\documentclass[11pt,a4paper]{amsart}
\usepackage[T1]{fontenc}
\usepackage{lmodern}
\usepackage[margin=1in]{geometry}
\usepackage{amsmath,amssymb,amsthm,mathtools,bm}
\usepackage{microtype,needspace,xcolor,enumitem,booktabs,mathrsfs,graphicx}
\usepackage{array}
\definecolor{VMink}{HTML}{172635}
\definecolor{VMblue}{HTML}{006992}
\definecolor{VMrust}{HTML}{A04615}
\usepackage{tikz}
\usetikzlibrary{arrows.meta}
\usepackage[colorlinks=true,linkcolor=blue!45!black,
citecolor=blue!45!black,urlcolor=blue!45!black]{hyperref}
\usepackage{bookmark}
\newtheorem{theorem}{Theorem}[section]
\newtheorem{proposition}[theorem]{Proposition}
\newtheorem{lemma}[theorem]{Lemma}
\newtheorem{corollary}[theorem]{Corollary}
\theoremstyle{remark}
\newtheorem{remark}{Remark}[section]
\newtheorem{definition}{Definition}[section]
\numberwithin{equation}{section}
\allowdisplaybreaks[1]
\setlist[enumerate,1]{label=\textup{(\alph*)},leftmargin=2.1em,
   itemsep=1.5pt,topsep=3pt,parsep=0pt}
\makeatletter
\renewcommand{\subsubsection}{\@startsection{subsubsection}{3}%
  \z@{\medskipamount}{\smallskipamount}{\normalfont\bfseries}}
\let\VMbeginthm\@begintheorem
\def\@begintheorem#1#2[#3]{%
  \bookmark[level=3,dest=\@currentHref]{#1 #2. #3}%
  \VMbeginthm{#1}{#2}[#3]\leavevmode}
\newcommand{\VMproofmark}[2]{%
  \pdfbookmark[3]{Proof of #1 \getrefnumber{#2}}{proof.#2}}
\makeatother
\newcommand{\R}{\mathbb R}
\newcommand{\Z}{\mathbb Z}
\newcommand{\T}{\mathbb T}
\newcommand{\Sph}{\mathbb S}
\newcommand{\dd}{\,\mathrm d}
\newcommand{\eps}{\varepsilon}
\newcommand{\Div}{\operatorname{div}}
\newcommand{\curl}{\operatorname{curl}}
\newcommand{\supp}{\operatorname{supp}}
\newcommand{\sgn}{\operatorname{sgn}}
\newcommand{\FF}{\mathcal F}
\newcommand{\GG}{\mathcal G}
\newcommand{\pB}{\mathfrak b}
\newcommand{\cA}{\mathcal A}
\newcommand{\cC}{\mathcal C}
\newcommand{\cD}{\mathcal D}
\newcommand{\cJ}{\mathcal J}
\newcommand{\cL}{\mathcal L}
\newcommand{\cM}{\mathcal M}
\newcommand{\cP}{\Upsilon}
\newcommand{\Pbd}{\mathsf{P}}
\newcommand{\Vmax}{V_{ \max }}
\newcommand{\cR}{\mathcal R}
\newcommand{\cS}{\mathcal S}
\newcommand{\cT}{\mathcal T}
\newcommand{\cV}{\mathcal V}
\newcommand{\one}{\mathbf 1}
\newcommand{\wD}{\mathfrak D}
\newcommand{\refl}{\mathsf D}
\newcommand{\side}{\mathsf S}

\newcommand{\bg}{\mathcal E_b}
\newcommand{\holder}[1]{\mathcal X^{ #1 }}
\newcommand{\stephead}[1]{\par\smallskip\noindent\emph{#1.}\enspace}
\newcounter{VMproof}
\newcounter{VMstep}[VMproof]
\AddToHook{env/proof/begin}{\stepcounter{VMproof}}
\newcommand{\proofstep}[1]{%
  \par\smallskip\noindent\refstepcounter{VMstep}%
  \textup{Step~\theVMstep.}\enspace\emph{#1.}\enspace}
\newcommand{\DOne}{\partial_{ x_1 }}
\newcommand{\gradx}{\nabla_x}
\title[Finite-time blowup in the Vlasov--Maxwell system]{Finite-time blowup in the nonrelativistic Vlasov--Maxwell system}
\author[F.M. Huang]{Feimin Huang}
\address[F.M. Huang]{State Key Laboratory of Mathematical Sciences,
Academy of Mathematics and Systems Science, Chinese Academy of Sciences,
Beijing 100190, China; School of Mathematical Sciences,
University of Chinese Academy of Sciences, Beijing 100049, China}
\email{fhuang@amt.ac.cn}

\author[J.P. Wu]{Jingpeng Wu}
\address[J.P. Wu]{Department of Applied Mathematics,
Nanjing Forestry University, Nanjing 210000, China}
\email{jp.wu@njfu.edu.cn}

\author[H. Xiong]{Hang Xiong}
\address[H. Xiong]{School of Mathematics and Computational Science,
Xiangtan University, Xiangtan 411105, China}
\email{hbear0810@amss.ac.cn}

\date{}

\begin{document}
\begin{abstract}
We construct smooth initial data for the nonrelativistic
Vlasov--Maxwell system such that the first singularity occurs
at a finite time $T$ and is confined to a single prescribed
point $x_*$. The construction covers the four pairs of spatial
and velocity dimensions $(1,2)$, $(2,2)$, $(2,3)$ and $(3,3)$.
Particle speeds, densities, currents and electromagnetic fields
remain bounded, while the $L^\infty$ norm of the spatial field
gradient tends to infinity in every neighborhood of $x_*$ as
$t\uparrow T$. For a neutral pair of oppositely charged species
with zero background, we obtain compactly supported data with
finite energy and arbitrarily small initial particle speeds.

The blowup is driven by a cascade of wave--particle resonances.
When the longitudinal velocity of a particle matches that of
a wave, the projection of its trajectory onto the $(t,x_1)$-plane
is tangent to a light ray. We arrange for many such tangencies
to occur in a narrow strip between neighboring light rays.
The resulting transverse current generates an electromagnetic
wave that prepares the next group of particles for resonance.
As the resonance times approach $T$, the wave amplitudes tend
to zero, while the ratio of amplitude to longitudinal width
tends to infinity.

We further identify the particles responsible for gradient
amplification and show that, on the scale of a single wave,
the rescaled electromagnetic field converges to the sum
of two counterpropagating waves.
\end{abstract}
\maketitle
\setcounter{tocdepth}{1}
\tableofcontents

\section{Introduction}\label{sec:intro}
The Vlasov--Maxwell system describes a collisionless plasma in
which charged particles interact through their self-consistent
electromagnetic field. It couples kinetic transport nonlinearly
to hyperbolic wave propagation. For the relativistic system,
the continuation criterion of Glassey and Strauss \cite{GS}
precludes singularity formation as long as the momentum support
remains bounded. Under this hypothesis particle speeds stay
uniformly below the wave speed.

In the nonrelativistic system the component of the particle
velocity in the direction of wave propagation can reach or exceed
the wave speed. Can the resulting wave--particle resonance lead to a
finite-time singularity while all particle speeds remain bounded?
We answer this question in the affirmative in one, two and three
space dimensions. 

\subsection{The Cauchy problem}
We consider the nonrelativistic Vlasov--Maxwell system with spatial
dimension $d_x$ and velocity dimension $d_v$, where
\[
 (x,v)\in\R^{d_x}\times\R^{d_v},\qquad
 (d_x,d_v)\in\{(1,2),(2,2),(2,3),(3,3)\}.
\]
Normalizing the wave speed and particle masses to one, the equations are
\begin{equation}\label{VM}
\begin{gathered}
 \partial_t f_\sigma+\pi v\cdot\nabla_x f_\sigma+
       \sigma K_\FF\cdot\nabla_v f_\sigma=0,\qquad \sigma\in\Sigma,\\
 \partial_t E-\curl B=-j,\qquad \partial_t B+\curl E=0,\\
 \Div E=\rho-b,\qquad \Div B=0,\qquad
 (\rho,j)=\sum_{\sigma\in\Sigma}\sigma
             \int_{\R^{d_v}}(1,v)f_\sigma\dd v .
\end{gathered}
\end{equation}
Here $\FF=(E,B)$ and $K_\FF=E+v\times B$. For one species
we take $\Sigma=\{1\}$, write $f=f_1$ and allow a stationary
background charge density $-b$. For two species we take
$\Sigma=\{1,-1\}$ and $b=0$.

In \eqref{VM}, $\pi v$ is the projection of $v$ onto the active
spatial coordinates. We use the three-dimensional operators
$\curl$ and $\Div$, setting the derivatives listed in the last
column to zero.
\begin{center}
\small
\setlength{\tabcolsep}{3pt}
\renewcommand{\arraystretch}{1.12}
\begin{tabular*}{\linewidth}{@{\extracolsep{\fill}}cccccc@{}}
\toprule
$(d_x,d_v)$ & $x$ & $\pi v$ & $E$ & $B$ & Omitted derivatives \\
\midrule
$(1,2)$ & $x_1$ & $v_1$
  & $(E_1,E_2,0)$ & $(0,0,B_3)$
  & $\partial_{x_2},\partial_{x_3}$ \\
$(2,2)$ & $(x_1,x_2)$ & $(v_1,v_2)$
  & $(E_1,E_2,0)$ & $(0,0,B_3)$
  & $\partial_{x_3}$ \\
$(2,3)$, $x_1x_2$-plane & $(x_1,x_2)$ & $(v_1,v_2)$
  & $(E_1,E_2,E_3)$ & $(B_1,B_2,B_3)$
  & $\partial_{x_3}$ \\
$(2,3)$, $x_1x_3$-plane & $(x_1,x_3)$ & $(v_1,v_3)$
  & $(E_1,E_2,E_3)$ & $(B_1,B_2,B_3)$
  & $\partial_{x_2}$ \\
$(3,3)$ & $(x_1,x_2,x_3)$ & $(v_1,v_2,v_3)$
  & $(E_1,E_2,E_3)$ & $(B_1,B_2,B_3)$
  & --- \\
\bottomrule
\end{tabular*}
\end{center}

\noindent
We write $x=(x_1,y)$ and $v=(v_1,w)$, where $y\in\R^{d_x-1}$
and $w\in\R^{d_v-1}$ retain their original coordinate indices. We omit $y$ when $d_x=1$. For $d_v=2$ we identify $v=(v_1,v_2)$ with $(v_1,v_2,0)$ in
$v\times B$ and in the integral defining $j$. 
For $(d_x,d_v)=(2,3)$, the two coordinate representations
are equivalent up to a rotation about the $x_1$-axis.

Unless otherwise stated, we assume that the initial data
$(f_{\sigma,0},E_0,B_0)$ are smooth,
that $f_{\sigma,0}\ge0$ for every $\sigma\in\Sigma$,
and that the compatibility conditions
\[
  \Div E_0=\rho_0-b,\qquad \Div B_0=0,
  \qquad
  \rho_0=\sum_{\sigma\in\Sigma}\sigma
  \int_{\R^{d_v}} f_{\sigma,0}\dd v
\]
hold. For a compactly supported density $h$, the Coulomb
field in the active spatial coordinates is
\begin{equation}\label{data}
 \cC[h](x)=\frac1{|\Sph^{ d_x-1 }|}
        \int_{ \R^{d_x} }\frac{x-z}{|x-z|^{d_x}}h(z)\dd z.
\end{equation}
Its components in the omitted directions are zero. We write
$\Vmax$ for the maximal particle speed and $R,L_-$ for the two
transverse wave components given by
\[
 \Vmax(t)=\sup_{ \sigma,\,(x,v)\in\supp f_\sigma(t) } |v|,\qquad
 R=\tfrac12(E_2+B_3),\qquad L_-=\tfrac12(B_3-E_2).
\]

\subsection{Previous work}
The local-in-time well-posedness of the three-dimensional
nonrelativistic Vlasov--Maxwell system was proven in
\cite{Asano,Degond,Wollman82,Wollman84,Wollman87}.
DiPerna and Lions \cite{DL} used compactness of velocity averages
to construct global weak solutions of both the relativistic
and nonrelativistic systems. Rein \cite{Rein} simplified the proof
in the relativistic case.

A continuation criterion based on bounded momentum support
was established by Glassey and Strauss \cite{GS} for classical
solutions of the three-dimensional relativistic system. See also
\cite{KS,BGP03} for alternative proofs and \cite{BGP} for
related nonresonant smoothing estimates. Further
continuation criteria were developed by Luk and Strain \cite{LS14,LS16}.

For $(d_x,d_v)=(1,2)$, $(2,2)$ and $(2,3)$, Glassey and
Schaeffer \cite{GSch90,GSch98a,GSch98b,GSch97} established
global existence of classical solutions to the relativistic
system for initial data of arbitrary size.
In three dimensions, global existence was established
by Glassey and Strauss \cite{GS87} for small, compactly supported
data and by Glassey and Schaeffer \cite{GSch88} for nearly neutral
plasmas with possibly large particle distributions. Wei and Yang
\cite{WY21} allowed arbitrarily large initial electromagnetic fields
with suitable decay, provided the initial particle distribution is
sufficiently small in a weighted supremum norm. Wang
\cite{Wang2022RVM1,Wang2026RVM2} proved global existence for
cylindrically symmetric data of arbitrary size with suitable
regularity and decay.
More recently, a preprint by OpenAI~\cite{OpenAI2026RVM}
announced global classical existence for general smooth
compactly supported particle data.

For the nonrelativistic Vlasov--Maxwell system, Asano and Ukai
\cite{AU86} and Degond \cite{Degond} established the Vlasov--Poisson
limit $c\to\infty$ for suitable smooth data on a time interval
independent of the speed of light $c$. Schaeffer \cite{Sch86}
proved the corresponding result for the relativistic system.
Ben-Artzi, Calogero and Pankavich \cite{BCPvp,BCPrvm} constructed
smooth, spherically symmetric global solutions of both
Vlasov--Maxwell systems with $B=0$ for which $\|\rho\|_\infty$
and $\|E\|_\infty$ grow from arbitrarily small to arbitrarily
large values.
Zhang \cite{Zhang19} obtained the same growth for the corresponding
Vlasov--Poisson systems with arbitrarily small initial $C^k$ norms
of $\rho$ and $E$ for any fixed integer $k\geq1$.
For the two-dimensional nonrelativistic Vlasov--Maxwell system
with $B\not\equiv0$, Zhang \cite{Zhang} obtained analogous growth
of the density and radial electric field, assuming $C^1$ existence
up to the focusing time.

In these focusing results the initial data depend on the prescribed
size of the density and the electric field. In Theorem~\ref{main}
a single choice of initial data yields finite-time blowup of the
field gradient as in \eqref{intro:point}, while the density and the
electric field remain bounded.

For a one-dimensional nonrelativistic model with a scalar field
transported at unit speed, Nguyen and Pankavich
\cite[Theorem~4.1]{NP} proved global existence when the initial
field is nonnegative and the initial velocity support lies in
$(1,\infty)$. For general smooth data, they also obtained an
a priori $C^{0,1/2}$ estimate for the scalar field in space and time
\cite[Theorem~5.1]{NP}.
G\'erard and Pallard \cite{GP} gave conditions for global existence
and for finite-time blowup in a mean-field model of resonant
transport.

As Glassey \cite[p.~159]{Glassey96} observed, the denominator
$1+v\cdot\omega$, $\omega\in\Sph^2$, in the nonrelativistic
analogue of the three-dimensional Glassey--Strauss representation
can vanish at finite velocities. For wave speed $c$ and
$\omega\in\Sph^{d_x-1}$, the corresponding resonant hyperplane
$\pi v\cdot\omega=-c$ leaves every bounded velocity set as $c\to\infty$.
In the nonrelativistic $(1,2)$ system with $c=1$, the characteristics of
$R$ and $L_-$ have speeds $1$ and $-1$, respectively. A particle
trajectory is tangent to one of these characteristics precisely
when $v_1=1$ or $v_1=-1$, irrespective of $v_2$.
Glassey, Pankavich and Schaeffer \cite{GPS} proved global existence
when $f_0$ is even in $v_2$ and $E_{2,0}=B_{3,0}=0$. Then $j_2$
vanishes identically and the system reduces to Vlasov--Poisson.
For compactly supported, globally neutral data, they obtained
bounds on the velocity support and the fields on every finite
interval of classical existence without assuming this symmetry.
For each $\eps>0$ they also bounded $|\partial_x f|+|\nabla_v f|$
uniformly where
$\bigl||v_1|-1\bigr|>\eps$.

Carrillo and Labrunie \cite{CL06} established global existence of
weak solutions and local existence of characteristic solutions for
a one-dimensional nonrelativistic Vlasov--Maxwell model with
vanishing transverse canonical momentum.
For a reduced model with fixed transverse canonical momentum,
Schaeffer \cite{Schaeffer16} investigated numerically whether
the interaction of a steep electromagnetic wave with particles
near $v_1=1$ could lead to blowup. In his simulations the spatial
derivatives of the fields grew only modestly.
For the full $(1,2)$ system, it remained open whether the first
derivatives of $f$ could become unbounded in finite time near
the resonant velocities $v_1=\pm1$.

\subsection{Main results}
For each solution constructed below, let $[0,T)$ be the maximal
interval of smooth existence.
On compact subintervals the velocity support and all spatial
derivatives of the fields are bounded, and the distributions
agree with their far-field values outside a compact spatial set.

\begin{definition}[Regular and singular points]
Suppose $T<\infty$. A point $x$ is \emph{regular} if the solution
extends across $T$ near $(T,x)$ as a smooth solution of \eqref{VM}
for all velocities, with locally bounded velocity support.
The remaining points form the singular set $\cS_T$.
\end{definition}

\Needspace{13\baselineskip}
\begin{theorem}[First singularity at a prescribed point]\label{main}
Fix $(d_x,d_v)\in\{(1,2),(2,2),(2,3),(3,3)\}$,
$x_*\in\R^{d_x}$ and $\sigma_0,T_0>0$.
Consider the following three classes of smooth initial data
$(f_{\sigma,0},E_0,B_0)$ satisfying the compatibility conditions
for \eqref{VM}, with $0\le f_{\sigma,0}\not\equiv0$ for every
$\sigma\in\Sigma$.
\begin{enumerate}
\item \textup{One species, $b=0$.}
We require $f_0,E_0-\cC[\rho_0],B_0\in C_c^\infty$.
On the line $E_{1,0}=\cC[\rho_0]_1$ equals $\pm M/2$ near
$\pm\infty$, respectively, where $M=\int\rho_0\dd x$.

\item \textup{One species, $b\not\equiv0$.}
Prescribe $b\ge0$ with $b-b_\infty\in C_c^\infty(\R^{d_x})$
for some $b_\infty\ge0$. Assume that near $x_*$
\begin{equation}\label{intro:localb}
 b(x)=
 \begin{cases}
 b_c\big(e\cdot(x-x_*)\big), & d_v=3,\\
 0, & d_v=2,
 \end{cases}
\end{equation}
for a smooth $b_c$ and a unit vector $e\in\R^{d_x}$.
On the line assume also that $b$ is positive somewhere on each
side of $x_*$. Fix any $0\le F_\infty\in C_c^\infty(\R^{d_v})$
with $\int(1,v)F_\infty\dd v=(b_\infty,0)$. We require
\[
 f_0-F_\infty,\ E_0,\ B_0\in C_c^\infty,\qquad
 \int_{\R^{d_x}}(\rho_0-b)\dd x=0 .
\]
On the line the balance holds separately on each side of $x_*$.

\item \textup{Two species, $b=0$.}
All data are compactly supported and
$\iint f_{+,0}\dd x\dd v=\iint f_{-,0}\dd x\dd v>0$.
\end{enumerate}
In each case we require $\Vmax(0)<\sigma_0$, except in
\textup{(b)} with $b_\infty>0$, where the initial velocities
must lie in $\supp F_\infty\cup\{|v|<\sigma_0\}$.

Then in each class there exist initial data for which the maximal
smooth solution satisfies
\begin{equation}\label{intro:life}
 0<T<T_0,\qquad \cS_T=\{x_*\},\qquad
 \sup_{0\le t<T}\big(\|\FF(t)\|_\infty+\Vmax(t)\big)<\infty .
\end{equation}
The distributions and fields extend continuously to $T$, and
the densities and currents remain bounded. In case \textup{(c)}
on the line, the solution also satisfies
$f_-(t,x,v_1,v_2)=f_+(t,x,v_1,-v_2)$, so $\rho=j_1=E_1=0$.

In all three cases one can choose coordinates so that, for every
ball $B$ centered at $x_*$,
\begin{equation}\label{intro:point}
 \lim_{t\uparrow T}\|\gradx\FF(t)\|_{L^\infty(B)}=\infty,\qquad
 \limsup_{t\uparrow T}\DOne E_2(t,x_*)=+\infty .
\end{equation}

No nonnegative $C^1$ solution with these data exists on $[0,T]$
if its velocity support is bounded on each $[0,s]$, $s<T$, or if
it satisfies any other applicable condition of Lemma~\ref{uniqueness}.
\end{theorem}

\begin{remark}[Background and symmetry]
For $d_v=3$ we align the $x_3$-axis with $e$ in \eqref{intro:localb}
when $b$ does not vanish identically near $x_*$. Locally constant backgrounds
are allowed, in particular at any $x_*\notin\supp(b-b_\infty)$.
For $d_v=2$ we require $x_*\notin\supp b$.

On the line in \textup{(b)}, integrating
$\partial_{x_1}E_{1,0}=\rho_0-b$ on each half-line shows that
the two balances are equivalent to $E_{1,0}(x_*)=0$ since
$E_{1,0}$ has compact support.
Positivity somewhere on each side is automatic if $b_\infty>0$.
If $b_\infty=0$, the data satisfy the neutrality hypothesis
of \cite{GPS}, with $j_2\not\equiv0$ and crossings of $|v_1|=1$.
By \cite[Theorem~2.2]{GPS}, the weighted integrals of
$\|\partial_x f\|_{L^\infty(B\times\R^2)}$ in Corollary~\ref{weighted}
become finite upon restricting to $\bigl||v_1|-1\bigr|>\eps$
for any $\eps>0$.

In \textup{(a)} and \textup{(c)} we may impose
\begin{equation}\label{inversion}
 f_{\sigma,0}(2x_*-x,-v)=f_{\sigma,0}(x,v),\quad
 E_0(2x_*-x)=-E_0(x),\quad B_0(2x_*-x)=B_0(x).
\end{equation}
The same holds in \textup{(b)} if $b$ is even about $x_*$ and
$F_\infty$ is even in $v$. For compactly supported particle data
this fixes the center of mass at $x_*$. The central families satisfy \eqref{core:side}
even for asymmetric exterior data.
\end{remark}

\begin{remark}[Initial speed and energy]
The initial fields may be large and some particles later exceed
the wave speed. The total energy is finite in \textup{(a)} for
$d_x=3$, in \textup{(b)} for $b_\infty=0$, and in \textup{(c)}
in every dimension.
In \textup{(b)} with $b_\infty>0$ the field energy and the absolute mass of the
perturbation are finite. For $d_x=3$ and $b=0$, the scaling in
Corollary~\ref{weighted} makes the mass, initial energy and lifespan
simultaneously arbitrarily small while increasing $\|f_{\sigma,0}\|_\infty$.

In \textup{(a)} the field energy is infinite on the line and in
the plane. This follows from the constant tails on the line and
from \eqref{data} in the plane, where the leading term of $E_0$
at infinity is $M(x-x_*)/(2\pi|x-x_*|^2)$ with $M=\int\rho_0\dd x>0$.
The remainder is $O(|x-x_*|^{-2})$, so the divergence is logarithmic.
\end{remark}

\subsection{Wave--particle resonance and the singularity profile}
The waves responsible for the growth in \eqref{intro:point}
propagate along the $x_1$-axis. The transverse current $j_2$
couples them to the particles. Indeed, Maxwell's equations give
\begin{equation}\label{intro:ray}
   (\partial_t+\DOne)R
        =\tfrac12(\partial_{ x_3 }B_1+\partial_{ x_2 }E_1-j_2).
\end{equation}
Along $x_1=t+q$ with fixed transverse coordinates, the left side
is an ordinary time derivative. In the \emph{planar} motion of
Proposition~\ref{reduction}\textup{(c)} the dynamical field depends only
on $t,x_1$. The change in $R$ along a ray is then the integral of
$-j_2/2$. The resulting magnetic field acts on the longitudinal
velocity of the next group through $\sigma v_2B_3$.

The construction uses smooth incident waves to steer successive
groups of particles through resonance. To determine which particles
supply the growing force gradient, we mark a fraction of each
sufficiently late group and follow it from the initial surface
through the turn. We compare its field with the full field along
the paths of the next group and at $x_*$. The marked fraction of
the mass tends to zero.

We include the initial Coulomb field of each marked group and the
field generated by its current from time zero. For a transported
part $g$ of one species, possibly the entire species, write
$(\rho_g,j_g)=\int(1,v)g\dd v$ and, when $g$ is integrable, set
$M(g)=\int\rho_g\dd x$. Denote the free Maxwell group by $U_M$.
For $g$ with compact initial support put
\begin{equation}\label{emit:operators}
 \begin{aligned}
 \cD_a[g](t)&=\int_a^t U_M(t-s)(-j_g(s),0)\dd s,\qquad 0\le a\le t,\\
 \cM[g](t)&=(\cC[\rho_g(0)],0)+\cD_0[g](t).
 \end{aligned}
\end{equation}
The operators are defined without the charge sign. Bounded speeds preserve
compact support on closed time intervals before $T$. The continuity
equation $\partial_t\rho_g+\Div j_g=0$ conserves $M(g)$ and gives
$\rho_g(t)-\rho_g(a)$ as the divergence of the electric component of
$\cD_a[g]$. The free group fixes the curl-free Coulomb field.

For a field $G=(G^E,G^B)$, with electric part $G^E$ and magnetic
part $G^B$, write $K_G=G^E+v\times G^B$.
We differentiate $K_G$ in space at fixed $v$.

On the line we omit all restrictions on $y$ and drop the transverse entries in
points such as $(x_1,0)$ and directions $z$, so $z_1=z$.
Center the transverse coordinates at $x_*$, write $x_*=(T+q_\infty,0)$,
and put $\lambda_\sigma=1/|\Sigma|$. The side index $\nu$ takes the values $L$ and $R$ for the left and
right families, with signs $+1$ and $-1$, respectively.
The incoming longitudinal velocity is close to $+1$ on the left and
to $-1$ on the right. The letter $R$ in \eqref{intro:ray} denotes the
right-going wave component.

\begin{theorem}[Wave--particle resonance and gradient amplification]\label{main:transfer}
For the solutions constructed in Theorem~\ref{main}, there are
times $a_i,t_{p,i}$ and slope scales $H_i>0$ such that
\[
 a_i<t_{p,i}<a_{i+1},\qquad a_i\uparrow T,\qquad
 H_i\to\infty,\qquad H_{i+1}/H_i\to\infty .
\]
For each $\sigma\in\Sigma$ there are particle groups $f_i^\sigma$
on the left with marked parts $g_i^\sigma$. Both are compactly
supported at $t=0$ and transported by the characteristic flow of
species $\sigma$. For fixed $\sigma$ the groups have pairwise
disjoint positivity sets. For all sufficiently large $i$,
\[
 0\le g_i^\sigma\le f_i^\sigma\le f_\sigma,\qquad
 0<\frac{M(g_i^\sigma)}{M(f_i^\sigma)}\longrightarrow0 .
\]

Let $A_i=\sum_{\tau\in\Sigma}\tau\cM[g_i^\tau]$.
For all sufficiently large $i$, uniformly along the marked paths
with $g_i^\sigma>0$ throughout preparation $a_i\le t\le t_{p,i}$,
\[
\sigma\DOne(K_\FF)_1
   =\sigma\DOne(K_{A_{i-1}})_1+o(H_i)=(1+o(1))H_i.
\]
Each such path then crosses $v_1=1$ in $(t_{p,i},a_{i+1})$ with
$\dot v_1<0$ and $\sigma v_2=1+o(1)$ at the crossing.

The marked current accounts for the leading change in slope
along the next light ray. We have
$\sqrt{H_i}(t_{p,i}-a_i)\to\infty$, and there are $q_i\to q_\infty$
such that, for each $\sigma\in\Sigma$ and both $h=f_\sigma$ and
$h=g_i^\sigma$,
\begin{equation}\label{intro:transfer}
 \begin{aligned}
  H_i^{ -1 }\DOne R(a_i,a_i+q_i,0)&\longrightarrow1,\\
  -\frac{\sigma}{2H_{ i+1 }}\int_{ a_i }^{ a_{ i+1 } }
       \DOne(j_h)_2(t,t+q_{ i+1 },0)\dd t&\longrightarrow\lambda_\sigma .
 \end{aligned}
\end{equation}
The corresponding assertions on the right follow by
\eqref{core:side}. There $v_1$ crosses $-1$ with $\dot v_1>0$
and $\sigma v_2=-1+o(1)$.
\end{theorem}

We now compare the waves from the two sides near $(T,x_*)$.
Write $f^\sigma_{i,L}=f_i^\sigma$ and $g^\sigma_{i,L}=g_i^\sigma$,
and denote the corresponding groups and marked parts on the right
by $f^\sigma_{i,R}$ and $g^\sigma_{i,R}$. The field of each marked
part, including its charge sign, is
\[
 A^\sigma_{i,\nu}=\sigma\cM[g^\sigma_{i,\nu}],\qquad
 A_i=\sum_{\tau\in\Sigma} A^\tau_{i,L}.
\]
For a sequence of wave widths $\ell_i\downarrow0$, the two
families contribute equally to the leading term of $\DOne E_2$
at $(T-s\ell_i,x_*)$, uniformly for $7/5\le s\le8/5$.
We give the contributions of the individual species
in \eqref{intro:two}.

Identify $L,R$ with $\nu=+1,-1$, respectively, and put
$\mathbf e_\nu=(\nu e_2,e_3)$. With $H_i$ as in
Theorem~\ref{main:transfer}, the transition heights $\kappa_i>0$
in \eqref{axis:rise} satisfy
\[
 \kappa_i\ell_i H_i\longrightarrow0,\qquad
 \kappa_i H_i\longrightarrow\infty .
\]
Let $\Phi$ be the smooth transition from zero to one on
$[5/4,7/4]$, constant elsewhere, fixed before
Proposition~\ref{sym:atlas}. For any field $G$ put
\[
 (\mathscr S_iG)(s,z)=
 \frac{G(T-\ell_i s,x_*+\ell_i z)}{\kappa_i\ell_iH_i},
 \qquad 0\le s\le T/\ell_i,\quad z\in\R^{d_x} .
\]

\begin{theorem}[Asymptotic profile on the scale of one wave]\label{first:profile}
For the solutions and marked groups of Theorem~\ref{main:transfer},
on each fixed bounded closed cylinder in $s\ge0$ we have, as $i\to\infty$,
\begin{equation}\label{first:shape}
  \mathscr S_i\FF\longrightarrow
        \sum_{\nu=\pm1}\Phi(s+\nu z_1)\mathbf e_\nu .
\end{equation}
The convergence holds in $C^{0,\alpha}$ for every $0<\alpha<1$
and, through first derivatives, in $C_s L^r_z$ for every $1\le r<\infty$.
At $s=0$ the first derivatives are understood as $L^r_z$ traces
from $s>0$.
For each $\sigma\in\Sigma$ and $\nu=\pm1$, the individual marked fields satisfy
\begin{equation}\label{first:emitted}
 \mathscr S_i A^\sigma_{i-1,\nu}\longrightarrow
 \lambda_\sigma\big(\Phi(s+\nu z_1)-1\big)\mathbf e_\nu
 \qquad\text{in }C^1 .
\end{equation}
\end{theorem}

\begin{figure}[!htbp]
\centering
\resizebox{.985\linewidth}{!}{%
\begin{tikzpicture}[font=\small,>=Stealth,draw=VMink,text=VMink,
  ax/.style={->,line width=.48pt},guide/.style={VMink!60,densely dotted,thin}]
\begin{scope}[x=1.44cm,y=1.16cm]
  \node at (0,4.34) {\textup{(a)}\quad Transition bands in $(z_1,s)$};
  \begin{scope}
    \clip (-2.20,0) rectangle (2.20,3.84);
    \fill[VMblue!13] (-2.4,3.65)--(-2.4,4.15)--(2.25,-.5)--(2.25,-1)--cycle;
    \fill[VMrust!17] (-2.25,-1)--(-2.25,-.5)--(2.4,4.15)--(2.4,3.65)--cycle;
    \fill[VMink!21] (0,1.25)--(.25,1.5)--(0,1.75)--(-.25,1.5)--cycle;
    \foreach \v in {1.25,1.75}{
      \draw[VMblue,line width=.5pt] (-2.3,{\v+2.3})--(2.3,{\v-2.3});
      \draw[VMrust,dashed,line width=.58pt] (-2.3,{\v-2.3})--(2.3,{\v+2.3});
    }
    \draw[VMblue,->,line width=1.05pt] (-1.94,3.44)--(-1.32,2.82);
    \draw[VMrust,->,line width=1.05pt] (1.94,3.44)--(1.32,2.82);
    \draw[guide] (-2.2,3.5)--(0,3.5);
    \draw[VMink!74,dash pattern=on 2.2pt off 2.1pt] (-2.2,1.5)--(.45,1.5);
    \draw[guide] (0,0)--(0,3.83);
    \draw[VMink,line width=2.8pt,line cap=round] (0,1.4)--(0,1.6);
  \end{scope}
  \draw[ax] (-2.2,0)--(2.43,0) node[right] {$z_1$};
  \draw[ax] (-2.2,0)--(-2.2,4) node[above] {$s$};
  \foreach \v/\lab in {1.5/{3/2},3.5/{7/2}}{
     \draw (-2.2,\v)--(-2.26,\v) node[left] {$\lab$};}
  \foreach \v in {-2,0,2}{\draw (\v,0)--(\v,-.065) node[below] {$\v$};}
  \node[VMblue,rotate=-38.86,inner sep=1pt] at (-1.28,2.23) {$s+z_1$};
  \node[VMrust,rotate=38.86,inner sep=1pt] at (1.28,2.23) {$s-z_1$};
  \fill[VMink] (0,0) circle (1.75pt);
  \fill[VMink] (0,3.5) circle (1.55pt);
  \node[right,inner sep=3.6pt] at (0,3.5) {$\Phi'(s)=0$};
  \draw[VMink!85,->,line width=.5pt] (-.39,3.32)--(-.39,2.61);
  \node[anchor=east,inner sep=2pt] at (-.39,2.99) {$t$};
  \node[fill=white,inner sep=1.8pt] at (0,.37) {\footnotesize $t=T$};
  \node[anchor=west,inner sep=1.6pt] at (.49,1.50)
       {\footnotesize $t_i=T-\tfrac32\ell_i \uparrow T$};
  \node at (0,-.75) {$s=(T-t)/\ell_i,\qquad \tfrac54<s\pm z_1<\tfrac74$};
\end{scope}
\begin{scope}[xshift=8.72cm,x=20.7cm,y=2.03cm]
  \node at (0,2.48) {\textup{(b)}\quad Limiting electric field at $s=3/2$};
  \begin{scope}[shift={(0,1.07)}]
    \draw[guide] (0,-1.03)--(0,1.03);
    \foreach \v in {-1,1}{\draw[guide] (-.15,\v)--(.15,\v);}
    \draw[ax] (-.15,-1.07)--(-.15,1.18);
    \draw[ax] (-.15,0)--(.163,0) node[right] {$z_1$};
    \foreach \v in {-1,0,1}{\draw (-.15,\v)--(-.154,\v) node[left] {$\v$};}
    \foreach \v in {-0.1,0,0.1}{\draw (\v,-1.07)--(\v,-1.107) node[below] {$\v$};}
    \draw[VMink!55,thin] (-.15,-1.07)--(.15,-1.07);
    % P(z)=Phi(3/2+z). The derivative of P on |z|<1/4 is proportional
    % to exp(-1/(1/16-z^2)), normalized to unit integral. Step 0.001.
    \def\VMtransition{plot coordinates {
        (-0.150,0.00000559) (-0.149,0.00000687) (-0.148,0.00000841) (-0.147,0.00001025)
        (-0.146,0.00001244) (-0.145,0.00001504) (-0.144,0.00001812) (-0.143,0.00002175)
        (-0.142,0.00002602) (-0.141,0.00003103) (-0.140,0.00003687) (-0.139,0.00004368)
        (-0.138,0.00005158) (-0.137,0.00006072) (-0.136,0.00007127) (-0.135,0.00008341)
        (-0.134,0.00009734) (-0.133,0.00011328) (-0.132,0.00013149) (-0.131,0.00015222)
        (-0.130,0.00017576) (-0.129,0.00020245) (-0.128,0.00023261) (-0.127,0.00026664)
        (-0.126,0.00030492) (-0.125,0.00034792) (-0.124,0.00039609) (-0.123,0.00044996)
        (-0.122,0.00051006) (-0.121,0.00057700) (-0.120,0.00065139) (-0.119,0.00073391)
        (-0.118,0.00082528) (-0.117,0.00092626) (-0.116,0.00103765) (-0.115,0.00116033)
        (-0.114,0.00129519) (-0.113,0.00144321) (-0.112,0.00160538) (-0.111,0.00178278)
        (-0.110,0.00197653) (-0.109,0.00218781) (-0.108,0.00241785) (-0.107,0.00266794)
        (-0.106,0.00293943) (-0.105,0.00323372) (-0.104,0.00355229) (-0.103,0.00389665)
        (-0.102,0.00426839) (-0.101,0.00466915) (-0.100,0.00510062) (-0.099,0.00556456)
        (-0.098,0.00606278) (-0.097,0.00659715) (-0.096,0.00716959) (-0.095,0.00778208)
        (-0.094,0.00843664) (-0.093,0.00913536) (-0.092,0.00988035) (-0.091,0.01067381)
        (-0.090,0.01151793) (-0.089,0.01241499) (-0.088,0.01336728) (-0.087,0.01437714)
        (-0.086,0.01544694) (-0.085,0.01657909) (-0.084,0.01777601) (-0.083,0.01904016)
        (-0.082,0.02037402) (-0.081,0.02178007) (-0.080,0.02326083) (-0.079,0.02481882)
        (-0.078,0.02645654) (-0.077,0.02817654) (-0.076,0.02998132) (-0.075,0.03187340)
        (-0.074,0.03385528) (-0.073,0.03592944) (-0.072,0.03809835) (-0.071,0.04036443)
        (-0.070,0.04273011) (-0.069,0.04519774) (-0.068,0.04776966) (-0.067,0.05044814)
        (-0.066,0.05323542) (-0.065,0.05613368) (-0.064,0.05914504) (-0.063,0.06227153)
        (-0.062,0.06551516) (-0.061,0.06887781) (-0.060,0.07236132) (-0.059,0.07596742)
        (-0.058,0.07969778) (-0.057,0.08355394) (-0.056,0.08753738) (-0.055,0.09164944)
        (-0.054,0.09589138) (-0.053,0.10026433) (-0.052,0.10476934) (-0.051,0.10940729)
        (-0.050,0.11417899) (-0.049,0.11908509) (-0.048,0.12412612) (-0.047,0.12930248)
        (-0.046,0.13461444) (-0.045,0.14006213) (-0.044,0.14564555) (-0.043,0.15136453)
        (-0.042,0.15721878) (-0.041,0.16320787) (-0.040,0.16933120) (-0.039,0.17558805)
        (-0.038,0.18197752) (-0.037,0.18849860) (-0.036,0.19515008) (-0.035,0.20193064)
        (-0.034,0.20883881) (-0.033,0.21587293) (-0.032,0.22303123) (-0.031,0.23031179)
        (-0.030,0.23771251) (-0.029,0.24523119) (-0.028,0.25286544) (-0.027,0.26061276)
        (-0.026,0.26847050) (-0.025,0.27643587) (-0.024,0.28450595) (-0.023,0.29267767)
        (-0.022,0.30094787) (-0.021,0.30931321) (-0.020,0.31777029) (-0.019,0.32631553)
        (-0.018,0.33494529) (-0.017,0.34365578) (-0.016,0.35244312) (-0.015,0.36130335)
        (-0.014,0.37023238) (-0.013,0.37922604) (-0.012,0.38828010) (-0.011,0.39739021)
        (-0.010,0.40655197) (-0.009,0.41576091) (-0.008,0.42501249) (-0.007,0.43430213)
        (-0.006,0.44362516) (-0.005,0.45297692) (-0.004,0.46235266) (-0.003,0.47174763)
        (-0.002,0.48115705) (-0.001,0.49057612) (0.000,0.50000000) (0.001,0.50942388)
        (0.002,0.51884295) (0.003,0.52825237) (0.004,0.53764734) (0.005,0.54702308)
        (0.006,0.55637484) (0.007,0.56569787) (0.008,0.57498751) (0.009,0.58423909)
        (0.010,0.59344803) (0.011,0.60260979) (0.012,0.61171990) (0.013,0.62077396)
        (0.014,0.62976762) (0.015,0.63869665) (0.016,0.64755688) (0.017,0.65634422)
        (0.018,0.66505471) (0.019,0.67368447) (0.020,0.68222971) (0.021,0.69068679)
        (0.022,0.69905213) (0.023,0.70732233) (0.024,0.71549405) (0.025,0.72356413)
        (0.026,0.73152950) (0.027,0.73938724) (0.028,0.74713456) (0.029,0.75476881)
        (0.030,0.76228749) (0.031,0.76968821) (0.032,0.77696877) (0.033,0.78412707)
        (0.034,0.79116119) (0.035,0.79806936) (0.036,0.80484992) (0.037,0.81150140)
        (0.038,0.81802248) (0.039,0.82441195) (0.040,0.83066880) (0.041,0.83679213)
        (0.042,0.84278122) (0.043,0.84863547) (0.044,0.85435445) (0.045,0.85993787)
        (0.046,0.86538556) (0.047,0.87069752) (0.048,0.87587388) (0.049,0.88091491)
        (0.050,0.88582101) (0.051,0.89059271) (0.052,0.89523066) (0.053,0.89973567)
        (0.054,0.90410862) (0.055,0.90835056) (0.056,0.91246262) (0.057,0.91644606)
        (0.058,0.92030222) (0.059,0.92403258) (0.060,0.92763868) (0.061,0.93112219)
        (0.062,0.93448484) (0.063,0.93772847) (0.064,0.94085496) (0.065,0.94386632)
        (0.066,0.94676458) (0.067,0.94955186) (0.068,0.95223034) (0.069,0.95480226)
        (0.070,0.95726989) (0.071,0.95963557) (0.072,0.96190165) (0.073,0.96407056)
        (0.074,0.96614472) (0.075,0.96812660) (0.076,0.97001868) (0.077,0.97182346)
        (0.078,0.97354346) (0.079,0.97518118) (0.080,0.97673917) (0.081,0.97821993)
        (0.082,0.97962598) (0.083,0.98095984) (0.084,0.98222399) (0.085,0.98342091)
        (0.086,0.98455306) (0.087,0.98562286) (0.088,0.98663272) (0.089,0.98758501)
        (0.090,0.98848207) (0.091,0.98932619) (0.092,0.99011965) (0.093,0.99086464)
        (0.094,0.99156336) (0.095,0.99221792) (0.096,0.99283041) (0.097,0.99340285)
        (0.098,0.99393722) (0.099,0.99443544) (0.100,0.99489938) (0.101,0.99533085)
        (0.102,0.99573161) (0.103,0.99610335) (0.104,0.99644771) (0.105,0.99676628)
        (0.106,0.99706057) (0.107,0.99733206) (0.108,0.99758215) (0.109,0.99781219)
        (0.110,0.99802347) (0.111,0.99821722) (0.112,0.99839462) (0.113,0.99855679)
        (0.114,0.99870481) (0.115,0.99883967) (0.116,0.99896235) (0.117,0.99907374)
        (0.118,0.99917472) (0.119,0.99926609) (0.120,0.99934861) (0.121,0.99942300)
        (0.122,0.99948994) (0.123,0.99955004) (0.124,0.99960391) (0.125,0.99965208)
        (0.126,0.99969508) (0.127,0.99973336) (0.128,0.99976739) (0.129,0.99979755)
        (0.130,0.99982424) (0.131,0.99984778) (0.132,0.99986851) (0.133,0.99988672)
        (0.134,0.99990266) (0.135,0.99991659) (0.136,0.99992873) (0.137,0.99993928)
        (0.138,0.99994842) (0.139,0.99995632) (0.140,0.99996313) (0.141,0.99996897)
        (0.142,0.99997398) (0.143,0.99997825) (0.144,0.99998188) (0.145,0.99998496)
        (0.146,0.99998756) (0.147,0.99998975) (0.148,0.99999159) (0.149,0.99999313)
        (0.150,0.99999441)
    }}
    % Symmetry gives -Phi(3/2-z)=P(z)-1, so the sum is 2P(z)-1.
    \draw[VMblue,line width=1.40pt,line join=round] \VMtransition;
    \begin{scope}[yshift=-2.03cm]
      \draw[VMrust,line width=1.40pt,line join=round,dash pattern=on 3.7pt off 1.7pt] \VMtransition;
      \begin{scope}[yscale=2]
        \draw[black,line width=1.03pt,line join=round] \VMtransition;
      \end{scope}
    \end{scope}
    \fill[VMblue] (0,.5) circle (1.65pt);
    \fill[VMrust] (0,-.5) circle (1.65pt);
    \fill[black] (0,0) circle (1.70pt);
    \node[VMblue] at (-.083,.66) {$\Phi(\tfrac32+z_1)$};
    \node[VMrust] at (.083,-.68) {$-\Phi(\tfrac32-z_1)$};
    \node[VMblue,anchor=east,inner sep=2pt] at (-.004,.5) {\footnotesize $1/2$};
    \node[VMrust,anchor=west,inner sep=2pt] at (.004,-.5) {\footnotesize $-1/2$};
    \draw[black,line width=.42pt] (.021,0.38137357)--(.047,.31)--(.061,.31)
      node[anchor=west,inner sep=2.5pt,text=black] {$E_{2,\mathrm{lim}}$};
  \end{scope}
  \node at (0,-.429) {$E_{2,\mathrm{lim}}(s,0)=0,\quad \partial_{z_1}E_{2,\mathrm{lim}}(s,0)=2\Phi'(s)$};
\end{scope}
\end{tikzpicture}%
}
\caption{The two waves in the limit \eqref{first:shape}.
\textup{(a)} Physical time increases downwards. The thick segment marks
$7/5\le s\le8/5$ at $z_1=0$. Both bands miss the center at $s=7/2$.
\textup{(b)} The plot magnifies $|z_1|\le0.15$ along the dashed line $s=3/2$.
The black curve is the sum of the two electric contributions.
At the center their values cancel and their slopes add. By~\eqref{axis:read},}
\label{fig:two-waves}
\par\nobreak\smallskip
{\centering$\displaystyle
 \partial_{x_1}E_2(t_i,x_*)\sim 2\kappa_i H_i\,\Phi'(\tfrac32)
 \longrightarrow +\infty,\qquad
 t_i=T-\tfrac32\ell_i\uparrow T .
$\par}
\end{figure}
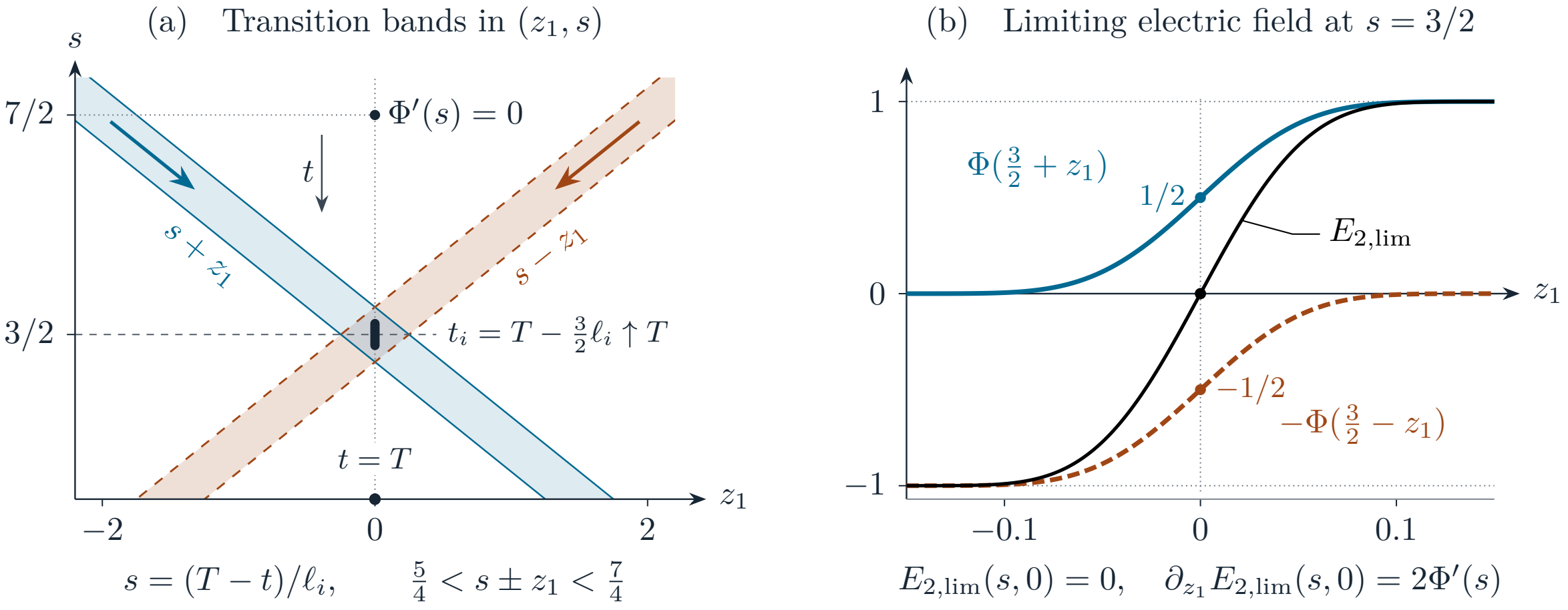

By \eqref{first:shape} and \eqref{first:emitted}, the rescaled field
remaining after subtraction of the marked fields of index $i-1$ on
both sides tends to $(0,2e_3)$.
Figure~\ref{fig:two-waves} shows the two contributions to the
electric component of the limiting profile. The pointwise
measurements for the original field at $x_*$ are given separately
in Proposition~\ref{sym:directions}.

\subsection{Proof strategy}

The argument is organized in two parts.
In Sections~\ref{sec:one}--\ref{sym:pair} we prove Theorem~\ref{main}
by constructing smooth initial data for which the first singularity
occurs in finite time at a single prescribed point.
We then study the solution thus constructed.
Section~\ref{sec:radiation} identifies the particles responsible for
the amplification of the field gradient (Theorem~\ref{main:transfer}),
and Section~\ref{first:section} determines the asymptotic profile
of the field near the singularity (Theorem~\ref{first:profile}).

\Needspace{5\baselineskip}
\subsubsection{Construction of the blowup solution}
\noindent
Near $x_*$ we obtain the solution as a limit of smooth solutions
with finitely many particle groups. Passing to the limit requires
two estimates, one for convergence of the initial data and one
for growth of the field gradient.

We first solve the transport and curl equations on
$\R\times\T^2$, imposing the divergence constraints near the
particles. Before translating time, we take
$0=a_1<a_2<\cdots\uparrow T<\infty$. At $a_i$ we insert a group
of particles on each side of $x_*$ and adjust the field. Let
$\mathcal P_N$ be the solution on $[a_N,T]$ obtained by evolving
the state just after the $N$th insertion. From $\mathcal P_N(a_N)$
we solve backward to zero without further insertions or field
corrections. The resulting solutions $\mathcal W_N$ are smooth
on $[0,T]$. We prove that
\[
 \mathcal W_N=\mathcal P_N\quad\text{on }[a_N,T],\qquad
 \mathcal W_N(0)\longrightarrow\mathcal W(0)\quad\text{in }C^\infty .
\]
The solutions converge smoothly to $\mathcal W$ on each
$[0,t_0]$ with $t_0<T$.

We need a lower bound for the slope of the $N$th wave on
$[a_N,T)$, where this convergence gives no control of derivatives.
Throughout this interval we arrange a rise of size $\cA_N$ in
$R$ over a distance $\ell_N$, with
\[
 \cA_N\longrightarrow0,\qquad
 H_N=\frac{\cA_N}{\ell_N}\longrightarrow\infty .
\]
To preserve this rise it suffices to bound the error in the
\emph{values} of $R$ by $o(\cA_N)$.
The construction proceeds in four steps.

\begin{figure}[!htbp]
\centering
\begin{tikzpicture}[x=1cm,y=1cm,>=Stealth,font=\small,
    axis/.style={->,line width=.45pt},
    ray/.style={densely dashed,line width=.67pt},
    orbit/.style={VMblue,line width=1.05pt},
    guide/.style={thin,black!55}]
  % The time and space axes in (a) have different units.
  \draw[axis] (0,0)--(4.32,0) node[right] {$t$};
  \draw[axis] (0,0)--(0,3.43) node[above] {$x_1$};
  \draw[ray] (.11,.6859)--(4.14,3.2248);
  \draw[orbit,domain=.5:4.04,samples=51,smooth,variable=\u]
    plot ({\u},{1.99+.63*(\u-2.18)-.20*(\u-2.18)^2});
  \fill (2.18,1.99) circle (1.5pt);
  \node[above left,inner sep=2pt] at (2.18,1.99) {$v_1=1$};
  \node[rotate=32.21,above,inner sep=2.3pt] at (3.3,2.696)
    {$x_1=t+q_{i+1}$};
  \node at (1.52,.60) {$v_1>1$};
  \node at (3.57,1.67) {$v_1<1$};
  \node at (2.16,-.48) {\textup{(a)} Contact with a ray};
  \begin{scope}[xshift=5.48cm]
    \fill[VMblue!10] (.10,2.04) rectangle (4.15,2.80);
    \draw[axis] (0,0)--(4.32,0) node[right] {$s$};
    \draw[axis] (0,0)--(0,3.43) node[above] {$Q$};
    \draw[ray] (.10,2.80)--(4.15,2.80);
    \draw[guide] (.10,2.04)--(4.15,2.04);
    \node[above right,inner sep=2pt] at (.19,2.80) {$Q=q_{*,i}$};
    \draw[orbit,domain=.29:3.95,samples=51,smooth,variable=\u]
      plot ({\u},{2.80-.76*(\u-2.12)^2});
    \fill (2.12,2.80) circle (1.5pt);
    \draw[guide] (1.12,2.04)--(1.12,.75) (3.12,2.04)--(3.12,.75);
    \draw[<->,thin] (1.12,.91)--(3.12,.91)
      node[midway,above=1pt] {$O(\sqrt{\eps_i})$};
    \draw[<->,thin] (3.75,2.04)--(3.75,2.80) node[midway,right] {$\eps_i$};
    \node at (2.16,-.48) {\textup{(b)} Time near the turn};
  \end{scope}
  % Model sublevel sets at the same height loss, epsilon = 1/16.
  \begin{scope}[shift={(13.00,1.68)}]
    \def\flatset{plot[domain=0:360,samples=121,smooth cycle,variable=\a]
      ({1.70*cos(\a)*(.0625/(abs(cos(\a))^16+abs(sin(\a))^16))^(1/16)},
       {1.70*sin(\a)*(.0625/(abs(cos(\a))^16+abs(sin(\a))^16))^(1/16)})}
    \filldraw[draw=VMblue,fill=VMblue!9,line width=.8pt] \flatset;
    \filldraw[draw=VMrust,fill=VMrust!19,dashed,line width=.84pt]
        (0,0) circle (.425cm);
    \draw[axis] (-1.80,0)--(1.82,0) node[right] {$\theta$};
    \draw[axis] (0,-1.68)--(0,1.78) node[above] {$\eta$};
    \node[VMblue] at (-.73,1.02) {$k=16$};
    \draw[VMrust,thin] (.30,-.30)--(.61,-.64);
    \node[VMrust] at (.78,-.85) {$k=2$};
    \node at (0,-2.16) {\textup{(c)} Contributing labels};
  \end{scope}
\end{tikzpicture}
\caption{Geometry of the auxiliary turn. \textup{(a)} The central path
is tangent to the dashed ray (axes scaled independently).
\textup{(b)} The strip of width $\eps_i$ in $Q$ has physical width
$\ell_{i+1}=\ell_i\eps_i$. The path spends $O(\sqrt{\eps_i/H_i})$
units of physical time in it. \textup{(c)} The model sets
$\theta^k+\eta^k\le\eps$ are shown at $\eps=1/16$. Their areas
scale as $\eps^{2/k}$, giving $\eps^{1/2+2/k}$ together with
the time factor in \textup{(b)}.}
\label{fig:turn}
\end{figure}
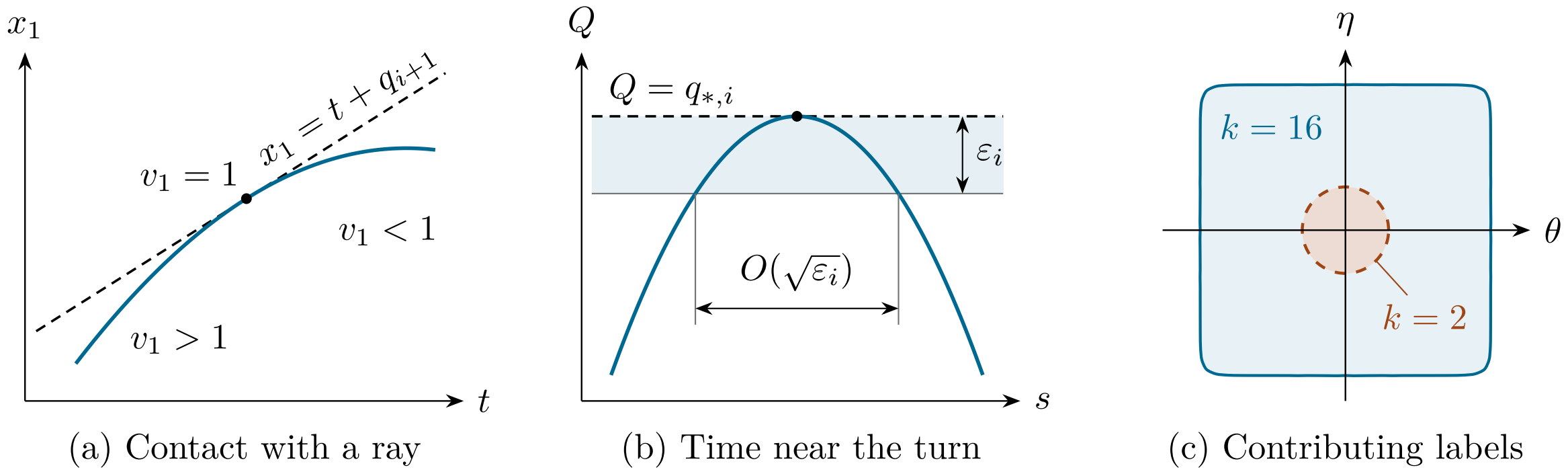

\proofstep{Geometry of resonance and gradient amplification}
Consider the family on the left in the planar problem of
Proposition~\ref{reduction}. By \eqref{intro:ray} the change in $R$
along a right-going ray is the time integral of $-j_2/2$.
To compare this integral on neighboring rays we use the coordinates
\[
 s=\sqrt{H_i}(t-a_i),\qquad Q=(x_1-t-q_i)/\ell_i,\qquad \cA_i=\ell_i H_i.
\]
Along a particle trajectory,
\[
 Q'=\frac{v_1-1}{\ell_i\sqrt{H_i}},\qquad Q''=\frac{\dot v_1}{\cA_i},
\]
where primes denote differentiation in $s$ and the dot in $t$.
At a nondegenerate maximum of $Q$, the longitudinal trajectory
is quadratically tangent to a light ray, with $v_1=1$ and
$\dot v_1<0$ (Figure~\ref{fig:turn}). The height $q_{*,i}$ of
the central auxiliary turn determines the next reference ray by
$q_{i+1}=q_i+\ell_i q_{*,i}$ in \eqref{ray:positions}.

During preparation, $0\le s\le S_i=\sqrt{H_i}(t_{p,i}-a_i)$,
the incoming wave contracts the spread in $v_1$ near the central
graph by a factor $(1+o(1))e^{-S_i}$ at fixed position and
transverse velocity. A left-going wave then exerts a force
depending almost entirely on time. On the marked paths $v_1$
crosses one from above with $v_2\ne0$. A short pulse moves the
particles clear of the rays needed at later stages. Reflection
gives the family on the right.

Put $\eps=\eps_i=\ell_{i+1}/\ell_i$ and $k=k_i$. Quadratic contact
gives a time of order $\sqrt\eps$ in the strip of width $\eps$
below each maximum, in rescaled variables. To make many trajectories
contribute to the same strip, we first prescribe the turning height
in the absence of the particle field (Proposition~\ref{sym:atlas}).
After adjustment of the auxiliary motion in Lemma~\ref{out:height},
the turning height on the central velocity graph $\xi=0$ satisfies
\[
 H_c(\theta,\eta)=q_{*,i}-\theta^k-\eta^k+O((|\theta|+|\eta|)^{k+1}),
\]
where $\theta=Q(S_i)-1$ and $\eta=w_2(S_i)-1$ with $w_2=v_2$.
Figure~\ref{fig:turn}\textup{(c)} compares the corresponding model
sets of labels for a quadratic and a higher-order maximum.
At fixed order the strip below $q_{*,i}$ receives contributions
from a range of order $\eps^{1/k}$ in each label. Together with
the time spent in the strip this gives the factor $\eps^\alpha$,
$\alpha=\alpha_i=1/2+2/k$, in the rescaled current integral.

Dividing the wave increment by its width gives the slope.
With $\gamma=\gamma_i$ the rescaled coupling, the scales satisfy
\[
 \frac{\ell_{i+1}}{\ell_i}=\eps,\qquad
 \frac{\cA_{i+1}}{\cA_i}=\tfrac12\gamma\eps^\alpha,\qquad
 \frac{H_{i+1}}{H_i}=\tfrac12\gamma\eps^{\alpha-1}.
\]
A quadratic maximum in both labels would give $\alpha=3/2$.
For $k>4$ we have $\alpha<1$, so we can take $\gamma_i\to0$
while $\gamma_i/\eps_i^{1-\alpha_i}\to\infty$. Thus
$\cA_{i+1}/\cA_i\to0$ and $H_{i+1}/H_i\to\infty$.

We fix the number of derivatives needed for the backward estimates
before choosing the scales. We let $k_i\to\infty$, repeating each
order until the scales and derivative bounds meet the requirements
of the next order (Sections~\ref{sec:scales} and~\ref{sym:fixed}).

\Needspace{5\baselineskip}
\proofstep{Self-consistent dynamics and wave matching}
In Section~\ref{sec:optics} we justify the scale calculation for
the coupled system. We first control the effect of the current
on the trajectories that produce it.
Near the turn the spatial projection of the particle sheet can
develop a fold. We omit the current near the fold to obtain
a smooth comparison field. Restoring it can produce a large change
in the field gradient. We estimate the field difference in boxes
moving with the particles. A sublevel estimate in the emission and
observation times controls the accumulated error along a trajectory,
including the effect of the transverse cutoff
(Proposition~\ref{opt:thm}).

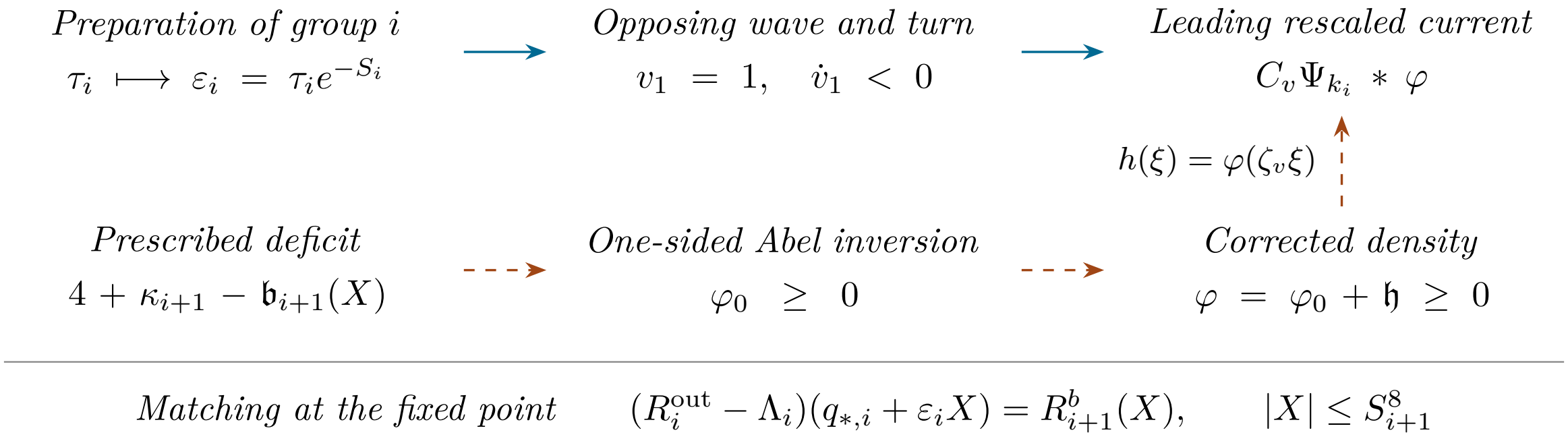
\begin{figure}[!htbp]
\centering
\begin{tikzpicture}[x=1cm,y=1cm,>=Stealth,font=\small,
    stage/.style={align=center,text width=4.52cm,inner sep=0pt,minimum height=1.11cm},
    flow/.style={->,line width=.64pt,shorten >=1.8pt,shorten <=1.8pt},
    forward/.style={flow,VMblue},inverse/.style={flow,VMrust,dashed}]
  \node[stage] (prep) at (0,0)
    {\emph{Preparation of group $i$}\\[3pt]
     $\tau_i\longmapsto\eps_i=\tau_i e^{-S_i}$};
  \node[stage] (turn) at (5.47,0)
    {\emph{Opposing wave and turn}\\[3pt]
     $v_1=1,\quad \dot v_1<0$};
  \node[stage] (current) at (10.94,0)
    {\emph{Leading rescaled current}\\[3pt]
     $C_v\Psi_{k_i}*\varphi$};
  \draw[forward] (prep.east)--(turn.west);
  \draw[forward] (turn.east)--(current.west);
  \node[stage] (target) at (0,-2.14)
    {\emph{Prescribed deficit}\\[3pt]
     $4+\kappa_{i+1}-\pB_{i+1}(X)$};
  \node[stage] (inverse) at (5.47,-2.14)
    {\emph{One-sided Abel inversion}\\[3pt]
     $\varphi_0\ge0$};
  \node[stage] (density) at (10.94,-2.14)
    {\emph{Corrected density}\\[3pt]
     $\varphi=\varphi_0+\mathfrak h\ge0$};
  \draw[inverse] (target.east)--(inverse.west);
  \draw[inverse] (inverse.east)--(density.west);
  \draw[inverse] (density.north)--node[left=3pt,font=\footnotesize,text=black]
       {$h(\xi)=\varphi(\zeta_v\xi)$} (current.south);
  \draw[black!50,thin] (-2.18,-3.04)--(13.12,-3.04);
  \node at (5.47,-3.52)
    {\emph{Matching at the fixed point}\qquad
    $(R_i^{\rm out}-\Lambda_i)(q_{*,i}+\eps_i X)
        =R_{i+1}^b(X),\qquad |X|\le S_{i+1}^8$};
\end{tikzpicture}
\caption{One step on the left. The solid arrows follow the motion.
The thickness in $U$ is measured at fixed $Q,w_2$ near the central
graph. The dashed arrows show how the target profile determines
the density across the layer. After subtraction of the regular
current and simultaneous adjustment of both families,
\eqref{axis:transition} gives the base profile for group $i+1$.
Along its marked paths during preparation,
$\sigma\DOne(K_{A_i})_1=(1+o(1))H_{i+1}$ by Theorem~\ref{main:transfer}.}
\label{fig:gradient-transfer}
\end{figure}

\begin{figure}[!htbp]
\centering
\resizebox{.98\linewidth}{!}{%
\begin{tikzpicture}[x=1cm,y=1cm,>=Stealth,font=\small,
  axis/.style={->,line width=.45pt},
  orbit/.style={VMblue,line width=1.05pt,line cap=round},
  departed/.style={black!46,line width=.75pt,line cap=round},
  wave/.style={-{Stealth[length=3.5pt,width=3.3pt]},densely dashed,
               line width=.67pt,shorten <=2.3pt,shorten >=3.6pt},
  guide/.style={black!50,thin,densely dotted},
  tick/.style={inner sep=2pt}]
  % (a) The arrows indicate wave propagation between groups.
  % The arcs belong to different particles.
  \draw[axis] (0,0)--(8.82,0) node[right,tick] {$t$};
  \draw[axis] (0,0)--(0,4.18) node[above,tick] {$x_1-t$};
  \draw[guide] (0,3.87)--(8.42,3.87)--(8.42,0);
  \draw (0,3.87)--(-.07,3.87) node[left,tick] {$q_\infty$};
  \foreach \x/\y/\j in {.46/.36/i,4.10/1.91/{i+1},6.41/2.88/{i+2}}{
    \draw[guide] (\x,0)--(\x,\y);
    \draw (\x,0)--(\x,-.07) node[below,tick] {$t_{p,\j}$};}
  \draw (8.42,0)--(8.42,-.07) node[below,tick] {$T$};
  % Dots on an arc omit the intermediate control intervals.
  \foreach \xx/\yy/\dx/\dy/\mm in {
    .46/.36/2.14/1.55/.36,4.10/1.91/1.48/.97/.26,6.41/2.88/.89/.56/.16}{
    \begin{scope}[shift={(\xx,\yy)},x=\dx cm,y=\dy cm]
      \foreach \lo/\hi in {0/.32,.66/1}{
        \draw[orbit,domain=\lo:\hi,samples=24,variable=\z]
          plot ({\z},{\z*(\mm+\z*(3-2*\mm+(\mm-2)*\z))});}
      \draw[orbit,line width=.83pt,dash pattern=on 0pt off 2.45pt,
            domain=.32:.66,samples=16,variable=\z]
        plot ({\z},{\z*(\mm+\z*(3-2*\mm+(\mm-2)*\z))});
      \draw[departed,domain=0:.40,samples=22,variable=\z]
        plot ({1+\z},{1-(3-\mm)*\z*\z});
    \end{scope}}
  \draw[wave] (2.60,1.91)--(4.10,1.91);
  \draw[wave] (5.58,2.88)--(6.41,2.88);
  \draw[wave] (7.30,3.44)--(7.91,3.44);
  \foreach \x/\y in {2.60/1.91,5.58/2.88,7.30/3.44}
    \fill (\x,\y) circle (1.6pt);
  \foreach \x/\y in {.46/.36,4.10/1.91,6.41/2.88,7.91/3.44}
    \draw[fill=white,line width=.65pt] (\x,\y) circle (1.55pt);
  \foreach \x/\y in {8.03/3.54,8.16/3.65,8.29/3.76}
    \fill (\x,\y) circle (.72pt);
  \fill (8.37,3.82) rectangle (8.47,3.92);
  \node[above left,tick] at (2.60,2.00) {$v_1=1$};
  \node[above,tick] at (3.36,1.96) {Wave};
  \node[above,tick] at (.98,1.39) {Group $i$};
  \node[above,tick] at (4.41,2.79) {Group $i+1$};
  \node[above,tick] at (6.12,3.33) {Group $i+2$};
  \node at (4.20,-.82) {\textup{(a)} Successive resonances};
  % (b) The two secants have a common time and translated origins.
  \begin{scope}[xshift=10.45cm]
    \draw[axis] (0,0)--(4.27,0) node[right,tick] {$\Delta x_1$};
    \draw[axis] (0,0)--(0,4.18) node[above,tick] {$\Delta R$};
    \foreach \x/\y/\j/\col/\lw in {
      3.84/3.45/i/VMblue/1.05pt,1.01/2.12/{i+1}/VMrust/1.35pt}{
      \draw[guide] (0,\y)--(\x,\y)--(\x,0);
      \draw (0,\y)--(-.07,\y) node[left,tick] {$\cA_{\j}$};
      \draw (\x,0)--(\x,-.07) node[below,tick] {$\ell_{\j}$};
      \draw[\col,line width=\lw] (0,0)--(\x,\y);
      \fill[\col] (\x,\y) circle (1.65pt);}
    \node[VMrust,above,tick] at (1.01,2.22) {$H_{i+1}$};
    \node[VMblue,below right,tick] at (2.68,2.39) {$H_i$};
    \node at (2.06,-.82) {\textup{(b)} Smaller rise, steeper slope};
  \end{scope}
\end{tikzpicture}%
}
\caption{The cascade of wave--particle resonances (not to scale).
\textup{(a)} In the left family, each blue arc runs from the end of
preparation (open circle) to a turn at $v_1=1$ (filled dot).
The particle continues along the gray arc while the wave travels
to the next group (dashed arrow). The turns accumulate at
$(T,q_\infty)$ in the $(t,x_1-t)$ plane.
\textup{(b)} At fixed $t\in[a_{i+1},T)$ and $y=0$, the secants of $R$
over $|x_1-t-q_j|\le\ell_j/2$, $j=i,i+1$, are translated to a common
origin. By \eqref{sym:secant}, the rise is $(1+o(1))\cA_j$ and the
slope is $(1+o(1))H_j$.}
\label{fig:resonance-cascade}
\end{figure}
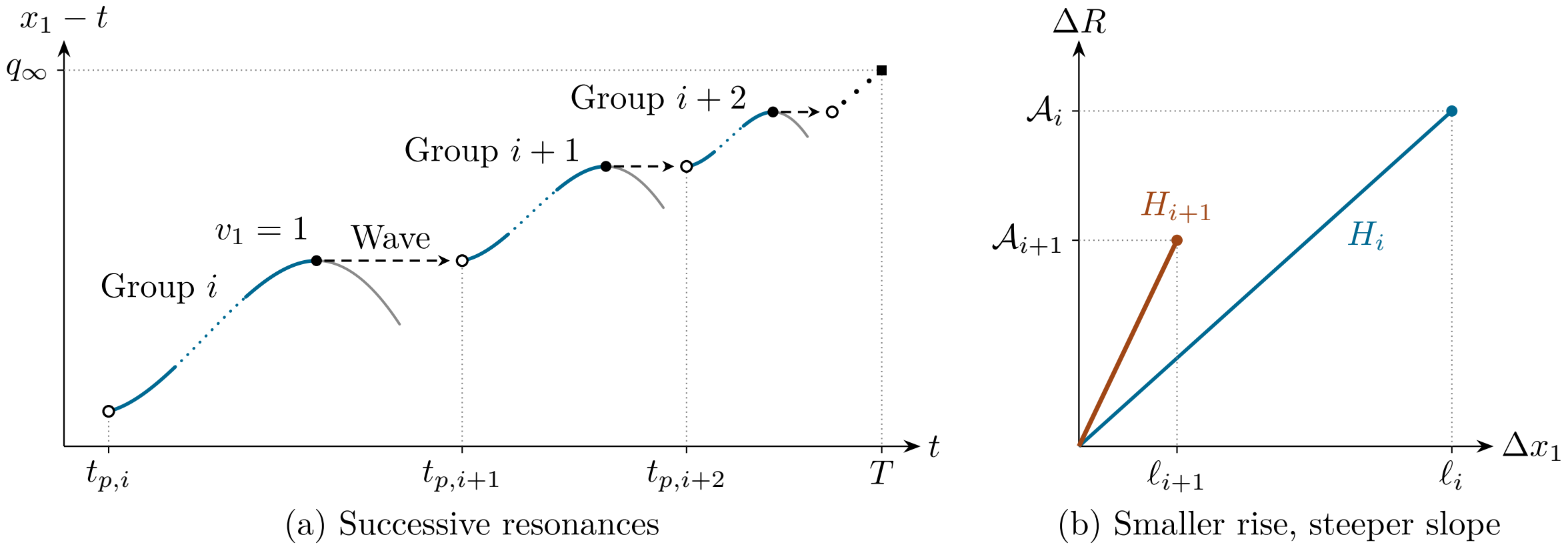

The outgoing wave must also have the profile needed to prepare the
next group. On a fixed ray the leading contribution near the turn
is a one-sided Abel convolution of the density across the velocity
layer (Proposition~\ref{out:main}). Inverting it for the difference
between the right plateau and the prescribed profile gives a
nonnegative density (Lemma~\ref{out:invert}).
We subtract the regular part of the current and correct the
remaining error where the density has a positive lower bound.
The turning heights on each side determine when the opposite
family encounters its incident waves. A Schauder--Tychonoff
fixed point matches both families at all scales
(Proposition~\ref{axis:closed}). The matching identity
\eqref{axis:transition} supplies the profile for the next group.
Figure~\ref{fig:gradient-transfer} shows how the profile enters
both the choice of the density and the outgoing wave.
Figure~\ref{fig:resonance-cascade} traces the cascade through several
groups and compares the secant slopes of two successive waves.

\Needspace{4\baselineskip}
\proofstep{Backward stability and construction of smooth initial data}
With all profiles fixed, we carry out the first $N$ insertions.
Longitudinal separation determines the field incident on each new
group. For $d_x\ge2$ we localize the $i$th insertion to a transverse
radius $r_i=S_i^{-2}$ and join the solutions on an open overlap
(Lemma~\ref{forward:join}). On the line the construction is planar
throughout. From the state $\mathcal P_N(a_N)$ after the last
insertion we solve backward to time zero. The later particles cross
the steep waves produced by earlier groups. An auxiliary pulse
limits the time they spend in each steep layer. The smallness
of the later additions compensates for the loss in the stability
estimate on each interval.

For $M>N$ we compare $\mathcal W_M$ and $\mathcal W_N$ at $a_N$
and propagate their difference back to zero. Interpolation gives,
for each fixed integer $m\ge0$,
\[
 \lim_{N\to\infty}\ \sup_{M>N}\ \sup_{0\le t\le a_N}
 \|\mathcal W_M(t)-\mathcal W_N(t)\|_{H^m}=0 .
\]
We use $H^m_{x,v}$ for the total distribution and $H^m_x$ for
the field. This gives the smooth datum $\mathcal W(0)$ and the
solution on $[0,T)$ (Proposition~\ref{reverse:limit}).

\Needspace{4\baselineskip}
\proofstep{Formation of the first singularity}
Write $R^N$ and $R$ for the right-going components of $\mathcal W_N$
and $\mathcal W$. On the rays $x_N^\pm(t)=(t+q_N\pm\ell_N/2,0)$
the new current changes the incident values by $o(\cA_N)$
(proof of Proposition~\ref{sym:directions}). The linear part
of the incident profile therefore gives, uniformly for $a_N\le t<T$,
\[
 R^N(t,x_N^+(t))-R^N(t,x_N^-(t))=(1+o(1))\cA_N .
\]
On this same interval $\mathcal W_N=\mathcal P_N$, so
\eqref{sym:uniform-tail} gives
\[
 \sup_{a_N\le t<T}\|R(t)-R^N(t)\|_\infty
 \le C\eps_{N+1}^{1/10}=o(\cA_N).
\]
Thus the secant slope of $R$ is $(1+o(1))H_N$ throughout
$[a_N,T)$, as in \eqref{sym:secant}. Since $q_N\to q_\infty$
and $X_*=T+q_\infty$, the whole segment lies in any given ball
$B$ about $x_*$ for all such $t$ once $N$ is large.
The mean value theorem gives
\[
 \inf_{a_N\le t<T}\|\gradx\FF(t)\|_{L^\infty(B)}
     \ge c H_N\longrightarrow\infty .
\]

At $x_*$ we use the stronger comparison \eqref{reverse:actual}
on $[a_i,a_{i+1}]$. The two waves contribute equally to the
peaks of $\DOne E_2$ in \eqref{axis:read}. Between peaks this
derivative tends to zero along the sequence in \eqref{intro:quiet}.
Lemma~\ref{point:away} gives smooth continuation away from $x_*$.

We move the initial surface back to $t_{\rm in}<0$ through finitely
many plane pulses to reduce the initial speeds of the central
groups. In Section~\ref{sec:whole} we impose the divergence
constraints on $\R^{d_x}$ while preserving the solution near
the singularity. We extend the solenoidal fields for $d_x\ge2$.
On the line we integrate Gauss' law, balancing the charge on each
half-line when $b\not\equiv0$. This completes the construction
for Theorem~\ref{main}.

\Needspace{6\baselineskip}
\subsubsection{Properties of the blowup solution}
\removelastskip % The following \stephead supplies the vertical space.
\stephead{Transfer of the field gradient}
For each sufficiently large $i$ we mark particles at $t_{p,i}$
whose labels are close to those of the central path. Their share
of the group's mass tends to zero. To determine their contribution
to the field gradient along the selected paths of the next group,
we must include their current all the way back to $t_{\rm in}$.
Differentiating the transported cutoff would cost an exponential
factor in $S_i$.
We use the label $\theta$ at $t_{p,i}$ as an integration variable,
choosing a locally nonvanishing velocity minor at each passage.
Proposition~\ref{emit:prop} identifies the contribution of the
marked particles at the turn. Proposition~\ref{hist:thm} bounds
the sum of the absolute contributions of the remaining sources,
both along the selected paths and at $x_*$.
These estimates yield Theorem~\ref{main:transfer} and the
individual contributions in \eqref{intro:force} and \eqref{intro:two}.
We then prove the weighted divergence in Corollary~\ref{weighted}.

\Needspace{4\baselineskip}
\stephead{Asymptotic profile near the singularity}
We now measure time backwards from $T$, setting $s=(T-t)/\ell_i$
and $z=(x-x_*)/\ell_i$. After estimating the contribution of
groups of index $i$ and higher, we use \eqref{axis:transition}
to recover the two profiles $\Phi(s+z_1)$ and $\Phi(s-z_1)$
in \eqref{first:shape}. Their contributions to $\partial_{z_1}E_2$
in the limiting profile add at the center
(Figure~\ref{fig:two-waves}). For the marked fields
of group $i-1$, Proposition~\ref{emit:prop} gives the limits of
the field values and their spatial derivatives. The sources stay
away from the observation region, so the homogeneous Maxwell
equations give convergence of the time derivatives up to $T$.
This proves \eqref{first:emitted} and completes the proof of
Theorem~\ref{first:profile}.

\subsection{Notation and scales}\label{first:notation}
We give the scales for the family on the left before translating
time. Reflection \eqref{core:side} gives the right family.
The index $i$ numbers the groups on each side and is omitted
when we consider a single group.

\medskip
\begingroup
\small
\setlength{\tabcolsep}{4pt}
\renewcommand{\arraystretch}{1.07}
\noindent
\begin{tabular*}{\linewidth}{@{\extracolsep{\fill}}%
  >{\raggedright\arraybackslash}p{.161\linewidth}%
  >{\raggedright\arraybackslash}p{.606\linewidth}%
  >{\raggedleft\arraybackslash}p{.192\linewidth}@{}}
\toprule
\textit{Symbol} & \textit{Meaning} & \textit{Reference}\\
\midrule
\multicolumn{3}{@{}l}{\textbf{Coordinates and labels}}\\[2pt]
$u_L,\ u_R$ & $x_1-t,\ 2X_*-x_1-t$, where $X_*=T+q_\infty$ &
  \eqref{ray:positions}--\eqref{ray:coords}\\
$q_i,\ d_i$ & Ray offset and gap $d_i=q_\infty-q_i$ to the limiting ray &
  \eqref{ray:positions}\\
$q_{c,i},\ q_{*,i}$ & Prescribed and auxiliary turning heights in $Q$.
  The latter gives $q_{i+1}=q_i+\ell_i q_{*,i}$ by \eqref{ray:positions}. &
  \eqref{one:jet}, \eqref{axis:center}\\
$q_{A,i}$ & Start of the regular extension at $q_{*,i}+\eps_i(q_{c,i+1}+3)$ &
  \eqref{sym:advance}\\
$s,\ Q$ & Forward time $\sqrt{H_i}(t-a_i)$ and position $(u_L-q_i)/\ell_i$ &
  \eqref{cone:coord}\\
$U,\ w$ & $(v_1-1)/\omega_i,\ v_\perp$, with $Q'=U$ &
  \eqref{cone:coord}, \eqref{one:paths}\\
$\theta,\ \eta,\ \xi$ & $Q(S_i)-1,\ w_2(S_i)-1$ and the label across the initial graph &
  \eqref{one:born}, \S\ref{sec:output}\\
$s,\ z$ & Backward time $(T-t)/\ell_i$ and position $(x-x_*)/\ell_i$ &
  Thm.~\ref{first:profile}\\
\midrule
\multicolumn{3}{@{}l}{\textbf{Times and scales on one interval}}\\[2pt]
$a_i,\ t_{p,i}$ & Start and end of preparation, separated by $S_i/\sqrt{H_i}$ &
  \eqref{scales:times}\\
$t_{b,i},\ a_{i+1}$ & End of the wait and next start, with gap $4d_{g,i}/\sqrt{H_i}$ &
  \eqref{one:pulse}, \eqref{scales:times}\\
$p_i,\ S_i$ & Order parameter and scaled preparation time & \eqref{scales:rules}\\
$m_i,\ k_i,\ \alpha_i$ & Energy order, flatness order and exponent $1/2+2/k_i$ &
  \eqref{scales:rules}\\
$\ell_i,\ H_i,\ \cA_i$ & Width, slope and amplitude unit $\cA_i=\ell_i H_i$ &
  \eqref{scales:rules}\\
$\tau_i,\ \eps_i$ & Initial scale in $U$ and width ratio $\ell_{i+1}/\ell_i=\tau_i e^{-S_i}$ &
  \eqref{one:born}, \eqref{scales:rules}\\
$\omega_i,\ r_i$ & Longitudinal velocity unit and transverse cutoff radius &
  \eqref{scales:rules}\\
$\GG_i,\ L_i$ & Slope ratio $H_{i+1}/H_i$ and $|\log\ell_i|$ &
  \eqref{scales:rules}\\
$\gamma_i,\ \beta_i,\ \mu_i$ & Coupling $2\GG_i\eps_i^{1-\alpha_i}$,
  density unit $H_i\gamma_i$ and weight $\gamma_i\tau_i$ &
  \eqref{one:curl}, \eqref{scales:rules}\\
\midrule
\multicolumn{3}{@{}l}{\textbf{Fields, profiles and comparison solutions}}\\[2pt]
$b,\ \bg,\ l_b$ & Background charge $-b$, field $-V_b'e_3$ and invariant factor &
  Prop.~\ref{reduction}\\
$b_0,\ \pB$ & Incident profile and reference profile for the turning height &
  \eqref{one:inc}, Prop.~\ref{sym:atlas}\\
$A_i,\ \cA_i$ & Field of the marked particles on the left and amplitude unit &
  Thm.~\ref{main:transfer}, \eqref{scales:rules}\\
$\FF^v,\ Z$ & Incident and scaled generated fields, $\FF=\FF^v+\cA_iZ$ &
  \eqref{one:inc}--\eqref{one:curl}\\
$Z^0,\ W$ & Comparison field and difference $W=Z-Z^0$ & \S\ref{sec:compare}\\
$D_*,\ \wD_i$ & Derivatives in the layer and in the physical variation norm &
  \eqref{cone:D}, \eqref{strips:D}\\
$P_i,\ \mathcal P_i$ & Incident profile correction and fully localized solution &
  \eqref{sym:trial}, \S\ref{sec:changes}\\
$\mathcal U_i,\ \mathcal V_i$ & Planar and localized insertions into the same planar state &
  \S\ref{sec:changes}\\
$\mathcal W_i,\ \mathcal W$ & Backward continuation from $\mathcal P_i(a_i)$ and its limit on $[0,T)$ &
  Props.~\ref{reverse:bound}, \ref{reverse:limit}\\
\bottomrule
\end{tabular*}
\par\endgroup
\medskip

\noindent
In the construction, $\FF$ denotes the field with $(\bg,0)$ subtracted.
We restore this term for the physical field in \S\ref{sec:whole} and retain
it in Sections~\ref{sec:radiation} and~\ref{first:section}.
At fixed order $\Pbd_m(S_i)$ is a polynomial bound and $\log\cP_i=o(L_i)$.

\section{Preliminaries and the geometry of resonance}\label{sec:one}

For a particle on the left, the longitudinal position relative to a
right-going ray has a critical point when $v_1=1$. The incoming waves
must arrange that many particles reach nearly the same height at
their respective turns. After the local estimates and the reduction
to a single transport equation, we construct the incident waves in
Section~\ref{sec:incident}. Proposition~\ref{sym:atlas} shows that we can
prescribe the order of flatness of the turning height with respect
to the particle labels.
Lemma~\ref{scales:lemma} sets the time and length scales on which
we repeat the construction.

Only the divergence constraints near the particles enter this
calculation. We work on $\R\times\T^2$, with $\T=\R/(20\Z)$, and
construct data on $\R^{d_x}$ in Section~\ref{sym:pair}.

In cylinder estimates we retain $y=(x_2,x_3)$ and $w=(v_2,v_3)$.
Extend functions constantly in every suppressed spatial coordinate.
Write $y_{\rm act}$ for the spatial coordinates among $y$ retained
in \eqref{VM}. Distances, support restrictions and cutoffs in $y$
refer to $y_{\rm act}$, so a physical box lifts to the entire torus
in each suppressed direction. For $d_x=1$ we set $|y_{\rm act}|=0$.
The lifted flow has spatial velocity $v$ and projects to the physical
flow with velocity $\pi v$, equal to $v_1$ on the line. Thus in
the local estimates below $\pi$ is the identity on the full
cylinder and the physical projection on $\R^{d_x}$.

Use ordinary Lebesgue measure in cylinder norms. For the constant
extension $\widehat h$ of a spatial function $h$ and integer $m\ge0$,
\[
 \|\widehat h\|_{H^m(\R\times\T^2)}
  =20^{(3-d_x)/2}\|h\|_{H^m(\R\times\T^{d_x-1})}.
\]
Here $\T^0$ has mass one. The same identity holds with a different
period in place of $20$. In particular a line estimate on this
cylinder gains no small factor from transverse localization.
Velocity moments are taken at a fixed spatial point.

\subsection{Local solutions}
Lemma~\ref{local} applies both forward and backward in time.
Lemma~\ref{uniqueness} gives criteria for excluding competing
continuations.

At fixed time, $C^m$ and $H^m$ involve derivatives through order $m$
in $(x,v)$ for densities and in $x$ for fields. In $H^m$ we sum
squares over derivatives and field components. We add the norms of
separately transported distributions.

\begin{lemma}[Local solutions and dependence on the data]\label{local}
On $\R^{d_x}$ or the cylinder, use the species and moments of
\eqref{VM}. For $z=(x,v)$ put
\[
 T_\sigma=\partial_t+W_\sigma\cdot\nabla_z,\qquad
 W_\sigma=(\pi v,\sigma K_\FF+F_\sigma^a),
\]
where $F_\sigma^a$ is smooth and $\Div_v F_\sigma^a=0$.
For $f_{\sigma,0}\in C_c^\infty$, $\FF_0\in H^\infty=\bigcap_{k\ge0}H^k$,
$T_\sigma f_\sigma=0$ and the curl equations of \eqref{VM} have a unique
smooth solution $U=(f,\FF)$ near $t_0$ with locally bounded velocity support.
The divergence errors are independent of time. At either finite endpoint, boundedness
of $\Vmax+\|U\|_{C^1}$ suffices for continuation.

Write $N_m(U)=\sum_\sigma\|f_\sigma\|_{H^m}+\|\FF\|_{H^m}$,
$N_m(t)=N_m(U(t))$, and $N_{m,Q}$ for the same norm restricted to $x\in Q$.
Let $I_t$ be the interval between $t_0$ and $t$. Assume $\Vmax\le V$,
$V>1$, in the estimates below. Constants may depend on $V$.
\begin{enumerate}
\item For $m\ge6$,
\begin{equation}\label{local:high}
 \begin{aligned}
 N_m(t)&\le N_m(t_0)\exp\left(C_m\int_{I_t} M_m(s)\dd s\right),\\
 M_m&=1+\|\FF\|_{C^1_x}+\sum_\sigma
 \big(\|\nabla_z f_\sigma\|_\infty+\|F_\sigma^a\|_{C^m_z}\big).
 \end{aligned}
\end{equation}
Here $F_\sigma^a$ is measured on $\supp f_\sigma(s)$. The estimate
holds also on boxes with inward face speeds $>V$ and side lengths
$\ge h>0$, with $C_m$ depending also on $h$.
For smooth data as above, with initial distributions supported in a
common compact set, the solution map $(U_0,F^a)\mapsto U$ is continuous
in the $H^m\times C_t C^m_z$ and $C_tH^m$ topologies on compact intervals
of existence with the stated speed bound. Compare the forces on a
common compact neighborhood of the transported supports.

\item For two $C^1$ solutions write $\delta U=U_1-U_2$. If the prescribed
forces agree over $Q_s=B_{r-V|s-t_0|}(x)$, $s\in I_t$, $r>V|t-t_0|$, then
\[
 N_{0,Q_t}(\delta U(t))\le N_{0,Q_{t_0}}(\delta U(t_0))
 \exp\left(C\int_{I_t}\Big(1+\sum_\sigma
       \|\nabla_v f_\sigma(s)\|_{L^\infty(Q_s\times\R^{d_v})}\Big)\dd s\right)
\]
with $f$ from either solution. Under this force hypothesis, agreement
on $\Omega$ at $t_0$ persists for $\operatorname{dist}(x,\Omega^c)>V|t-t_0|$.
For curl evolution with identical currents in the cone take $V=1$.
In particular, for $t\ge t_0$,
\[
 \delta\FF(t_0)=0,\qquad \delta j=0\ \text{on }\{x_1-t\ge u_0\}
 \quad\Longrightarrow\quad \delta\FF=0\ \text{on }\{x_1-t\ge u_0\}.
\]

\item For $F^a=0$, local existence, uniqueness and continuation extend to
smooth data with all derivatives bounded and bounded velocity support.
For one species with $F_\infty\in C_c^\infty(\R^{d_v})$,
$\int vF_\infty\dd v=0$ and a compactly
supported initial perturbation of $(F_\infty,0)$, estimate
\eqref{local:high} holds with $f-F_\infty$ in place of $f$
and $C_m$ depending also on $F_\infty$.
Both $f-F_\infty$ and $\FF$ have compact spatial support on every
compact time interval of existence containing $t_0$.

\item Write $Z$ for the field generated by the curl equations
with current $j[f]$ and $B_j=N_j(f,Z)$. On an interval $I$ of
length at most $L$ with endpoint $t_0$, suppose $\sup_I B_6\le1$
and, on the particle supports,
\[
 |\nabla_z F_\sigma^a|\le A,\qquad
 \max_{2\le k\le6}|D_z^k F_\sigma^a|\le D .
\]
For the force $F_\sigma^a+\sigma K_Z$ we have
\begin{equation}\label{local:paths}
 \sup_I B_j\le C(1+D)^j B_6(t_0),\qquad 0\le j\le6 .
\end{equation}
Here $C$ may depend on $A,L$ and is uniform in $D$ and the
transverse period $\ge1$. The same estimate holds with the source
projection \eqref{core:proj}.
\end{enumerate}
\end{lemma}

\begin{proof}[Proof\VMproofmark{Lemma}{local}]
To obtain the energy estimate in \textup{(a)} in both time directions,
write $t=t_0+\eta u$, $\eta=\pm1$, $u\ge0$. On a face moving inward
at speed $c>V$ with outward normal $n$, the boundary terms have
the favorable sign since $c+\eta\pi v\cdot n\ge0$ on $|v|\le V$ and
$2|(E\times B)\cdot n|\le |E|^2+|B|^2$. We have $\Div_z W_\sigma=0$ and
\[
 T_\sigma D_z^\alpha f_\sigma
 =-\sum_{0<\beta\le\alpha}\binom{\alpha}{\beta}
 D_z^\beta W_\sigma\cdot\nabla_zD_z^{\alpha-\beta}f_\sigma .
\]
Cut off $K_\FF$ outside the velocity ball in this sum. The Sobolev
product estimate and Cauchy--Schwarz in $v$ give, with $D_u^+$ the upper right derivative,
\[
 \begin{aligned}
 D_u^+\|f_\sigma\|_{H^m}
 &\le C_m\big[(1+\|\FF\|_{C^1}+\|F_\sigma^a\|_{C^m})\|f_\sigma\|_{H^m}
       +\|\nabla_z f_\sigma\|_\infty\|\FF\|_{H^m}\big],\\
 D_u^+\|\FF\|_{H^m}&\le\|j\|_{H^m}
              \le C\sum_\sigma\|f_\sigma\|_{H^m}.
 \end{aligned}
\]
For a uniform extension across each face use
$w(-s)=\sum_{\ell=1}^m c_\ell w(\ell s)$ in the normal coordinate,
$\sum_{\ell=1}^m c_\ell(-\ell)^k=1$ for $0\le k<m$, with a cutoff
in $0\le s<h/(2m)$. Summing and integrating gives \eqref{local:high}.

For the comparison in \textup{(b)}, set $\delta U=U_1-U_2$. Then
\[
 T_\sigma^{(1)}\delta f_\sigma
 =-(\sigma K_{\delta\FF}+\delta F_\sigma^a)\cdot\nabla_v f_\sigma^{(2)},
 \qquad
 \|K_{\delta\FF}\cdot\nabla_v f_\sigma^{(2)}\|_2
 \le C\|\delta\FF\|_2\|\nabla_v f_\sigma^{(2)}\|_\infty .
\]
Gronwall on $Q_s$ and interchange of the solutions give (b).
For \eqref{core:proj} use reflection-invariant domains.
The curl flux requires only $c\ge1$, and $|y-x|\le t-s$ implies $y_1-s\ge x_1-t$.

We construct the solution by iteration. Starting from $U^0\equiv U_0$,
transport $f^{n+1}$ in $\FF^n$ and solve the curl equations for
$\FF^{n+1}$ with $j[f^{n+1}]$, keeping the data fixed.
Choose $V>\max(1,\Vmax(t_0))$. While $|v|\le V$ and $u\le1$ the particles
stay in a fixed compact set. The characteristic equations,
$H^6\hookrightarrow W^{1,\infty}$ and the order-six estimates give
$\Vmax[U^n]\le V$, $N_6(U^n)\le2N_6(U_0)+1$ by induction for
$0\le u\le\tau$ small. With $N_m^n=N_m(U^n)$ and
$d_n=\sup_{u\le\tau}N_0(U^n-U^{n-1})$, we obtain
\[
 d_{n+1}\le C\tau(1+\tau)d_n,\qquad
 N_m^{n+1}(u)\le N_m^0+C_m\int_0^u(N_m^{n+1}+N_m^n)\dd s .
\]
Choose $C\tau(1+\tau)<1$. Gronwall for $\max_{n\le k}N_m^n$ gives
bounds independent of $k$. Interpolation and the equations give a smooth limit.

For continuous dependence in \textup{(a)}, fix the second solution.
At order $m$, while $N_m(\delta U)\le1$, we have
\[
 D_u^+N_m(\delta U)\le C\Big(N_m(\delta U)+
                       \sum_\sigma\|\delta F_\sigma^a\|_{C^m}\Big).
\]
Only the term with $\nabla_v f_\sigma^{(2)}$ uses the $H^{m+1}$ norm
of the fixed density. Thus $C$ is uniform for nearby data and forces,
and Gronwall's inequality keeps $N_m(\delta U)<1$ on each compact
interval for sufficiently small perturbations.
Estimate \eqref{local:high} at order six gives a uniform restart time.
Integrating in $v$ yields $\partial_t\rho=-\Div j$, hence
$\partial_t(\Div E-\rho+b,\Div B)=0$.

To treat data without a decay assumption in \textup{(c)}, take
a smooth cutoff $\one_{B_4}\le\chi\le\one_{B_5}$.
The data $\chi(x-y)U_0$ have $H^6$ bounds uniform in $y$.
For $V\tau<3$, (b) identifies the solutions on overlaps of the balls
$B_1(y)$. For continuation use \eqref{local:high} on translated boxes
contracting to cubes containing $B_5(y)$ and repeat the construction.

For $h=f-F_\infty$ we have $T_1 h=-K_\FF\cdot\nabla_v F_\infty$
and $j[f]=j[h]$. Part (b) confines $(h,\FF)$ to the expanding
support of the perturbation. The bound
$\|K_\FF\cdot\nabla_v F_\infty\|_{H^m}\le C_m(F_\infty)\|\FF\|_{H^m}$
gives the asserted estimate.

For \textup{(d)}, consider the commutator at order $1\le j\le6$.
The terms involving $(\pi v,F_\sigma^a)$ are bounded in $L^2$ by
$C((1+A)B_j+D B_{j-1})$. Those involving $K_Z$ are bounded by
\[
 C\big(\|\nabla_z K_Z\|_\infty\|f_\sigma\|_{H^j}
      +\|\nabla_z K_Z\|_{H^{j-1}}\|\nabla_v f_\sigma\|_\infty\big)
 \le C B_6 B_j
\]
with the same velocity cutoff. Fixed cubes of bounded overlap give
uniform Sobolev constants for periods $\ge1$. The projection in
\eqref{core:proj} is contractive in $H^j$. The curl energy estimate
therefore gives $D_u^+B_j\le C(1+A)B_j+CD B_{j-1}$, also at
$j=0$ with $B_{-1}=0$. Gronwall's inequality and induction give
\eqref{local:paths}.
\end{proof}

If both solutions have bounded particle speeds, local uniqueness on
contracting balls gives agreement up to $T$. The issue is that a
competing $C^1$ solution need not come with a speed bound. We give
several ways of ruling out an influx of particles from infinity.

\begin{lemma}[Uniqueness up to the first singular time]\label{uniqueness}
Let $(f_\sigma,\FF)$ be a smooth solution on $[0,T)$ with $T<\infty$ and
$\sup_{ 0\le t\le s }\Vmax(t)<\infty$ for every $0<s<T$. Let
$(\widetilde f_\sigma,\widetilde\FF)$ be a $C^1$ solution on $[0,T]$
with the same initial data and $\widetilde f_\sigma\ge0$. Assume that
the moments in \eqref{VM} are well defined and both solutions have
the same background $b$.

The solutions coincide on $[0,T)$ if the second solution satisfies
one of the following conditions for every $s\in(0,T)$. Parts
\textup{(b)} and \textup{(c)} require compactly supported initial
distributions. In \textup{(d)} assume for the smooth solution that
\[
 \sup_{0\le t\le s}\left(\|E(t)\|_\infty+
              \sum_\sigma\|\nabla_v f_\sigma(t)\|_\infty\right)<\infty .
\]
No spatial decay is required in \textup{(a)} or \textup{(d)}.

\begin{enumerate}
\item The speeds are bounded on $[0,s]$.
\item For some $\delta>0$, possibly depending on $s$,
\begin{equation}\label{point:massflux}
 \liminf_{ R\to\infty }\frac1R\sum_\sigma\int_0^s
 \int_{ R<|x|<2R }\int
 \left(-\delta R-\frac{x\cdot\pi v}{|x|}\right)_+
          \min(1,\widetilde f_\sigma)\dd v\dd x\dd t=0 .
\end{equation}
In particular, integrable total kinetic energy suffices.
\item On a dense subset of $[0,s]$,
\begin{equation}\label{point:count}
 \sum_\sigma\iint \Phi_\sigma(\widetilde f_\sigma(t))\dd x\dd v
 \le \sum_\sigma\iint \Phi_\sigma(f_{\sigma,0})\dd x\dd v
\end{equation}
for fixed nonnegative, locally bounded, lower semicontinuous functions
$\Phi_\sigma$ vanishing precisely at zero. In particular one may
take $\Phi_\sigma(u)=u$.
\item For some $\delta=\delta(s)>0$,
\begin{equation}\label{point:inflow}
 \liminf_{ R\to\infty }\frac1R\sum_\sigma\int_0^s
 \int_{ R<|x|<2R }\int
   \left(-\delta R-\frac{x\cdot\pi v}{|x|}\right)_+
                    |v|^2\widetilde f_\sigma\,\dd v\dd x\dd t=0 .
\end{equation}
\end{enumerate}
\end{lemma}

\begin{proof}[Proof\VMproofmark{Lemma}{uniqueness}]
Fix $s<T$ and write $h=\widetilde f_\sigma$ for the species under
consideration. Part (a) follows from
Lemma~\ref{local}(b) on contracting balls of arbitrarily large initial
radius. In (b) and (c) we show that transport of the initial support
accounts for all particles. In (d) we estimate the field difference
together with the kinetic energy above a moving speed threshold.
Throughout this proof we work on the physical phase space
$\R^{d_x}\times\R^{d_v}$. We impose no auxiliary product structure
on a competing solution. In particular, when $d_x=1$ the
boundary integral on $\partial B_R$ is the sum at $-R,R$ with
outward normals $-1,1$. The flux bounds use $|\pi v|\le |v|$
and $2|E_2B_3|\le |E|^2+|B|^2$.

We now prove \textup{(c)} and then use it to deduce \textup{(b)}.
In \textup{(c)}, Fatou's lemma and lower semicontinuity give
\eqref{point:count} at every time. Suppose the solutions agree
up to $t_0<s$. The reference flow carries the compact initial support
to a compact set at $t_0$, since its speeds are bounded. For a short
time after $t_0$ the second flow carries this set into a bounded set.
Conservation of phase volume and constancy along paths account for the
entire right hand side of \eqref{point:count} on this image. Positivity
anywhere outside the image would increase the integral, by continuity
of the densities and the hypotheses on $\Phi_\sigma$. Hence all
speeds remain bounded for a short time and (a) gives agreement.
Continuity rules out a last time of agreement before $s$.

For (b), take $[t_0,t_1]\subset[0,s]$ of length at most $1/(8\delta)$
with agreement at $t_0$. Choose a smooth nonincreasing function $\chi$,
equal to one up to $5/4$ and zero from $7/4$ onward, and put
\[
 X_R=\chi(|x|/R+\delta(t-t_0)),\qquad
  Y_N=\chi((|v|+C_R(t-t_0))/N).
\]
Here $C_R>1+\sup|\widetilde E|$ on
$[t_0,t_1]\times B_{ 2R }$. Along the second flow in this cylinder, $Y_N$
is nonincreasing for large $N$ because the magnetic field does no work.
The derivative of $X_R$ is at most
$CR^{ -1 }\one_{ \{R<|x|<2R\} }(-\delta R-x\cdot\pi v/|x|)_+$.

The transported function $h/(1+h)$ is bounded by $\min(1,h)$. Test its
equation against $X_RY_N$, send $N\to\infty$ first, and then take $R$ to
infinity along a sequence realizing \eqref{point:massflux}.
Fatou's lemma gives \eqref{point:count} on $[t_0,t_1]$ with
$\Phi_\sigma(u)=u/(1+u)$, since the reference flow preserves this
integral. Part (c) gives agreement there. Iterate on the short
intervals. On the incoming part of the shell $|v|>\delta R$,
so integrable kinetic energy suffices for \eqref{point:massflux}.

For the energy estimate in \textup{(d)}, use the intervals and cutoffs
of \textup{(b)} with the value of $\delta$ in \eqref{point:inflow}.
Let $R\to\infty$ through radii for which
the integral in \eqref{point:inflow}, including $1/R$, is
$\eta_R\to0$. Put $d=(d_E,d_B)=\widetilde\FF-\FF$,
$r_\sigma=h-f_\sigma$ and $M=\max_\sigma\|f_{\sigma,0}\|_\infty$.
The bound $M<\infty$ follows for noncompact data from the bounds
on initial velocity support and on $\nabla_v f_{\sigma,0}$.

Test the equation for $h$ against $(1+|v|^2)X_RY_N$. For
$\delta R>1$ the incoming flux costs at most $C\eta_R$, and the
interior term is bounded by $C'_R$ times the truncated moment.
Gronwall's inequality followed by $N\to\infty$ gives a uniform
second moment bound on $B_R$ for $t_0\le t\le t_1$, for each such
$R$. The same test with $X_RY_N$ and the transported quantity
$(h-M)_+^2/(1+(h-M)_+)$, initially zero at $t_0$ and bounded
by $h$, costs at most $C(\delta R)^{-2}\eta_R$. First let
$N\to\infty$ and then $R\to\infty$ to get $h\le M$.

Take $L(0)>\sup_{[0,s]}\Vmax+1$ and $L'$ constant with
$L'>\sup_{[0,s]}\|E\|_\infty$. With $X=X_R$ and $Y=Y_N$ set
\begin{equation}\label{point:relative}
 W=(|v|^2-L^2)_+,\qquad
 J=\frac12\int X\left(|d|^2+\sum_\sigma\int
                  Y(r_\sigma^2+Wh)\dd v\right)\dd x .
\end{equation}
At $t_0$ we have $J=0$. The curl boundary terms are nonpositive
since $\delta R>1$. The source for $r_\sigma^2/2$ is
$-\sigma r_\sigma(d_E+v\times d_B)\cdot\nabla_v f_\sigma$.
It vanishes for $|v|>L$. For fixed $R$ take $N$ so large that
$Y=1$ on $|v|\le L$. On this velocity ball Cauchy--Schwarz bounds
both the source term and the work of the current difference by
$C_s J$ in \eqref{point:relative}.

For $|v|>L$, $r_\sigma=h$. The velocity derivative of $W/2$ cancels
the work of $d_E$ up to $-(1-Y)\sigma d_E\cdot v\,h$.
The remaining derivative of $W/2$ along the second flow is at most
\[
 \sigma v\cdot E-LL'\le L'(|v|-L)\le C_s W .
\]
Below the threshold $W$ vanishes. Approximation justifies the
calculation with this Lipschitz weight. On the incoming shell
$|v|>\delta R>L$ for $R$ large, $r_\sigma^2\le Mh$ and
$Wh\le |v|^2h$. The integrated incoming error is at most $C_s\eta_R$.
The derivative of $Y$ along the second flow is nonpositive.
For fixed $R$ the local second moment bound on $B_{2R}$
(obtained with a larger radius) gives
\[
 \sum_\sigma\int_{t_0}^{t_1}\!\!\int\!\!\int
 X(1-Y)|\sigma d_E\cdot v|\,\widetilde f_\sigma
                 \dd v\dd x\dd t\longrightarrow0
 \qquad (N\to\infty).
\]
Gronwall's inequality therefore gives
$\limsup_{N\to\infty}\sup_{[t_0,t_1]}J\le C_s\eta_R$,
with $C_s$ independent of $R$. Exhausting space and velocity gives
equality of the solutions on this interval. Iteration proves (d).
\end{proof}

Lemma~\ref{uniqueness} gives the following sufficient conditions
for excluding a competing nonnegative $C^1$ solution in
Theorem~\ref{main}. If, for some $A>0$, its third velocity moment
over $|v|>A$ is integrable on $[0,s]\times\R^{d_x}$ for every
$0<s<T$, then \eqref{point:inflow} holds. For compactly supported
particle data, the corresponding first moment condition implies
\eqref{point:massflux}.
Indeed, for $\delta R>A$,
\[
 (-\delta R-x\cdot\pi v/|x|)_+
   \le |v|\one_{\{|v|>A\}} .
\]
In each case the corresponding moment integral bounds the flux
integral uniformly in $R$, so the factor $1/R$ gives the required
limit. For compactly supported initial distributions, conservation
of particle number also gives \eqref{point:count} with $\Phi_\sigma(u)=u$.

\subsection{Reduction of the Vlasov--Maxwell system}
For one species we incorporate the background into the transverse
motion. For two species we recover both distributions from a single
Vlasov equation by reflection. In the $(2,3)$ case we take
$x=(x_1,x_3)$ for one species to allow the background to vary
locally in $x_3$, and $x=(x_1,x_2)$ for two species so that the
reflection reverses both $x_2$ and $v_2$.

Decreasing $\sigma_0$ if needed, take $\sigma_0<1/2$ and put the transverse
origin at the singular point. If $b$ does not vanish identically near
$x_*$, we have $d_v=3$ and choose orthonormal coordinates with $e=e_3$
in \eqref{intro:localb}, so that locally $b(x)=b_c(x_3)$. Otherwise
we take $b_c=0$, including when $x_3$ is suppressed.

Set $\refl=\operatorname{diag}(1,-1,1)$. On distributions use the reflection
$f^\#(x,v)=f(\refl x,\refl v)$, and on fields use
$\mathscr D(E,B)(x)=(-\refl E(\refl x),\refl B(\refl x))$.

\Needspace{4\baselineskip}
For one species, let $\Pi$ be the identity. For two species, set
\begin{equation}\label{core:proj}
 \Pi(n,J)(x)=\tfrac12\big(n(x)-n(\refl x),
                            J(x)-\refl J(\refl x)\big).
\end{equation}

\begin{proposition}[A unified formulation for one and two species]\label{reduction}
There is a smooth periodic potential $V_b$ with $V_b(0)=V_b'(0)=0$
and $V_b''=b_c$ near the origin. It may be chosen even when $b_c$ is
even. If $b_c$ vanishes near the origin, take $V_b=0$. Write
$\bg=-V_b'(x_3)e_3$.
\begin{enumerate}
\item There is a smooth $l_b(x_3,w_3)\ge0$, periodic in $x_3$ and even in
$w_3$, with support in $|w_3|<\sigma_0/8$. For some $e_1^b>\sup V_b$ it is
positive precisely on $\{V_b+w_3^2/2<e_1^b\}$ and satisfies
\begin{equation}\label{core:passive}
 \int l_b(x_3,w_3)\dd w_3=1,\qquad
 (w_3\partial_{ x_3 }-V_b'\partial_{ w_3 })l_b=0.
\end{equation}
When $V_b=0$ the factor can be chosen independent of $x_3$.
\item Let $f$ be transported by $K_\FF+\bg$ and take the sources of the
curl equations to be
\begin{equation}\label{core:rep}
           (\rho,j)=\Pi\int(1,v)f\dd v.
\end{equation}
For two species set $V_b=0$ and impose $\mathscr D\FF=\FF$ initially.
The evolution preserves this symmetry. Wherever
$\Div E=\rho$, $\Div B=0$, and $V_b''=b$, the field $(E+\bg,B)$ and the
distribution $f$ for one species, or $(f/2,f^\#/2)$ for two species, solve
\eqref{VM}. The projection $\Pi$ is a contraction in spatial Sobolev norms
even with distinct constant weights on the derivatives.
\item For fields $E_1,E_2,B_3$ depending only on $t,x_1$, the product
form $f=f^p(t,x_1,v_1,w_2)l_b(x_3,w_3)$ is preserved.
Omit $l_b$ when $d_v=2$. The reduced force is $(E_1+w_2B_3,E_2-v_1B_3)$
and the curl equations become
\begin{equation}\label{planar}
    (\partial_t+\DOne)R=-j_2/2,\qquad
    (\partial_t-\DOne)L_-=j_2/2,\qquad \partial_t E_1=-j_1 .
\end{equation}
For one species take the moments of $f^p$. For two species,
$\rho=j_1=E_1=0$ and $j_2=\int w_2 f^p\dd v_1\dd w_2$.
\end{enumerate}
\end{proposition}

\begin{proof}[Proof\VMproofmark{Proposition}{reduction}]
Choose $0<e_0<e_1^b$ with $\sqrt{2(e_1^b+e_0)}<\sigma_0/8$. Multiply
$\int_0^z(z-t)b_c(t)\dd t$ by an even cutoff equal to one near zero and
extend the product periodically. Shrink the support of the cutoff so that
$|V_b|<e_0$.
Let $\chi_0$ be smooth, equal to one below $e_0$ and zero above $e_1^b$,
and strictly decreasing on $(e_0,e_1^b)$. Set
\[
 l_b(z,w)=-\frac1{\sqrt2\pi}\int_0^\infty
            \chi_0'(V_b(z)+w^2/2+r)\frac{\dd r}{\sqrt r}.
\]
The integral is a smooth function of the conserved energy and gives the
positivity set in (a). For the marginal, substitute $a=w^2/2$ and $u=a+r$.
Integrating first in $a$ uses
$\int_0^u(a(u-a))^{ -1/2 }\dd a=\pi$ and leaves $\chi_0(V_b)=1$.

For (b), the projected current satisfies $j(x)=-\refl j(\refl x)$.
The identity $(\refl u)\times(\refl v)=-\refl(u\times v)$ gives commutation
of the curl evolution with $\mathscr D$. The preserved symmetry implies
$K_\FF(\refl x,\refl v)=-\refl K_\FF(x,v)$, so $f^\#$ solves the transport
equation with charge $-1$. Taking the signed moments yields
\eqref{core:proj}. The projection is an average of two isometries in the
stated norms. For one species, use $\curl\bg=0$ and $\Div\bg=-b$ locally.

For (c), substitute the product form into the transport equation. The
transverse terms cancel by \eqref{core:passive}, and evenness gives a zero
third current component. Project the remaining moments to obtain the stated
equations, with $E_1=0$ by symmetry for the pair. Uniqueness preserves the
product form.
\end{proof}

For $d_v=2$ take $V_b=0$ and use the fixed even factor $l_b(w_3)$
of integral one. The fields are independent of $x_3$ and satisfy
$E_3=B_1=B_2=0$. Thus $v_3$ is constant and the first two force
components are independent of $v_3$. Given a physical solution
$f^{\rm phys}$, its constant spatial extension times $l_b$ solves
the lifted equation. Integration in $v_3$ recovers $f^{\rm phys}$
and the third current vanishes.
This also holds under backward evolution by uniqueness.

For $(d_x,d_v)=(1,2)$ write $f^p=f^{\rm phys}$ as in part (c).
The active equations close on $(x_1,v_1,v_2)$.
Given this trajectory, the remaining map from $a$ to $t$ is
\[
 (y_2,y_3,w_3)\longmapsto
 \left(y_2+\int_a^t v_2(r)\dd r,\ y_3+(t-a)w_3,\ w_3\right).
\]
Its determinant is one. The full derivative is block triangular,
so phase volume is preserved in the active variables as well.
With the Sobolev norm summing each multi-index once we have
\[
 \|f\|_{H^m}^2=20^2\sum_{a=0}^m\|l_b^{(a)}\|_2^2
             \|f^p\|_{H^{m-a}(\R\times\R^2)}^2 .
\]
The term $a=0$ controls the full physical norm since
$\|l_b\|_2>0$. No division by the pointwise value of $l_b$ occurs. For the pair,
\eqref{core:proj} acts at the same $x_1$ and retains only $J_2$.

Until the physical field is restored, $f$ denotes the representative
distribution and $\FF$ the field after subtracting $(\bg,0)$. Even in the
planar reduction of Proposition~\ref{reduction}(c), $f$ can depend on $x_3$
through $l_b$. Where the transverse cutoff varies, use the full projection
in \eqref{core:rep}, given by \eqref{core:proj} for the pair.
In comparison regions not invariant under
$\refl$, apply Lemma~\ref{local}(b) to both species.

\subsection{Moving coordinates}
To describe the turn, we follow a particle in a frame moving
with a right-going light ray. In this frame the particle's
longitudinal position reaches a local maximum when $v_1$ crosses
$1$ from above.

Fix a right-going ray $x_1=t+q_0$ and an initial time $a$. A wave of
slope $H$ varies by $\cA=\ell H$ over a length $\ell$. For an
acceleration of this size a displacement of order $\ell$ takes time
of order $H^{ -1/2 }$, with a change in velocity of order
$\omega=\ell\sqrt H$. We use these units for relative position, time
and longitudinal velocity. With coupling constant $\gamma$ and
density unit $\beta=H\gamma$, set
\begin{equation}\label{cone:coord}
 s=\sqrt H(t-a),\qquad Q=(x_1-t-q_0)/\ell,\qquad
 x_\perp=y,\qquad v_1=1+\omega U,\quad v_\perp=w .
\end{equation}
A prime denotes differentiation in $s$. The incident field has only the
components $E_2^v=R^v-L_-^v$ and $B_3^v=R^v+L_-^v$, with
\begin{equation}\label{one:inc}
       R^v=c+\cA b_0(Q),\qquad
       L_-^v=-c+\cA g(s+\omega Q/2),\qquad |c|\le 1 .
\end{equation}
Here $R^v$ travels to the right and $L_-^v$ to the left. Write
\[
 \FF=\FF^v+\cA Z,\quad Z=(Z_E,Z_B),\quad f=\beta G,\quad
 (n,J)=\Pi\int(1,v)G\dd U\dd w,\quad v=(1+\omega U,w).
\]
The velocity Jacobian gives $(\rho,j)=\beta\omega(n,J)$. In terms of
$D_\ell=(\partial_Q,\ell\nabla_y)$ the curl equations for $Z$ are
\begin{equation}\label{one:curl}
 \begin{split}
  (\partial_s-\omega^{ -1 }\partial_Q)Z_E
   &=\omega^{ -1 }D_\ell\times Z_B-\gamma J,\\
  (\partial_s-\omega^{ -1 }\partial_Q)Z_B
   &=-\omega^{ -1 }D_\ell\times Z_E .
 \end{split}
\end{equation}
The homogeneous curl evolution conserves the $L^2$ norm of every
constant-coefficient spatial derivative of $Z$. Where imposed, the electric
divergence constraint is $D_\ell\cdot Z_E=\gamma\omega n$. Put
$b_{ \rm w }=b_0(Q)+g$, with $g$ evaluated at $s+\omega Q/2$. On the full cylinder the characteristic
equations are
\begin{equation}\label{one:paths}
 \begin{split}
     Q'&=U,\quad y'=w/\sqrt H,\qquad U'=F=w_2 b_{ \rm w }+(K_Z)_1,\\
     w'&=F_\perp(s,Q,y,U,w)\\
        &:=\big(2c/\sqrt H+\omega(-2g-\omega U b_{ \rm w }),
                            -V_b'(y_3)/\sqrt H\big)
                    +\omega (K_Z)_\perp .
 \end{split}
\end{equation}
In particular, $F_U=\Div_w F_\perp=0$ and
$|F_{ \perp,U }|\le C\omega^2(|b_{ \rm w }|+|Z|)$ for an absolute $C$.
The flow preserves $\dd Q\dd y\dd U\dd w$.

On the line let $Z_R=(Z_{E,2}+Z_{B,3})/2$ and
$Z_{L_-}=(Z_{B,3}-Z_{E,2})/2$. Equation~\eqref{one:curl} reads
\[
 \begin{aligned}
 \partial_s Z_R&=-\gamma J_2/2,&
 (\partial_s-2\omega^{-1}\partial_Q) Z_{L_-}&=\gamma J_2/2,\\
 (\partial_s-\omega^{-1}\partial_Q)Z_{E,1}&=-\gamma J_1,&
 \partial_Q Z_{E,1}&=\gamma\omega n ,
 \end{aligned}
\]
with the last equality wherever the constraint is imposed.
In \eqref{one:paths} only $Q,U,w_2$ enter their own evolution.

\subsection{Construction of the incident waves}\label{sec:incident}
We first neglect the field of the particles and freeze the transverse
velocity. For $w_2>0$ and $\pB$ of the sign of $Q$ put
\[
 v_*(Q,w_2)=\sgn Q\left(2w_2\int_0^Q\pB(z)\dd z\right)^{ 1/2 }.
\]
For $b_0=\pB$ and $g=0$, the identity
$v_*\partial_Qv_*=w_2\pB$ makes $U=v_*$ an invariant graph of the
limiting motion. We use a second wave to take the particle off the
graph and produce a nondegenerate maximum of $Q$ in time. The height
of this maximum is flat to high order in both labels. The parameters
$\varrho$ of the wave allow us to restore the Taylor coefficients of
the height after adding the particle field. Measure time from the
onset of the second wave and consider
\begin{equation}\label{one:ode}
 Q''=(1+\eta)(\pB(Q)+g_\varrho(s)),\qquad Q(0)=1+\theta,\qquad
 Q'(0)=v_*(1+\theta,1+\eta)+d .
\end{equation}
Here $d$ is the initial velocity offset from the graph $U=v_*(Q,w_2)$.
With $U=Q'$, the first column of the Jacobian with respect to
$(\theta,\eta,d)$ is $(Q_\theta,U_\theta)=\partial_\theta(Q,U)$.
Fix a smooth increasing transition $\Phi$ from zero to one
on $[5/4,7/4]$, constant elsewhere, with $\Phi'$ proportional to
$\exp(-1/((z-5/4)(7/4-z)))$ in the interior.
Write $\asymp$ for bounds in both directions by positive factors
and $A\ll B$ for $A/B\to0$ in scale comparisons.

\begin{proposition}[Prescribed flatness of the turning height]\label{sym:atlas}
Given an even $k\ge16$, $P\ge4$ and a finite set of exponents
$\alpha\in(0,1)$, there are smooth profiles $\pB,g_\varrho$,
times $0<S_f<T_c<D<5$ with $D>1$, and numbers $q_c>10$ and
$0<\kappa<1/100$ with the following properties. Both $\kappa$ and
$D-S_f$ can be arbitrarily small.
\begin{enumerate}
\item $\pB(Q)=Q$ for $|Q|\le2$, $Q\pB(Q)>0$ for $Q\ne0$,
$\pB=-3$ far to the left, $-3\le\pB\le4+\kappa$ and
$\pB\ge7/4$ for $Q\ge2$. The Lipschitz bound and the positive
lower bound on $|\pB|$ for $|Q|\ge2$ are absolute. We have
\begin{equation}\label{axis:rise}
           \pB(Q)=4+\kappa\Phi(Q-q_c)\qquad(Q\ge q_c-P),
\end{equation}
and for every prescribed $\alpha$
\begin{equation}\label{sym:march}
 \int_0^\infty(\pB(x+u)-\pB(x))u^{ -1-\alpha }\dd u\ge0
                                          \quad(x\in\R).
\end{equation}
\item The control depends smoothly on finitely many parameters
$\varrho$ near zero, vanishes near $s=0$ and equals $g_f=-5$
on $[S_f,D]$. For $\theta=\eta=d=0$ the turn occurs at
$(T_c,q_c)$ with $Q''(T_c)=-1$ for every such $\varrho$.
For $\varrho=0$ the nearby height satisfies
\begin{equation}\label{one:jet}
 H_c(\theta,\eta,0)=q_c-\theta^k-\eta^k+
 O((|\theta|+|\eta|)^{ k+1 }),\qquad
        |\partial_d H_c(0,0,0)|\ge1/4 .
\end{equation}
At $d=0$ the map from $\varrho$ to the nonconstant Taylor coefficients
of the height in $(\theta,\eta)$ through degree $k$ has invertible
differential at zero. At the central turn for $\varrho=0$, the
derivative of the turning time with respect to $\eta$ is strictly negative.
\item Take $\eta=d=\varrho=0$. For some $\theta_m>0$ and
$S_f<s_h<T_c$, there is a nondecreasing $C^1$ boundary $b(s)$
equal to $q_c$ on $[s_h,D]$. The derivative $Q_\theta$ has a
positive lower bound through $S_f$ for all labels and through
$D$ for $\theta\ge\theta_m$. On $[S_f,D]$ the labels
$\theta\le\theta_m$ satisfy $Q<b(s)$ except at the central turn,
with a uniform gap off any fixed small neighborhood of the event
in $(s_h,D)\times(-\infty,\theta_m)$. At the unique outer label
$\theta>\theta_m$ with $Q=b(s)$, $b'(s)-Q'$ has a positive
lower bound. For large $|\theta|$ the paths stay in the constant
tails with outward speeds $\asymp\sqrt{1+|\theta|}$ and
$Q_\theta\ge1$.
\end{enumerate}
Outside the central neighborhood the strict inequalities persist for small
$\eta,d,\varrho$, for small smooth perturbations supported in a fixed
compact interval of labels and for small constant translations of the
boundary, provided the constant tails are retained at infinity.
\end{proposition}

\begin{proof}[Proof\VMproofmark{Proposition}{sym:atlas}]
We first prescribe the Taylor coefficients in \eqref{one:jet} by choosing
derivatives of $\pB$ at finitely many points. To adjust them later with
$\pB$ fixed, we reserve separate intervals on which to vary the central
trajectory. Both calculations use moment matrices for a ratio of first
variations. We place the successive stops of the central trajectory
so that the ranges of the ratio on the reserved intervals are disjoint
and ordered.

\proofstep{Construction of the central trajectory}
Prescribing the central trajectory $C$ determines the control
$g=C''-\pB(C)$. Start with $C=e^s$ near zero and set $X=Q-C$ and
$Z=X-\eta(C-1)$. Then
\begin{equation*}\tag{\theequation a}\label{app:rel}
 Z''=(1+\eta)\{\pB(C+Z+\eta(C-1))-\pB(C)\},\qquad
 Z(0)=\theta,\quad Z'(0)=v_*(1+\theta,1+\eta)+d-1-\eta .
\end{equation*}
The equation for $Z$ depends on $C$ through its value at $s$ alone.
We can thus allow jumps in $C$ with $Z,Z'$ continuous and choose both sets of
parameters before smoothing. Near the central labels
$v_*(1+\theta,1+\eta)=\sqrt{1+\eta}(1+\theta)$. The final part of $C$
is a parabolic arc in a wide interval where $\pB=4$,
\begin{equation*}\tag{\theequation b}\label{app:arc}
 C(s)=q_c-\tfrac12(s-T_c)^2,\qquad
              S_f=T_c-\tau_f\le s\le T_c+\tau_f
\end{equation*}
where $0<\tau_f<1/40$ may be arbitrarily small. We stop the arc at
$D<T_c+\tau_f$, and $g_\varrho=g_f=-5$ on the arc.

Write $b_l=\pB^{ (l) }(C)$ and denote the variations of $X$ at zero by
$y_\theta,y_\eta,y_d$. The functions $y_\theta$ and $y_d$ solve
$y''=b_1y$ with data $(1,1)$ and $(0,1)$, respectively, and
\begin{equation*}\tag{\theequation c}\label{app:eta}
 (y_\eta-(C-1))''=b_1(s)y_\eta,\qquad
 (y_\eta-(C-1),(y_\eta-(C-1))')(0)=(0,-1/2).
\end{equation*}
By \eqref{app:eta}, a jump in $C$ produces an equal jump in $y_\eta$.
With $b_1=-1$ up to $S_f$, the condition $y_\theta(T_c)=0$ is
\[
 \cos S_f+\sin S_f+\tau_f(\cos S_f-\sin S_f)=0.
\]
The first positive root is simple and close to $3\pi/4$. Let $z_h$
be the successive positions and $t_h$ the times of entry. In the
discontinuous model $C$ jumps from $z_0=1$ to $z_1$ at $t_1=0$, then
from $z_1$ to $z_2$ at $t_2=\lambda$. It stays at $z_2$ until
$s_{ \rm stop }$, where $0<\lambda<s_{ \rm stop }<\pi/4$. The slope is
$-1$ at the first two stops, and $\pB'(1)=1$ at the initial point.

Between $s_{ \rm stop }$ and $\pi/4$ insert two lists of disjoint short
intervals, at a new position farther to the right on each interval.
Assign $l+1$ intervals to each degree $2\le l\le k$ in the first
list and to each degree $1\le l\le k$ in the second. Take $b_1=0$ on
the second list and $b_1=-1$ on the rest of the path up to the final
arc. The last stop begins before $\pi/4$. With the intervals of
zero slope sufficiently short compared with $\tau_f$, vary the
duration of the last stop to restore the first zero of $y_\theta$ at
$T_c$. Then
\[
 \min_{ [0,S_f] }y_\theta\ge c\tau_f,\quad
 y_\theta'(T_c)=-a,\quad 1<a<2,\quad y_d(T_c)=1/a.
\]
Here we use continuous dependence of the fundamental matrix on $b_1$
in $L^1$ and the unit Wronskian. Since $y_\theta''+y_\theta
=(1+b_1)y_\theta\ge0$ on $[0,t_L]$, we have
$y_\theta'(t_h)\ge\cos t_h-\sin t_h>0$ for $1\le h\le L$.

At entry into a constant interval, the coefficient of its position
in $(y_\eta,y_\eta')$ is $(1,0)$. Until the next jump the coefficient
in $y_\eta$ is one if $b_1=0$ and the cosine of elapsed time if $b_1=-1$.
Both this coefficient and $y_\theta$ are positive on the short
intervals of the two lists. Moving each position sufficiently far to
the right therefore puts the entire range of $y_\eta/y_\theta$ above
the preceding range, with any prescribed minimum separation.

Put $q_c=z_L+D_f$. The response to a unit jump at $t_h$ has data
$(1,0)$ in $(y_\eta,y_\eta')$. Its Wronskian with $y_\theta$,
in the order $y_\theta$ first, is $-y_\theta'(t_h)$ just after the
jump. Evaluate the same Wronskian at $T_c$, where $y_\theta=0$, to
obtain the contribution of $z_h-z_{ h-1 }$ in
\begin{equation*}\tag{\theequation d}\label{app:linear-end}
 y_\eta(T_c)=-\tfrac12 y_d(T_c)
      +\sum_{ h=1 }^L (z_h-z_{ h-1 })
             \frac{y_\theta'(t_h)}{y_\theta'(T_c)}+D_f .
\end{equation*}
The term $D_f$ is the displacement $C-z_L$ at the turn. The
coefficients of the jumps are negative in this identity and in
$y_\eta'(T_c)$. In the latter case they are close to $-\sin(S_f-t_h)$,
and $C'(T_c)=0$. Separate the positions sufficiently to have
$y_\eta'(T_c)<-1$ and to make the value of $D_f$ set by
$y_\eta(T_c)=0$ as large as required. The first derivatives of the
height in $\theta$ and $\eta$ now vanish. Differentiating the
condition $Q'=0$ at the turn and using $Q''(T_c)=-1$ gives
$y_\eta'(T_c)$ as the derivative of the turning time with respect to
$\eta$.

\proofstep{Prescribing the Taylor coefficients of the turning height}
Let $\mathcal K(T_c,s)=-y_\theta(s)/y_\theta'(T_c)$ be the
position response at $T_c$ to a unit speed increment at $s$.
At $d=0$ a variation of $b_l$, $l\ge2$, first contributes to
the height at degree $l$, by
\begin{equation*}\tag{\theequation e}\label{app:moment}
 \frac{1}{l!}\int_0^{ T_c }
     \mathcal K(T_c,s)\,\delta b_l(s)
                  (y_\theta(s)\theta+y_\eta(s)\eta)^l\dd s .
\end{equation*}
In \eqref{app:rel} the factor $\eta$ raises the degree by one.
A variation of $b_l$ can first affect the turning time at degree $l$.
At that degree the time variation is multiplied by $Q'(T_c)=0$ in
the height, so \eqref{app:moment} gives the differential at the
moving turning time as well. The case $l=1$ follows from the linear
equations.

We now verify that the differentials of the spatial and control
adjustments both have full rank.
On the $l+1$ disjoint intervals assigned to degree $l$, choose
nonnegative weights $\chi_j$ of positive integral and set
$r=y_\eta/y_\theta$. The columns in \eqref{app:moment} are weighted
integrals of $(1,r,\ldots,r^l)^{ \mathsf T }$, up to positive binomial
coefficients and factorials. By multilinearity the determinant of
these moment columns is
\[
 \int \prod_{ j=0 }^l
  \big(\mathcal K(T_c,s_j)\chi_j(s_j)y_\theta(s_j)^l\big)
  \prod_{ i<j }(r(s_j)-r(s_i))\dd s_0\cdots\dd s_l>0
\]
since the ranges of $r$ are ordered and disjoint. On the stops
assigned to degree $l$, retain $b_1$ and $b_l$ in the first list.
In the second list set $b_{ l+1 }=1$ and all other positive-order
derivatives to zero. At the remaining positions use affine germs.
Determine the coefficients $b_l$ in the first list in increasing
order of degree. Once the lower degrees are fixed, the height
coefficients of degree $l$ depend affinely on $b_l$, with the
matrix just computed using constant weights.

For the spatial adjustment at degree one, use the two slopes $b_1$
reserved for that degree in the second list. Evaluate both
differentials at the discontinuous reference path, where these
slopes vanish. For the control differential, fix $\pB$ and vary $C$
by $\sum_j\varrho_j\chi_j$ on the second list, using smooth weights
supported in the interiors of the intervals. Since $\pB'(C)=0$
there, the variation of the right-hand side of \eqref{app:rel}
at fixed $Z$ and $d=0$ is
\[
 (1+\eta)\chi_j\{(1+\eta)\pB'(C+X)-\pB'(C)\}
     =\chi_j X^l/l!+O((|\theta|+|\eta|)^{ l+1 }).
\]
At the end of the interval the coordinate shift due to the
variation of $C$ vanishes. Ordering the Taylor coefficients by
degree makes both differentials triangular, with the nonsingular
diagonal blocks computed above. In the spatial adjustment the
positions and durations of the stops are fixed. The control
adjustment is supported before the final arc.

\proofstep{Extension of the profile and separation of the outer branch}
Set $\eta=d=\varrho=0$. To separate the central maximum from
the outer crossing at the same height, start with a smooth
nondecreasing profile from $-3$ to $3$, equal to $Q$ on $[-2,2]$.
Take its value to be $3$ at all the chosen stops and increase
it smoothly to $4$ before the arc. At the first stop prescribe
the relative force at a small fixed scale $\delta$ by
\begin{equation*}\tag{\theequation f}\label{sym:W}
    -X+\delta W(X/\delta),\qquad
 W(y)=\psi(y)(y-3)+\psi(-y)(y+1),
\end{equation*}
where $\psi$ increases smoothly from zero to one on $[1,2]$ and is
constant elsewhere. The force agrees with the affine germ near zero
and is constant on each side beyond $2\delta$. At the other stops
before the arc use the prescribed polynomial in $X$ on $|X|\le A\delta$.
Saturate its argument smoothly with derivative in $[0,1]$ so it is
constant for $|X|\ge2A\delta$. For any fixed $\iota>0$, the force
derivative is at least $b_1-\iota$ for small $\delta$. Keep the
constant values over wide margins and join to the baseline on
outer strips of fixed width. The deviations are $O(A\delta)$ with
an absolute Lipschitz bound.

Use this bound to fix $A$ so that the paths with
$|\theta|\le4\delta$ stay in $|X|\le A\delta$ on the later
intervals, also with $W$ multiplied by any number in $[0,1]$.
To choose $A$ first, allow a derivative bound one larger than
the maximum for the linear germs and \eqref{sym:W}, then
decrease $\delta$.

The bound for large labels must be uniform in the positions and
the higher coefficients. For small enough $\delta$, the total
variation of the profile is bounded in terms of the number of
positions alone. For large $|\theta|$, the bounds $|X''|\le10$ and
$|v_*(1+\theta,1)|\asymp\sqrt{|\theta|}$ give $X'$ of constant sign
with $|X'|\gtrsim\sqrt{|\theta|}$. On each stay and on the final arc,
change variables from $s$ to $Q$ to obtain
$\int|\pB'(Q)|\dd s\le C_k/\sqrt{|\theta|}$. Each smooth transition
adds at most its duration times the Lipschitz bound to this integral.
The variational equation, compared with the free term
$1+s\partial_Qv_*\ge1$, gives $Q_\theta\ge1/2$ for $|\theta|\ge A_1$,
independently of the positions.

For $|\theta|\le A_1$ the relative paths stay in a fixed bounded
range. Choose $\lambda$ as below before placing the stops. Leave
margins larger than this range and take the terminal plateau
wider than $P+10$ on the left, as allowed by \eqref{app:linear-end}.
Fix the polynomial coefficients and then take $\delta$ small.
For $1/2\le|\theta|\le A_1$ the initial relative speed has the
sign of $\theta$. The $O(A\delta)$ relative force keeps $|X|\ge1/3$
on the constant intervals and the arc, where the force derivative
is zero and $Q_\theta\ge1$.

We next prove the lower bounds for $Q_\theta$ in \textup{(c)}.
For $|\theta|\le1/2$ we have $(Q_\theta,U_\theta)(0)=(1,1)$.
Before the arc the equation for $Q_\theta$ has coefficient at least
$b_1-\iota-C\one_{ [0,\lambda] }$. Take first $\lambda$ and then
$\iota$ sufficiently small. Continuous dependence in $L^1$ keeps the
solution with this lower coefficient positive through $S_f$. The
comparison follows from the identity $(Yy'-Y'y)'=(\widetilde q-q)Yy$
for solutions of $Y''=qY$ and $y''=\widetilde q y$ with the same
initial data. If $\widetilde q\ge q$, the ratio $y/Y$ is
nondecreasing while the two solutions are positive.

For $5\delta/2\le|\theta|\le1/2$, the uniform Lipschitz estimate
and $X(0)=X'(0)=\theta$ give $|X|\ge2\delta$ throughout the first
short interval. The coefficient of $Q_\theta$ there is zero.
Compare with $b_1-\iota+\one_{ [0,\lambda] }$ before the arc and
with zero on the arc. At $\iota=0$ the increase at $T_c$ is the
integral over $[0,\lambda]$ of $\mathcal K(T_c,s)$ times the new
comparison solution. Both factors are positive there and the
increase is at least $c\lambda$. For small $\iota$, continuity
keeps the lower solution positive through $T_c+c_1\lambda$. Thus
$Q_\theta>0$ for these outer labels up to $D=T_c+\delta$.

We now construct the separating curve.
For $|\theta|\le A_1$ let $Y(\theta)=X'(T_c,\theta)$ and
$D_h(\theta)=X(T_c,\theta)+Y(\theta)^2/2$. On the arc
\begin{equation*}\tag{\theequation g}\label{sym:height}
 Q(s,\theta)=q_c+D_h(\theta)
             -\tfrac12(s-T_c-Y(\theta))^2 .
\end{equation*}
For $|z|\le4$ we have, with $Y'$ denoting the $\theta$ derivative
and the second estimate taken in $C^1_z$,
\begin{align*}
  Y'(\delta z)&=-a+O(\lambda)+O_k(\delta),\nonumber\\
 \delta^{ -1 }D_h(\delta z)
       &=\lambda\mathcal K(T_c,0)W(z)
                          +O(\lambda^2)+O_k(\delta).             \tag{\theequation h}\label{sym:exp}
\end{align*}
Replace $W$ by $\vartheta W$, where $0\le\vartheta\le1$. The
initial data for $(X,X')/\delta$ are $(z,z)$. At $\lambda$ the
difference from the solution for $\vartheta=0$ is
$(O(\lambda^2),\vartheta\lambda W(z)+O(\lambda^2))$ in $C^1_z$.
On the remaining intervals the rescaled equations are within
$O_k(\delta)$ of the linear equations in $C^2$. At $T_c$ the
linear position is zero, the response to the impulse is
$\mathcal K(T_c,0)+O(\lambda)$ and $Y=O(\delta)$. The constants in
the errors of order $\lambda^2$ depend only on $W$ and the
linear evolution.
For $|z|\le4$ we use the full arc \eqref{app:arc} to compute the
height at $T_c+Y$, which may exceed $D$.

For $0<|z|\le5/2$ we determine the sign by varying $\vartheta$.
At $\vartheta=0$ the unscaled polynomial equations give
$D_h=-\theta^k+O_k(|\theta|^{ k+1 })$ uniformly. The derivative
of the height with respect to $\vartheta$ is the integral over
$[0,\lambda]$ of $\delta W(X/\delta)$ times the response at the
turn to a unit impulse. The response is positive because the
coefficient is close to $b_1$ in $L^1$ and $|Y|=O(\delta)$. On
this interval $X/\delta<3$, so $W\le0$. The height is thus
nonincreasing in $\vartheta$ and $D_h<0$.

For $5/2\le z\le4$ we have $W=z-3$. By \eqref{sym:exp},
$D_h'\ge c\lambda$ in this range, with a unique zero of $D_h$
at $\theta_b\in(11\delta/4,13\delta/4)$ and
$D_h(4\delta)\ge c\lambda\delta$. Also $Y(0)=0$ and $Y'\le-c$
on $[-4\delta,4\delta]$. Put
\[
 \theta_m=5\delta/2,\quad t_\circ=T_c+Y(\theta_b),\quad
 s_h=t_\circ+\nu,\quad 0<\nu<\delta^2,\qquad
 b(s)=q_c-\tfrac12(s_h-s)_+^2 .
\]
Then $S_f<t_\circ<s_h<T_c<D$. For $|\theta|\le\theta_m$ the
turning time $T_c+Y$ exceeds $s_h+c'\delta$. By \eqref{sym:height}
there is a strict gap through $s_h$ and equality later only
at the central event. For $\theta<-\theta_m$ the gap follows
from $Q_\theta>0$ in that range.

On the outer branch $Q$ increases strictly to $+\infty$ for
$\theta>\theta_m$, so the label with $Q=b(s)$ is unique. For
$s<t_\circ+\nu/2$ the path of $\theta_b$ is above the boundary,
and the crossing label lies between $\theta_m$ and $\theta_b$.
There $D_h<0$ gives $|Q'|<s_h-s=b'(s)$. At $s=t_\circ+\nu/2$
the crossing label is $\theta_b$ and its speed is $-\nu/2$.
Afterwards the label lies between $\theta_b$ and $4\delta$.
The height gain $c\lambda\delta$ of the last path dominates
its $O(\delta^2)$ squared time displacement.
This gives $Q'\le-\nu/2$. Compactness yields a uniform crossing
margin.

\proofstep{Smoothing and the integral inequality}
Smooth the jumps by short transitions, beginning with the passage
from $e^s$ to $z_1$ and ending with the passage from the last
stop to the arc \eqref{app:arc}. Make the transitions flat where
they meet the constant pieces and support the control variations
inside those pieces. Fix the spatial parameters and let the total
transition time tend to zero. On compact sets of relative positions
the right-hand side of \eqref{app:rel} converges in $L^1_s$, also
after the required label differentiations and one parameter
differentiation. The bounds are uniform for nearby parameters at
fixed $\delta$. The highest variation at each order solves a linear
equation. Since nearby turns lie on the common terminal arc, induction
gives convergence of the terminal Taylor coefficients and of both
differentials.

Subtract from the spatial parameters the inverse limiting differential
applied to the Taylor coefficient error. At the reference parameters
the limiting correction map has zero derivative. On a small closed
ball about them the smoothed map therefore has derivative of norm at
most $1/2$ for sufficiently short transitions. The displacement of
the center tends to zero, so the map contracts the ball into itself.
Its fixed point restores the prescribed polynomial at $\varrho=0$.
The control differential remains invertible by continuity. Since
$Q'(T_c)=0$ at the reference turn, $\partial_d H_c=y_d(T_c)=1/a>1/2$.
Thus $|\partial_d H_c|\ge1/4$ after smoothing and adjustment.
For each perturbed central trajectory the choice
$g_\varrho=C''-\pB(C)$ fixes the central turning time and position.

The relative trajectories and their label derivatives converge
across the transitions. This preserves the bounds on $Q_\theta$ and
the gaps on compact sets. Near zero, at $\eta=d=0$, the leading
height correction is again negative, with a remainder uniform for
fixed $\delta$. The large-label bound continues to hold, and for
sufficiently large labels the motion stays in the constant tails
with $Q_\theta\ge1$. Smooth dependence gives the asserted stability
outside the central neighborhood.

For \eqref{sym:march}, the perturbation of the nondecreasing profile
has bounded Lipschitz norm and supremum norm $O_k(\delta)$. Its
increment over a distance $u>0$ is therefore bounded by
$C_k\min\{u,\delta\}$. Since $0<\alpha<1$,
\[
 \int_0^\infty\frac{\min\{u,\delta\}}{u^{1+\alpha}}\dd u
 =\int_0^\delta u^{-\alpha}\dd u
   +\delta\int_\delta^\infty u^{-1-\alpha}\dd u
 =\frac{\delta^{1-\alpha}}{\alpha(1-\alpha)}.
\]
The error is thus $O_{k,\alpha}(\delta^{1-\alpha})$, uniformly in $x$.
Between the end of the negative tail and the last perturbation, the
unperturbed profile is at most three. Its subsequent rise to four
gives a uniform positive lower bound on this compact interval.
Farther left the profile is at its minimum. Farther right it is
nondecreasing. Choose $\delta$ for the finite set of exponents at
once. The same bounds hold after smoothing.

The monotone term $\kappa\Phi(Q-q_c)$ contributes a nonnegative
term to the integral and adds $\kappa$ to the variation.
We can keep $C\le q_c+1/4$, where
the term vanishes together with its derivatives, so the central
path and its variations are preserved. All strict inequalities
persist for sufficiently small $\kappa$. On the final arc the
central acceleration equals $-1$, and $D-S_f=\tau_f+\delta$ can
be arbitrarily small.
\end{proof}

We call these choices the profile and control of order $k$.
Then $\partial_Qv_*\asymp(1+|Q|)^{ -1/2 }$ near $w_2=1$.
The boundary $b(s)$ in part (c) will always carry its argument.

\subsection{Initial data and the three stages of particle motion}\label{sec:intervals}
We now place this turn between two intervals of different lengths.
During the first $S$ units of rescaled time the incident wave prepares
the velocity graph. After the turn a short pulse separates the group
from the rays that will meet the next group. More precisely, as a
function of its scalar argument, $g$ vanishes up to $S$ and equals
$g_\varrho(\cdot-S)$ on $[S,S+D]$. After this interval it stays at $g_f$
up to $s_b$, apart from the pulse
\begin{equation}\label{one:pulse}
 -\frac I{d_p}\psi\left(\frac{s-S-D-d_p}{d_p}\right),\qquad
 I=S^4,\quad d_p=S^{ -12 },\quad d_w=S^{ -1 },\quad
 s_b=S+D+2d_p+d_w .
\end{equation}
Take $0\le\psi\in C_c^\infty(0,1)$ of integral one. For a further
$2/S$ units of time, the
opposite side supplies a bounded smooth continuation with polynomial bounds
on its derivatives.

Put $\tau=\ell^{ 12 }$ and $\eps=\tau e^{ -S }$. The initial distribution is
\begin{equation}\label{one:born}
 G(0,Q,y,v_*(Q,w_2)-\tau\xi,w)=
       \chi(Q)\zeta(y)h(\xi)b_*(S^2(w_2-1))l_b(y_3,w_3).
\end{equation}
The fixed smooth nonnegative cutoffs $\chi$ and $b_*$ are supported in
$(-1,1)$ and $(-2,2)$ and equal one on $[-1/2,1/2]$ and $[-1,1]$,
respectively. Take $l_b$ from Proposition~\ref{reduction} and write
$b_S(\eta)=b_*(S^2\eta)$. The velocity graphs are parametrized by
$\varsigma=\tau\xi$. The smooth nonnegative $h$ is supported in
$[-\Xi,\Xi]$, with polynomial bounds in $S$ on $\Xi$ and the required
norms of $h$. Take $\zeta=1$ for planar motion. For $d_x=1$ this is the only
choice used, including in the localized construction. For $d_x>1$
with a transverse cutoff in the active coordinates,
rescale a fixed radial cutoff to radius $r=S^{ -2 }$ so that $0\le\zeta\le1$
and $\zeta=1$ on $|y|\le r/2$.

For the longitudinal component of the initial field, Gauss' law gives
\begin{equation}\label{one:gauss}
      Z_{ E,1 }(0,Q,y)=-\gamma\omega\int_Q^\infty n(0,z,y)\dd z .
\end{equation}
Cut off the primitive far to the left at a fixed physical distance.
The $\xi$ integral contributes a factor $\tau$ even after spatial
differentiation, giving an $H^m_{ Q,y }$ bound of
$\Pbd_m(S)\gamma\tau\omega\ell^{ -1/2 }$. For two species the primitive is zero
by evenness in $y_2$. This determines $Z(0)$ in the planar problem. On the
cylinder we allow an additional field of norm $\le \Pbd_m(S)\gamma\tau$ at the
orders in use, with the same symmetry as above for two species.
In a reduced problem we always respect the suppressed coordinates
and field components of Section~\ref{sec:intro}. In particular on
the line the data used below have no extra cutoff field.

\subsection{Choice of scales for the resonance cascade}\label{sec:scales}
We choose the scales so that the wave amplitudes tend to zero
while the slopes grow without bound. The successive time intervals
must also have finite total length.

Two orders enter the construction. In the backward estimates of
Section~\ref{sym:pair} we use orders eight and fourteen from the
first interval, and each fixed pair $q,q+6$, $q\ge8$, on all
sufficiently late intervals.

The parameter $p_i$ controls the order of flatness of the turning
height and grows with the group index. For each integer $p$
we can prepare the profiles and list the finitely many estimates
needed at the transition from $p$ to $p+1$. These include the
derivative bounds for matching specified in Section~\ref{sym:fixed}.
Lemma~\ref{scales:lemma} allows us to meet the resulting thresholds
by repeating $p$ before making the transition.

\stephead{The recursion for the scales}
Take large integers $p_i\to\infty$ with $p_{i+1}-p_i\in\{0,1\}$.
Choose $S_0$ large and $H_1$ a sufficiently large fixed power of $S_1$.
The energy estimate uses $m_i$ derivatives. The degree $k_i$ of the
height loss determines the current exponent $\alpha_i$. We use $\ell_i$,
$H_i$ and $\cA_i$ as units of width, slope and amplitude, respectively.
\begin{equation}\label{scales:rules}
 \begin{gathered}
 S_i=p_iS_{i-1},\qquad m_i=p_i^4,\qquad k_i=2m_i,\qquad
 \alpha_i=\tfrac12+2/k_i,\\
 \ell_1=e^{-S_0},\qquad \tau_i=\ell_i^{12},\qquad
 \eps_i=\tau_i e^{-S_i},\qquad \ell_{i+1}=\ell_i\eps_i,\\
 \sqrt{H_{i+1}}=2S_{i+1}/\ell_i,\qquad
 \cA_i=\ell_i H_i,\qquad \omega_i=\ell_i\sqrt{H_i},\\
 \GG_i=H_{i+1}/H_i,\qquad \gamma_i=2\GG_i\eps_i^{1-\alpha_i},\\
 \beta_i=H_i\gamma_i,\qquad \mu_i=\gamma_i\tau_i,\qquad
 r_i=S_i^{-2},\qquad L_i=|\log\ell_i|.
 \end{gathered}
\end{equation}
The next width $\ell_{i+1}$ in $x_1-t$ is $\eps_i$ in $Q$. Hence
\[
 \frac{\cA_{i+1}}{\cA_i}=\eps_i\GG_i=\tfrac12\gamma_i\eps_i^{\alpha_i},
 \qquad
 \frac{H_{i+1}}{H_i}=\GG_i=\tfrac12\gamma_i\eps_i^{\alpha_i-1}.
\]
Choosing $p_{i+1}$ fixes $S_{i+1}$ and $H_{i+1}$ before we compute
$\GG_i$ and $\gamma_i$. At order $p=p_i$, use Proposition~\ref{sym:atlas}
with $k=2p^4$, $P=p+4$ and exponents $1/2+1/p^4$ and $1/2+1/(p-1)^4$.
We suppress $i$ on a single interval.

Starting from $a_1=0$, define
\begin{equation}\label{scales:times}
 \begin{aligned}
  t_{ p,i }&=a_i+S_i/\sqrt{H_i}, &t_{ b,i }&=a_i+s_{ b,i }/\sqrt{H_i},\\
  d_{ g,i }&=S_i^{ -8 },&a_{ i+1 }&=t_{ b,i }+4d_{ g,i }/\sqrt{H_i}.
 \end{aligned}
\end{equation}
Preparation occupies $[a_i,t_{ p,i }]$. The wait after the pulse ends at
$t_{ b,i }$. Set $T=\lim_i a_i$ before the common translation of all times.

\stephead{Dependence of the constants}
Fix the dimension, the species parameters, $\sigma_0$,
$V_b,l_b$ and the exterior prescriptions, including the cutoffs.
The exterior data constructed in Lemma~\ref{point:lift} may still
depend on the central charge, with uniform bounds for small charge.
Dependence on the indicated finite norms is understood. At fixed $p$,
the constant $C_p$ and the coefficients and degree of $\Pbd_m(S)$ may also depend on the profiles
and controls at the present and adjacent orders, the cutoffs, the orders
of differentiation, and the prescribed polynomial bounds. Subject to
these bounds they are uniform in $i$. Absolute constants are independent
of the order and the interval.

We write $\Pbd(S)$ or $\Pbd_m(S)$ for a polynomial bound at fixed order.
The quantities $C,\Pbd,\Pbd_m,\cP$ may change at each occurrence. A factor $\cP_i\ge1$ satisfies
$\log\cP_i=o(L_i)$, as does any fixed finite product of such factors.
If an exponent increases with $p_i$, first take the indicated power of the
polynomial at fixed order, then choose the threshold. The weaker estimate
$\eps_i^{ -o(1) }$ allows fixed powers of $\ell_i^{ -1 }$.

Require the incident profile to satisfy
\begin{equation}\label{scales:input}
 b_{ 0,i }(0)=0,\qquad
 \|b_{ 0,i }-\pB_i\|_{ C^{ M(p_i) }(|Q|\le S_i^8) }
                                      \le S_i^{ -B(p_i) } .
\end{equation}
Choose $B(p)\ge15$ and the lower power for $H_i$ according to the required
accuracy and regularity. These choices are independent of the degree of
the polynomial bounds for $h$, since terms containing $h$ carry a factor
$\gamma$. The orders $M(p)$ are fixed in Section~\ref{sym:fixed}.

\begin{lemma}[Compatibility of the scales]\label{scales:lemma}
At each $p$, prescribe finitely many constants (including $C_p\ge1$),
polynomial bounds as above, and lower powers of $S_i$ for $H_i$. The
repetitions of $p$ can meet all lower bounds, keep the listed bounds below
$\exp(L_i/p_i)$ and the constants below $S_i^{ 1/10 }$, and ensure
\begin{equation}\label{order:scales}
 \begin{gathered}
   S_{ i-1 }\le L_i\le2S_{ i-1 },\quad L_i=o(S_i),\quad
   \log S_i+\log H_i=o(L_i),\\
   \gamma_i=\sqrt{\eps_i}\,\ell_i^{ -2+o(1) },\qquad
   \mu_i=\sqrt{\eps_i}\,\ell_i^{ 10+o(1) },\qquad
   \eps_i^{ -1/m_i }\le\exp((p_i+12)L_i/m_i).
 \end{gathered}
\end{equation}
In particular $\kappa_iH_i,\kappa_{ i+1 }\GG_i\to\infty$. We may also require
$\supp\pB_i'\subset[-2S_i,2S_i]$, $q_{ c,i }\le S_i$,
$\kappa_i^{ -1 }\le S_i^{ 1/10 }$,
$S_i/\sqrt{H_i}\le S_i^{ -10 }$, and $\Pbd_m(S_i)\le\eps_i^{ -1/(20k_i) }$ for each
listed polynomial, together with
\begin{equation}\label{axis:precision}
           C_{ p_i }\eps_i^{ 4(p_i+1) }\le\eps_{ i+1 }^2.
\end{equation}
The times satisfy
\begin{equation}\label{scales:tail}
 \begin{gathered}
 T=\lim_i a_i<1/100,\qquad T-a_i\le 2 S_i/\sqrt{H_i}\ll r_i,\\
 1\le\frac{2(T-a_{ i+1 })}{\ell_i}\le 1+7/S_{ i+1 },
 \qquad T-t_{ b,i }\ge 4d_{ g,i }/\sqrt{H_i}\gg\ell_i S_i^8 .
 \end{gathered}
\end{equation}
Suppressing indices, for each factor $\cP$ as above and all sufficiently
large $i$,
\begin{equation}\label{order:key}
 \cP\gamma\mu\sqrt\ell\le\eps\ell^{ 2/5 },\qquad
 \cP\gamma\eps\le\eps\ell,\qquad \cP\omega\le\ell^{ 9/10 },
\end{equation}
\begin{equation}\label{out:small}
     \cP\big(\ell^{ 1/5 }+\gamma+\tau+\eps\big)\le\eps^{ 3/k }.
\end{equation}
\end{lemma}

\begin{proof}[Proof\VMproofmark{Lemma}{scales:lemma}]
If $p_1\ge26$, induction in $L_{ i+1 }=S_i+13L_i$ gives
$S_{ i-1 }\le L_i\le2S_{ i-1 }$. In particular,
$|\log\eps_{ i+1 }|\le(p_i+25)S_i$ and
$4(p_i+1)|\log\eps_i|-2|\log\eps_{ i+1 }|\ge(2p_i-46)S_i$.
For $i\ge2$,
\[
  2S_i/p_i^2\le\log H_i\le C L_i/p_{ i-1 }+C\log S_i,\qquad
  \log\GG_i=2L_i+O(\log H_i+\log S_{ i+1 }).
\]
At the first step use $\log H_1=O_{ p_1 }(\log S_1)$. Then
$\log(\gamma_i/\sqrt{\eps_i})=\log(2\GG_i)+2|\log\eps_i|/k_i$ and
$|\log\eps_i|\le(p_i+12)L_i$ give \eqref{order:scales}.

Since $L_i\ge S_i/p$ at fixed $p$, all the prescribed bounds, including
\eqref{axis:precision}, hold above a finite threshold for $S_i$. The
same holds after adjoining any fixed finite powers of the listed
polynomials. Choose the power defining $H_1$ separately. Enlarge the
thresholds to cover the adjacent orders and repeat $p$ until the
threshold for $p+1$ is reached. The two limits involving $\kappa$
follow from $\GG_i=4S_{ i+1 }^2/\omega_i^2$.

Use $a_{ i+1 }-a_i\le(S_i+6)/\sqrt{H_i}$ and sum the tail to get
\[
 \frac{2(T-a_{ i+1 })}{\ell_i}
 =1+\frac{D_{ i+1 }+2d_{ p,i+1 }+d_{ w,i+1 }+4d_{ g,i+1 }}{S_{ i+1 }}
   +O(\eps_i).
\]
Together with $\omega_iS_i^{ 16 }\to0$ and the choice of the first length,
this gives \eqref{scales:tail}. For \eqref{order:key} use
$\gamma\mu\sqrt\ell/\eps=\ell^{ 17/2+o(1) }$,
$\gamma\le\ell^{ p/4 }$, and $\omega=\ell^{ 1+o(1) }$. Finally,
$\eps^{ 3/k }\ge\ell^{ 3(p+12)/k }$ and $(p+12)/k\to0$ give \eqref{out:small}.
\end{proof}

On $|Q|\le S^8$, dropping the shift $\omega Q/2$ in a smooth control with
polynomial derivative bounds introduces an error smaller than each fixed
inverse power of $S$.
To resolve the thickness in \eqref{one:born}, use
\begin{equation}\label{cone:D}
 D_*=(\eps\partial_Q,(\eps/\mu)\partial_y,
         \eps\partial_U,\eps\partial_{ w_2 },(\eps/\mu)\partial_{ w_3 }).
\end{equation}
The equal weights on $y_3,w_3$ put both off-diagonal entries of their
separate variational system at order $H^{ -1/2 }$. For functions of position
alone, omit the velocity derivatives. Write
$|J|_{ *,m }=\sum_{ j\le m }|D_*^j J|$, summing over components as well, and
let $H^m_*$ denote the corresponding Sobolev norm with ordinary Lebesgue
measure in the variables \eqref{cone:coord}. Derivatives taken without
these weights are called unscaled.
On the line we keep $\mu=\gamma\tau>0$ in this convention.
All $y$ derivatives of lifted densities vanish, while $w_3$
derivatives fall on $l_b$ and carry the bounded weight $\eps/\mu$.
The $w_2$ derivative retains its full role in resolving the graph.

\section{Particle dynamics and the generation of outgoing waves}\label{sec:optics}

The wave emitted by group $i$ must prepare group $i+1$.
To determine its profile on the scale $\ell_{i+1}$ we use
the wave representation in two ways.

In Sections~\ref{sec:projection}--\ref{sec:compare} we compare
the actual motion with the motion obtained by omitting the
current near the fold. We control the field error along particle
paths by estimating the measure of pairs of emission and
observation times.

On a fixed light ray we integrate the current in the emission
time alone. In Sections~\ref{sec:output}--\ref{sec:correction}
we invert the leading Abel operator to obtain a nonnegative
density and then correct the profile.

The turning heights on each side determine when the opposite
family encounters its waves. Sections~\ref{axis:prefix}
and~\ref{sym:fixed} match both families simultaneously.
Identity~\eqref{axis:transition} supplies the profiles for
Section~\ref{sym:pair}. We use the conventions of
Section~\ref{sec:scales} for constants.

\subsection{Velocity and path integrals near a fold}\label{sec:projection}
We use the width of the velocity section at fixed position and the time
spent near the fold along a path. A reciprocal pair of weights lets us
exploit both bounds in each of the two integrations.

Let $Z$ be a measurable label set. For $0\le s\le b$ let $\Phi_s$ be a
$C^1$ diffeomorphism from $Z$ onto $D_s=\{(x,v):v\in D(s,x)\}$. In the
coordinates used below, which may be rescaled in $x,v$, assume both
absolute Jacobians are bounded by $C_0$. Denote the spatial component
of $\Phi_s$ by $X_s$. For a positive weight $W$ and $g\ge0$, define the
velocity and path bounds, respectively, by
\begin{equation}\label{proj:pair}
 J_1=\sup_{ s,x }\int_{ D(s,x) } Wg(s,x,v)\dd v,\qquad
 J_2=\sup_z\int_0^b W(s,\Phi_s z)^{ -1 }\dd s .
\end{equation}
Integrate in velocity at fixed $(s,x)$ for $\mathsf A$ and in time at
fixed $z$ for $\mathsf B$.
\[
 (\mathsf A h)(s,x)=\int_{ D(s,x) }\sqrt{g(s,x,v)}
              h(\Phi_s^{ -1 }(x,v))\dd v,\quad
 (\mathsf B R)(z)=\int_0^b\sqrt{g(s,\Phi_s z)}R(s,X_s z)\dd s.
\]

\begin{lemma}[Projection and integration along paths]\label{proj:pairlemma}
With the notation above,
\begin{equation}\label{proj:operators}
 \|\mathsf A\|_{ L^2_z\to L^2_{ s,x } }+
 \|\mathsf B\|_{ L^2_{ s,x }\to L^2_z }\le C(C_0)(J_1J_2)^{ 1/2 }.
\end{equation}
These bounds persist under measurable truncation. If a kernel along
label $z$ is bounded in modulus by
$L\sqrt{g(s,\Phi_s z)g(r,\Phi_r z)}$, integrating it first in $r$ along
the path and then in velocity at $(s,x)$ defines an operator on $L^2_{ s,x }$
with norm at most $C(C_0)LJ_1J_2$.
\end{lemma}

\begin{proof}[Proof\VMproofmark{Lemma}{proj:pairlemma}]
In $\mathsf A$ split the integrand for Cauchy--Schwarz so that the first
factor gives $\int_{ D(s,x) }Wg\dd v\le J_1$. This bounds $|\mathsf A h|^2$
by $J_1\int_{ D(s,x) }W^{ -1 }|h\circ\Phi_s^{ -1 }|^2\dd v$. Integrate over
$(s,x)$ and return to label coordinates. The Jacobian contributes $C_0$
and the time integral of $W^{ -1 }$ contributes $J_2$.

In $\mathsf B$ use Cauchy--Schwarz in time, with $\int W^{ -1 }\dd s\le J_2$
as the first factor. Integrate in $z$ and go to phase space. The
Jacobian and the integral of $Wg$ in velocity give $C_0J_1$. For the
kernel operator, taking moduli bounds its action on $R$ by
$L\mathsf A\mathsf B|R|$.
\end{proof}

For a fold, write $x=(q,y)$ and $v=(u,w)$, with the allowed set of $w$
of bounded measure.

\begin{lemma}[Width of a projection]\label{proj:fold}
Let $0<a<1/4$ and $m\ge2$. Assign each point of $D_s$ a value $\theta$ in
a compact interval $J$, measurably. For fixed $s,q,y,w$ let $Q,U$ be
functions of $\theta$ on $J$, measurable in $s,q,y,w$, with
\[
 \|Q\|_{ C^m }+\|U\|_{ C^1 }\le C,\qquad
 |q-Q(\theta)|+|u-U(\theta)|\le Ca
\]
at all assigned labels. Then $W=a+|Q'(\theta)|$ satisfies
\begin{equation}\label{proj:width}
                 \sup_{ s,x }\int_{ D(s,x) } W\dd v\le C_m a^{ 1-1/m }.
\end{equation}
For the time bound, assume also $W(s,\Phi_s z)\ge c(a+|Y_z(s)|)$ on
each of at most $C$ intervals covering $[0,b]$, where
\begin{equation}\label{proj:column}
 Y_z\in C^1,\quad |Y_z|+|Z_z|\ge c>0,\quad
       |Y_z'-Z_z|\le c/8,\quad\|Z_z\|_{ C^1 }\le C.
\end{equation}
Then $J_2\le C_*(1+|\log a|)$, with $C_*$ polynomial in
$1+C+c^{-1}+b$, independently of $m$. One may take $Z_z=Y_z'$
if $\|Y_z'\|_{C^1}\le C$ and $|Y_z|+|Y_z'|\ge c$.
For fixed $m$, $C_m$ in \eqref{proj:width} is polynomial in
$1+C+|J|$ and the bound on the transverse measure.
\end{lemma}

\begin{proof}[Proof\VMproofmark{Lemma}{proj:fold}]
Fix $s,q,y,w$. For $|J|<a$ the variation bound for the velocity suffices.
Otherwise partition $J$ into intervals $I$ of length comparable to $a$.
If $I$ meets the band, $U'$ bounds the length of the possible $u$
interval by $Ca$. Throughout $I$, $|Q-q|\le C'a$ and $Q'$ oscillates
by at most $C'a$. The weighted length from $I$ is thus bounded by
$C'\int_I(a+|Q'|)\dd\theta$.

Sum these integrals by a second partition, now with intervals of length
$a^{ 1/m }$ except possibly the last. On each, the Taylor polynomial of
degree $m-1$ has errors $O(a)$ in value and $O(a^{ 1-1/m })$ in derivative.
The integrated derivative error is $O(a)$. On each of the polynomial's
at most $m$ monotonicity intervals its variation inside the enlarged
band is also $O(a)$. Sum over at most $C(1+|J|)a^{ -1/m }$ intervals
and integrate in $w$ to obtain \eqref{proj:width}.
The transverse measure here is velocity measure alone. For
$d_x=1$ one can take $y$ empty and $w=w_2$, or work at fixed
auxiliary $y$ and integrate also over the fixed $w_3$ interval.

For the path bound, further subdivide the time intervals to length at
most $c/(8(1+C))$. If $|Y_z|\le c/4$ at any point, then $|Z_z|\ge5c/8$
throughout the subinterval. Hence $Y_z'$ has one sign and modulus at
least $c/2$. The change of variable to $Y_z$ bounds the time integral
of $(a+|Y_z|)^{ -1 }$ by a logarithm. The subintervals on which
$|Y_z|>c/4$ contribute a bound independent of $a$.
\end{proof}

For the local product estimate take $D$ in coordinates rescaled by
arbitrary positive constants. Let $\cM_a$ be the centered maximal
average of the modulus over balls of radii $\le a$ in those coordinates.
Its $L^2$ operator norm is independent of the scaling.

\begin{lemma}[Local products]\label{proj:products}
For smooth functions on a unit neighborhood and $1\le j\le m$,
\begin{align}
 |D^j f\,D^{ m+1-j }g|
 \le C_m\big[&
 M_1(f)(M_1(g)+\cM_1|D^m g|)
 \nonumber\\[-2pt]
 &+M_1(g)(M_1(f)+\cM_1|D^m f|)\big],
 \qquad M_1(f)(z)=\sup_{ |\zeta-z|\le1 }|Df(\zeta)|.             \label{proj:tame}
\end{align}
Either or both suprema of first derivatives may be replaced by the
corresponding maximal averages $\cM_1|Df|,\cM_1|Dg|$. If the function depends
only on position, its phase space average is bounded by its spatial maximal
average times a dimensional constant.

In dimension $n$ take $h(s,\cdot)=0$ off the image of $\Phi_s$ and extend
$H(z)=\sup_s|h(s,\Phi_s z)|$ by zero off the labels. If $|\det D\Phi_s|\le C_0$
and $\Phi_s^{ -1 }B_r(\Phi_s z)\subset B_{ Lr }(z)$ on the support for
$0<r\le1$, then
\begin{equation}\label{proj:maximal}
       \sup_s\cM_1 h(s,\Phi_s z)\le C_0 L^n\cM_L H(z).
\end{equation}
\end{lemma}

\begin{proof}[Proof\VMproofmark{Lemma}{proj:products}]
For $1\le j<m$ Taylor expansion of $Df$ on a ball of radius
$t\le1$ gives
\[
 |D^jf|\le C_m(t^{ 1-j }\cM_1|Df|+t^{ m-j }\cM_1|D^m f|).
\]
To obtain this estimate, recover the coefficients of the Taylor polynomial
by integration against smooth kernels on the ball. On the unit ball,
such kernels for degree at most $m-2$ are obtained by inverting the
Gram matrix of monomials for a smooth weight positive in the interior.
Rescaling gives the kernels for radius $t$. The Taylor remainder is
bounded by averages of $|D^m f|$ on balls of radii $ut$ against
$C_m(1-u)^{ m-2 }\dd u$ for $0<u<1$.

Minimizing over $t\le1$ assigns exponents $(m-j)/(m-1)$ and
$(j-1)/(m-1)$ to the first maximal average and the sum of the two
averages, respectively. For $g$ the exponents are interchanged.
Multiplication and the weighted arithmetic--geometric mean inequality
give \eqref{proj:tame}. At the endpoint orders use averages with radii
decreasing to zero. For functions of position alone, take sections
of the phase-space ball.

For \eqref{proj:maximal}, pull the average over $B_r(\Phi_s z)$ back
to labels. On the support the preimage is contained in $B_{ Lr }(z)$.
Use the Jacobian bound $C_0$ and the volume ratio $L^n$.
\end{proof}

\subsection{Field estimates along particle trajectories}\label{sec:cone}
For an observation fixed at a tangency, a source of width $\eps$ can
contribute over $O(\sqrt\eps)$ in emission time. The joint measure in
emission and observation times along a path recovers the full power of
$\eps$, with a logarithmic loss. The sublevel estimate records this
distinction.

\begin{lemma}[A two-variable sublevel estimate]\label{cone:double}
On a rectangle of side lengths $\le C$, suppose $\|\phi\|_{ C^3 }\le C$,
$|\phi_{ sr }|\le c/8$ and $\max_{ j=1,2 }|\partial_\nu^j\phi|\ge c>0$
for both $\nu=r,s$. For $0<h\le1$,
\begin{equation}\label{cone:measure}
 |\{(s,r):|\phi(s,r)|\le h\}|
      \le C' h\log(2/h),\qquad
 \sup_s|\{r:|\phi(s,r)|\le h\}|\le C'\sqrt h ,
\end{equation}
where $C'$ is polynomial in $1+C+c^{ -1 }$.
\end{lemma}

\begin{proof}[Proof\VMproofmark{Lemma}{cone:double}]
Use rectangles of side length at most $c/(8(1+C))$. For either variable,
one of its first two pure derivatives then has modulus at least $c/2$
throughout the rectangle. A first derivative bound gives a section
estimate by monotonicity. In the second derivative case, for example
$|\phi_{ rr }|\ge c/2$, the interval $|\phi_r|\le\sqrt h$ has length
$O(\sqrt h)$. The remaining two pieces are monotone with slope of
modulus at least $\sqrt h$, so the sublevel length on each is $O(\sqrt h)$.

A first derivative bound in either variable controls the area by slicing.
When both pure second derivatives are large, let $D_s,D_r$ be the
diameters of the projections of $\{\max(|\phi_s|,|\phi_r|)\le d\}$.
Compare the first derivatives at two of its points by changing one
coordinate at a time. The mixed derivative bound yields
$D_s\le4d/c+D_r/4$ and $D_r\le4d/c+D_s/4$, hence both diameters are
$O(d)$. At $d=\sqrt h$ the area is therefore $O(h)$.

For the bands where $\max(|\phi_s|,|\phi_r|)\in(d/2,d]$, slice in the
direction of the derivative with larger modulus. The sublevel set in
a section is covered by at most two intervals of length $O(h/d)$,
and the projection on the other axis has length $O(d)$. This gives
$O(h)$ per dyadic band and proves \eqref{cone:measure}.
\end{proof}

Let $R=(s-r)/\sqrt H>0$ and write $\cS(R)=\sin(R|D_x|)/|D_x|$. In the
coordinates \eqref{cone:coord} the operators to be estimated are
\[
 \cR J=\gamma\int_{ r<s }K((s-r)/\sqrt H)J(r)\dd r,\qquad
 K(R)\in\{\cos(R|D_x|),\DOne\cS(R),\nabla_y\cS(R)\}.
\]
Assume bounds $\cP$ on the time and longitudinal interval lengths and
on the parameter volumes. On at most $\cP$ time intervals, suppose
\begin{equation}\label{cone:source}
 |J(r,Q,y)|_{ *,m+1 }
      \le \cP\int \one_{ \{|Q-p(r,\theta,y)|\le \cP\eps\} }\dd\theta .
\end{equation}
The labels $\theta$ in $p=p(r,\theta,y)$ may be multidimensional.
Require $\|p\|_{ C^4 }\le\cP$, $\max_{ j=1,2 }|\partial_r^jp|\ge1/\cP$ and
$|\nabla_y p|\le\mu\cP$. All other derivatives involving $y$ through
order four are $\le\eps^{ 2/5 }$. An admissible receiver $(q(s),y(s))$
obeys
\begin{equation}\label{cone:receiver}
 \begin{gathered}
 |q(s)-q^0(s)|+\mu |y(s)-y^0(s)|\le\cP\eps,\qquad
 \|(q^0,y^0)\|_{ C^4 }\le\cP,\\
           \max_{ j=1,2 }|(q^0)^{ (j) }|\ge1/\cP.
 \end{gathered}
\end{equation}
The moving observation box has radii fixed multiples of $\eps$ in
$Q$ and $\eps/\mu$ in $y$. Intervals with a lower bound on the speed
allow weaker hypotheses. For $|p_r|\ge1/\cP$ take
$\|p\|_{ C^1 }\le\cP$ and $|\nabla_y p|\le\mu\cP$. For
$|(q^0)'|\ge1/\cP$ use $C^1$ in place of $C^4$ in \eqref{cone:receiver}.
Subdivide emission and observation times separately, into at most
$\cP$ intervals each.

\begin{proposition}[Field of a narrow source]\label{cone:thin}
Assume \eqref{cone:source} and the preceding conditions, including the
alternatives for intervals of nonzero speed. On the cylinder, and for the
boxes along any admissible path, respectively,
\begin{align}
 \sup_{ s,q,y }|\cR J|_{ *,m }
   &\le\cP\big(\gamma\sqrt\eps+\gamma\mu\sqrt\ell\big),                 \label{cone:onebound}\\
 \int \sup_{ \text{box at }s }|\cR J|_{ *,m }\dd s
   &\le\cP\big(\gamma\eps+\gamma\mu\sqrt\ell\big).          \label{cone:twobound}
\end{align}
We also need an estimate uniform in the transverse position.
On any interval where $|q'|\ge1/\cP$ or $q''\le-1/\cP$,
\begin{equation}\label{cone:slices}
 \int\sup_y|\cR J(s,q(s),y)|_{*,m}\dd s
     \le\cP\gamma(\eps^{3/4}+\mu\sqrt\ell).
\end{equation}
For general $|J|_{ *,m+1 }\le D_0$ supported at each time in a
longitudinal interval of length $\le\cP$, the left sides of
\eqref{cone:onebound} and \eqref{cone:twobound} are at most
\begin{equation}\label{cone:thick}
                  \cP(\gamma+\gamma\mu\sqrt\ell/\eps)D_0 .
\end{equation}
Without support restrictions, for each $K$ and smooth bounded $h$,
\begin{equation}\label{cone:transverse}
       \|K(R)h\|_\infty\le C\big(\|h\|_\infty+
                                  R\|\nabla_y h\|_\infty\big),
\end{equation}
with absolute $C$, also after spatial differentiation.

Suppose the initial fields vanish at $t_0$ and the sources satisfy the
continuity equation. In physical coordinates the fields are then given by
\begin{equation}\label{cone:curlrep}
 \begin{aligned}
 E(t)&=-\int_{ t_0 }^t\big\{\cos((t-u)|D_x|)j(u)
          +\nabla_x\cS(t-u)(\rho(u)-\rho(t_0))\big\}\dd u,\\
 B(t)&=\int_{ t_0 }^t\curl\cS(t-u)j(u)\dd u .
 \end{aligned}
\end{equation}
Thus the estimates apply to the current itself and to the charge density after
subtraction of its initial value at the same physical point.
\end{proposition}

\begin{proof}[Proof\VMproofmark{Proposition}{cone:thin}]
We single out in the spherical mean the two poles of the sphere on the line
parallel to $e_1$ through its center. Put $R=(s-r)/\sqrt H$, $A=2R/\ell$ and
$z(\delta)=(2R\ell\delta-\ell^2\delta^2)^{ 1/2 }$. With angular brackets denoting
the mean in $e\in\Sph^1$, we have in the coordinates \eqref{cone:coord}
\[
 \cS(R)J=\frac{\ell}{2}\int_0^A
          \langle J(r,q+\delta,y+z(\delta)e)\rangle\dd\delta .
\]
In the integrals below $J$ has these arguments. Write $J_-,J_+$
for its values at $\delta=0,A$, respectively. Integration by parts
in $\delta$ gives
\begin{align*}
 \partial_{ x_1 }\cS(R)J
 &=\tfrac12(J_+-J_-)
     -\tfrac12\int_0^A\frac{\ell(R-\ell\delta)}{z(\delta)}
                \langle e\cdot\nabla_y J\rangle\dd\delta, \nonumber\\
 \cos(R|D_x|)J
 &=\tfrac12(J_++J_-)
     +\tfrac12\int_0^A\frac{\ell R}{z(\delta)}
                \langle e\cdot\nabla_y J\rangle\dd\delta,          \tag{\theequation a}\label{cone:identity}\\
 \nabla_{ x_\perp }\cS(R)J
 &=\frac\ell2\int_0^A\langle\nabla_y J\rangle\dd\delta.\nonumber
\end{align*}
At fixed physical observation point and emission time,
$\partial_Rq=-1/\ell$. Since $z(\delta)\le R$, all three integral
coefficients are bounded in modulus by
$C\sqrt{\ell R}(\delta^{-1/2}+(A-\delta)^{-1/2})$.
This majorant integrates to $O(R)$, giving \eqref{cone:transverse}. We may
commute $D_*$ with the identities and lift them from the cylinder
to its covering space.

For $d_x=1$ the three integrals containing $\nabla_y J$ vanish.
Thus $\DOne\cS(R)J$ and $\cos(R|D_x|)J$ are exactly the half
difference and half sum of $J_+=J(r,q+2(s-r)/\omega)$ and
$J_-=J(r,q)$, respectively, and $\nabla_{x_\perp}\cS(R)J=0$.
Only the endpoint estimates below are needed. In \eqref{cone:thick}
direct time integration of these
endpoints costs at most $\cP\gamma D_0$. The charge subtraction in
\eqref{cone:curlrep} still applies.

\proofstep{Contributions from the two poles}
At the first pole $J_-$ the relevant distance is
$\phi(s,r)=p(r,\theta,y^0(s))-q^0(s)$. The mixed derivative and the
contributions of $y^0$ to the pure $s$ derivatives are
$O(\cP\eps^{ 2/5 })$, so Lemma~\ref{cone:double} applies through
\eqref{cone:measure}. Enlarge the band by $\cP\eps$ to include the
whole observation box. For a single observation the point is fixed.

With only first derivative bounds for the source, integrate in $r$
using $|p_r|\ge1/\cP$. With the weaker observer assumption integrate
in $s$, using $|\nabla_y p\cdot(y^0)'|\le\cP\mu$. Thus for width
$h\ge\eps$ the time measure is at most $\cP h^\nu$, where $\nu=1/2$
in one time variable and $\nu=1$ in two. The convention for $\cP$
includes the logarithm.

For $J_+$, the $r$ derivative of $q^0(s)+2(s-r)/\omega-p$ has modulus
at least $1/\omega$. Hence the time measure is at most $\cP\omega\eps$
for a band of width $\cP\eps$.

\proofstep{The angular integrals}
Fix the label and the angle in \eqref{cone:identity}. Let $(q_o,y_o)$
be the observation point for a single time or $(q^0(s),y^0(s))$ for
the moving box. On the two halves of the sphere write
\[
 (\delta_0,\delta)=(0,d)\ \text{or}\ (A,A-d),\qquad
 0<d\le A/2,\qquad \widetilde p(d)=p(r,\theta,y_o+z(\delta)e).
\]
Set $\Phi=q_o+\delta_0-p(r,\theta,y_o)$. For $\nu=1/2,1$ let
$\dd m_\nu$ denote $\dd r$ at fixed $s$ and $\dd r\dd s$, respectively.
The endpoint estimates give
\[
 m_\nu\{|\Phi|\le\cP h\}\le\cP\min(1,h^\nu),\qquad h\ge\eps ,
\]
where $\cP$ includes the logarithm in \eqref{cone:measure}.
Since $z\le\sqrt{2R\ell d}$ and $|z'|\le C\sqrt{R\ell/d}$, the
transverse bound following \eqref{cone:source} and \eqref{order:scales} give
\[
 \begin{aligned}
 |\widetilde p(d)-p(r,\theta,y_o)|&\le\cP\mu\sqrt{\ell d}
                              \le\cP\max(d,\eps),\\
 |\widetilde p'(d)|&\le\cP\mu\sqrt{\ell/\eps}=o(1)
                                      \qquad(d\ge\eps).
 \end{aligned}
\]
Enlarge the constant in
$\mathcal B=\{|q_o+\delta-\widetilde p(d)|\le\cP\eps\}$
to cover the observation box. Indeed, the transverse displacement
$O(\eps/\mu)$ changes $p$ by at most $\cP\eps$. On $\mathcal B$
we have $|\Phi|\le\cP\max(d,\eps)$. Thus for $d<\eps$ the
time measure is at most $\cP\eps^\nu$. For $d\ge\eps$ and fixed
times, the derivative of $q_o+\delta-\widetilde p(d)$ in $d$
has constant sign and modulus at least $1/2$ on each half.
The admissible $d$ therefore have length at most $\cP\eps$.
On a band $D\le d\le2D$ with $D\ge\eps$ the time variables
also satisfy $|\Phi|\le\cP D$. Integrating first in $d$ gives
\[
 \iint_{\mathcal B} d^{-1/2}\dd d\dd m_\nu
 \le\cP\left(\eps^{1/2+\nu}
    +\sum_{D=2^j\eps,\ j\ge0}\eps D^{-1/2}\min(1,D^\nu)\right)
 \le\cP\eps .
\]
For $\nu=1/2$ the bands $D\le1$ cost a logarithm, absorbed into
$\cP$. For $\nu=1$ their sum is geometric, as is the sum for
$D>1$ in either case. The kernel contributes at most
$\cP\gamma\sqrt\ell$ after extracting $d^{-1/2}$, and one
unscaled $y$ derivative costs $\mu/\eps$ by \eqref{cone:D}.
Integrating over the labels and averaging over the angle thus
costs at most $\cP\gamma\mu\sqrt\ell$ in either estimate. Adding the pole terms
proves \eqref{cone:onebound} and \eqref{cone:twobound}. For
\eqref{cone:thick} use $\int_E d^{-1/2}\dd d\le2|E|^{1/2}$ on each
half, with $|E|\le\cP$ by longitudinal support.

\proofstep{Transverse slices and the field representation}
For \eqref{cone:slices} the fixed-time estimates for the angular
terms and $J_+$ leave only $J_-$. Fix a source label and
put $p_0(r)=p(r,\theta,0)$. On a nonzero-speed interval the band
in \eqref{cone:source} has length at most $\cP\eps$ in $r$.
On the other intervals the derivative bounds and the fixed period give
\[
 |p-p_0|\le\cP\mu,\qquad
 |p_r-p_0'|+|p_{rr}-p_0''|\le\cP\eps^{2/5}.
\]
By the $C^3$ bound split into at most $\cP$ pieces where either
$|p_0'|$ or $|p_0''|$ is at least $1/\cP$. The first case again
gives the speed bound. In the second case
$I=\{|p_0'|\le2\eps^{1/4}\}$ is an interval of length
$\le\cP\eps^{1/4}$. On each component of its complement,
$|p_r|\ge\eps^{1/4}$, so the band costs at most $\cP\eps^{3/4}$.
On $I$, $|p_{rr}|\ge1/\cP$ gives length at most $\cP\sqrt\eps$.
If $I$ is nonempty, fix $\xi\in p_0(I)$. Since
$\operatorname{osc}_I p_0\le\cP\sqrt\eps$ and $\mu\le\cP\sqrt\eps$,
this last contribution requires $|q(s)-\xi|\le\cP\sqrt\eps$
uniformly in $y$. The set of such $s$ has length $\le\cP\eps^{1/4}$
by either hypothesis on $q$ (in the curvature case split at
$|q'|=\eps^{1/4}$). Integration in $s$ and the labels proves
\eqref{cone:slices}.

Finally, the continuity equation gives $\Div E=\rho(t)-\rho(t_0)$. Differentiate
the curl equations in time and integrate $-\partial_tj$ by parts in
the electric wave formula. The lower endpoint cancels the term from
$\partial_tE(t_0)$, giving \eqref{cone:curlrep}. Rescaling yields
$\beta\omega/(\sqrt H\cA)=\gamma$.
\end{proof}

\subsection{Regular graphs and the comparison field}\label{sec:regulargraphs}
The velocity Jacobian measures both the contraction of the layer
during preparation and its contribution to the current. We use
the same graph equations up to $s_0=S+S_f$,
and thereafter for the exterior current alone.

Label the surfaces by $\varsigma=\tau\xi$. As long as projection onto
$z=(Q,y,w)$ is regular, the images of the surfaces in \eqref{one:born}
can be written $U=V(s,z,\varsigma)$. Write $\Psi$ for $G$ restricted to
a graph and put $a_V=(V,w/\sqrt H,F_\perp(s,Q,y,V,w))$,
$\cT_V=\partial_s+a_V\cdot\nabla_z$. The transport equations and the
equation for variation of the label at fixed field are
\begin{equation}\label{graph:evolution}
 \cT_V V=F,\qquad \cT_V\Psi=0,\qquad
 \cT_V V_\varsigma=-d_V V_\varsigma,\qquad
 d_V=V_Q+F_{ \perp,U }\cdot V_w=\Div_z a_V .
\end{equation}
The divergence formula uses $F_U=\Div_w F_\perp=0$ at fixed $U$.
Since $V_\varsigma(0)=-1$, $V_\varsigma$ stays negative while the graph
exists. For a moment with smooth weight $p$, the velocity change of
variables gives
\begin{equation}\label{graph:moment}
 \int p(U,w)G\dd U\dd w
    =-\int p(V,w)\Psi V_\varsigma\dd\varsigma\dd w.
\end{equation}
Apply $\Pi$ to the resulting integral. In the variable $\xi$ write
$J_V=-V_\xi$. Integration by parts in $\xi$, with any monomial $D$
in the spatial derivatives, gives
\begin{equation}\label{graph:ibp}
 \int p(V,w)\Psi D J_V\dd\xi\dd w
   =\int \big(p_U(V,w)V_\xi\Psi+p(V,w)\Psi_\xi\big)
                  DV\dd\xi\dd w .
\end{equation}
There is no boundary term, since the density vanishes in a neighborhood of the
ends of $|\xi|\le2\Xi+1$. We extend the speed to the whole of this interval.
Its derivatives in $\varsigma$ are always taken with the field held fixed.

Use \eqref{one:born} and \eqref{one:gauss} with the incident field of
Section~\ref{sec:intervals} satisfying \eqref{scales:input}. Given
the target order $j$, reserve the finitely many extra derivatives
before choosing thresholds in Lemma~\ref{scales:lemma}. In the next
two propositions $\cP$ denotes a polynomial in $S$ for these orders.
It includes the bounds on initial fields divided by $\mu$, since
$\omega\ell^{ -1/2 }\le1$. Outside the planar region retain the small
factor on a differentiated field when a time derivative costs a large
factor.

\begin{proposition}[The initial graphs]\label{graph:prep}
Given $j$ and $A_0\ge12$, take the accuracy in \eqref{scales:input}
and the lower power for $H$ sufficiently large. The solution is
regular on graphs up to $S$. On the support,
$|Q|\le C(1+S)^2$, $|U|\le C(1+S)$, $|w_2(S)-1|<3S^{ -2 }$.
\begin{enumerate}
\item For $|Q|\le S^7$ in a fixed neighborhood of the transverse
velocity support, $\|V-v_*\|_{ C_z^j }\le CS^{ -A_0 }$. Through order $j$,
$\cP$ bounds $V$ and the positive-order derivatives of
$\log(-V_\varsigma)$ in $(z,\varsigma)$, and $\Psi$ in $(z,\xi)$.
The bound is $\mu\cP$ for the derivatives of $V$ involving $y$ or $w_3$
and for $\|Z\|_{ H^j_{ Q,y } }$. Setting $Z=0$ changes $V$ and
$\log(-V_\varsigma)$ by at most $\gamma\cP$ in the same orders.
\item At $S$, for $Q$ in fixed compact intervals,
$|w_2-1|\le4S^{ -2 }$ and $w_3$ in the chart, the initial $Q$
is $O(S^{ -A_0 }+e^{ -cS })$ and
\begin{equation}\label{graph:thin}
  0<c_1\le -e^S V_\varsigma\le c_2 .
\end{equation}
The constants depend on the interval and profile. Derivatives
of $e^S V_\varsigma$ through order $j$ in $(z,\varsigma)$ are polynomially
bounded. For $Q$ near one the backward paths stay in $|Q|<3/2$
and
\begin{equation}\label{graph:norm}
  -e^S V_\varsigma=1+
 O\big(S|w_2-1|+S^{ 1-A_0 }+S^2/\sqrt H+\omega\cP\big).
\end{equation}
\item At fixed $(s,Q,y)$,
$\int|\nabla_{ Q,y,U,w }G|\dd U\dd w\le\cP$, also for parts selected
by smooth label weights with the same polynomial graph bounds.
\end{enumerate}
\end{proposition}

To define the comparison field, we split the density at $S$ into a
compact part and an exterior part. Fix $\varrho$ near zero and label
the paths at $S$ by
\[
 Q=1+\theta,\quad (y,w)=(y_0,w_0),\qquad
 U=V(S,1+\theta,y_0,w_0,\tau\xi).
\]
The compact density is selected by the cutoff $0\le\chi_c(1+\theta)\le1$,
equal to one on $|1+\theta|\le A$ and zero on $|1+\theta|\ge2A$.
The exterior density is the remainder. For $A$ sufficiently large its
particles stay in the constant tails throughout the control.

At $s_0=S+S_f$ retain the field and remove the compact current from
Maxwell's equations. The exterior graphs remain regular while the
compact trajectories turn. Up to $s_e=S+D+2d_p+2S^{ -1 }$ evolve $Z^0$
with the exterior current alone. The corresponding compact charge
in Gauss' law is its $s_0$ value at each physical point, as required
by charge conservation with the compact current removed. Follow the
compact particles as test particles in $Z^0$.

Fix a large $A_0'$ and choose $A$ so that the exterior support at $s_0$
lies in $|Q|>3A_0'$. By dilation choose a smooth cutoff $\chi_e$ equal
to one for $2A_0'\le|Q|\le S^5$ and zero for $|Q|\le A_0'$ and
$|Q|\ge2S^5$. Set $V_0(z)=V(s_0,z,0)$ and extend the exterior initial
speed across the gap by
\begin{equation}\label{graph:extdata}
            V(s_0,z,\tau\xi)-(1-\chi_e(Q))V_0(z).
\end{equation}

\begin{proposition}[Motion with the exterior current]\label{graph:aux}
Fix $j\ge1$ and assume the hypotheses of Proposition~\ref{graph:prep}
through sufficiently many orders. Put $Z^0=Z$ up to $s_0$ and
$s_+=S+D+2d_p$.
\begin{enumerate}
\item \emph{Graphs and fields.}
Both parts remain regular through $s_0$ and the auxiliary solution exists
through $s_e$. The extension \eqref{graph:extdata} preserves $J_V(s_0)$.
The exterior graphs remain regular on shrinking intervals containing
$|Q|\le S^6$. On regular graphs $V,\Psi$ have polynomial bounds through
order $j$ in the variables of Proposition~\ref{graph:prep}(a).
Using only exterior graphs after $s_0$, we have
\[
 \int_S^{s_e}(\|V_Q\|_\infty+\|d_V\|_\infty)\dd s\le C_p,\qquad
 \|\nabla_{y,w_3}V\|_{C^{j-1}}+\|Z^0\|_{H^j_{Q,y}}\le\mu\cP .
\]
At $s_0$ the compact moments with smooth polynomially bounded weights
are $O(\eps\cP)$ in $C^j_{Q,y}$. On both particle supports,
\[
 U(s)=-(1+o(1))S^4\quad(s_+\le s\le s_e),\qquad
 Q(s_b)=-(1+o(1))S^3 .
\]

\item \emph{Test paths.}
For compact paths with $\xi=0$ write
$\mathcal Y_{s,\theta}\colon (y_0,w_0)\mapsto(y,w)$ at fixed $\theta$.
In the current transverse coordinates put
\begin{equation}\label{graph:p}
 (Q,U)=(p(s,\theta,y,w),u(s,\theta,y,w)).
\end{equation}
Uniformly for $S\le s\le s_e$, including derivatives in $\theta$,
\[
 \begin{gathered}
 \|\mathcal Y_{s,\theta}^{\pm1}-\mathrm{Id}\|_{C^j}
       \le \Pbd_j(S)(H^{-1/2}+\omega),\\
 \|(p,u)\|_{C^j_{\theta,y,w}}\le\cP,\qquad
 \|\nabla_{y,w_3}(p,u)\|_{C^{j-1}_{\theta,y,w}}\le\mu\cP .
 \end{gathered}
\]
On $[s_0,s_e]$, $p$ meets the geometric hypotheses following
\eqref{cone:source} with labels $(\theta,w)$, and $p_\theta$ along
test paths satisfies \eqref{proj:column} with polynomial constants.
On this same time interval both families of test paths satisfy \eqref{cone:receiver}, also on slightly enlarged
charts and on unmodified paths with $|Q(S)|\le S^5$, $|\xi|\le2\Xi+1$
in the same velocity chart.

\item \emph{Comparison before the pulse.}
On compact sets at $\xi=0$ the motion agrees with \eqref{one:ode}
for $\eta=w_{0,2}-1$, $d=0$ up to $O(S^{-12})$. Increasing the input
accuracy and the lower bound on $H$ gives any prescribed inverse power.
The estimates include label derivatives, one control derivative in
the regular estimates and the first response to an additive
change in $U(S)$. For the control derivative we vary only $g_\varrho$,
keeping $G(0),Z(0),b_0,c$ fixed.

For planar data, fix a time interval around the turn compactly
contained in $(s_0,S+D)$ at each order. On this interval the estimates
include time derivatives through $k+2$.
Write $(n_e,J_e)$ for the projected exterior moments and extend
$J_{e,2}$ by zero for $s<s_0$ in the retarded integral.
On the same interval, for $|Q|\le S^5$, we have
\begin{equation}\label{graph:late}
 \begin{aligned}
 \partial_s Z_R^0&=-\tfrac12\gamma J_{e,2}(s,Q),\\
 Z_{L_-}^0&=\tfrac14\gamma\omega\int_Q^\infty
        J_{e,2}\big(s-\omega(z-Q)/2,z\big)\dd z,\\
 Z_{E,1}^0&=-\gamma\omega\int_Q^\infty n_e(s,z)\dd z .
 \end{aligned}
\end{equation}
The mixed derivatives of these generated components are $O(\gamma\cP)$.
At fixed controls the motion and its speed variation differ from their
vacuum counterparts by $O(\gamma\cP)$.
\end{enumerate}
\end{proposition}

\begin{proof}[Proof of Propositions~\ref{graph:prep} and~\ref{graph:aux}]
\pdfbookmark[3]{Proof of Propositions \getrefnumber{graph:prep} and \getrefnumber{graph:aux}}{proof.graph.prepaux}%
We use the full current on $[0,S]$ and $[S,s_0]$, then the exterior
current on $[s_0,s_e]$. Write $Z^0$ for the generated field on all
three intervals. Take $m\ge j+10$, reserving the spatial orders
needed for time and control derivatives. On each interval assume
provisionally $\|Z^0\|_{H^m}\le S^{-B_1}$ with $B_1$ large.

\proofstep{A common estimate for the graphs and the current}
Suppose the base projection is regular on a shrinking box with
nonnegative outward flux relative to its boundary. We shall verify
polynomial bounds through order $m-2$ for $V,\Psi$ in the variables
of Proposition~\ref{graph:prep}(a), and
\[
 \int\big(\|(V_Q)_-\|_\infty+\|(d_V)_-\|_\infty\big)\dd s\le C_p ,
 \qquad a_-=\max(-a,0).
\]
Starting with $J_V(0)=\tau$, the equation $\cT_V\log J_V=-d_V$
gives $0<J_V\le e^{C_p}\tau$ and polynomial bounds for positive-order
derivatives of $\log J_V$ through order $m-3$. The extension
\eqref{graph:extdata} leaves $J_V$ unchanged. In the
differentiated transport equation the diagonal is $iV_Q$ for
$i$ longitudinal indices. A transverse derivative on $V\partial_Q$
raises $i$ by one, whereas a $Q$ derivative on $F_\perp$ lowers it
at cost $\omega\cP$ by \eqref{one:paths}. The other entries at fixed
$i$ are $O(H^{-1/2}+\omega\cP)$ with bounded time integral.
We use this ordering also with the label adjoined as a constant
coordinate.

For $D=\partial_z^\alpha$, $i=\alpha_Q$, estimate in succession
\[
 DV\ (|\alpha|=m-1,m),\qquad
 DJ_V\ (|\alpha|=m-2,m-1),\qquad
 J_VD\Psi\ (|\alpha|=m-1,m)
\]
in $L_z^2$ uniformly in $\xi$, in increasing order within each family.
For each such $u$ write $R_\alpha=(\cT_V+d_V+iV_Q)u$. Then
\[
 \frac12\frac{\dd}{\dd s}\|u\|_2^2+
 \int(\tfrac12d_V+iV_Q)|u|^2\dd z\le\langle R_\alpha,u\rangle .
\]
By \eqref{graph:evolution} the top speed derivative in $a_V$ gives $d_V DV$,
while for the other two quantities the same coefficient comes from
$\cT_VJ_V=-d_VJ_V$. The divergence returns $d_V/2$.
In $R_\alpha$ the terms with one derivative on the drift have
the ordering above. Differentiating $d_V$ in the Jacobian equation
uses at most $m$ derivatives of the speed. In the transport of
$J_VD\Psi$, two derivatives on the drift leave at most $m-1$ on
$\Psi$, still weighted by $J_V$. In each remaining product at most
one factor exceeds order $m-3$. A highest field derivative
costs $\cP\|Z^0\|_{H^m}$ on the bounded velocity box. With
$E_i=\sum_{|\alpha|=r,\,\alpha_Q=i}\sup_{s,\xi}\|u\|_2$ at a fixed
order $r$, Gronwall's inequality gives
\[
 E_i\le A_r+\cP E_{i+1}+\omega\cP E_{i-1},\qquad E_{-1}=E_{r+1}=0 .
\]
Here $A_r$ bounds the initial norms and the integrated terms already
estimated. Substitute from $i=r$ down to zero and absorb
$\omega\cP\sum_i E_i$ by \eqref{order:key}.

When all $m$ moment derivatives hit $J_V$, \eqref{graph:ibp}
leaves $DV$ against a bounded first label derivative of $p\Psi$.
For $m-1$ or $m$ derivatives on $\Psi$ retain the factor
$J_V$, using $D_z J_V/J_V=D_z\log J_V$ if necessary. At order
$m-3$ use $J_V=-\tau V_\varsigma$ directly. Cauchy--Schwarz in
$(w,\xi)$, the contraction of $\Pi$ and the energy identity for
\eqref{one:curl} give, for the active moments,
\begin{equation}\label{graph:common}
 \begin{aligned}
 \|(n,J)\|_{H^m}&\le\cP &&\Longrightarrow&
       \|Z^0\|_{H^m}&\le\gamma\cP\ll S^{-B_1},\\
 \|(n,J)\|_{H^{m-3}}&\le\tau\cP &&\Longrightarrow&
       \|Z^0\|_{H^{m-3}}&\le\mu\cP .
 \end{aligned}
\end{equation}
The initial field satisfies both bounds by \eqref{one:gauss} and
the allowed correction. At a change of interval we retain the field.
For $A=(V_{y_2},V_{y_3},V_{w_3})$ we also have
\[
 (\cT_V+d_V)A=H^{-1/2}(0,V_b''A_3,-A_2)+\mathcal R,\qquad
 \|\mathcal R\|_{C^{j-1}}\le\cP\|Z^0\|_{H^{j+2}} .
\]
Each term in $\mathcal R$ contains $Z^0$ or a derivative of it.
Since $j+2\le m-3$, the same ordering propagates the bound
$\|A\|_{C^{j-1}}\le\mu\cP$ from each left endpoint, starting with
$A(0)=0$.
For fixed $S$, $J_V$ stays strictly positive on the closed charts.
Thus inversion bounds the phase density in $C^1$ and
Lemma~\ref{local} gives continuation as long as the projection and
the stated bounds persist.

\proofstep{Preparation and the layer width at $S$}
Lemma~\ref{local} and the inverse function theorem give the initial
graphs. On $[0,S]$ assume also
$\|V-v_*\|_{C^1_z}\le S^{-10}$ for $|\varsigma|\le\tau(2\Xi+2)$.
Both provisional bounds hold strictly at zero. The flow is outgoing
at $|Q|=S^7$, and $V_Q\ge cS^{ -7/2 }$ throughout
the domain. Use a fixed box around the transverse velocity support
with $w_2$ bounded away from zero. Moving its sides inward faster
than $\sup|F_\perp|$ costs width $O(S/\sqrt H+\omega\cP)$ and leaves
a fixed margin. The shift in $g$ lies in the original interval
of vanishing because $\omega S^7\to0$. Consequently $e=V-v_*$ obeys
\[
 (\cT_V+\partial_Q v_*)e
 =w_2(b_0-\pB)+(K_Z)_1-F_\perp\cdot\partial_wv_* .
\]
Sobolev embedding bounds $Z$ through order $m-2$. Derivatives of
$v_*,b_0$ are polynomially bounded on this domain. At fixed $U$ the
bounds for $F_\perp$ and $F_{ \perp,U }$ are
$(H^{ -1/2 }+\omega)\Pbd_m(S)$ and $\omega^2\Pbd_m(S)$, respectively.

For $1\le a\le m-2$ let $X_i$ be the supremum of the order $a$
derivatives of $e$ with $i$ longitudinal indices. The diagonal
$\partial_Qv_*+iV_Q$ is nonnegative. The ordering above gives
\[
 X_i\le A_a+L X_{i+1}+\delta L\sum_l X_l,\qquad
 X_{a+1}=0,\qquad \delta=H^{-1/2}+\omega+\mathbf1_{a>1}\|e_Q\|_\infty .
\]
Here $A_a$ bounds the data and integrated lower orders, and $L$ is
polynomial in $S$. The last term in $\delta$ comes from putting all
$a>1$ derivatives on $V$ in $V\partial_Qe$. At order one this term
is already accounted for by the diagonal and the $X_{i+1}$ term.
Substitution from $i=a$ down costs at most $(a+1)(1+L)^{a+1}$.
At $a=1$ the resulting bound on $\|e_Q\|_\infty$ can be made
small enough for absorption at every higher order on the finite list. Induction gives
\[
 \|e\|_{ C_z^{ m-2 } }\le \Pbd_m(S)
 \big(\|b_0-\pB\|_{ C^{ m-2 } }+\tau(1+\Xi)+H^{ -1/2 }+\omega+S^{ -B_1 }\big).
\]
The polynomial in the homogeneous estimate involves no norm of the initial distribution.
Including derivatives in $\varsigma$ and starting with $V_\varsigma=-1$ gives
polynomial bounds by the same argument. For the transported coordinates and
scalars the diagonal is $iV_Q$. Use displacements on the torus and
$\xi$ in differentiating $\Psi$ to avoid negative powers of $\tau$.
Since $V_Q>0$ and $d_V-V_Q=O(\omega^2\cP)$, the common estimate
applies, with initial norms from \eqref{one:born}. It improves the
field bound, and the estimate for $e$ improves the graph bound
after increasing the input accuracy and the lower power for $H$.

Let $V_v$ denote the speed for $Z=0$. Subtract the equations for
the two speeds. The equation for $V-V_v$ along $\cT_V$ has coefficient
$(V_v)_Q+F^v_{ \perp,U }\cdot(V_v)_w$ by affine dependence on $U$, and source
$(K_Z)_1-\omega(K_Z)_\perp\cdot(V_v)_w$ evaluated at $U=V$. This gives the
bound $O(\gamma\cP)$. In the difference of the logarithmic equations the drift
difference multiplies known first derivatives, so the same bound follows.

Integration of the acceleration gives $|U|\le C(1+S)$ and $|Q|\le C(1+S)^2$
on the support, and $|\Delta w_2|\le2S/\sqrt H+\omega\cP=o(S^{ -2 })$.
This proves Proposition~\ref{graph:prep}(a).

We now estimate the width of the layer at $S$.
Start at bounded final $Q$ and follow the path backward. The sign
and size of $v_*$ bring it to $|Q|\le3/2$ in bounded time. In that
region, $V=\sqrt{w_2}Q+O(S^{ -A_0 })$ gives the initial position bound,
and $d_V=\sqrt{w_2}+O(S^{ -A_0 }+\omega^2\cP)$. Integrate $-d_V$
using the variation bound on $w_2$. The interval outside the region
contributes a bounded factor in \eqref{graph:thin}. For final $Q$
near one there is no such interval, which gives \eqref{graph:norm}.
The estimates for the logarithm give the derivative bounds.

The Eulerian derivatives involve $\Psi_z$, $\Psi_\xi/V_\xi$ and
$\Psi_\xi V_z/V_\xi$. The velocity measure $|\dd U|=J_V\dd\xi$
cancels the small denominator, also for a density selected by a
smooth weight.
On the line $V$ is independent of $y,w_3$ and
$\Psi=\Psi^p l_b(w_3)$. A $w_3$ derivative therefore costs
$\|l_b'\|_1\int |G^p|\dd U\dd w_2$ for the active density $G^p$,
plus the derivative of the weight if present. This completes the
proof of Proposition~\ref{graph:prep}.

\proofstep{Regularity of the exterior graphs and bounds for the field}
At $S$ multiply $\Psi$ by $\chi_c(Q)$ and $1-\chi_c(Q)$ and
transport both parts to $s_0$. The cutoff preserves the preceding
bounds, including those for $J_VD\Psi$. For energy order $m$ after $S$,
take target order $m+2$ in the preparation estimate, hence energy
order at least $m+12$ on $[0,S]$.

On $[S,s_0]$ the transverse map at fixed $\theta$ is a small Lipschitz
perturbation of the identity by the block estimates below, which
also apply here with bounded $F_Q$ and no pulse. At fixed final
$(y,w)$, Proposition~\ref{sym:atlas}(c) and continuous dependence
give $\partial_\theta Q\ge c>0$ on compact sets for $w_2$ near one.
In the tails,
\[
 \begin{aligned}
 \left.\partial_\theta Q\right|_{y,w}
    &=1+(s-S)\partial_Qv_*(1+\theta,w_{0,2})+o(1),\\
 |V_0|&\le C\sqrt{1+|Q|},\qquad
 |\partial_QV_0|\le C(1+|Q|)^{-1/2}+o(1).
 \end{aligned}
\]
Indeed $|b_0'|\le S^{-B(p)}$, $D_{Q,U}w'=O(\omega\cP)$ and at $S$,
$V_w=O(\sqrt{1+|Q|})$, $\nabla_{y,w_3}V=O(\mu\cP)$.
These estimates bound $V_Q$ up to $s_0$. At fixed field the inverse
has polynomial derivative bounds, so $\|V(s_0,\cdot,\tau\xi)-V_0\|_{C_z^1}
\le\tau(1+\Xi)\cP$.

The exterior support lies in $3A_0'<|Q|\le C(1+S)^2$.
Thus \eqref{graph:extdata} leaves its density unchanged and preserves
$J_V$ everywhere since the subtracted term is independent of $\xi$. The extended speed $V^{\rm e}$ is $O(S^{5/2})$ with
arbitrarily small $Q$ derivative by dilation and the choice of $A_0'$.
Shrink the velocity box and move the endpoints $\pm S^7$ inward
faster than the graphs, retaining $|Q|\le S^6$.

Fix $\xi$ and write $X=(Q,U)$, $Y=(y,w)$, $X(s_0)=(q,V^{\rm e}(q,b))$,
$Y(s_0)=b$. Linearizing \eqref{one:paths} at fixed $Z^0$ gives
\[
 \binom{\delta X}{\delta Y}'=
 \begin{pmatrix}A_{XX}&A_{XY}\\ A_{YX}&A_{YY}\end{pmatrix}
 \binom{\delta X}{\delta Y},\qquad
 A_{XX}=\begin{pmatrix}0&1\\ F_Q&0\end{pmatrix}.
\]
Up to $S+D$, $|F_Q|\le 2\|\pB'\|_\infty+1$. It remains bounded
since the pulse contributes $O(\omega I/d_p^2)=o(1)$ to $F_Q$.
On any subinterval of $[S,s_e]$ within either stage, starting at $s_*$, put
$M_X=\sup|\delta X|$, $M_Y=\sup|\delta Y|$. Variation of constants gives
\[
 \begin{gathered}
 \|A_{YY}\|_{L^1_s}\le CH^{-1/2}+\omega\cP,\qquad
 \|A_{YX}\|_{L^1_s}\le\omega\cP,\qquad \|A_{XY}\|_{L^1_s}\le\cP,\\
 M_X\le C|\delta X(s_*)|+\cP M_Y,\qquad
 M_Y\le C|\delta Y(s_*)|+\omega\cP M_X .
 \end{gathered}
\]
By \eqref{order:key}, $\omega\cP^2=o(1)$. Substitution bounds the
propagator polynomially. For the initial columns this gives
$X_q=O(1)$, $Y_q=O(\omega\cP)$, $X_b=O(\cP)$ and, by integration,
$Y_b=\mathrm{Id}+O(H^{-1/2}+\omega\cP^2)$.

With initial column $(1,\partial_q V^{\rm e})$ the uncoupled position
variation exceeds $3/4$ through $S+D$ for $D-S_f$ small. Coupling
costs $O(\omega\cP^2)$, and $U_q=O(1)$ limits the subsequent change
in $Q_q$ to $O(S^{-1})$. At fixed final $Y$,
\[
 \left.\partial_q X\right|_Y=X_q-X_bY_b^{-1}Y_q=X_q+O(\omega\cP^2),
 \qquad \left.\partial_q Q\right|_Y\ge\tfrac12 .
\]
Thus $V_Q=(\left.\partial_q U\right|_Y)/(\left.\partial_q Q\right|_Y)=O(1)$.
Since $V_w=O(\cP)$ and $F_{\perp,U}=O(\omega^2\cP)$, this also bounds
$\int_S^{s_e}\|d_V\|_\infty\dd s$. Higher variations solve the same system
with products of lower variations as sources. Inversion gives the
graph estimates through order $m-2$.

On both supports, $w_2=1+O(S^{-2})$ and before the pulse
$U=O(1+S)$, $Q=O((1+S)^2)$. In \eqref{one:pulse} the argument
$s+\omega Q/2$ has derivative $1+o(1)$ and shift $o(d_p)$. Since
$\psi\in C_c^\infty(0,1)$, the shifted pulse lies in $[S+D,s_+]$. Hence
\[
 U(s_+)=-(1+o(1))I,\qquad
 Q(s_b)=O((1+S)^2+I d_p)-(1+o(1))I d_w=-(1+o(1))S^3 .
\]
The acceleration is bounded after $s_+$, giving (a) for the speed
and $-CS^3<Q<-cS^3$ on $[s_b,s_e]$.

We return to the field estimate in
Proposition~\ref{graph:aux}\textup{(a)}.
On $[S,s_0]$ use both parts of $\Psi$ in \eqref{graph:common}.
At $s_0$ the extension \eqref{graph:extdata} preserves $J_V$ and
its derivatives. The bound $\sup_\xi\|V\|_{H^m_z}\le\cP$ applies also
to $V_0$ at $\xi=0$, and multiplication by $\chi_e(Q)$ preserves
both this bound and the small transverse derivatives. The exterior
part alone now gives \eqref{graph:common} through $s_e$.
For the compact part, \eqref{graph:thin} at $S$ and transport of
$\log J_V$ give $J_V=O(\tau e^{-S}\cP)$ through order $j$ at
$s_0$, hence the stated $\eps\cP$ moment bound.

\proofstep{Inversion of the transverse map along test paths}
At fixed $\theta$ we invert only $\mathcal Y_{s,\theta}$, even when
$Q_\theta=0$. Integrating the transverse equations in \eqref{one:paths}
and differentiating the inverse identity gives the displacement bound
in (b). For $Z^0=0$, $(Q,U,w_2)$ evolves independently of $y,w_3$.
Thus derivatives in these directions start at $O(\mu\cP)$ in the
longitudinal and $w_2$ components and have forcing of the same size.
The propagator and then inversion of the transverse map preserve this
factor, giving the spatial bounds for \eqref{graph:p}.

On the line the only inversion affecting $(p,u)$ is that of
$w_{0,2}\mapsto w_2$. Its derivative is $1+O(\omega\cP)$ by
\eqref{one:paths}. The matrix formula below then reduces to a scalar
correction, including when $p_\theta=0$.

Write $\mathcal B=\mathcal Y_{s,\theta}^{-1}$, with current $Y=(y,w)$ fixed.
On $[s_0,s_e]$ take right derivatives at $s_0$. Differentiating
$\mathcal Y_{s,\theta}(\mathcal B)=Y$ by \eqref{one:paths} gives
\[
 \begin{aligned}
 |\partial_s^a\mathcal B|&\le \Pbd(S)(H^{-1/2}+\omega)+\gamma\ell^{-C}\cP
                                      &&(1\le a\le4),\\
 |\partial_s^a D_{\theta,y,w}^{\beta}p|&\le\eps^{2/5}
                   &&(a\ge1,\ |\beta_y|\ge1,\ a+|\beta|\le4).
 \end{aligned}
\]
Indeed \eqref{one:curl} and \eqref{graph:evolution} cost at most
$\ell^{-C}$ per field time derivative at these orders. Only fixed low
orders enter the polynomial multiplying $H^{-1/2}$. The second line
uses \eqref{order:scales} since every such term contains the generated
field or initial transverse dependence.

Along the test paths $p_s=U+o(1)$ and $p_{ss}=Q''+o(1)$ by the
first two inverse estimates. Since $g_f=-5$, $\sup_{|Q|\le S^8} b_0\le4+\kappa+o(1)$
and the pulse is nonpositive,
\[
 Q''\le-c\quad(s_0\le s\le s_+),\qquad
 Q'=U\le-cI\quad(s_+\le s\le s_e).
\]
The shift of the argument at $s_0$ costs $o(1)$. The same bounds hold on the extended
graphs and unmodified paths of (b), since $w_2$ stays near one and
the pre-pulse speed is $O(S^{5/2})=o(I)$. This verifies the geometric
conditions of \eqref{cone:source} and \eqref{cone:receiver}.

For the compact paths take $X=(Q,U)$, $Y=(y,w)$ with initial
transverse label $b=Y(S)$. At fixed $b$, $Y_\theta(S)=0$ and the
block estimates give $\|Y_\theta\|_{C^1_s}\le\omega\cP$. Along each path,
\[
 \binom{p_\theta}{u_\theta}
   =X_\theta-X_bY_b^{-1}Y_\theta
   =X_\theta+O_{C_s^1}(\omega\cP).
\]
The longitudinal fundamental matrix has bounded inverse and the
coupling costs $O(\omega\cP^2)$, so $|X_\theta|\ge c$. Taking
$Y_z=p_\theta$, $Z_z=u_\theta$ along the path gives
$|Y_z'-Z_z|\le\omega\cP$ and $\|Z_z\|_{C^1}\le\cP$ as required
in \eqref{proj:column}.

\proofstep{Dependence on the control and comparison before the pulse}
Write a dot for one derivative in $\varrho$, taken at fixed $U$ in
the forces. Since $g_\varrho$ vanishes near zero and $\omega S^7=o(1)$,
preparation is independent of $\varrho$. Thus
$\dot V(S)=\dot\Psi(S)=\dot Z^0(S)=0$. On $[S,s_0]$ and $[s_0,S+D]$,
\[
 \begin{aligned}
  (\cT_V+d_V)\dot V&=\dot F-\dot F_\perp\cdot V_w,\\
  \cT_V\dot\Psi&=-\dot V\Psi_Q-
                  (\dot F_\perp+F_{\perp,U}\dot V)\cdot\Psi_w .
 \end{aligned}
\]
For a fixed moment weight $p$, integration by parts as in
\eqref{graph:ibp} cancels the terms containing $p_U$, giving
\[
 \partial_\varrho\int p(V,w)\Psi J_V\dd\xi\dd w
   =\int p(V,w)(J_V\dot\Psi+\Psi_\xi\dot V)\dd\xi\dd w .
\]
Take $r\ge j+6$ and $m\ge r+4$ in the preceding estimates.
At fixed scales Lemma~\ref{local}(a) and regular inversion give
continuity in these norms. For difference quotients integrate the
moment identity along the segment between the two graph pairs.
The endpoint densities vanish near the label boundary. The subtracted
transport equations and \eqref{one:curl} thus bound the quotients
at order $r+1$ by Gronwall, without derivative loss. Subtracting
at two increments gives the same system with errors tending to zero
at order $r$ by continuity of the coefficients and the extra derivative.
Thus the quotients converge to the displayed variation.

Write $Y_r=\sup_{s,\xi}\|(\dot V,\dot\Psi)\|_{H^r_z}$ and
$Z_r=\sup_s\|\dot Z^0\|_{H^r_{Q,y}}$. Estimate $\dot V$ first,
ordering derivatives as above. For $\dot\Psi$ without the weight
$J_V$ we use the bound on $\int_S^{S+D}\|d_V\|_\infty\dd s$.
The moment identity and \eqref{one:curl} give
\[
 Y_r\le\cP(1+Z_r),\qquad Z_r\le\gamma\cP Y_r .
\]
The switching time is fixed and \eqref{graph:extdata} acts linearly
on $\dot V$. Thus $Z_r\le\gamma\cP$ by absorption.
Since $H_z^r\hookrightarrow C_z^{r-3}$, differentiating
$\cT_V\log J_V=-d_V$ gives
$|D_z^\alpha\partial_\varrho J_V|\le\cP J_V$ for $|\alpha|\le r-4$.
Using the original moment formula at these orders preserves the
factor $\tau$ and, on the compact part at $s_0$, the factor $\eps$.
Thus the field variation is $O(\mu\cP)$ in $H^{j+2}$. The equation
for $\partial_\varrho A$ gives the same small factor in $C^{j-1}$
using the bound for $A$ with one order to spare.

For planar data we also estimate time derivatives near the turn.
By Proposition~\ref{reduction}(c) the split leaves $(Q,U,w_2)$ independent
of $y,w_3$.

Near the turn, a fixed distance from $s_0$ in $(s_0,S+D)$, the
backward left-going ray from $|Q|\le S^5$ reaches $s_0$ beyond the
earlier left-going radiation. The compact charge frozen in physical
space has $Q=O(S^2)-(s-s_0)/\omega<-S^5$ there, since
$\omega S^m\to0$ for each fixed $m$. Gauss' law integrated from the right
and the two curl equations give \eqref{graph:late}. Since the source
has $|z|\le S^4$, setting $r=z-Q$ gives
\[
 \partial_s^a\partial_Q^b Z_{L_-}^0(s,Q)
  =\frac{\gamma\omega}{4}\int_0^{2S^5}
      (\partial_s^a\partial_Q^b J_{e,2})(s-\omega r/2,Q+r)\dd r .
\]
For $a\ge1$, \eqref{graph:evolution}--\eqref{graph:moment} express
the differentiated moment using at most $a-1$ time derivatives of
the field. Each iteration uses finitely many spatial derivatives
and at most $\omega S^5$ of the time margin. This gives $O(\gamma\cP)$
through the prescribed orders, including one control derivative.

At fixed controls compare the motion and its initial speed variation
with vacuum. The initial estimates and the bounded propagator on compact
sets give an error $O(\gamma\cP)$. Passing to \eqref{one:ode} gives the
total error bound
\[
 C\big(\gamma\cP+S^{-A_0}+S^{-B(p)}+H^{-1/2}+\omega\cP\big)
 \le CS^{-12}
\]
before the pulse. Raising $A_0$, $B(p)$ and the lower power of $H$
gives any prescribed inverse power.
\end{proof}

\subsection{Self-consistent motion through the turn}\label{sec:compare}
We now restore the compact current omitted in the comparison problem.
To resolve the next wave, we must show that the resulting shift in
particle positions is much smaller than the width of that wave.

Let $G_c$ be the actual compact density,
$W=Z-Z^0$ the field difference, and $\Delta V,\Delta\Psi$ the
exterior graph differences. The compact projection can fold, so we
estimate $G_c$ along the full phase flow and keep the graph equations
for the exterior part. On graphs replace $\eps\partial_U$ in
$D_*$ by $\eps\partial_\xi$. Extend both graphs in the same way to a
circle in $\xi$, using $\dd Q\dd y\dd w\dd\xi$ over one period for
the $L^2$ norms. The moments in \eqref{graph:moment} retain the original
interval $|\xi|\le2\Xi+1$. Take field norms on the whole cylinder.

\begin{proposition}[The self-consistent motion through the turn]\label{opt:thm}
Assume Proposition~\ref{graph:aux} through sufficiently many
orders. Fix $j\ge1$ independently of $p$ and take $m\ge20$,
$m>2j+12$, possibly increasing with $p$, such that
\begin{equation}\label{opt:m}
              \eps^{ -(j+4)/m }\le\cP .
\end{equation}
The solution exists through $s_e$. On $[s_0,s_e]$,
\begin{enumerate}
\item On the cylinder and in the moving boxes of
Proposition~\ref{cone:thin}, respectively,
\begin{align}
   \sup |W|_{ *,j }&\le\cP\gamma\sqrt\eps,                        \label{opt:sup}\\
   \int\sup_{ \mathrm{box} }|W|_{ *,j }\dd s
     &\le\cP(\gamma\eps+\gamma\mu\sqrt\ell)
                   \le\eps\ell^{ 2/5 } .                         \label{opt:imp}
\end{align}
On the compact support $|G_c|_{ *,j }\le\cP$, and on the exterior
graphs
\begin{equation}\label{opt:ext}
 |\Delta V|_{ *,j }+|\Delta\Psi|_{ *,j }
 \le\cP(\gamma\eps+\gamma\mu\sqrt\ell)\le\eps\ell^{ 1/4 }.
\end{equation}
The top order bounds are
\begin{equation}\label{opt:high}
 \sup_s\|W(s)\|_{ H^m_* }\le\cP\gamma\eps,\quad
 \sup_s\|G_c(s)\|_{ H^m_* }\le\cP\sqrt\eps,\quad
 \sup_s\|(\Delta V,\Delta\Psi)(s)\|_{ H^m_* }\le\cP\gamma\eps .
\end{equation}
\item At $s_0$ and on the subsequent compact support, respectively,
\begin{equation}\label{opt:start}
      |G_c(s_0)|_{ *,m }\le\cP,\qquad |\supp G_c(s_0)|\le\cP\eps .
\end{equation}
\begin{equation}\label{opt:proj}
          |Q-p(s,\theta,y,w)|+|U-u(s,\theta,y,w)|\le\cP\eps .
\end{equation}
Here $\theta$ is the label at $S$. At the current transverse
coordinates $p_\theta$ differs by $O(\cP\eps)$ from its value
on the test path with the same labels and $\xi=0$. The velocity
measure at $(s,Q,y)$ is bounded by the right side of
\eqref{cone:source} with labels $(\theta,w)$.
\item In $(Q,U,w_2,\mu y,\mu w_3)$ the first variations and their inverses
are bounded by $\cP$ on subarcs of particle paths. Actual and test paths
agreeing at $s_0$ differ by at most
\begin{equation}\label{opt:map}
            \cP(\gamma\eps+\gamma\mu\sqrt\ell)
                       \le\eps\ell^{ 1/4 }
\end{equation}
through order $j$ in initial $D_*$ units, also for unmodified
exterior paths in Proposition~\ref{graph:aux}(b). On compact
charts at $S$ one may use
$(\eps\partial_\theta,\partial_\xi,\eps\partial_{ w_0 })$ on
$|w_{ 0,2 }-1|\le4S^{ -2 }$. Positive variations in these units
are $O(\cP\eps)$ for both paths. Include empty paths with
$|\xi|\le2\Xi+1$.
\end{enumerate}
Let $Y,X_e$ be the time suprema of the first and third norms in
\eqref{opt:high}. For the compact flow from $s_0$ take the time
supremum before integrating in labels, so that
$X_c=\|\sup_s |G_c|_{ *,m }(s,\Phi_s z)\|_{ L^2_z }$. The comparison
inequalities are
\begin{equation}\label{opt:system}
  X_e\le\cP Y,\qquad
  X_c\le\cP(\sqrt\eps+Y/\sqrt\eps),\qquad
  Y\le\gamma\cP(\sqrt\eps X_c+X_e).
\end{equation}
They hold on each initial subinterval on which
\begin{align}
 \sup |W|_{ *,1 }&\le\eps^{ 3/4 },\qquad
 \int\sup_{ \mathrm{box} } |W|_{ *,1 }\dd s\le\eps\ell^{ 1/5 },
                                                              \label{opt:boot}\\
 \sup (|\Delta V|_{ *,1 }+|\Delta\Psi|_{ *,1 })&\le\eps\ell^{ 1/10 }.
                                                              \label{opt:boot2}
\end{align}
The integral in \eqref{opt:boot} follows one path and is imposed on
every subarc. Use common bounds in \eqref{cone:receiver} covering
the test paths, those on the extended graphs that meet a polynomial
enlargement of the coupling region, and their fixed enlargements in
$D_*$ units. Once the source is estimated, \eqref{opt:imp} applies
with the common bounds of any family satisfying
\eqref{cone:receiver}, including unoccupied paths.
On an interval where $|q'|\ge1/\cP$ or $q''\le-1/\cP$ we also have
\begin{equation}\label{opt:slices}
 \int\sup_y |W(s,q(s),y)|_{*,j}\dd s
 \le\cP\gamma(\eps^{3/4}+\mu\sqrt\ell)\le\eps\ell^{2/5}.
\end{equation}
\end{proposition}

\par\medskip
Fix the orders and the reference solution of Proposition~\ref{opt:thm}.
For the two estimates below, let $I=[s_0,s_1]\subset[s_0,s_e]$ be any
initial interval of smooth existence on which the extended exterior
graphs have regular base projections and
\eqref{opt:boot}--\eqref{opt:boot2} hold. Use the same extensions on both
graphs, as specified below. All bounds are uniform in $s_1$.
For the fixed family of paths and subarcs in \eqref{opt:boot}, write
\[
 \mathfrak B_k(I)=
 \sup_\Gamma\int_{I\cap I_\Gamma}
    \sup_{\mathrm{box}_\Gamma(s)}|W(s)|_{*,k}\dd s .
\]
Here $I_\Gamma$ is the time interval of the path $\Gamma$. The boxes
include the fixed enlargements in scaled coordinates specified after
\eqref{opt:boot2}. The supremum over paths is taken after integration.

\par\medskip\noindent
\pdfbookmark[3]{Auxiliary estimate A for Proposition \getrefnumber{opt:thm}}{opt.geometry}%
\textbf{Auxiliary estimate A} (Geometry of the characteristic flow).
\emph{On $I$, the first variations and their inverses in part~\textup{(c)}
are bounded by $\cP$. On the corresponding supports the phase and
graph flows satisfy the ball inclusion required for \eqref{proj:maximal}.
Part~\textup{(b)} holds,
$|G_c|_{*,1}\le\cP$, and the operators of Lemma~\ref{proj:pairlemma}
on the transported compact support satisfy \eqref{opt:avg}.}

\begin{proof}[Proof of A]
We begin by extending the graphs.
At $s_0$ choose two nested enlargements of the charts. Retain
\eqref{graph:extdata} for $|Q|\le S^6/2$ in a fixed open neighborhood
of the velocity support. Cut off the speed before $|Q|=S^6$ and
extend the density by zero. On the transition $\chi_e=0$, so the
estimate in the proof of Proposition~\ref{graph:aux}(a) gives
\[
 \|V(s_0,\cdot,\tau\xi)-V_0\|_{C_z^1}\le\tau(1+\Xi)\Pbd(S).
\]
In the larger chart saturate the components of $w$ separately in
the data and coefficients, keeping $w_2$ near one.

Cut off the identity in $\xi$ between $|\xi|=2\Xi+1$ and $|\xi|=2\Xi+2$
and extend it with period $8(1+\Xi)$. The resulting map takes values
in $[-2\Xi-2,2\Xi+2]$ and has polynomial derivative bounds. Compose
the initial speed with it, allowing the extra unit of empty labels
in the regular estimates. In each period the density vanishes outside
the original interval. The label $\xi$ is constant along paths.

Stop the incident arguments smoothly before $|Q|=S^8$, retaining
the pulse and the passive acceleration. Only the couplings to the
generated fields receive a common cutoff in $Q,w$. It equals one on
the inner enlargement, vanishes for $|Q|>2S^7$ or outside the larger
velocity box and has $Q$ derivatives of order $a$ bounded by
$O_a(S^{-7a})$. The coefficients have no explicit $\xi$ dependence.
Proposition~\ref{graph:aux} and the dilation keep the initial slopes
small in the tails. The reference terms from the generated field and their derivatives
remain $O(\mu\cP)$, and the $w$ derivative of the saturated spatial
drift is $O(H^{-1/2})$.

The initial-$Q$ derivative of $Q$ starts at one with small slope.
Differentiation of the shifted pulse brings $\omega/2$, so the
scalar second-order coefficient is bounded by $2\|\pB'\|_\infty+1$.
By \eqref{one:paths}, transverse coupling changes the derivative
by $O(\omega\cP)$. On the short interval of
Proposition~\ref{graph:aux} it stays above $1/2$, also at fixed
transverse output. The same propagator estimates higher derivatives.
With $w_2$ near one and initial speed $O(S^{ 5/2 })$, the acceleration
sign through the pulse and the speed bound after it persist.

For the volume estimate we take the full divergence. On the margins it differs
from $d_V$ by $O(\omega\cP)$. In the speed equation $d_V$ is still given by
$V_Q+F_{ \perp,U }\cdot V_w$.

We next estimate the first variations of the flow. In the coordinates
$\lambda=(Q,U,w_2,\mu y,\mu w_3)$ the longitudinal block
of the reference system has bounded integral by the bounds on $b_0',\omega g'$.
The entries coupling the transverse variables into this block are bounded
by $\cP$. Indeed the $y$ derivatives of $Z^0$ and the component $B_2$
multiplying $w_3$ carry the factor $\mu$. In the reverse direction
the entries are bounded by $\omega\cP$. The transverse block has bounded
integral, with drift $\mu/\sqrt H$ from $w_2$ to $\mu y_2$, matrix
$H^{ -1/2 }\left(\begin{smallmatrix}0&1\\-V_b''&0\end{smallmatrix}\right)$
in $(\mu y_3,\mu w_3)$ and remaining terms $O(\omega\cP)$.
On a subarc $J$ write $u_\parallel,u_\perp$ for the variations in
$(Q,U)$ and $(w_2,\mu y,\mu w_3)$, respectively. Variation of constants
from either endpoint $s'$ of $J$ gives, with $\|\cdot\|_J=\|\cdot\|_{L^\infty(J)}$,
\[
 \|u_\parallel\|_J\le C|u_\parallel(s')|+\cP\|u_\perp\|_J,\qquad
 \|u_\perp\|_J\le C|u_\perp(s')|+\omega\cP\|u_\parallel\|_J .
\]
Substitution and \eqref{order:key} bound both propagators by $\cP$.
For graphs omit $U$ and adjoin $\xi$. Use the time integral of $V_Q^0$
and the other derivative bounds for $V^0$ in Proposition~\ref{graph:aux}.

Let $\Phi_{s,r}$ and $\Phi^0_{s,r}$ be the actual and reference phase
flows, starting at the same point at $r$. We measure displacements
and first variations in $\lambda$ coordinates, keeping the original
Lebesgue measures in the norms.
On the unmodified line chart the last three variations satisfy
\[
 \big(\delta(\mu y_2),\delta(\mu y_3),\delta(\mu w_3)\big)'
   =H^{-1/2}\big(\mu\,\delta w_2,\delta(\mu w_3),0\big).
\]
They have no effect on the active variations there. On the
extension margins we use the full bounds above for the reference
flow, including derivatives of the cutoff in $w_3$.
The added vector is bounded by $\cP|W|$. On a unit scaled tube
about the reference path, the time integral of the supremum of
its $\lambda$ derivative is at most
$\cP\mathfrak B_1(I)/\eps\le\cP\ell^{1/5}$.
Across this tube of $\lambda$ radius $O(\eps)$ the reference derivative
varies by $O(\cP\eps/\mu)$ since $\partial_y^2Z^0=O(\cP\mu)$ and the
passive force carries a factor $\mu$ in the output.
Variation of constants for the paths and then for their first
variations gives, as long as the actual path stays in the tube,
\[
 \begin{aligned}
 |\Phi_{s,r}-\Phi^0_{s,r}|&\le\cP\eps\ell^{1/5},\\
 \|D_\lambda\Phi_{s,r}-D_\lambda\Phi^0_{s,r}\|
   &\le\cP(\ell^{1/5}+\eps/\mu).
 \end{aligned}
\]
The first bound is $o(\eps)$, precluding a first exit on the subarc.
On the graph base the vector difference is bounded by
$C(|\Delta V|+\omega\cP|W|)$. The same argument using
\eqref{opt:boot2} replaces $\ell^{1/5}$ by $\ell^{1/10}$ in both
bounds. The Jacobians and their inverses are bounded by $\cP$.
When a scaled derivative falls on a cutoff in the added vector divided by $\eps$, the cost is
at most $\cP|W|/\mu$ with integral $\le\cP(\eps/\mu)\ell^{ 1/5 }$. Each further
cutoff derivative gains $\eps/\mu$. Outside a polynomial enlargement of the
coupling region the differences vanish.

To use \eqref{proj:maximal}, the inverse bound is needed on the
entire scaled unit ball at time $s$. Trace the reference path back
from each point in the ball. The reference inverse keeps it within
$\cP\eps$ of the central path in $\lambda$ coordinates. Trace the
actual path back from the same point and apply \eqref{opt:boot} on
its reference subarc. The backward first variation bounds the
actual inverse derivative by $\cP$ throughout the ball. Integrating
on segments gives, in scaled units,
\[
 \Phi_s^{-1}\big(B_\rho(\Phi_s z)\big)\subset B_{L\rho}(z),
 \qquad 0<\rho\le1,\quad L\le\cP,\quad \Phi_s=\Phi_{s,s_0}.
\]
The same inclusion holds for the graph base flow in
$(Q,w_2,\mu y,\mu w_3,\xi)$ with the corresponding scaling.
Indeed, in the scaled units the transverse periods are
$20\mu/\eps$ and $L\eps/\mu=o(1)$ by \eqref{order:scales}.
The scaled period $8(1+\Xi)/\eps$ in $\xi$ is also larger than
$2L$ for large $S$. Thus the balls used in these averages lift
to Euclidean balls. All volume ratios can be taken in the full
set of lifted coordinates, even for data constant in $y$.

On either graph the support at time $s$ is contained in $|Q|\le CS^3$.
Indeed, the extended speed is initially $O(S^{ 5/2 })$, and reaches at most
$O(S^4)$ during the pulse and the remaining interval of length $O(S^{ -1 })$.
Fix $(Q,y,w)$ in the projection of either support and trace back on \emph{both}
graphs every label $|\xi|\le2\Xi+1$, including the labels in the gaps.
By \eqref{one:paths} the displacements in $Q$ and $w$ are at most $CS^4$
and $O(H^{ -1/2 }+\omega\cP)$, respectively. Hence all the paths stay well
inside $|Q|\le S^6/2$ and the velocity box. For this whole interval of labels
\eqref{graph:extdata} preserves $J_V(s_0)$ and we have
\[
       -V_\xi(s)=J_V(s_0)\exp\left(-\int_{ s_0 }^s d_V(r)\dd r\right)>0
\]
along every path. To bound the integral, note that the differences
in $V_Q,V_{ w_2 }$ are $O(\ell^{ 1/10 })$ and the difference in $V_{ w_3 }$
is $O(\mu\ell^{ 1/10 })$. In addition $|F_{ \perp,U }|\le\omega^2\cP$ by
\eqref{one:paths} and \eqref{opt:boot}--\eqref{opt:boot2}. We have thus
justified the change of velocity variable on the interval where it is needed.
The sign of the derivative on the rest of the periodic extension is immaterial.

On the compact component we recover the velocity label $\xi$ at $S$ from
\[
 (U-V(S,z,0))/\eps=(V(S,z,\tau\xi)-V(S,z,0))/\eps .
\]
In the band $|w_2-1|\le4S^{ -2 }$ the label derivative on the right
is $e^SV_\varsigma$, bounded away from zero by \eqref{graph:thin}.
The needed derivatives there and the positive-order scaled
derivatives on the left have bounds $\cP$: in $V_{ y,w_3 }$ the
factor $\mu$ cancels the extra inverse weight. Implicit
differentiation, \eqref{one:born}, and regular transport to $s_0$
give \eqref{opt:start}. For the volume bound integrate at $S$ over
$|1+\theta|\le2A$, $|\xi|\le\Xi$ and the bounded velocity chart.
The Jacobian from $\xi$ to $U$ is
$\tau |V_\varsigma|\le\cP\tau e^{-S}=\cP\eps$ by \eqref{graph:thin}.
Even with the full transverse area $20^2$ the volume is at most
$\cP\eps$, and transport to $s_0$ preserves it. The first variations
also give $|G_c|_{*,1}\le\cP$ throughout.

At fixed $1+\theta$ at $S$, setting $\xi=0$ changes the initial
speed by at most $\cP\eps$. For this test path,
$|w_2-w_2^0|+\mu(|y-y^0|+|w_3-w_3^0|)\le\cP\eps$. With
\eqref{graph:p} and the transverse derivative bounds on $p,p_\theta$,
the size of the path difference gives \eqref{opt:proj} and the
comparison of $p_\theta$ at common current transverse coordinates.

Use $a+|p_\theta|$ at those coordinates in \eqref{proj:pair} with $g=1$.
Choose the polynomial in $a=\cP\eps$ to cover both the band and the
error in $p_\theta$. Along the actual path the weight is at least
half the test-path weight by \eqref{opt:boot} and the reference bounds.
Lemma~\ref{proj:fold} gives $J_1\le \Pbd_m(S)\eps^{1-1/m}$, and
\eqref{proj:column} gives $J_2\le \Pbd_m(S)(1+|\log\eps|)$.
Here $|\log\eps|=S+12|\log\ell|=O(S)$. Labeling by actual phase points
at $s_0$ gives both Jacobians equal to one for $\dd Q\dd y\dd U\dd w$
in Lemma~\ref{proj:pairlemma}. On the line the first bound uses
the $U$ sections at fixed $w_2$ and the bounded velocity support,
and the second uses time along a path. Neither involves the size
of the spatial projection in $y$. With $\Lambda=\eps^{-1/(2m)}$ we obtain
\begin{equation*}\tag{\theequation a}\label{opt:avg}
   \|\mathsf A\|+\|\mathsf B\|\le \Pbd_m(S)\sqrt\eps\,\Lambda
                                    \le\cP\sqrt\eps
\end{equation*}
by \eqref{opt:m}. This argument gives the assertion about velocity measure as
well. Fix $w$ and take intervals in $\theta$ of length comparable to $\eps$.
Each interval meeting the assigned labels accounts for at most $\cP\eps$
in $U$ and lies wholly in the enlarged band in \eqref{cone:source}.
Summation suffices, with no regularity requirement on the boundary of the
velocity support.
\end{proof}

\par\medskip\noindent
\pdfbookmark[3]{Auxiliary estimate B for Proposition \getrefnumber{opt:thm}}{opt.energy}%
\textbf{Auxiliary estimate B} (Coupled energy estimates).
\emph{On the same interval $I$, the quantities $X_e,X_c,Y$ of
Proposition~\ref{opt:thm} satisfy \eqref{opt:system} and the
top order bounds \eqref{opt:high} hold.}

\begin{proof}[Proof of B]
We first estimate the integrals of products along the characteristic paths.
For exterior terms in \eqref{opt:system}, take the stronger norm
\[
 \widetilde X_u=\Big\|\sup_{s\in I}|u|_{*,m}(s,\Phi_s^g z)\Big\|_{L^2_z},
 \qquad u=\Delta V,\Delta\Psi ,
\]
where $\Phi^g$ is the actual graph base flow including $\xi$.
For $u=G_c$ use $\Phi_s$ in place of $\Phi_s^g$, so
$\widetilde X_{G_c}=X_c$.

One derivative on the transport vector $a$ in the commutator acts by the scaled
matrix $Da$ on each of the $b$ indices of $D_*^b u$. The homogeneous propagator
is consequently the $b$th tensor power of the inverse transpose of the first
variation. For $b\le m$ the reference bounds and the small first variation
errors bound this power by $\Pbd_m(S)$. The transverse factors above bound
derivatives of the reference vector of order $r\ge2$ in the same coordinates by
$\Pbd_m(S)(\eps/\mu)^{ r-1 }$.

Write the varying vector in these coordinates as $B_*/\eps$ including any
output factors $\mu$ in $B_*$. For $2\le r\le a\le m$ Lemma~\ref{proj:products}
bounds the path integral of $\eps^{ -1 }|D_*^rB_*D_*^{ a+1-r }u|$ by
a constant times
\[
 \begin{aligned}
 &\sup_s\cM_1|u|_{ *,a }(s,\Phi_s z)
                 \int\eps^{ -1 } M_1(B_*)(s,\Phi_s z)\dd s\\
 &\quad+\sup_s\eps^{ -1 }\cM_1|D_*u|(s,\Phi_s z)
                 \int\cM_1|B_*|_{ *,a }(s,\Phi_s z)\dd s ,
 \end{aligned}
\]
On graphs use $\Phi^g$ in place of $\Phi$. The first line includes
the lower derivatives of $u$ in the first maximal average.
Its $L^2_z$ norm is at most $\cP\widetilde X_u$ by
\eqref{proj:maximal}. The integral in the other factor is over a
single path and its boxes. In the second line bound the first
derivative of $u$ pointwise and integrate higher coefficient
derivatives along paths. Neither integral uses the spatial
supremum of $D_*W/\eps$ over the whole cylinder before time
integration.

We first apply the product estimates to the exterior graphs,
suppressing the common cutoff on the margins. Denote the
reference quantities by a superscript zero and evaluate $K_W(V)$
at $(1+\omega V,w)$. Since the force is affine in $U$,
\[
 \begin{aligned}
 \cT_V\Delta V&=(K_W)_1-d_{ V^0 }\Delta V
                  -\omega(K_W(V))_\perp\cdot V^0_w,\\
 \cT_V\Delta\Psi&=-\Delta V(\partial_Q+
       F^0_{ \perp,U }\cdot\partial_w)\Psi^0
                  -\omega(K_W(V))_\perp\cdot\Psi^0_w .
 \end{aligned}
\]
Before output factors the nonzero entries of $B_*$ are
$\Delta V,F^0_{ \perp,U }\Delta V+\omega(K_W(V))_\perp$.
Tame multiplication in scaled coordinates gives
\[
 \|B_*\|_{ H^m_* }\le\cP(\|\Delta V\|_{ H^m_* }+Y),\qquad
 \|\omega(K_W(V))_\perp\|_{ H^m_* }
 \le\cP(Y+\omega^2\eps^{ 3/4 }\|\Delta V\|_{ H^m_* }).
\]
Indeed the product containing $\Delta V$ has the factor $\omega^2$
and $\sup|W|\le\eps^{ 3/4 }$. The velocity and label volumes introduce only
polynomial factors.

In the first line of the product estimate the integral of the low
derivative of $B_*/\eps$ is bounded by $\cP\ell^{ 1/10 }$ by
\eqref{opt:boot}--\eqref{opt:boot2}. In the second line use
$\eps^{ -1 }\sup|D_*u|\le\ell^{ 1/10 }$, followed by Minkowski's inequality,
the volume estimates on the graphs and the $L^2$ maximal inequality. The total
is bounded by $\cP\ell^{ 1/10 }(\widetilde X_u+\widetilde X_{ \Delta V }+Y)$.

The reference commutators and derivatives of $d_{ V^0 }$ cost
$\cP\eps/\mu$ times the unknowns. Its undifferentiated coefficient
gives a bounded integrating factor. First solve for $\Delta V$,
then for $\Delta\Psi$, whose equation adds a term bounded by
$\cP\widetilde X_{ \Delta V }$. Absorbing the small multiples gives
$X_e\le\cP(\widetilde X_{ \Delta V }+\widetilde X_{ \Delta\Psi })\le\cP Y$.

For $P_U=p$ put $D_P=P(V,w)-P(V^0,w)$. Integration by parts in $\xi$ gives
the exterior moment difference
\begin{equation*}\tag{\theequation b}\label{opt:mext}
 \int\big[-\Delta\Psi\,\partial_\xi P(V^0,w)
             +\partial_\xi\Psi^0 D_P-\Delta\Psi\,\partial_\xi D_P\big]
                                                   \dd\xi\dd w .
\end{equation*}
There is no boundary term because the densities vanish at both ends of the
original label interval. The linear terms cost at most $\Pbd_m(S)X_e$ in $H^m_*$.
In the last term transfer $\partial_\xi$ to $\Delta\Psi$ if every derivative
hits $\partial_\xi D_P$. All remaining positive order products have $a,b\ge1$
scaled derivatives on the two factors, $a+b\le m+1$, and one factor $\eps^{ -1 }$.
By \eqref{proj:tame} and the $L^2$ maximal inequality the cost is at most
\[
 \frac{C_m}{\eps}\Big(
 \|D_*\Delta\Psi\|_\infty\|D_P\|_{ H^m_* }
 +\|D_*D_P\|_\infty\|\Delta\Psi\|_{ H^m_* }\Big).
\]
For the current and charge $p$ is affine. Hence the first
derivative norms are $\le \Pbd_m(S)\eps\ell^{ 1/10 }$ by
\eqref{opt:boot2}, and $\|D_P\|_{ H^m_* }\le \Pbd_m(S)X_e$.
This includes the term with the derivative moved, by direct
multiplication. Integration in the bounded velocity box and
label interval thus costs at most $\Pbd_m(S)X_e$ for
$\Delta(n_e,J_e)$.

We next estimate the compact component and combine the two current
bounds in the energy estimate for the curl equations.
On the compact part $|B_*|_{ *,m }\le\cP|W|_{ *,m }$. The integral of the low
derivative of $B_*/\eps$ over the moving unit balls costs at most $\cP\ell^{ 1/5 }$,
giving $\cP\ell^{ 1/5 }X_c$ in the first product.

For the second product restrict the labels to the closed support
of $G_c(s_0)$. All density derivatives vanish off its flow image.
On the support use $|G_c|_{ *,1 }\le\cP$. Integrating out velocities
in the ball bounds a phase-space average of a field derivative
by a dimensional multiple of its spatial maximal function.
Apply $\mathsf B$ in \eqref{opt:avg} to this function and use the
spatial $L^2$ maximal inequality to obtain $\cP\sqrt\eps Y/\eps$.

The initial term is $\cP\sqrt\eps$ by \eqref{opt:start}, and the
reference terms cost $\cP(\eps/\mu)X_c$. Absorb both small multiples
of $X_c$ to obtain the middle inequality in \eqref{opt:system}.

For the compact current take $h(z)=\sup_s|G_c|_{ *,m }(s,\Phi_s z)$ in $\mathsf A$.
Up to polynomial factors, $\mathsf A h$ dominates all the scaled spatial
derivatives of the current through order $m$. Thus \eqref{opt:avg} gives
$\cP\sqrt\eps X_c$ in space-time $L^2$. Adding the exterior difference
\eqref{opt:mext} and using contractivity of $\Pi$ in the curl equations
gives the last inequality of \eqref{opt:system}. Before using \eqref{opt:m}
these estimates read
\[
 \begin{aligned}
 X_e&\le \Pbd_m(S)Y,\qquad
 X_c\le \Pbd_m(S)(\sqrt\eps+\Lambda Y/\sqrt\eps),\\
 Y&\le\gamma \Pbd_m(S)(\sqrt\eps\,\Lambda X_c+X_e)
 \le\gamma \widetilde \Pbd_m(S)\big(\eps\Lambda+(1+\Lambda^2)Y\big).
 \end{aligned}
\]
The factor $\eps^{-1}$ on the highest field derivative in the
compact equation is offset by the two integrations in \eqref{opt:avg}.
The path integral $\mathsf B$ enters $X_c$ and the velocity integral
$\mathsf A$ enters $Y$. Apart from polynomial factors the combined loss is
\[
 \eps^{-1}\big(\sqrt\eps\,\Lambda\big)^2=\Lambda^2=\eps^{-1/m}.
\]
The tensor powers have already been bounded by $\Pbd_m(S)$.
By \eqref{opt:m} and \eqref{order:scales} we may take
$\gamma\widetilde \Pbd_m(S)(1+\Lambda^2)\le1/2$. Thus
$Y\le2\gamma\widetilde \Pbd_m(S)\eps\Lambda$.
Substitution yields \eqref{opt:high}, since the phase flow preserves
volume and hence $\sup_{s\in I}\|G_c(s)\|_{H^m_*}\le C_m X_c$.
\end{proof}

\begin{proof}[Proof of Proposition~\ref{opt:thm}\VMproofmark{Proposition}{opt:thm}]
At $s_0$ the graph projection is regular and
$W=\Delta V=\Delta\Psi=0$. Choose the boxes for \eqref{opt:boot} using
the reference paths, their subarcs and nearby unoccupied paths.
By Lemma~\ref{local} the projection remains regular and
\eqref{opt:boot}--\eqref{opt:boot2} hold on a short interval.
Fix any such initial interval $I$. Estimate A gives part~(b)
and the first variation bounds in (c). Estimate B gives
\eqref{opt:system} and \eqref{opt:high}.

Before applying the wave estimates, we interpolate the bounds for
the compact density and the differences on the exterior graphs.
By \eqref{order:scales}, $\eps<\eps/\mu<1$. The product of the at most
six scale lengths in \eqref{cone:D} is at least $\eps^6$, also with
$\xi$ in place of $U$ on the graphs. Rescaling the $L^2$ norm thus costs
at most $\eps^{ -3 }$. Local Sobolev embedding gives the bound
$C\eps^{ -3 }\cP$ for derivatives through $m-4$ of $G_c$ and
$(\Delta V,\Delta\Psi)/\eps$. Their zeroth order bounds are
$\cP$ by transport and \eqref{opt:boot2}. Interpolation on
unit scaled balls and \eqref{opt:m} give
\begin{equation*}\tag{\theequation c}\label{opt:interp}
   |G_c|_{ *,j+1 }+
        \eps^{ -1 }|(\Delta V,\Delta\Psi)|_{ *,j+1 }
      \le C_m\cP\eps^{ -3(j+1)/(m-4) }\le\cP .
\end{equation*}
For $m\ge20$ we have $3(j+1)/(m-4)\le4(j+4)/m$, so the fourth power of
\eqref{opt:m} suffices. In \eqref{opt:mext} integrate the last $\xi$ derivative by
parts at top order as above. We obtain $\cP\eps$ through order $j+1$.

The velocity measure bound in estimate~A and \eqref{opt:interp} give
\eqref{cone:source} for the compact moments in \eqref{cone:curlrep}.
Apply the wave estimates separately to the terms
of \eqref{core:proj}, reflecting $y$ in the source as needed. Source
and receiver may use different charts. At emission coordinates $(r,Q,y)$
the charge frozen at the same physical point is
$n_c(s_0,Q+(r-s_0)/\omega,y)$. Its size is $\cP\eps$ and its translated
support has polynomial length by Proposition~\ref{graph:aux}(a).
Use \eqref{cone:thick} for this term and the exterior difference.

Since $\mu\sqrt\ell\le\cP\sqrt\eps$, \eqref{cone:onebound} and
\eqref{cone:twobound} give \eqref{opt:sup} and \eqref{opt:imp} on $I$.
In particular $\mathfrak B_j(I)\le\cP\gamma(\eps+\mu\sqrt\ell)
\le\eps\ell^{2/5}$ for any fixed family with common bounds in
\eqref{cone:receiver}. For \eqref{opt:slices} apply \eqref{cone:slices}
to the compact current and charge, and the pointwise bound
\eqref{cone:thick} with $D_0=\cP\eps$ to the two regular terms.
By \eqref{order:scales},
$\eps^{3/4}/(\mu\sqrt\ell)=\eps^{1/4}\ell^{-21/2+o(1)}=o(1)$
since $L_i=o(S_i)$. This gives the last inequality as in \eqref{opt:imp}.

To improve the bootstrap bounds for the exterior graphs, set
$\mathfrak d_k(I)=\sup_I(|\Delta V|_{*,k}+|\Delta\Psi|_{*,k})$.
Integrating the two exterior equations in order with the actual
first propagators gives $\mathfrak d_1(I)\le\cP\mathfrak B_1(I)$.
At order $2\le k\le j$, a derivative of order $r\ge2$ on
$B_*/\eps$ multiplies a lower derivative of a difference.
If all $k$ derivatives hit $\Delta V/\eps$, the first derivative
of the difference contributes at most $\eps\ell^{1/10}$ by
\eqref{opt:boot2}. For the other products use \eqref{opt:interp}
and the improved lower orders. The coefficient to integrate is at
most $\cP(1+\eps^{-1}|W|_{*,k})$ and pure field forcing costs
$\cP\mathfrak B_k(I)$. Estimating $\Delta V$ before $\Delta\Psi$ gives
\[
 \mathfrak d_k(I)\le\cP\Big[\mathfrak B_k(I)
   +\big(1+\eps^{-1}\mathfrak B_k(I)\big)\mathfrak d_{k-1}(I)
   +\ell^{1/10} \mathfrak d_k(I)\Big].
\]
Absorption and induction give $\mathfrak d_j(I)\le\cP\mathfrak B_j(I)$,
hence \eqref{opt:ext} by \eqref{order:key}.

At order one, dividing by the right sides of
\eqref{opt:boot}--\eqref{opt:boot2} gives
\[
 \frac{\sup_I|W|_{*,1}}{\eps^{3/4}}\le
   \cP\gamma\eps^{-1/4},\qquad
 \frac{\mathfrak B_1(I)}{\eps\ell^{1/5}}\le\ell^{1/5},\qquad
 \frac{\mathfrak d_1(I)}{\eps\ell^{1/10}}\le\ell^{3/20}.
\]
By \eqref{order:scales} the first bound is
$\eps^{1/4}\ell^{-2+o(1)}=o(1)$ since $L_i=o(S_i)$.
All three improvements are strict and uniform in $s_1$.

To justify continuation, we first check how the path integrals
depend on the endpoint. The family defining $\mathfrak B_1$ is fixed.
Intersecting its subarcs with the current time interval changes
the supremum of integrals by at
most the added time times the uniform pointwise bound.

At fixed scales $J_V(s_0)$ has a positive minimum on the relevant
compact set of initial fiber points. By the exponential formula in
estimate~A, $J_V(s)\ge J_V(s_0)\exp(-\int_{s_0}^s |d_V(r)|\dd r)$
on these paths. The uniform integral bound keeps $J_V$ bounded away
from zero up to any first loss of graph regularity. Graph inversion
therefore controls the first derivatives of the exterior density.

To exclude loss of the projection itself, use the uniform bounds
for the first derivatives of the extended projection and inverse.
The lower Lipschitz bound passes to the limit. For a fixed target,
the displacement bound keeps all its preimages bounded, so a
convergent subsequence yields a preimage at the limiting time.
The flow equations and inverse derivative bound give a nonsingular
differential there. The projection remains a diffeomorphism and
the graphs determine the transported densities. With the compact
density and field bounds, Lemma~\ref{local} gives continuation
through $s_e$.

To compare the paths, take $I=[s_0,s_e]$ and use \eqref{opt:imp}
on the boxes about the reference paths. In $\lambda$ coordinates
the reference vector $a^0$
and its perturbation $\delta a$ satisfy, for $r\ge2$,
\[
 |D_\lambda^r a^0|\le\cP\mu^{1-r},\qquad
 |D_\lambda^r\delta a|\le\cP\eps^{-r}|W|_{*,r}.
\]
Let $D_{*,0}$ act on the initial variables at $s_0$ in $D_*$ units.
The first variations in estimate~A give $O(\cP\eps)$ for one scaled derivative
of either path. At higher orders, keep the first derivative of the
vector field in the propagator. Each term with $r\ge2$ factors of
lower positive order then costs at most
$\cP\eps(\eps/\mu)^{r-1}$ for $a^0$ and $\cP |W|_{*,r}$ for $\delta a$.
Since $\eps/\mu\le1$ and $\mathfrak B_j(I)\le\eps\ell^{2/5}$,
induction gives the same $O(\cP\eps)$ bound through order $j$.

For paths starting together at $s_0$, variation of constants first
bounds the displacement by $\cP\mathfrak B_j(I)$. In the differentiated
difference equation use the reference propagator. A difference of
products of $r$ path derivatives leaves $r-1$ factors of size
$O(\cP\eps)$ multiplying a lower order difference when $r\ge2$.
A difference of the coefficients $D_\lambda^r a^0$ costs at most
$\cP\mu^{-r}$ times the displacement and multiplies $r$ such factors.
The perturbation terms, including the first derivative term, cost
at most $\cP\mathfrak B_j(I)$ after integration along the path. Thus
\[
 \max_{0\le k\le j}\sup_{s\in I}
 |D_{*,0}^k(\Phi_{s,s_0}-\Phi^0_{s,s_0})|
 \le\cP\mathfrak B_j(I)
 \le\cP\gamma(\eps+\mu\sqrt\ell).
\]
This gives \eqref{opt:map} by \eqref{order:key}. In the band
$|w_{0,2}-1|\le4S^{-2}$ the same argument works with
$(\eps\partial_\theta,\partial_\xi,\eps\partial_{w_0})$ at $S$.
Indeed \eqref{graph:thin} and $\tau e^{-S}=\eps$ give the initial
$O(\cP\eps)$ bounds for positive variations, and the two paths
coincide up to $s_0$. No positive lower bound on the density is needed.
The comparison includes the unmodified exterior paths in
Proposition~\ref{graph:aux}(b) and the stated unoccupied paths.
\end{proof}

\subsection{The transverse current along a light ray}\label{sec:output}
We have estimated the field along particle paths. To find the wave
the particles emit, we now integrate the transverse current along
a fixed light ray.

We work in the planar region where $\zeta=1$.
By Proposition~\ref{reduction}(a), $\int l_b\dd w_3=1$ and
$\int w_3l_b\dd w_3=0$ at each spatial point. A cutoff in the
active labels is independent of $w_3$ and hence commutes with
this integration. No spatial integration enters the current. Write
$G$ for the density in $(Q,U,w_2)$. The fields satisfy \eqref{planar}.
For both choices of charges, integrate $w_2$ against the representative
density in physical velocity coordinates to obtain $j_2$. For the
pair we have $j_1=E_1=0$. Choose the controls separately in the
two cases.

On a right-going ray $Q$ is constant. The change in the slope of $R$
is therefore determined by the $Q$ derivative of the time integral
of the current. The singular contribution comes from labels whose
turning heights are close to the height of the central path.
We prescribe the height coefficients before estimating the
measure of those labels. In \eqref{out:small}, retain polynomial
factors until after taking all powers depending on $p$.

Use Proposition~\ref{opt:thm} with $j=4$. At $S$ use labels
$z=(\theta,\eta)$ with $1+\theta=Q(S)$ and $1+\eta=w_2(S)$.
For $\xi=0$ let $q(s,z)$ be the auxiliary position, with turning
time $S+T_c(z)$ and height $H_c(z)$, and set $q_*=H_c(0)$.
Impose \eqref{one:jet} on the nonconstant coefficients through
degree $k$ in vacuum first. The vacuum coefficients determine
the choice of density below. Once the density is fixed, the
control for the comparison field restores the prescribed height
coefficients. In the first calculation take $Z=0$ at fixed
$b_0,c,H,\omega$ and use
\begin{equation}\label{out:coeff}
 A_v=-q_{ ss,v },\quad w_v=w_{ 2,v },\quad
 \mathfrak l_v=e^S V_{ \varsigma,v }(S,1,1,0),\quad
 \zeta_v=\mathfrak l_v\,\partial_{ U(S) }Q_v .
\end{equation}
Evaluate the path quantities at the vacuum central turn, with the
variation in $U(S)$ taken at fixed $Q(S),w_2(S)$. The arguments of
$V_\varsigma$ are $s,Q,w_2,\varsigma$. For the second adjustment use
the field of Proposition~\ref{graph:aux}.

\begin{lemma}[Adjustment of the height]\label{out:height}
For sufficiently accurate regular data both choices of
$\varrho$ exist, are locally unique and vary continuously with
the data. At fixed order the four quantities in \eqref{out:coeff}
are bounded above and away from zero in modulus, $A_v,w_v>0$,
and their auxiliary values differ by $O(\gamma\cP)$. We may require
\begin{equation}\label{axis:center}
                    |q_*-q_c|\le S^{ -10 }.
\end{equation}
On a fixed neighborhood of the turn,
\begin{align}
 H_c(z)&=q_*-\theta^k-\eta^k+O(|z|^{ k+1 }),&
  -z\cdot\nabla H_c(z)&\asymp |z|^k,\nonumber\\
 q_*-H_c(z)&\asymp |z|^k,&
                -q_{ ss }&\asymp1.                               \label{out:jet}
\end{align}
As in Proposition~\ref{graph:prep}(b), all bounds on the
normalized width and its inverse are restricted to compact
$Q(S)$ intervals and the band
\begin{equation}\label{out:strip}
                         |\eta|\le4S^{ -2 }.
\end{equation}
\end{lemma}

\begin{proof}[Proof\VMproofmark{Lemma}{out:height}]
At the limiting turn $q_{ ss }=-1$, so $q_s=0$ determines the time on
a common neighborhood of the central labels. For each motion, map
the control to the nonconstant Taylor coefficients of the corresponding
height. By Proposition~\ref{graph:aux}(c) both maps are within
$O(S^{ -12 })$ in $C^1$ of the map in Proposition~\ref{sym:atlas}(b).
The invertible differential gives locally unique controls of size
$O(S^{ -12 })$ by the inverse function theorem, continuous in the data.
The constant term changes by $O(S^{ -12 })$, yielding
\eqref{axis:center}. Taylor's formula through degree $k$, using the
next derivative in the remainder, gives \eqref{out:jet}.

At the same control the coefficient maps and turning times differ
by $O(\gamma\cP)$. Uniform Lipschitz bounds for the local inverses
give the same error for the selected controls and their times.
For the widths use the logarithm estimates in
Proposition~\ref{graph:prep}(a) and \eqref{graph:thin}. For $\zeta_v$,
differentiate the position with respect to the initial speed.
At the turn $q_s=0$, so this gives the derivative of the height
in $d$. The lower bound in modulus follows from \eqref{one:jet}. The other two coefficients
tend to one. Proposition~\ref{graph:prep} puts the support strictly
inside \eqref{out:strip}.
\end{proof}

At fixed $Q$ measure the compact part by $\dd s\dd U\dd w_2$ over
$s_0\le s\le s_b$. Smooth partitions in time and transported
labels are allowed.

\begin{lemma}[Time and velocity measure]\label{out:measure}
For $s_0\le s\le s_b$ and all $Q$,
\begin{equation}\label{out:cover}
  \int\one_{ \supp G_c(s) }(Q,U,w_2)\dd U\dd w_2
     \le \Pbd(S)\int\one_{ \{|q(s,z)-Q|\le \Pbd(S)\eps\} }\dd z .
\end{equation}
Use the compact labels in \eqref{out:strip}. For $Q$ near $q_*$
the time and velocity measure is at most $\Pbd(S)\eps^\alpha$,
and at most $\Pbd(S)\eps$ off a fixed smaller neighborhood of the
event in $(s-S,z)$. Both estimates hold on subintervals.
On the central chart the first bound applies whenever the height
loss $b=q_*-H_c$ has label density at most $\Pbd(S)b^{ 2/k-1 }$
and the turn has uniformly negative acceleration.
\end{lemma}

\begin{proof}[Proof\VMproofmark{Lemma}{out:measure}]
At fixed $s,Q,w_2$, cover the contributing $\theta$ by intervals
of length $\eps$. Each interval contributes at most $\Pbd(S)\eps$ in
$U$ and lies in the enlarged band. This follows from the error
$\eps\ell^{ 1/4 }$ in \eqref{opt:map}, the width $\Pbd(S)\eps$ at $S$
from \eqref{graph:thin}, and the polynomial reference derivative
bounds. At fixed $s,\theta$ change the current test velocity
$w_2$ to $1+\eta=w_2(S)$. The Jacobian is $1+O(\omega\cP)$ by
the proof of Proposition~\ref{graph:aux}(b). This gives \eqref{out:cover}
without replacing $w_2$ by its initial value inside a band of
width $\Pbd(S)\eps$. For restricted labels enlarge their set by the
same errors as in the covering argument.

Write $z=(\theta,\eta)=(Q(S)-1,w_2(S)-1)=r e$ with $e\in\Sph^1$.
These two labels remain available for $(d_x,d_v)=(1,2)$.
For $b=q_*-H_c(re)$, \eqref{out:jet} gives $b\asymp r^k$ and
$\partial_r b\asymp r^{k-1}$. Thus $r\dd r\le Cb^{2/k-1}\dd b$
uniformly in the angle, also on restricting to \eqref{out:strip}.
At height $H_c$, changing variables from time to
position on either side of the turn costs at most
$C(H_c-x)^{ -1/2 }$. The two changes of variables bound the density
at $x<q_*$ by
\[
 C\int_0^{ q_*-x } b^{ 2/k-1 }(q_*-x-b)^{ -1/2 }\dd b
                     =C_k(q_*-x)^{ \alpha-1 }.
\]
Integration over a band of length $\Pbd(S)\eps$ proves the first bound,
also under the stated height-density hypothesis.

Up to $S+D$, the labels off the central chart either stay away from
the band or satisfy $q_\theta\ge c>0$ wherever they approach it, by
Propositions~\ref{sym:atlas}(c), \ref{graph:aux}(c) and \eqref{axis:center}.
At $S+D$ the labels $\theta\le\theta_m$ are separated from the band
by a fixed gap. Their displacement during the pulse is
$O(S^4d_p)=O(S^{-8})$. For $\theta\ge\theta_m$ differentiate
\eqref{one:paths} along the auxiliary path at fixed $\eta$.
Since $w_{2,\theta}(S)=0$, the variation bounds of
Proposition~\ref{graph:aux} give $w_{2,\theta}=O(\omega\cP)$. Thus
\[
  \int_{\rm pulse}|g\,w_{2,\theta}|\dd s
       \le C S^4\omega\cP=o(1).
\]
Also $\omega\|g'\|_\infty=o(1)$, so $U_\theta$ stays bounded and
$q_\theta$ retains its positive lower bound on this branch.
Integrate in $\theta$ on the patches where $q_\theta\ge c>0$ and
in $s$ during the wait, when $|q_s|\asymp S^4$. A finite cover gives
the remaining bound $\Pbd(S)\eps$.
\end{proof}

\subsection{Dependence on the highest derivative of the incident wave}
In the iteration we need a bound on the contribution of the
highest incident derivative to the next wave. Keep
$T_m=1+\|b_0\|_{ C^m(|Q|\le S^8) }$ explicit and allow the
prescribed lower norms in the constants. At fixed $Q$, let
$\mathcal I$ be half the time integral of the transverse current,
and write the compact part separately,
\[
 I_c(Q)=\int_{ s_0 }^{ s_b }\!\int w_2G_c(s,Q,U,w_2)\dd U\dd w_2\dd s,\quad
 \mathcal I(Q)=\tfrac12\int_0^{ s_b }J_2(s,Q)\dd s,\quad
 \mathcal I_{ \rm reg }=\mathcal I-\tfrac12 I_c.
\]
The outgoing wave is $R=c+\cA(b_0-\gamma\mathcal I)$. Its
increment from $q_*$ to $q_*+\eps X$, divided by $\cA\eps\GG$,
defines $b_{ \rm new }(X)$. For the actual motion $M=(Q,U,w_2)$
with labels $(\theta,\xi,\eta)$ at $S$, use the derivatives
$\widehat D=(\eps\partial_\theta,\partial_\xi,\eps\partial_\eta)$.

\begin{lemma}[Dependence on the highest derivative]\label{out:top}
Retain the regular hypotheses of Proposition~\ref{opt:thm} at $j=4$
and of Lemma~\ref{out:height}. For each $p$ keep the energy order
fixed ($m_i=p_i^4$ in \eqref{scales:rules}). Here $m\ge2$ denotes
the order of differentiation of $b_{\rm new}$. Take the scales
sufficiently large for this order. Assume polynomial bounds on
$T_{m-1}$ and on the initial distribution \eqref{one:born} through
order $m$ in $(Q,y,\xi,w)$. All polynomial factors below
are independent of the size of $T_m$ beyond the prescribed
bounds. On polynomial $X$ intervals,
\begin{equation}\label{out:recur}
  1+\|b_{ \rm new }\|_{ C^m }
       \le \Pbd_m(S)\big(1+\tau^{ m-1 } T_m\big).
\end{equation}
Through $s_0$ the $C^m$ norms of $(V,\Psi)$ in $(Q,w_2,\xi)$
and of $Z/\gamma$ in $Q$ are bounded by $\Pbd_m(S)(1+T_m)$.
On $[s_0,s_b]$ set
\[
 \begin{aligned}
  X_m&=\sup\eps^m|D^m_{Q,U,w_2}G_c|,\\
  B_m&=\sup\eps^{m-1}|D^m_{Q,w_2,\xi}(V,\Psi)|,\\
  Y_m&=\sup_\Gamma\int_\Gamma\eps^{m-1}|\partial_Q^m Z|\dd s.
 \end{aligned}
\]
The first two suprema are taken in phase space and on the exterior
graphs, respectively. In the third, $\Gamma$ ranges over paths of
both parts, including those in the enlarged charts. Then
\begin{equation}\label{out:xy}
 X_m+B_m\le \Pbd_m(S)\{1+\tau^{ m-1 }T_m+Y_m\}.
\end{equation}
\begin{equation}\label{out:y}
       Y_m\le \Pbd_m(S)
       \{\gamma\eps^{ m-1 }(1+T_m)+\gamma X_m
                                      +\gamma(1+B_m)\}.
\end{equation}
If $T_m$ too is polynomially bounded, the following hold.
\begin{enumerate}
\item On compact charts in \eqref{out:strip}, $|\xi|\le2\Xi+1$,
$\eps^{ -1 }|\widehat D M|\le \Pbd_m(S)$ and
$\eps^{ -1 }|\widehat D^a M|\le \Pbd_m(S)(\gamma+\tau+\eps)$
for $2\le a\le m$.
\item For $0\le a\le m$, $\eps^a|D^a G_c|\le \Pbd_m(S)$ after
$s_0$, also with a transported cutoff having polynomially
bounded scaled derivatives at $S$.
\item For $1\le a\le m$ the $a$th $Q$ derivatives of regular
moments, including exterior moments after $s_0$, and of
$\mathcal I_{ \rm reg }$ are bounded by $\Pbd_m(S)\eps^{ 1-a }$.
\end{enumerate}
\end{lemma}

\begin{proof}[Proof\VMproofmark{Lemma}{out:top}]
We induct on the output order with the energy order in
Proposition~\ref{opt:thm} fixed. The input bounds are polynomial
through order $m-1$. At order $m$ we track the coefficient
of $T_m$ through the graph inversion, transport, and outgoing
current estimate.

\proofstep{Dependence on the highest derivative up to $s_0$}
Adjoin $\xi$ as a constant coordinate. For derivatives of order $m$ with $i$
longitudinal indices, the diagonal coefficient in \eqref{graph:evolution}
is $d_V+iV_Q$ for the speed and $iV_Q$ for a transported value.
On $[0,S]$ both coefficients are bounded below by $-O(\omega^2\Pbd(S))$. On
$[S,s_0]$ their absolute integrals are bounded by Propositions~\ref{graph:prep}
and \ref{graph:aux}. In fact $V_Q$ stays positive until $S$ by comparison
with $\partial_Q v_*$.

When all $m$ derivatives fall on the drift, the speed equation
contains $d_V D^mV$ up to terms from the field, incident data and
lower derivatives. In the equation for a transported value this
term is a known multiple of $D^mV$ after we estimate the speed.
The remaining top terms place one derivative on the drift.
By planar reduction each such off-diagonal term either replaces
a nonlongitudinal index by a $Q$ index or has coefficient
$O(\omega \Pbd(S))$. If $V_i^\sharp$ is the speed supremum at fixed $i$
and $Z_m$ the order $m$ field supremum, then
\[
 V_i^\sharp\le \Pbd_m(S)\Big(1+T_m+Z_m+\sum_{ l>i }V_l^\sharp+\omega\sum_l V_l^\sharp\Big).
\]
Substitute in decreasing order of $i$ and absorb the resulting
polynomial times $\omega$ on the last sum. Use the same order
for the transported values. Since $m\ge2$, each product has at
most one factor of order $m$.

In the moment
$-\int p(V,w)\Psi\partial_\xi\partial_Q^m V\dd\xi\dd w$,
integrate $\partial_\xi$ by parts as in \eqref{graph:ibp}.
This places just one derivative on the other factors.
Integrate \eqref{planar} along the rays with initial data
from \eqref{one:gauss} to obtain
$Z_m\le\gamma \Pbd_m(S)(1+T_m+Z_m)$. Absorb the last term
to get the two regular estimates.

At fixed field the same argument controls the derivatives of
$V$ and of the initial base coordinates in $(Q,w_2,\varsigma)$.
The initial speed is affine in $\varsigma$. Apply $m-1$
derivatives to $\cT_V\log(-V_\varsigma)=-d_V$. Its right-hand
side involves at most $m$ derivatives of $V$, linearly at
order $m$. The triangular estimate gives
\begin{equation*}\tag{\theequation a}\label{out:log}
 \big|D_{ Q,w_2,\varsigma }^{ m-1 }\log(-V_\varsigma)\big|
                       \le \Pbd_m(S)(1+T_m).
\end{equation*}
For inversion at $S$, put $\mathcal D=\eps D_{ Q,U,w_2 }$ and
differentiate $V(S,Q,w_2,\tau\xi)=U$ on \eqref{out:strip}.
The lower bound $|V_\xi|\ge c\eps$ in \eqref{graph:thin}
gives $|\mathcal D\xi|\le \Pbd(S)$. Isolate
$V_\xi\mathcal D^m\xi$ in the order $m$ equation. The
remaining terms use inverse derivatives through order $m-1$.

Consider an outer derivative of $V$ of order $a\le m$ with
$r$ indices in $\varsigma$. When $r\ge1$, write the first
such derivative as $V_\varsigma=-\exp(\log(-V_\varsigma))$.
The remaining derivatives give products of logarithmic
derivatives times $V_\varsigma$, whose size is $e^{ -S }$ up to
a polynomial by \eqref{graph:thin}. By \eqref{out:log},
$T_m$ occurs only in one factor of order $m-1$ when $a=m$.
Division by $V_\xi$ leaves the weights
\[
 \eps^{ a-1 }\quad(r=0),\qquad
 \eps^{ a-r }\tau^r e^{ -S }/\eps=\eps^{ a-r }\tau^{ r-1 }
             \le\tau^{ a-1 }\quad(r\ge1).
\]
Since $\eps\le\tau$, either weight at $a=m$ is at most $\tau^{ m-1 }$.
All lower inverse derivatives have polynomial bounds. Hence
$|\mathcal D^m\xi|\le \Pbd_m(S)(1+\tau^{ m-1 }T_m)$. In the initial coordinates
composed with this inverse, the top outer derivatives carry $\eps^{ m-r }\tau^r$,
and $\mathcal D^m\xi$ occurs only against a first outer derivative.
For $h$ we use the assumed bounds on $\partial_\xi^a h$ for $0\le a\le m$.
This gives the same estimate for the scaled density with its compact cutoff.
In transport to $s_0$ the highest flow coefficient carries $\eps^{ m-1 }$, so
$\eps^m\|D^mG_c(s_0)\|_\infty\le \Pbd_m(S)(1+\tau^{ m-1 }T_m)$. On the exterior graphs
multiply the regular estimate by $\eps^{ m-1 }$.

\proofstep{Propagation of the bound through the turn}
The planar first propagators have polynomial bounds since the return
coefficient in \eqref{one:paths} is small and the longitudinal coefficient
has bounded integral. The bound $\Pbd(S)$ persists under perturbation.
Indeed \eqref{opt:imp} bounds the integral of $|\partial_QW|$ by $\ell^{ 2/5 }$,
while \eqref{opt:ext} bounds the change in the first graph derivatives by
$\ell^{ 1/4 }$. Both errors are still small after multiplication by the reference
polynomials. Together with \eqref{graph:thin} this bounds $X_1,B_1,Y_1$ by
polynomials. By \eqref{opt:map} the bounds extend to the unoccupied paths
in \eqref{out:strip}.

For \eqref{out:xy}, commute $m$ derivatives with transport.
The first propagators account for the drift derivative acting
on each of the $m$ slots. A field derivative of order $m$
multiplies a gradient bounded by $\Pbd(S)/\eps$ in the compact
part and by $\Pbd(S)$ on the graphs. After weighting, each term
costs at most $\Pbd_m(S)Y_m$. Estimate the top graph speed first
with the bounded integrating factor for $d_V$, then the
transported scalar. For $2\le r<m$, the terms with $r$ field
derivatives and $m+1-r$ derivatives on the unknown have
the respective weights
\[
 \eps^m\eps^{ 1-r }\eps^{ -(m+1-r) }=1,\qquad
 \eps^{ m-1 }\eps^{ 1-r }\eps^{ 1-(m+1-r) }=1 .
\]
Integrate the field factor first using $Y_r$ and take the supremum of the other
factor. In a coefficient affine in graph speed, putting $b\ge1$ derivatives
on that speed costs $\eps^{ 1-b }$ while reducing the remaining order by $b$.
The split product thus gains a factor $\eps$. Use $Y_1$ for one field
derivative and the uniform field bound for none. The incident term costs
$\Pbd_m(S)\eps^{ m-1 }(1+T_m)$ at top order. This proves \eqref{out:xy}.
In the exterior moments move the last $\xi$ derivative by \eqref{graph:ibp}
if necessary. Two or more differentiated factors of total order $m+1$ cost
at most $\eps^{ 1-m }$ times polynomial factors, with at most one of order $m$.
Thus $\eps^{ m-1 }$ times the order $m$ moment is bounded by $\Pbd_m(S)(1+B_m)$.

Integrating \eqref{planar} along the rays gives the first and last terms
of \eqref{out:y} from the initial data and the exterior current. For the
compact current on the right-going ray, write $\bar Q(s)$ for
the reference path of the observer $Q(s)$. Then
\[
 \begin{aligned}
 \int_{ s_0\le r\le s\le s_b }\int
    \one_{ \supp G_c(r) }(Q(s),U,w_2)\dd U\dd w_2\dd r\dd s
 &\le \Pbd(S)\int\one_{ \{|q(r,z)-\bar Q(s)|\le \Pbd(S)\eps\} }\dd z\dd r\dd s\\
 &\le \Pbd_1(S)\eps .
 \end{aligned}
\]
For the first inequality use \eqref{out:cover} with the
path comparison \eqref{opt:map}. Its final bound in
\eqref{opt:map} is smaller than $\eps$, so after replacing
both paths by their reference paths the band still has
width at most $\Pbd(S)\eps$. At fixed $z$, the mixed
$r,s$ derivative of $q(r,z)-\bar Q(s)$ is zero. Enlarge the
time triangle to a product, splitting each time interval at $s_+$.
On the pieces with a post-pulse time, integrate in that variable
using the speed bound $\gtrsim S^4$. On the preceding product use
Lemma~\ref{cone:double} with Proposition~\ref{graph:aux}(b).
The logarithmic loss is polynomial since $|\log\eps|=S+12L$.
Both integrations here are in time.
For $\bar Q(s)+c(s-r)/\omega$, $c=1,2$, fix $s,z$ instead.
The $r$ derivative of the difference has lower bound
$c/\omega-|q_r|\ge1/(2\omega)$. Its time in the band
is at most $\Pbd(S)\omega\eps$.

The two time integrations thus supply the factor $\eps$
needed to cancel $\eps^{ m-1 }\eps^{ -m }$ on $X_m$ in the bound
for $Y_m$. This proves \eqref{out:y}. Substitute in
\eqref{out:xy}, absorb $\gamma \Pbd_m(S)(X_m+B_m)$ and use
$\eps\le\tau$. Then return to the field estimate to obtain
\[
  X_m+B_m+\gamma^{ -1 }Y_m\le \Pbd_m(S)(1+\tau^{ m-1 }T_m).
\]
This supplies the next induction step for polynomial $T_m$.

On the outgoing ray $q_*+\eps X$ the observation point is fixed.
The time integral in Lemma~\ref{out:measure} gives $\Pbd_m(S)\eps^\alpha$.
Each $X$ derivative contributes $\eps\partial_Q$. Absorbing the factor
$1/2$ in $\Pbd_m$, we bound the normalized compact term of order $m$ by
\[
 \Pbd_m(S)\frac{\gamma\eps^m}{\eps\GG}
             \eps^{ \alpha-m }X_m=2\Pbd_m(S)X_m.
\]
The regular terms give at most $\Pbd_m(S)\gamma(\eps^{ m-1 }(1+T_m)+1+B_m)/\GG$
and the incident term at most $\eps^{ m-1 }T_m/\GG$. At lower orders we use
the corresponding estimates, starting with $X_1,B_1$ for the first derivative
and using $b_{ \rm new }(0)=0$ for the value. This proves \eqref{out:recur}.
The proof for transported cutoffs is unchanged, giving (b), while the
integrated regular estimates give (c).

To verify (a), divide the higher initial variations by $\eps$.
The resulting quantities are bounded by $\Pbd_m(S)(\tau+\eps)$ by \eqref{out:log}.
In the variational equations we then have $Y_r\le\gamma \Pbd_m(S)$ for
$2\le r\le m$ and a factor $\eps^{ r-1 }$ on the regular coefficients.
Induction using the first propagator bound proves (a).
\end{proof}

\subsection{The leading term of the current integral}
Changing from time to position at a nondegenerate turn gives an inverse
square root. Integration over the two labels at the flat maximum
produces the Abel kernel $\Psi_k$. The remaining label gives convolution
with the density across the velocity layer.

Write $(u)_+^\lambda=u^\lambda$ for $u>0$ and zero otherwise.
With $a_k=\Psi_k(-1)>0$, dilation gives
\begin{equation}\label{out:kernel}
 \begin{aligned}
  \Psi_k(x)&=\int_{ \R^2 }(-Z_1^k-Z_2^k-x)_+^{ -1/2 }\dd Z
                  =a_k(-x)_+^{ \alpha-1 },\\
  C_v&=(2/A_v)^{ 1/2 }|\mathfrak l_v|w_v/|\zeta_v|.
 \end{aligned}
\end{equation}
Let $F_*$ denote the value of the density $G$ at $S$ in the above labels,
multiplied by a cutoff in time and labels on the central chart. Put
\[
 \mathsf M=(M_\theta,\eps^{ -1 }M_\xi,M_\eta),\quad
 \mathfrak l=e^S V_\varsigma(S,1+\theta,1+\eta,\tau\xi),\quad
 \cV=(\mathsf M^{ -1 }e_1)\cdot\widehat D.
\]

\begin{lemma}[A velocity section through the turn]\label{out:section}
On a sufficiently small central chart in \eqref{out:strip},
$|\xi|\le2\Xi+1$, $\det\mathsf M=\mathfrak l$ and
$|Q_\xi|/\eps\ge c>0$. The contribution of $F_*$ to the $j$th
$X$ derivative of $\eps^{ -\alpha }I_c(q_*+\eps X)$ is
\begin{equation}\label{out:co}
  \eps^{ -\alpha }\int
   \left.\frac{|\mathfrak l|}{|Q_\xi|/\eps}\,
             \cV^j(w_2F_*)\right|_{ Q=q_*+\eps X }
                                   \dd s\dd\theta\dd\eta ,
\end{equation}
interpreted as zero in the absence of a root in $\xi$.
For polynomially bounded $X$, contributing labels satisfy
$|z|\le \Pbd(S)\eps^{ 1/k }$, $|s-S-T_c(z)|\le \Pbd(S)\sqrt\eps$.
With $z=\eps^{ 1/k }Z$, $s=S+T_c(z)+\sqrt\eps\,r$,
\begin{equation}\label{out:model}
 \begin{aligned}
  (Q-q_*)/\eps &=-Z_1^k-Z_2^k-A_v r^2/2+\zeta_v\xi+o_{ \rm p }(1),\\
  Q_\xi/\eps &=\zeta_v+o_{ \rm p }(1),\quad
  \mathfrak l=\mathfrak l_v+o_{ \rm p }(1),\quad w_2=w_v+o_{ \rm p }(1).
 \end{aligned}
\end{equation}
We also have $(\mathsf M^{ -1 }e_1)_2=\zeta_v^{ -1 }+o_{ \rm p }(1)$.
On polynomial boxes in $Z,r,\xi$ in the chart, $o_{ \rm p }(1)$
denotes an error of at most $\eps^{ 3/(4k) }$, smaller than every
prescribed inverse power of $S$ at fixed order.
\end{lemma}

\begin{proof}[Proof\VMproofmark{Lemma}{out:section}]
At $S$ the map from $(\theta,\xi,\eta)$ to $(Q,U,w_2)$ is
\[
 (\theta,\xi,\eta)\longmapsto
 \big(1+\theta,V(S,1+\theta,1+\eta,\tau\xi),1+\eta\big).
\]
By \eqref{one:paths} the planar flow has divergence
$\partial_Q U+\partial_U F+\partial_{w_2}(F_\perp)_2=0$.
It preserves the signed Jacobian. Dividing the middle column of
$DM$ by $\eps=\tau e^{-S}$ gives, with $V_\varsigma$ evaluated at
the displayed arguments,
\[
 \det DM=\tau V_\varsigma,\qquad
 \det\mathsf M=\frac{\tau}{\eps}V_\varsigma=e^S V_\varsigma=\mathfrak l.
\]
On an auxiliary path $Q_\xi/\eps$ equals $\mathfrak l$ times the derivative
of position with respect to speed at $S$. Lemma~\ref{out:height},
\eqref{graph:thin} and \eqref{opt:map} thus bound its modulus away from zero
also for the actual paths.

At fixed velocities, $\eps\partial_Q$ becomes $\cV$ in label
coordinates. Apply it to the density before taking the section
at fixed $Q$, so no derivative falls on the section Jacobian.
Since $Q_\xi$ has fixed sign, the root in $\xi$ is unique when
it exists. On this section the change of variables gives
\[
 \dd U\dd w_2
 =\frac{|\det DM|}{|Q_\xi|}\dd\theta\dd\eta
 =\frac{|\mathfrak l|}{|Q_\xi|/\eps}\dd\theta\dd\eta.
\]
Smooth extension by zero near the endpoints gives \eqref{out:co}.

For a contributing label, \eqref{out:jet}, the width estimate
and \eqref{opt:map} give
$c(|z|^k+|s-S-T_c(z)|^2)\le q_*-q(s,z)\le \Pbd(S)\eps$.
Expand about the auxiliary turning time and divide by $\eps$.
The height and time remainders are at most
$\Pbd(S)(\eps^{ 1/k }+\sqrt\eps)$ by Proposition~\ref{graph:aux}(c).
Integrate the scaled speed response in $\xi$ to include the
speed variation. The regular derivative bounds limit the
changes in width and response to
$\Pbd(S)(|z|+\sqrt\eps\,|r|+\tau|\xi|)$.

Replace the central coefficients by \eqref{out:coeff} with
error $O(\gamma\cP)$, keeping the auxiliary center $q_*$.
Passing to the full motion adds $\ell^{ 1/4 }$ after scaling by
\eqref{opt:map}. At the auxiliary center $Q_\theta=Q_\eta=0$,
so the first and third entries of the first row satisfy
the same error bounds. Bound the inverse by a polynomial
using \eqref{graph:thin} and Lemma~\ref{out:top}(a), then
use the first row of $\mathsf M(\mathsf M^{ -1 }e_1)=e_1$.
The combined error is bounded by
$\Pbd(S)(\eps^{ 1/k }+\sqrt\eps+\tau+\gamma\cP+\ell^{ 1/4 }) \le\eps^{ 3/(4k) }$ by
\eqref{out:small} and the choice of thresholds.
\end{proof}

\begin{proposition}[The leading current]\label{out:main}
Let $m\ge1$. Assume polynomial bounds on $T_m$ and
$\|h\|_{ C^{ m+1 } }$, with the regular orders of Lemma~\ref{out:height}.
On every polynomial interval $[-D',D']$,
\begin{equation}\label{out:asympt}
 \left\|\eps^{ -\alpha }I_c(q_*+\eps\,\cdot)
          -C_v\Psi_k*[h(\cdot/\zeta_v)]\right\|_{ C^m([-D',D']) }
                                       \le\eps^{ 1/(2k) } .
\end{equation}
This remains true with a fixed smooth cutoff to the central
chart equal to one near the event.
\end{proposition}

\begin{proof}[Proof\VMproofmark{Proposition}{out:main}]
Take a smooth cutoff to the central chart, equal to one on a smaller chart.
For $0\le j\le m$ the normalized contribution of its complement is at most
$\Pbd_m(S)\eps^{ 1-\alpha }$ by Lemmas~\ref{out:top}(b) and \ref{out:measure}.
In case $m=1$ we use the estimates available at order two.

Substitute \eqref{out:model} in \eqref{out:co}. The Jacobian
$\eps^{ 2/k+1/2 }=\eps^\alpha$ cancels the normalization.
For $|X|\le D'$ both integrands are supported in one polynomial
box in $(Z,r)$. There $F_*=h(\xi)$ because
Proposition~\ref{graph:prep}(b), $|\eta|\le \Pbd(S)\eps^{ 1/k }$
and $S/\sqrt H+\omega\cP=o(S^{ -2 })$ put both arguments
where the initial cutoffs equal one. By Lemma~\ref{out:top}(a)
and \eqref{graph:thin}, the $\widehat D$ derivatives of
$\mathsf M$ and its inverse of orders one through $m-1$
are bounded by $\Pbd_m(S)(\gamma+\tau+\eps)$. Since $\cV w_2=0$,
\[
 \cV^j(w_2 F_*)=w_v\zeta_v^{ -j }h^{ (j) }(\xi)
                             +O(\Pbd_m(S)\eps^{ 3/(4k) }).
\]
Replace the root by
$\xi_0=(X+Z_1^k+Z_2^k+A_vr^2/2)/\zeta_v$, with error
$O(\eps^{ 3/(4k) })$ in the argument. If either root contributes,
the derivative lower bound and the margin around the support
give the other root on the enlarged interval. This replacement
is the step that uses $h^{ (j+1) }$. Replacing the Jacobian by
its limit gives
\[
 \frac{|\mathfrak l_v|w_v}{|\zeta_v|}
      \int_{ \R^2 }\!\int_\R \zeta_v^{ -j }h^{ (j) }(\xi_0)\dd r\dd Z .
\]
On the two half-lines separately change the variable $r$ to
$-Z_1^k-Z_2^k-A_vr^2/2$. By \eqref{out:kernel} the result is the $j$th
derivative of the stated convolution. Including the volume of the box,
the error is at most $\Pbd_m(S)(\eps^{ 3/(4k) }+\eps^{ 1-\alpha })\le\eps^{ 1/(2k) }$.
\end{proof}

\subsection{Abel inversion and positivity of the density}
To produce the profile $B=\pB_{ \rm next }$ for the next group,
invert the limiting current operator for the difference between
the right plateau and $B$. We need a nonnegative density with
enough room for a small signed correction. Put
$q_c'=q_{ c,{\rm next} }$, $D'=S_{ \rm next }^8$ and
$\cL\varphi=C_v\Psi_k*\varphi$. The kernel $\Psi_k$ is
supported on the negative half-line, so use the right fractional
integral $I_+^\nu h(x)=\Gamma(\nu)^{ -1 }\int_0^\infty u^{ \nu-1 }h(x+u)\dd u$
for $\nu>0$. Set $\chi_-(x)=\vartheta_-(x/D')$ with
$0\le\vartheta_-\le1$ fixed and smooth, zero on $(-\infty,-2]$
and one on $[-1,\infty)$. The first approximation is
\begin{equation}\label{sym:phi}
     \varphi_0(x)=\frac{\chi_-(x)}{C_v a_k\Gamma(\alpha)}
                              I_+^{ 1-\alpha } B'(x).
\end{equation}
We shall also need the freedom to add a correction of either sign,
\begin{equation}\label{axis:h}
 \varphi=\varphi_0+\mathfrak h,\qquad h(\xi)=\varphi(\zeta_v\xi),
 \qquad\supp\mathfrak h\subset q_c'+[-2,33/20].
\end{equation}

\begin{lemma}[Positivity of the inverse]\label{out:invert}
The function $\varphi_0$ is nonnegative, supported in
$[-2D',q_c'+7/4]$ and polynomially bounded at each required order.
It satisfies
\[
 0\le\cL\varphi_0(X)\le4+\kappa_{ \rm next }-B(X)\le8
 \qquad (X\in\R),
\]
with $\cL\varphi_0(X)=4+\kappa_{ \rm next }-B(X)$ for $X\ge-D'$.
On $[-8/5,8/5]$ and $q_c'+[-2,33/20]$, $\varphi_0$ has a positive
lower bound depending only on the two fixed orders and controls.
Thus $\|\mathfrak h\|_\infty\le\eps^{ 1/(6k) }$ gives $h\ge0$ and
\begin{equation}\label{out:positive}
              \int_\R h(\xi)\dd\xi\ge c
\end{equation}
with the same dependence.
\end{lemma}

\begin{proof}[Proof\VMproofmark{Lemma}{out:invert}]
Subtracting the value at the lower endpoint and integrating
by parts gives
\[
 I_+^{ 1-\alpha }B'(x)=\frac{\alpha}{\Gamma(1-\alpha)}
    \int_0^\infty(B(x+u)-B(x))u^{ -1-\alpha }\dd u .
\]
Both boundary terms vanish since $0<\alpha<1$. Condition
\eqref{sym:march} for the next profile includes the present
$\alpha$, even when the next order is $p+1$. Thus
$I_+^{ 1-\alpha }B'\ge0$ everywhere. The left cutoff and
constant right tail give the support assertion. Differentiate
under the integral against $B'$ for the derivative bounds.
Using $0\le\chi_-\le1$, \eqref{out:kernel} and \eqref{sym:phi}
gives
\[
 \begin{aligned}
 0\le\cL\varphi_0(X)
    &=I_+^\alpha[\chi_- I_+^{ 1-\alpha }B'](X)\\
    &\le I_+^\alpha I_+^{ 1-\alpha }B'(X)
     =\int_X^\infty B'(x)\dd x=4+\kappa_{ \rm next }-B(X).
 \end{aligned}
\]
The change in order of integration is justified by evaluating the beta
integral first with $|B'|$ in place of $B'$, since $B'$ has compact support.
For $X\ge-D'$ the cutoff is identically one at all points of integration.
The last bound follows from $B\ge-3$ and $\kappa_{ \rm next }<1/100$ in
Proposition~\ref{sym:atlas}(a).

On $q_c'+[-2,33/20]$ each difference $B(x+u)-B(x)$ is nonnegative. The last
rise of the profile gives a strictly positive contribution since $33/20<7/4$.
For $|x|\le8/5$ the same sign follows from linearity on the central interval
and the lower bound $B\ge7/4$ farther to the right. Here the difference is
exactly $u$ for $0<u<1/4$. These lower bounds, together with the coefficient
bounds of Lemma~\ref{out:height}, persist under the indicated small correction
and give \eqref{out:positive}.
\end{proof}

Increase $\Xi$ by a polynomial amount to contain the supports
in $|\xi|\le\Xi$. Compute the vacuum coefficients to determine
$h$, then use that density to choose the auxiliary control
of Lemma~\ref{out:height}. Use the same control up to the
transverse edge whenever a spatial cutoff is present. Put
\begin{equation}\label{sym:advance}
       q_A=q_*+\eps(q_{ c,{\rm next} }+3).
\end{equation}

\begin{proposition}[The current ahead of the turn]\label{sym:regular}
On the central chart the support of the particle distribution satisfies
\begin{equation}\label{sym:gap}
                 Q\le q_*+\eps(q_{ c,{\rm next} }+2).
\end{equation}
The integrated current $\mathcal I$ vanishes for $Q\ge S^4$. On
$[q_A,\infty)$ it admits a smooth extension
$\mathcal E_{ q_A }\mathcal I$ supported in $[q_c-1,S^4]$.
The extension is linear in $\mathcal I$, bounded in each $C^m$
uniformly in $q_A$, and continuous under smooth variation of
the data and endpoint. Under the assumptions of Lemma~\ref{out:top}, for $m\ge2$,
\begin{equation}\label{sym:half}
 \|\mathcal I\|_{ C^m([q_A,\infty)) }
   +\|\mathcal E_{ q_A }\mathcal I\|_{ C^m(\R) }
                      \le \Pbd_m(S)(1+T_m).
\end{equation}
Orders zero and one have polynomial bounds. If $T_{ m+1 }$ and the
$C^{ m+1 }$ norm of the initial distribution in the coordinates of
Lemma~\ref{out:top} are polynomially bounded, the right hand side can
be replaced by $\tau \Pbd_m(S)$.
\end{proposition}

\begin{proof}[Proof\VMproofmark{Proposition}{sym:regular}]
We first isolate the outer branch and then use its graph to estimate
and extend the integrated current.

\proofstep{Separation of the central support}
A point of the central support violating \eqref{sym:gap}
must lie within $\Pbd(S)\eps$ of $q_*$ by maximality of the
central height, \eqref{graph:thin} and \eqref{opt:map}.
At such a point Lemma~\ref{out:section} gives
$(Q-q_*)/\eps\le\zeta_v\xi+o(1)\le q_c'+7/4+o(1)$,
where the last bound follows from Lemma~\ref{out:invert}
and \eqref{axis:h}. This proves the separation, which
extends by continuity to the closed support.

Keep $\xi$ fixed. Before the pulse, on bounded sets of labels, the projection
onto $Q,w_2$ is close in $C^1$ in the variables $\theta,\eta$ to the prescribed
projection for $d=0$. Indeed, use Proposition~\ref{graph:aux}(c) and divide
the first scaled variations in \eqref{opt:map} by $\eps$.
For $A=Q,U$ denote the derivative at fixed current $w_2$ by
\[
 \widehat\partial_\theta A
   = A_\theta-A_\eta (w_2)_\theta/(w_2)_\eta .
\]
Since the velocity map is close to the identity in $C^1$,
$(w_2)_\eta=1+o(1)$ and the correction is $o(1)$.

For large labels follow the unmodified test paths up to $|1+\theta|\le S^5$.
The initial speeds are $O(S^{ 5/2 })$. On the constant tails the initial slope is
nonnegative up to $o(1)$, the coefficients $\partial_Q b_0$ and $\omega g'$ are
small and $\int|\partial_QW|\dd s\le\ell^{ 2/5 }$. Thus $Q_\theta\ge1-o(1)$
before the pulse. By \eqref{one:paths} the transverse $\theta$-variation
is $O(\omega\cP)$ and remains small even after multiplication by the time
integral of the pulse coefficient, of size $O(I)$. Since $U_\theta$ is
bounded, the pulse and the wait change $Q_\theta$ by only $o(1)$.
For clarity, on both the bounded and tail charts the velocity
variation follows by differentiating the second velocity equation
in \eqref{one:paths}. The constant term has zero derivative,
the remaining terms have a factor $\omega$, and the integral
of $|\partial_Q W|$ is controlled by \eqref{opt:imp} and
\eqref{opt:map}. Thus $(w_2)_\theta,(w_2)_\eta-1=O(\omega\cP)$
through the wait. Since $(Q,U)_\eta$ is polynomially bounded,
the same conclusions hold at fixed current $w_2$, also on the
specified unoccupied paths.

We now choose the moving boundary.
For $\lambda=s-S\in[S_f,D]$ take
\begin{equation*}\tag{\theequation a}\label{sym:domain}
         Q\ge b(\lambda)+q_A-q_c .
\end{equation*}
For each $\xi$ only the outer graph can carry particles here.
Proposition~\ref{sym:atlas}(c) excludes lower labels off the central chart.
On the chart use \eqref{sym:gap} for $\lambda\in(s_h,D)$.
The shift $q_A-q_c=o(1)$ preserves both the positive lower bound on
$Q_\theta$ along the outer branch and the strict inequality at a crossing.

From $D$ onwards fix the boundary at $q_A$. The lower labels are
already a fixed distance away, move by only $o(1)$ during the pulse
and have negative speed afterwards. A path reaching the boundary during
the pulse must start at $Q(S+D)=q_A+o(1)$ with strictly negative speed.
Since $g_f=-5$ and the pulse is nonpositive, the upper bound on $b_0$ and
\eqref{opt:sup} keep the acceleration negative. After the pulse all
relevant longitudinal velocities are negative. The field cannot enter across
the nondecreasing boundary either, since the normalized Maxwell speeds are
$0,-1/\omega,-2/\omega$.

\proofstep{Estimates for the outer branch}
Starting at $S$, move the right graph boundary from $S^5/2$
to the left at speed $CS^4$. The position and pulse bounds
keep the particles in $Q<S^4$. For the fields retain the whole
right half-line. The velocity box about one shrinks by
$O(S/\sqrt H+\omega\cP)\ll S^{-2}$.
Write $a(s)=b(s-S)+q_A-q_c$ on $[s_0,S+D]$ and $a(s)=q_A$
on $[S+D,s_b]$. Since $a$ is nondecreasing, $a(s)\le q_A$.
For $s_0\le s\le s_b$ split $J_2=J_2^{\le}+J_2^{>}$ according as
$\theta\le\theta_m$ or $\theta>\theta_m$ at $S$. The separation
in \eqref{sym:domain} and the sign of the velocity at the boundary give
\[
 \begin{aligned}
 J_2^{\le}(s,Q)&=0 &&(s_0\le s\le s_b,\ Q\ge a(s)),\\
 2\mathcal I(Q)&=\int_0^{s_0}J_2(s,Q)\dd s+
               \int_{s_0}^{s_b}J_2^{>}(s,Q)\dd s &&(Q\ge q_A).
 \end{aligned}
\]
At fixed $\xi$ the Jacobian of $(\theta,\eta)\mapsto(Q,w_2)$
on the outer branch is
$(w_2)_\eta\,\widehat\partial_\theta Q\ge c>0$.
At fixed current $w_2$ the branch is strictly increasing in
$\theta$. It starts below $a(s)$ at $\theta_m$ and reaches
the right edge of the graph box by the tail estimates.
Consequently the second integral uses a single graph for each
$\xi$. The split at $\theta_m$ introduces no boundary term,
since this label stays strictly below $a(s)$.
As $|\widehat\partial_\theta U|\le C$, the ratio
$V_Q=\widehat\partial_\theta U/\widehat\partial_\theta Q$ is bounded.
The other first derivatives of the inverse projection are
polynomially bounded. Thus $\|d_V\|_\infty$ has bounded integral
on $[s_0,s_b]$ by \eqref{graph:evolution} and
$F_{\perp,U}=O(\omega^2\cP)$.

\proofstep{Derivatives and extension of the integrated current}
Take suprema over $0\le s\le s_b$. Through $s_0$ use the full
graphs and the whole $Q$-line. Thereafter use the outer graphs
and the half-line $Q\ge a(s)$. Restrict only the graph norms to
the shrinking boxes above. Write $Z_m$ for the supremum of
$\|Z\|_{C^m_Q}$.
In $\partial_Q^m J_2$ the sole term involving $m+1$ derivatives of
the speed becomes, by \eqref{graph:ibp},
\[
 -\int w_2\Psi\,\partial_\xi\partial_Q^m V\dd\xi\dd w_2
   =\int w_2\Psi_\xi\,\partial_Q^m V\dd\xi\dd w_2 .
\]
There is no endpoint contribution in $\xi$. For $n,J_1$ use
\eqref{graph:ibp} with weights $1,1+\omega V$, respectively,
before projection. This bounds the moments without losing a derivative.

Lemma~\ref{out:top} gives the estimates through $s_0$. For later
times trace graph characteristics backwards to $s_0$ within the
outer region. Induct on $m\ge2$, using the first variations above
and the polynomial bounds through order $m-1$. In the differentiated
equations \eqref{graph:evolution} each product contains at most
one derivative of order $m$. Estimate $V$ first and then $\Psi$,
in decreasing order of the number of $Q$ indices as in the proof
of Lemma~\ref{out:top}. Combining the graph and moment estimates gives
\[
 \|(n,J)\|_{C^m_Q}
 \le \Pbd_m(S)\big(1+\|(V,\Psi)\|_{C^m_{Q,w_2,\xi}}\big)
 \le \Pbd_m(S)(1+T_m+Z_m).
\]
The backward rays of \eqref{planar} stay to the right of the moving
boundary. Integration along these rays gives
\[
 Z_m\le\gamma \Pbd_m(S)(1+T_m+Z_m).
\]
Absorb $\gamma \Pbd_m(S)Z_m$ and integrate the moment bound in time
to estimate $\mathcal I$ in \eqref{sym:half}. With the extra
derivative in the hypotheses, first apply these bounds at order
$m+1$. Now use the equation for $V_\varsigma$ at fixed field.
All derivatives of $d_V$ through order $m$ are controlled by
the preceding $m+1$ bounds. For $i$ longitudinal indices the
negative part of $d_V+iV_Q$ has bounded time integral.
The off-diagonal terms either raise $i$ or
carry a factor $\omega \Pbd_m(S)$. Substitution in decreasing order of
$i$ and absorption by \eqref{order:key} bound $V_\varsigma$ polynomially
through order $m$. Keeping $\Psi$ in the $\xi$ coordinate gives
\[
 J_2=-\tau\int w_2\Psi V_\varsigma\dd\xi\dd w_2,\qquad
 \|\mathcal I\|_{C^m([q_A,\infty))}\le\tau \Pbd_m(S).
\]

Extend $\mathcal I$ to $x=Q-q_A<0$ by the series
$\sum_{ j\ge0 }c_j\mathcal I(q_A-2^jx)$ times a smooth cutoff
equal to one near zero and vanishing for $x\le-1/2$. Use
coefficients
\[
 c_j=\prod_{ l\ge0,\ l\ne j }\frac{1+2^l}{2^l-2^j}.
\]
The factors with $l<j$ yield the decay
$|c_j|\le C2^{ -j(j+1)/2 }$, since the factors with $l>j$
have a uniformly bounded product, also when truncated at any
$N\ge j$. The truncated coefficients are the Lagrange weights
for evaluation at one from the nodes $-2^j$, $0\le j\le N$.
Apply interpolation to the degree $a$ monomial for $N\ge a$,
then pass to the limit by dominated convergence. This gives
$\sum c_j(-2^j)^a=1$ for every integer $a\ge0$.

The derivatives from the two sides therefore agree at every order.
The coefficient bound makes the extension bounded at each order. Uniform
convergence and continuity of translations give continuous dependence on
$\mathcal I$ and $q_A$. The support assertion follows from $|q_A-q_c|<1/4$.
\end{proof}

\subsection{Correction of the outgoing wave profile}\label{sec:correction}
The regular current may exceed the wave increment on the
next group's scale. To remove it, subtract the extension of
$\mathcal I$ from the region ahead of the turn before rescaling.
By \eqref{sym:gap} no particles from the central chart reach this
region, so the extension uses regular data. The remaining error in
the limiting current will determine the local correction to the
density. Define
\[
 \mathcal H(X)=\frac{\gamma}{\eps\GG}
   (\mathcal I-\mathcal E_{ q_A }\mathcal I)(q_*+\eps X),\qquad
 \mathfrak r(X)=\cL\varphi(X)-\mathcal H(X).
\]
Then $\mathcal H=0$ on $[q_c'+3,\infty)$.

\begin{lemma}[The error after subtraction]\label{out:error}
Under the hypotheses of Proposition~\ref{out:main},
\begin{equation}\label{axis:residual}
              \|\mathfrak r\|_{ C^m([-D',D']) }\le\eps^{ 1/(3k) } .
\end{equation}
With $T_m$ unrestricted, the hypotheses of Lemma~\ref{out:top}
give
\begin{equation}\label{axis:rec}
 \|\mathcal H\|_{ C^m([-D',D']) }
      \le \Pbd_m(S)(1+\tau^{ m-1 } T_m).
\end{equation}
\end{lemma}

\begin{proof}[Proof\VMproofmark{Lemma}{out:error}]
At $q_A$, separation \eqref{sym:gap} excludes the central
chart and Lemma~\ref{out:measure} bounds the remaining $I_c$
by $\Pbd(S)\eps$. Since the extension agrees with $\mathcal I$
there, $\mathcal I_{ \rm reg }-\mathcal E_{ q_A }\mathcal I=O(\Pbd(S)\eps)$
at $q_A$. The polynomial first derivative bound from
Lemma~\ref{out:top}(c) and \eqref{sym:half} extends this
value estimate to $q_*+\eps X$ in the stated interval.
At order $a\ge1$ the derivative bound $\Pbd_a(S)\eps^{ 1-a }$
gains $\eps^a$ under the change to $X$. After normalization,
the error is at most $\Pbd_m(S)\gamma/\GG$.

The remaining term is $\gamma I_c/(2\eps\GG)=\eps^{ -\alpha }I_c$.
Apply Proposition~\ref{out:main} with
$h(x/\zeta_v)=\varphi(x)$, using the order two regular estimates
if $m=1$. This gives \eqref{axis:residual}.

For unrestricted $T_m$ use \eqref{out:recur} at top order, adding back the
incident term of size $\eps^{ m-1 }T_m/\GG$. The extension contributes at most
$\Pbd_m(S)\eps^{ m-1 }\gamma(1+T_m)/\GG$. Lower orders use the preceding estimates,
at order zero using $|I_c|\le \Pbd(S)\eps^\alpha$. This proves \eqref{axis:rec}.
\end{proof}

To improve the error on $J'=q_c'+[-1,3/2]$, translate two fixed
smooth cutoffs by $q_c'$ to obtain $\chi_2$ and $\chi_1$ with
\[
 \begin{aligned}
  \chi_2&=1\quad\text{near }J',
   &\supp\chi_2&\Subset q_c'+(-7/5,8/5),\\
  \chi_1&=1\quad\text{on }q_c'+[-7/5,8/5],
   &\supp\chi_1&\Subset q_c'+(-2,33/20).
 \end{aligned}
\]
Put $e=\chi_2\mathfrak r$ and $N_0=120(p+1)k$ at order $p=p_i$, $k=k_i$.
Let $J_{ \rm sm }$ denote convolution at scale
$d_{ \rm sm }=\eps^{ 1/(30k) }$ with a smooth kernel supported in $(-1,1)$,
of integral one, whose moments of orders one through $N_0$ vanish.
For instance, multiply a positive interior weight by a polynomial and determine
its coefficients from the moment equations. We indicate the new quantities
by $\sharp$ and set
\begin{equation}\label{axis:hsharp}
 \mathfrak h^\sharp
   =-\frac{\chi_1}{C_v a_k\Gamma(\alpha)}
                        I_+^{ 1-\alpha }\partial_X J_{ \rm sm } e .
\end{equation}
\begin{equation}\label{axis:bareout}
     \mathcal B(X)=\kappa_{ \rm next }-\mathcal H(X)
                   +\cL(\mathfrak h-\mathfrak h^\sharp)(X).
\end{equation}

\begin{lemma}[Improvement on the next turn interval]\label{out:correction}
For $m\ge2$ assume \eqref{axis:residual} at order $m-1$. Then
\[
 \|\mathfrak h^\sharp\|_{ C^m }
 \le C_m d_{ \rm sm }^{ -2 }\|\mathfrak r\|_{ C^{ m-1 }(\supp\chi_2) }
 \le\eps^{ 1/(6k) }.
\]
At a fixed step one also has the bound
$C_m d_{ \rm sm }^{ -m-1 }\|\mathfrak r\|_{ C^0(\supp\chi_2) }$ at any order.
On the next interval $\mathcal B-(B-4)=\mathfrak r-\cL\mathfrak h^\sharp$,
$\|\cL\mathfrak h^\sharp\|_{ C^m }\le \Pbd_m(S)\|\mathfrak h^\sharp\|_{ C^m }$,
and $\mathcal B=\kappa_{ \rm next }$ for $X\ge q_c'+3$. On $J'$,
\begin{equation}\label{axis:flaterr}
 \|\mathcal B-(B-4)\|_{ C^{ m' }(J') }
   \le C_{ m',N_0 }d_{ \rm sm }^{ N_0 }
                         \|\mathfrak r\|_{ C^{ m'+N_0 }(\supp\chi_2) } .
\end{equation}
\end{lemma}

\begin{proof}[Proof\VMproofmark{Lemma}{out:correction}]
On $\supp\chi_1$ the integral in \eqref{axis:hsharp} ranges
over an interval of bounded length. For the first bound,
put at most two derivatives on the smoothing kernel and
at most $m-1$ on $e$. In applying \eqref{axis:residual}, use
$d_{ \rm sm }^{-2}\eps^{1/(3k)}=\eps^{1/(6k)}\eps^{1/(10k)}$.
The last factor absorbs $C_m$ at fixed order by Lemma~\ref{scales:lemma}.
For the second bound put all derivatives on the kernel. By construction
$\supp\mathfrak h^\sharp\subset\supp\chi_1$.

Substitution of Lemma~\ref{out:invert} in \eqref{axis:bareout} gives the
formula for the difference. To estimate the norm, differentiate the second
factor in the convolution. To the right of $q_c'+3$ the extension agrees with
$\mathcal I$ and both corrections vanish.

For $d_{ \rm sm }$ sufficiently small,
$\supp J_{ \rm sm }e\subset q_c'+(-7/5,8/5)$.
If $X\in J'$, $Y\ge X$ and $\chi_1(Y)\ne1$, then $Y>q_c'+8/5$
and the inner right integral vanishes at $Y$. Thus on $J'$
$\cL\mathfrak h^\sharp=-I_+^\alpha I_+^{ 1-\alpha }\partial_X J_{ \rm sm }e=J_{ \rm sm }e$.
Since $e=\mathfrak r$ near $J'$, Taylor's formula and the vanishing
moments of the kernel give \eqref{axis:flaterr} for $e-J_{ \rm sm }e$.
\end{proof}

\subsection{Timing of the two wave families}\label{axis:prefix}
We now place the two families on opposite sides of $x_*$.
The incoming waves determine the turning heights of the particles.
These heights in turn determine when each group meets the wave
from the opposite side.

The transformation relating their particle densities and fields is
\begin{equation}\label{core:side}
 \begin{gathered}
 \side=-I\ \text{if } V_b\text{ is even},\qquad
 \side=\operatorname{diag}(-1,-1,1)\ \text{otherwise},\\
 \bar x=x_*+\side(x-x_*),\qquad
 f(t,\bar x,\side v)=f(t,x,v),\\
 E(t,\bar x)=\side E(t,x),\qquad
 B(t,\bar x)=(\det\side)\side B(t,x).
 \end{gathered}
\end{equation}
Both choices preserve $\bg,l_b$ and the equations, commute
with the symmetry of Proposition~\ref{reduction}(b), and exchange
$R,L_-$. The determinant accounts for the axial-vector
transformation of the magnetic field. For $\side=-I$ we
recover \eqref{inversion}. We take the determinant in three dimensions
before suppressing coordinates. On the line this sends $x_1$ to
$2X_*-x_1$, reverses both active velocity components and both
electric components, and leaves $B_3$ unchanged. Given the heights, set
\begin{equation}\label{ray:positions}
 q_1=0,\quad q_{ i+1 }=q_i+\ell_i q_{ *,i },\quad q_\infty=\lim_iq_i,\quad
 d_i=q_\infty-q_i,\quad X_*=T+q_\infty .
\end{equation}
For $x_*=(X_*,0)$ write
\begin{equation}\label{ray:coords}
 u_L=x_1-t,\qquad u_R=2X_*-x_1-t,\qquad
 r=u_R-q_\infty=2(T-t)-(u_L-q_\infty).
\end{equation}
On the left $s_i=\sqrt{H_i}(t-a_i)$ and $Q=(u_L-q_i)/\ell_i$.
The opposing wave is read at
\begin{equation}\label{axis:clock}
      \lambda_i(r)=\tfrac12\sqrt{H_i}
                \big(2(T-a_i)+d_i-r\big)
                 =s_i+\omega_i Q/2,\qquad d_i=q_\infty-q_i .
\end{equation}
Interchange $L,R$ for the family on the right.
To determine the waves and their timing together,
first take $C_i,\hat d_i,\hat b_i$ and $\hat\varrho_i$ as
independent trial parameters. Take $\hat\varrho_i$ in a sufficiently
small closed ball about zero and the other three parameters in
the intervals
\[
 |\hat d_i/\ell_i-q_{ c,i }|\le1/4,\quad
 \ell_i\le\hat b_i\le2\ell_i,\qquad |C_i|\le C_i^{ \max }.
\]
Take $C_1^{ \max }=10\cA_1$ and
$C_i^{ \max }=40\ell_i((p_{ i-1 }+1)S_{ i-1 }/\ell_{ i-1 })^2$ for $i>1$.
These bounds are comparable to $\cA_i$ and known before choosing
$p_i$ for $i>1$. Put
$\hat\lambda_i(r)=s_{ b,i }+4d_{ g,i }+
\tfrac12\sqrt{H_i}(\hat b_i+\hat d_i-r)$.

Read the trace in decreasing $r$, starting at level $C_1$.
On the preparation, control, pulse and wait intervals for
index $i$, prescribe
\begin{equation}\label{axis:prescribe}
           C_i+\cA_i g_i(\hat\lambda_i(r))
\end{equation}
using $\hat\varrho_i$ and \eqref{one:pulse}. Put $\nu_i=10^{ -5 }\kappa_i^2$.
Continue $C_i-5\cA_i$ to clock value $s_{ b,i }+(3/2-\nu_i)d_{ g,i }$.
Join monotonically by a fixed smooth step to $C_{ i+1 }$ at
$s_{ b,i }+(3/2+\nu_i)d_{ g,i }$ and keep it until the next prescription.
For $\Lambda^{ [j] }(r)$ retain connections through $j$, continuing
$C_{ j+1 }$ down to $r=3d_{ g,j }/\sqrt{H_j}$ and cutting it off smoothly
by dilation to zero at $r=5d_{ g,j }/(2\sqrt{H_j})$ and below. Write
\begin{equation}\label{axis:incr}
              D_i^{ \,v }(r)=\Lambda^{ [i+1] }(r)-\Lambda^{ [i] }(r).
\end{equation}
\begin{equation}\label{axis:lambda}
       \Lambda_i(Q)=\Lambda^{ [i+1] }(\ell_i Q-\hat d_i).
\end{equation}

\begin{lemma}[The prescribed trace]\label{axis:traces}
The prescriptions with their connections occupy disjoint
clock intervals. Uniformly in the trials,
\begin{align}
  \supp D_i^{ \,v }&\subset[0,3d_{ g,i }/\sqrt{H_i}],\nonumber\\
  \|\partial_r^m D_i^{ \,v }\|_\infty
       &\le \cA_{ i+1 }H_{ i+1 }^{ m/2 }\Pbd_m(S_i)
                                              \le\eps_i^{ 1-o(1) } .
                                                               \label{axis:incrsize}
\end{align}
The first bound on $\partial_r^m D_i^{ \,v }$ holds at all
prescribed orders, the last inequality for fixed $m$. Near $Q=0$, $\Lambda_i=0$,
and $\|\Lambda_i\|_{ C^m(|Q|\le S_i^8) }\le\cA_{ i+1 }\Pbd_m(S_i)$
through the prescribed orders of both profiles. For
$\hat b_i=2(T-a_{ i+1 }),\hat d_i=d_i$, we have
$\hat\lambda_i=\lambda_i$ and $|d_i/\ell_i-q_{ c,i }|<2S_i^{ -10 }$.
\end{lemma}

\begin{proof}[Proof\VMproofmark{Lemma}{axis:traces}]
At index $i$ the connection ends at
$r=\hat b_i+\hat d_i+(5-2\nu_i)d_{ g,i }/\sqrt{H_i}> 4d_{ g,i }/\sqrt{H_i}$.
The next prescription starts at
$\hat b_{ i+1 }+\hat d_{ i+1 }+2(s_{ b,i+1 }+4d_{ g,i+1 })/\sqrt{H_{ i+1 }} =O(\ell_i)$
by \eqref{scales:rules}, below the last cutoff by \eqref{scales:tail}.
The traces in \eqref{axis:incr} agree down to $3d_{g,i}/\sqrt{H_i}$
and vanish for $r\le0$. The two end cutoffs have reciprocal widths
$2S_j^8\sqrt{H_j}$, $j=i,i+1$. Since $S_{i+1}\le(p_i+1)S_i$, both
are bounded by $\Pbd(S_i)\sqrt{H_{i+1}}$, as is the reciprocal width of
the new connection. Using \eqref{one:pulse} and
$|C_{i+1}|+|C_{i+2}|\le C\cA_{i+1}$ gives the derivative bound in
\eqref{axis:incrsize}. The last inequality follows from
$\cA_{i+1}=\ell_i\eps_i H_{i+1}$ and $\log H_{i+1}=o(S_i)$.

The argument in \eqref{axis:lambda} is negative near zero and below
$5d_{ g,i }/(2\sqrt{H_i})$ throughout $|Q|\le S_i^8$. Each derivative supplies
$\ell_i$, leaving at most $(2S_{ i+1 })^m$ extra. Equations \eqref{ray:coords},
\eqref{scales:times} give the clock identity. Finally
\[
 |d_i/\ell_i-q_{ c,i }|\le S_i^{ -10 }
       +\sum_{ j>i }(\ell_j/\ell_i)(S_j+1)<2S_i^{ -10 }
\]
by \eqref{axis:center} and Lemma~\ref{scales:lemma}.
\end{proof}

\subsection{Simultaneous matching of the waves}\label{sym:fixed}
Each group must produce the wave profile needed to prepare the next.
A single fixed point argument matches these profiles for both
families at every step.

The trial traces determine the clocks. The resulting motion updates
the traces and the corrections to the incident wave and density.
Compactness at a fixed index requires bounds at every order.
To pass from $p$ to $p+1$ we need polynomial bounds only through the
next prescribed order. Repeating $p$ reduces the contribution of the
highest incoming derivative until these bounds hold.

For $p=p_i$ choose $M(p)$ increasing
and large enough for energy order $p^4$, for $j=4$ in
Proposition~\ref{opt:thm} and for the height calculation,
including its time and parameter derivatives. Reserve two
further orders. Choose $B(p)$ for $A_0\ge12$ in
Proposition~\ref{graph:prep} and for \eqref{axis:center}.
To allow for the $N_0$ derivatives in \eqref{axis:flaterr} at the next
order, take $M_1(p)$ increasing with
\begin{equation}\label{axis:orders}
             M_1(p)\ge M(p+1)+N_0+5.
\end{equation}

The trials consist of the four trace parameters, the
correction $\mathfrak h_i$ of \eqref{axis:h}, and a smooth
function $P_i$ supported in $[q_{ c,i }-1,S_i^4]$. Continue to
write $\Pbd(S_i)$ for a polynomial bound. Compute the uncorrected
profiles successively, starting from $R_1^b/\cA_1=\pB_1-4$,
and write
\begin{equation}\label{sym:bare}
 \begin{aligned}
   c_i&=R_i^b(0),\\
   e_i(Q)&=R_i^b(Q)/\cA_i-(\pB_i(Q)-4),\\
   J_i&=q_{ c,i }+[-1,3/2].
 \end{aligned}
\end{equation}
The incident wave and its profile are
\begin{equation}\label{sym:trial}
  R_i^{ \rm in }(Q)=R_i^b(Q)+\Lambda_i(Q)+\cA_i P_i(Q),
           \qquad b_0(Q)=\frac{R_i^{\rm in}(Q)-c_i}{\cA_i},\quad c=c_i .
\end{equation}
Use the incident wave to compute the vacuum coefficients
in \eqref{out:coeff} and form the density in \eqref{axis:h}.
At this fixed density choose the auxiliary control $\varrho_i$
for the motion. The hatted parameters are used only for
the trace.

For $x=Q-q_{ c,i }$ take smooth cutoffs between zero and one,
\[
\begin{array}{c|cc}
          &\text{equal to one on}&\text{supported in}\\ \hline
 \chi_P &[-1/2,7/5]&(-1,3/2)\\
 \chi_C &[-1/2,23/20]&(-4/5,6/5).
\end{array}
\]
Let $\psi_a(r)=\exp(-1/(r-21)-1/(24-r))$ on $21<r<24$,
zero elsewhere. The small pulse
\begin{equation}\label{axis:lead}
       P_i^a(Q)=\eps_i^{ 7/10 }\psi_a(S_{ i+1 }(Q-q_{ c,i }-1))
\end{equation}
vanishes on the matching interval $Q=q_{*,i}+\eps_i X$,
$|X|\le S_{i+1}^8$. Indeed, $|q_{*,i}-q_{c,i}|\le S_i^{-10}$
by \eqref{axis:center} and $\eps_i S_{i+1}^8=o(1)$ by
\eqref{scales:rules}. The purpose of the pulse is to move the
later particles out of the region of large slope during the
backward passage studied in Section~\ref{sec:strips}.

Use \eqref{axis:hsharp} for the density. In the update of $P_i$ the first term
compensates for the regular current, the next two set the plateau and
remove the profile error, and $P_i^a$ supplies the pulse. Set
\begin{equation}\label{sym:Pupdate}
 \begin{split}
 P_i^\sharp(Q)= {}& \gamma_i\mathcal E_{ q_{ A,i } }\mathcal I_i(Q)
                  +\kappa_{ i+1 }\eps_i\GG_i\chi_C(x)\\
                 &{}-\chi_P(x)e_i(Q)+P_i^a(Q).
 \end{split}
\end{equation}
\begin{equation}\label{sym:bupdate}
         R_{ i+1 }^b(X)/\cA_{ i+1 }=\mathcal B_i(X)
                        \qquad(|X|\le S_{ i+1 }^8).
\end{equation}
\begin{equation}\label{sym:trace}
   C_i^\sharp=-c_i-\kappa_i\cA_i,\quad
   \hat\varrho_i^\sharp=\varrho_i,\quad
   \hat d_i^\sharp=\sum_{ j\ge i }\ell_j q_{ *,j },\quad
   \hat b_i^\sharp=2(T-a_{ i+1 }).
\end{equation}
The bounds on the computed profile are imposed on $|Q|\le S_i^8$,
\begin{equation}\label{axis:barebounds}
 \begin{aligned}
    \|e_i\|_{ C^{ M_1(p_i) } }&\le S_i^{ -B(p_i)-2 },
       &\|e_i\|_{ C^{ M(p_i) }(J_i) }&\le\eps_i^2,\\
  R_i^b(Q)/\cA_i&=\kappa_i &&(q_{ c,i }+3\le Q\le S_i^8),
 \end{aligned}
\end{equation}
and for the two corrections their indicated supports and
\begin{equation}\label{sym:trialsize}
 \|\mathfrak h_i\|_{ C^{ M_1(p)+1 } }\le\eps_i^{ 1/(6k_i) },
 \qquad
 \|P_i\|_{ C^{ M(p) } }\le\eps_i^{ 9/20 },\qquad
 \|P_i\|_{ C^{ M_1(p) } }\le S_i^{ -B(p)-1 }.
\end{equation}

\begin{lemma}[Compact sets of profiles]\label{axis:invariant}
One can choose the repetitions of Lemma~\ref{scales:lemma} and
bounds at all higher orders so that the product of the trace
parameter sets and the sets for $\mathfrak h_i,P_i$ is nonempty,
compact and convex in the smooth product topology. The profiles
$R_i^b$ are computed by \eqref{sym:bupdate}. For every trial they
satisfy \eqref{axis:barebounds}, the incident profiles satisfy
\eqref{scales:input}, the updates preserve the product and
\begin{equation}\label{axis:psmall}
                \|P_i^\sharp\|_{ C^{ M(p) } }\le\mu_i \Pbd(S_i).
\end{equation}
The two estimates for raising the order are as follows.
\begin{enumerate}
\item Fix $i$ and let $m>M_1(p_i)$. With the lower input norms
and the initial distribution through order $m$ bounded, the first summand
$P_i^*$ of \eqref{sym:Pupdate} satisfies for every $\eta>0$
\begin{equation}\label{sym:compactest}
       \|P_i^*\|_{ C^m }\le A_{ m,i,\eta }+\eta\|P_i\|_{ C^m }.
\end{equation}
The constant depends also on those bounds.
\item Put $T^b_{ m,i }=1+\sup\|R_i^b/\cA_i\|_{ C^m(|Q|\le S_i^8) }$
over the preceding trials, including the independent trace parameters
used in computing $R_i^b$. On sufficiently late repetitions of $p$,
once the lower order bounds are polynomial, for
$M_1(p)<m\le M_1(p+1)$ one obtains
\begin{equation}\label{axis:repeat}
          T^b_{ m,i+1 }
                \le \Pbd_m(S_i)(1+\tau_i^{ m-1 } T^b_{ m,i }).
\end{equation}
The choices allow either $p_{ i+1 }=p$ or $p_{ i+1 }=p+1$ at
the last such repetition.
\end{enumerate}
\end{lemma}

\begin{proof}[Proof\VMproofmark{Lemma}{axis:invariant}]
We establish uniform bounds at the prescribed orders, choose the radii
at higher orders for each fixed index, and then show when we can
raise the order.

\proofstep{Uniform bounds at the prescribed orders}
Fix the orders in \eqref{axis:orders} and put $p=p_i$,
$R=|\log\eps_i|/L_i$. The bounds below are uniform over all repetitions
of $p$ and both choices $p_{i+1}\in\{p,p+1\}$. By \eqref{scales:rules},
$L_{i+1}=S_i+13L_i$. For $p_1\ge26$, induction gives
\[
 \frac{S_i}{p}\le L_i\le\frac{2S_i}{p},\qquad
 12+p/2\le R\le12+p,\qquad
 \frac{\log H_i}{L_i}\le\frac4{p-1}+\frac{2\log(2S_i)}{L_i}
 \quad(i\ge2).
\]
At each $p$ take $S_i$ large enough that
$\log(8S_{i+1}^2)\le\log(8(p+1)^2S_i^2)\le L_i/p$.
After fixing the power of $S_1$ defining $H_1$, increase $S_0$ so that
$\log H_1\le L_1/p_1$. Thus $\omega_i=\ell_i^{1+O(p^{-1})}$ and
\[
 A:=\frac{\log(\gamma_i/\sqrt{\eps_i})}{L_i}
   =2+\frac{\log(8S_{i+1}^2/H_i)}{L_i}+\frac{R}{p^4}
   =2+O(p^{-1}).
\]
Since $\eps_i=\ell_i^R$ and $\mu_i=\ell_i^{12}\gamma_i$,
\[
 \frac{\gamma_i\mu_i\sqrt{\ell_i}}{\eps_i}=\ell_i^{25/2-2A},\qquad
 \frac{\eps_i^{3/5}}{\mu_i\sqrt{\ell_i}}=\ell_i^{R/10-25/2+A},\qquad
 \gamma_i=\ell_i^{R/2-A}.
\]
The first exponent is $17/2+O(p^{-1})$ and the others are at least
$p/20-C$ and $p/4-C$, respectively, with $C$ absolute. All three
therefore exceed two for sufficiently large $p_1$.

For $j=4$ and $m=p^4$, each fixed power of the factor $\ell_i^{-8R/p^4}$
in \eqref{opt:m} costs $O(p^{-3})$ in the exponent. Form the prescribed
polynomial products with their $p$-dependent powers before choosing the
threshold. Lemma~\ref{scales:lemma} bounds each by
$\min(e^{L_i/p},\eps_i^{-1/(20k_i)})$. The total loss $O(p^{-1})$
leaves \eqref{order:key} and \eqref{out:small} valid since $3R/k_i=O(p^{-3})$.
Use \eqref{graph:late} for the increasing
number of time derivatives near the turn. The passage to
physical derivatives uses successively longer finite lists
of bounds.

At the first index, \eqref{axis:rise} gives \eqref{axis:barebounds}.
Suppose these bounds hold at index $i$. The group uses a
region strictly inside $|Q|\le S_i^8$, so cut off the profile
on its unused margins. The prescribed data and moments
determine the generated field. The two additions vanish
near zero. Lemma~\ref{axis:traces}, \eqref{sym:trialsize}
and $\cA_{ i+1 }/\cA_i=\eps_i\GG_i$ give \eqref{scales:input}
with polynomial input bounds through order $M_1(p)$.

Lemma~\ref{out:invert} gives $h\ge0$ in \eqref{axis:h}.
Lemmas~\ref{out:height} and \ref{out:error} give \eqref{axis:residual} through
order $M_1(p)$. Lemma~\ref{out:correction} at order $M_1(p)+1$ then preserves
the bound on $\mathfrak h_i$.

Through $M(p)$ the four terms of \eqref{sym:Pupdate} are bounded
respectively by
\[
 \gamma_i\Pbd(S_i),\qquad C_p\eps_i\GG_i,\qquad
 C_p\eps_i^2,\qquad \eps_i^{ 7/10 }\Pbd(S_i).
\]
Through $M_1(p)$ replace the third by $C_p S_i^{ -B(p)-2 }$.
These estimates follow from \eqref{sym:half} and \eqref{axis:barebounds}.
They preserve both bounds on $P_i$. At the lower orders the spare derivative
in Proposition~\ref{sym:regular} improves the first to $\mu_i\Pbd(S_i)$,
giving \eqref{axis:psmall} since $\eps_i^{ 3/5 }\le\mu_i\le\eps_i^{ 9/20 }/\Pbd(S_i)$
for large $p$. The scalar updates \eqref{sym:trace} preserve their sets by
$|c_i/\cA_i+4|\le S_i^{ -B(p)-2 }$, Lemma~\ref{out:height}, \eqref{scales:tail}
and Lemma~\ref{axis:traces}.

For a repetition $p_{ i+1 }=p$, the errors in
\eqref{axis:bareout}, \eqref{axis:residual} and
Lemma~\ref{out:correction} are smaller than any prescribed
inverse power of $S_{ i+1 }$. This yields the first norm
bound and the right plateau in \eqref{axis:barebounds} at
$i+1$. On $J_{ i+1 }$ take $m'=M(p_{ i+1 })$ in \eqref{axis:flaterr}.
The $m'+N_0$ required derivatives are available by
\eqref{axis:orders}. Since $d_{ {\rm sm},i }^{ N_0 }=\eps_i^{ 4(p_i+1) }$,
\eqref{axis:precision} gives precision $\eps_{ i+1 }^2$ even
when the order changes. To take that step we still need
the bound through $M_1(p+1)$ on the whole interval.

\proofstep{Bounds at every order for a fixed index}
Fix the preceding trial sets. The last clock in $\Lambda_{i-1}$
uses the parameters at $i$ and $C_{i+1}$. The range of $C_{i+1}$
depends only on the scales through $i$, and the clock centers are
independent trial parameters. Compactness of the preceding factors
and continuity of the finite calculations give $T^b_{m,i}<\infty$
at every order before the choice of $p_{i+1}$ by Lemmas~\ref{local}
and \ref{out:height} and Proposition~\ref{sym:regular}.

At each order, fix the common lower order bounds and test
$p_{i+1}=p_i$ and $p_{i+1}=p_i+1$ separately, each with its own support
in \eqref{axis:h} and range of $C_{i+2}$. Take suprema over both
choices before fixing each radius and use the common radii at the
next order. Once $p_{i+1}$ is chosen, retain its prescribed support.
Only the scalar updates use the actual tails of the sequence.

At $m>M_1(p_i)$ begin with $\mathfrak h_i$. Its first extra
bound is already fixed. At each subsequent order try
radius $\eps_i^{ 1/(6k_i) }$ for \emph{all smooth inputs}
satisfying the previous bounds and this order $m$ bound.
The order $m$ norm of $P_i$ remains unrestricted in the
test. Keep the trial radius if
\begin{equation*}\tag{\theequation a}\label{axis:test}
        \|\mathfrak h_i^\sharp\|_{ C^m }
                    \le\eps_i^{ 1/(6k_i) }
\end{equation*}
for both choices. If either test fails, take the maximum of the trial
radius and the two bounds from the zeroth residual in
Lemma~\ref{out:correction}. These bounds require no order $m$ radius
for $\mathfrak h_i$. Once the lower input norms are polynomially bounded
during the repetitions, the order
$m-1$ estimate in \eqref{axis:residual} uses $T_{ m-1 }$ and
the $\xi$ derivatives of $h$ in \eqref{axis:h} through order
$m$. The trial radius for $\mathfrak h_i$ bounds the last
derivative. Thus all sufficiently late repetitions pass
the test.

For \eqref{sym:compactest}, fix $i$ and allow the constants
to depend on it. On the regular charts through $s_0$,
$|V_\xi|$ has a positive lower bound on the occupied region,
uniform in the trials at this fixed index. Across the fold work
with the phase density itself. Propositions~\ref{graph:prep},
\ref{graph:aux} and \ref{opt:thm} bound the first derivatives
of the phase densities and fields.
The differentiated planar equations are linear in the order
$m$ derivatives, with velocity moments of the same order in
the field equations. Bounded support, induction and Gronwall's
inequality give $C_{ m,i }(1+\|P_i\|_{ C^m })$ for the top phase
derivatives. The vacuum coefficients and controls use the
regular norms already prescribed.

At fixed $m,i$, split $\mathcal I_i$ using a smooth cutoff
in $U/h_0$ equal to one on $|U|\le h_0$ and zero on
$|U|\ge2h_0$. Since the cutoff depends on velocity alone,
the integral of the $Q$ derivatives over the band costs
at most $C_{ m,i }h_0(1+\|P_i\|_{ C^m })$, with $C_{ m,i }$
independent of $h_0$. On the complementary support $|U|\ge h_0$ use
\[
 \partial_QG=-U^{ -1 }(\partial_sG+F\partial_U G+
                                     (F_\perp)_2\partial_{w_2}G)
\]
after applying $\partial_Q^{m-1}$ to both sides. The time
integral at fixed $Q$ gives endpoint values of
$\partial_Q^{m-1}G$ since the velocity weight $w_2$ and the
cutoff are independent of $s$. In the force terms integrate by
parts in velocity. Derivatives falling on $w_2$, the cutoff,
$1/U$ or the force require at most $m-1$ spatial derivatives
of the density and field, with constants depending on $h_0$.

Include the extension in \eqref{sym:half} and the fixed
multipliers in the small-band constant. Choose $h_0$ so that
the coefficient of $\|P_i\|_{ C^m }$ is at most $\eta$.
The complementary estimate enters $A_{ m,i,\eta }$ in
\eqref{sym:compactest}.

Fix $p_i=p$ and $m>M_1(p)$. With the common $C^m$ radius of
$\mathfrak h_i$ fixed, choose the radius for $P_i$ by setting
\[
 R_{m,i}=1+2\sup\left(\|P_i^\sharp\|_{C^m}
                      -\tfrac12\|P_i\|_{C^m}\right)_+ .
\]
The supremum runs over all smooth trials for both choices
$p_{i+1}\in\{p,p+1\}$ subject to the bounds already imposed,
with $\|P_i\|_{C^m}$ unrestricted. The last three terms of
\eqref{sym:Pupdate} are independent of $P_i$ and satisfy
\[
 \|P_i^\sharp-P_i^*\|_{C^m}\le \Pbd_m(S_i)(1+T^b_{m,i})
\]
by \eqref{sym:bare} and \eqref{axis:lead}. Together with
\eqref{sym:compactest} at $\eta=1/2$ this gives $R_{m,i}<\infty$.
For $\|P_i\|_{C^m}\le R_{m,i}$ we have
\[
 \|P_i^\sharp\|_{C^m}\le
 \tfrac12\|P_i\|_{C^m}+\tfrac12(R_{m,i}-1)<R_{m,i}.
\]

Once all radii at a given index are fixed, the order $m+1$ bound
gives relative compactness in $C^m$ on the prescribed support
interval by Arzel\`a--Ascoli. Diagonal extraction over orders
gives a smooth limit satisfying every closed norm and support
constraint. Both function sets are convex and contain zero.
The trace parameters range over nonempty compact convex sets.
After the orders are chosen, a second diagonal extraction over
indices gives compactness in the product topology. The profiles
$R_i^b$ are computed from the trials by \eqref{sym:bupdate}.

\proofstep{Passage from $p$ to $p+1$}
Keep $p$ fixed and treat $m=M_1(p)+1,\ldots,M_1(p+1)$ in order.
Once the lower norms are polynomially bounded, the proposed
$C^m$ radius for $\mathfrak h_i$ bounds $\|h\|_{C^m}$ polynomially.
The order $m-1$ estimate in \eqref{axis:residual} uses only this
bound and $T_{m-1}$. Hence Lemma~\ref{out:correction} gives
\eqref{axis:test} on all sufficiently late repetitions, uniformly
in $\|P_i\|_{C^m}$. The retained radius is then $\eps_i^{1/(6k_i)}$.
Before imposing $R_{m,i}$, \eqref{sym:trial}, Lemma~\ref{axis:traces}
and \eqref{sym:half} give
\[
 T_m\le \Pbd_m(S_i)(1+T^b_{m,i}+\|P_i\|_{C^m}),\qquad
 \|P_i^*\|_{C^m}\le\gamma_i\Pbd_m(S_i)(1+T_m).
\]
After substitution the coefficient of $\|P_i\|_{C^m}$ is at most
$\gamma_i\Pbd_m(S_i)\le\tfrac14$ on sufficiently late repetitions
for both choices of $p_{i+1}$. Adding the other three terms gives
\[
 \|P_i^\sharp\|_{C^m}\le \Pbd_m(S_i)(1+T^b_{m,i})
                         +\tfrac14\|P_i\|_{C^m}.
\]
Subtracting $\tfrac12\|P_i\|_{C^m}$ and taking positive parts gives
$R_{m,i}\le \Pbd_m(S_i)(1+T^b_{m,i})$ by definition.
The same bound holds for $T_m$ once $\|P_i\|_{C^m}\le R_{m,i}$.
For \eqref{axis:repeat}, apply \eqref{axis:rec} to $\mathcal H$
in \eqref{axis:bareout}. The factor $\tau_i^{m-1}$ comes from
\eqref{out:recur}. Both $\mathfrak h_i$ and $\mathfrak h_i^\sharp$
satisfy the retained bound, so their difference under $\cL$ has
polynomial $C^m$ norm by Lemma~\ref{out:correction}. With a common
nondecreasing polynomial for both choices of $p_{i+1}$ this gives
\[
 T^b_{m,i+1}\le \Pbd_m(S_i)(1+\tau_i^{m-1}T^b_{m,i})
              \le \Pbd_m(S_i)+\tfrac12 T^b_{m,i}\qquad(i\ge i_0).
\]
Here $i_0$ is large enough for Lemma~\ref{out:top} at order $m$ and
$\Pbd_m(S_i)\tau_i^{m-1}\le1/2$, with $j=4$ in Proposition~\ref{opt:thm}.
For $n>i_0$ during the repetitions of $p$, iteration gives
\[
 T^b_{m,n}\le 2^{i_0-n}T^b_{m,i_0}
 +\sum_{i=i_0}^{n-1}2^{i+1-n}\Pbd_m(S_i)
 \le 2^{i_0-n}T^b_{m,i_0}+2\Pbd_m(S_{n-1}).
\]
Since $T^b_{m,i_0}<\infty$, finitely many repetitions reduce its
contribution below one. This gives polynomial bounds also for $R_{m,n}$
and completes the step at order $m$.

Put $M'=M_1(p+1)$. After reaching order $M'$, require
\eqref{axis:test} also at $M'+1$ to supply the extra derivative
of $h$ for \eqref{axis:residual} at order $M'$. Now choose
$p_{i+1}=p+1$. With the regular powers at $p$ chosen for this
finite list, Lemma~\ref{out:correction} gives
\[
 \|e_{i+1}\|_{C^{M'}}\le \|\mathfrak r_i\|_{C^{M'}}
 +\Pbd_{M'}(S_i)\|\mathfrak h_i^\sharp\|_{C^{M'}}
 \le S_{i+1}^{-B(p+1)-2}
\]
by \eqref{axis:residual} and $S_{i+1}=(p+1)S_i$.
Repeating this construction gives $p_i\to\infty$.
\end{proof}

\begin{proposition}[Matching at every index]\label{axis:closed}
There is a simultaneous fixed point of the updates in the sets
of Lemma~\ref{axis:invariant}. Thus $\hat\varrho_i=\varrho_i$,
$\hat d_i=d_i$, $\hat b_i=2(T-a_{ i+1 })$, $C_i=-c_i-\kappa_i\cA_i$
and $\|P_i\|_{ C^{ M(p_i) } }\le\mu_i\Pbd(S_i)$. With
$R_i^{ \rm out }=R_i^{ \rm in }-\cA_i\gamma_i\mathcal I_i$,
\begin{equation}\label{axis:transition}
 (R_i^{ \rm out }-\Lambda_i)(q_{ *,i }+\eps_i X)=R_{ i+1 }^b(X),
                                  \qquad |X|\le S_{ i+1 }^8 .
\end{equation}
The function $J_i^R=(R_i^{ \rm out }-\Lambda_i)/\cA_i$ is
nonnegative on $[q_{ A,i },S_i^8]$ with $|\partial_Q J_i^R|\le C_{ p_i }$
and satisfies there
\begin{equation}\label{axis:ahead}
 \begin{aligned}
 J_i^R(Q)={}&\pB_i(Q)-4+(1-\chi_P(x))e_i(Q)\\
               &{}+\kappa_{ i+1 }\eps_i\GG_i\chi_C(x)+P_i^a(Q).
 \end{aligned}
\end{equation}
In particular
\begin{equation}\label{axis:levels}
  J_i^R(Q)=
  \begin{cases}
  \kappa_{ i+1 }\eps_i\GG_i+P_i^a(Q),
                & q_{ A,i }\le Q\le q_{ c,i }+23/20,\\
  \kappa_i, & q_{ c,i }+3\le Q\le S_i^8 .
  \end{cases}
\end{equation}
\end{proposition}

\begin{proof}[Proof\VMproofmark{Proposition}{axis:closed}]
For continuity in the product topology, work one output
coordinate at a time. The finite calculations are continuous
by Lemma~\ref{local}, the strict projection margins at fixed
scales, Lemma~\ref{out:height}, the fixed integration margins
and Proposition~\ref{sym:regular}. The only infinite sum is
the one in \eqref{sym:trace}. Its partial sums are continuous
and converge uniformly over the trials by \eqref{axis:center}
and \eqref{scales:rules}.

The update is thus a continuous self-map of the compact convex set of
Lemma~\ref{axis:invariant} in a locally convex space. The Schauder--Tychonoff
theorem gives a fixed point. At this point \eqref{sym:trace} gives the parameter
identities and \eqref{axis:psmall} the bound for $P_i$.

To verify matching, take $Q=q_{ *,i }+\eps_i X$ in the stated window at
the fixed point. By \eqref{axis:center} and \eqref{axis:rise} both cutoffs
in \eqref{sym:Pupdate} are one, $\pB_i=4$ and $P_i^a=0$. The two occurrences
of $e_i$ cancel and we are left with
\[
 \frac{R_i^{ \rm out }(Q)-\Lambda_i(Q)}{\cA_{ i+1 }}
   =\kappa_{ i+1 }-\mathcal H_i(X)=\mathcal B_i(X),
\]
since $\mathfrak h_i=\mathfrak h_i^\sharp$ and
$\cA_{ i+1 }=\cA_i\eps_i\GG_i$. This proves
\eqref{axis:transition}.

For $Q\ge q_{ A,i }$ the extension agrees with $\mathcal I_i$, so
substitution gives \eqref{axis:ahead}. The error term vanishes
through $x=7/5$. Beyond this point the rise above four has a
positive lower bound at fixed order which dominates $|e_i|$.
The derivative bound and \eqref{axis:levels} follow from
\eqref{axis:barebounds}, \eqref{axis:lead} and the cutoff supports.
\end{proof}

\section{Construction of the initial data and formation of the first singularity}\label{sym:pair}

Fix the profiles of Proposition~\ref{axis:closed}. For each $N$
we construct a smooth solution $\mathcal W_N$ on $[0,T]$ with
$N$ groups of particles on each side of $x_*$. We work on the
cylinder until Section~\ref{sec:whole}.

At each $a_i$ we insert the $i$th pair of groups and correct the
field. Longitudinal separation identifies the field incident on
the new groups. Only the free evolution of the field correction
can reach the earlier groups before $T$. For $d_x\ge2$ transverse
separation gives an open overlap on which we join the localized
solution to the preceding one. After the last insertion we obtain
$\mathcal P_N$ on $[a_N,T]$ (Section~\ref{sec:finite}).

From $\mathcal P_N(a_N)$ we solve backward to $a_1=0$ without
further insertions or field corrections. The resulting solution
$\mathcal W_N$ agrees with $\mathcal P_N$ on $[a_N,T]$.
The stability estimate of Proposition~\ref{comp:estimate} controls
both the response of the earlier groups to each insertion and the
accumulation of errors on the way back to zero.

Section~\ref{sec:backward} gives two estimates for the limit
$\mathcal W$. Smooth convergence before $T$ yields a single smooth
Cauchy datum. The uniform estimate \eqref{sym:uniform-tail} on
$[a_N,T)$ preserves the rise of the field over distances $\ell_N$.
Section~\ref{sec:point} establishes regularity
away from $x_*$ and gradient blowup in every neighborhood of $x_*$.
We then reduce the initial speeds of the central groups by moving
the initial surface to $t_{\rm in}$ and impose the divergence
constraints in the whole space. Section~\ref{sec:formation}
concludes the proof of Theorem~\ref{main}.

As in Section~\ref{sec:scales}, the estimates at orders eight and
fourteen hold from the first interval. For each fixed $q\ge8$
we use orders $q,q+6$ at sufficiently large indices.

\subsection{Insertion of the particle groups and the resulting fields}\label{sec:changes}
We choose the particle and field data at each insertion so that
the new groups encounter the waves prescribed in
Section~\ref{sec:optics}.

Let $\mathcal U_0$ have zero density and free waves
\begin{equation}\label{axis:initial}
 R^v(u)=\cA_1\big(\pB_1((u-q_1)/\ell_1)-4\big)
                                  +\Lambda^{ [1] }(u-q_\infty)
\end{equation}
and $L_-^v(x_1+t)=R^v(2X_*-x_1-t)$. Cut off both waves symmetrically
at large distances, keeping their initial values on $|x_1-X_*|\le4$.
For $d_x\ge2$ let $\zeta_i(y)=\zeta_*(y/r_i)$ be the radial cutoff
from Section~\ref{sec:intervals}. For $d_x=1$ set $\zeta_i=1$ and
read $|y|=|y_{\rm act}|=0$ in the spatial regions below. Their
lifts impose no restriction on the auxiliary positions. On the left at $a_i$, add the density
$f^{ \rm add }_{ i,L }=\beta_iG(0)$ from \eqref{one:born}, the primitive
\eqref{one:gauss} in physical units, and the wave profile
\begin{equation}\label{axis:added}
 D(u_L)=\cA_i P_i(Q)+D_i^{ \,v }(u_L-q_\infty),\qquad
                            Q=(u_L-q_i)/\ell_i .
\end{equation}
For $\zeta=1$ or $\zeta_i$ add
\begin{equation}\label{sym:gauss}
 \begin{aligned}
  \delta E_2&=\delta B_3=\zeta(y)D(u_L),\\
  \delta E_1&=\partial_{ x_2 }\zeta(y)\int_{ u_L }^\infty D(v)\dd v,\qquad
  \delta B_1=\partial_{ x_3 }\zeta(y)\int_{ u_L }^\infty D(v)\dd v .
 \end{aligned}
\end{equation}
Cut off the primitives in $3<X_*-x_1<4$ and obtain the right additions
by \eqref{core:side}. For two species the charge primitive vanishes
and the prescription preserves the symmetry of Proposition~\ref{reduction}(b).
Let $D_i^{ \rm free }$ be the free field whose data at $a_i$ are the
entire field change on both sides.

Set $\mathcal P_0=\mathcal U_0$. Evolve each row of the table on
$[a_i,T]$ without further changes.
\begin{center}
\renewcommand{\arraystretch}{1.12}
\begin{tabular}{@{}cll@{}}
\toprule
Solution & State at $a_i$ before the operation & Operation\\
\midrule
$\mathcal U_i$ & $\mathcal U_{i-1}(a_i)$ & Planar insertion ($\zeta=1$)\\
$\mathcal V_i$ & $\mathcal U_{i-1}(a_i)$ & Localized insertion ($\zeta=\zeta_i$)\\
$\mathcal P_i$ & $\mathcal P_{i-1}(a_i)$ & Localized insertion ($\zeta=\zeta_i$)\\
$\mathcal W_i$ & $\mathcal P_i(a_i)$ after insertion & Continue backward to $0$\\
\bottomrule
\end{tabular}
\end{center}
The first two rows start from the same planar state. The third retains
the cutoffs of all previous groups. In every dimension we keep
$\mathcal W_i=\mathcal P_i$ on $[a_i,T]$ and continue it backward
from $a_i$ without changing the data.

On the line the first three rows coincide,
$\mathcal P_i=\mathcal V_i=\mathcal U_i$. Here $V_b=0$ even in
Theorem~\ref{main}\textup{(b)}, since $b$ vanishes near the center.
As in the lift described after Proposition~\ref{reduction}, we retain
the same even factor $l_b(v_3)$
of integral one in every group when $d_v=2$. The fields have only
the components $E_1,E_2,B_3$ and $v_3$ is constant. The product
structure persists in both time directions, also through the
decelerating pulses. All estimates use the same cylinder norms,
including the passive periods.
In particular the equality of the first three rows follows by
induction from identical data at $a_i$ and uniqueness forward.
It does not identify the backward solution on $t<a_i$ with
the solution preceding the addition.

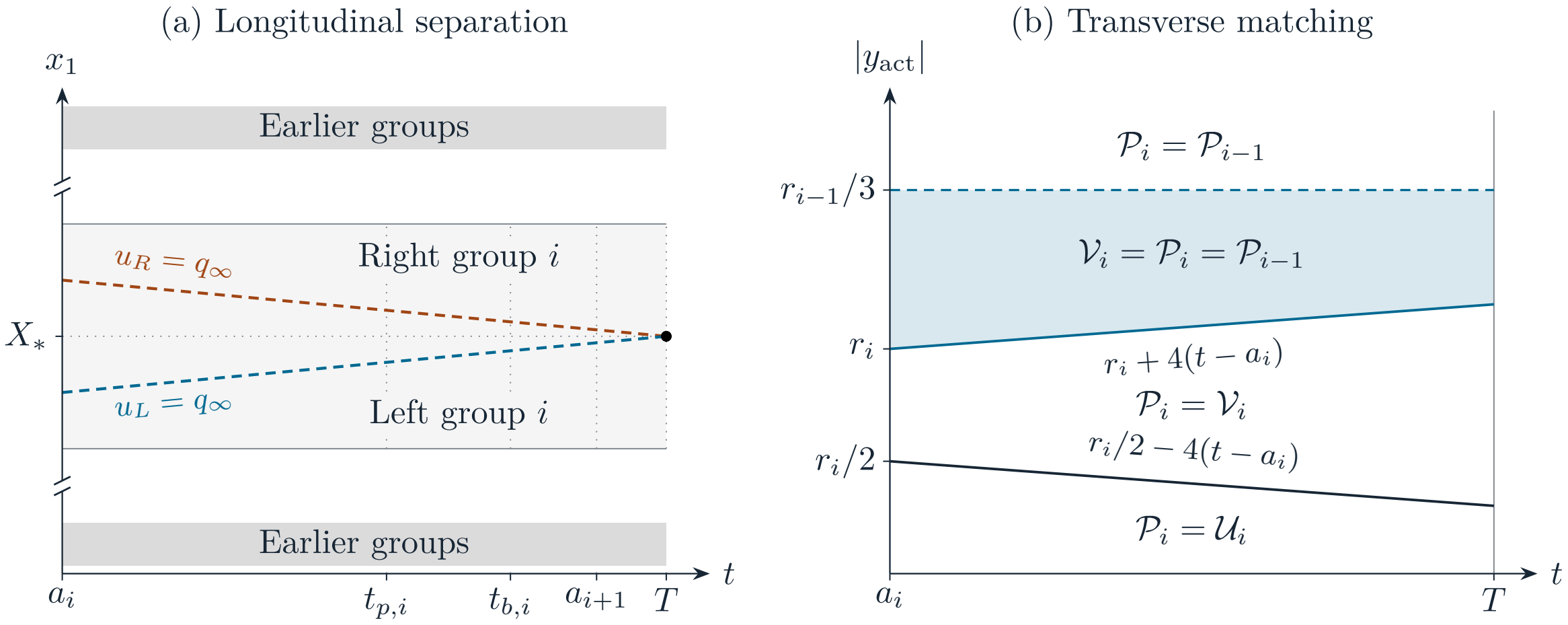
\begin{figure}[!htbp]
\centering
\resizebox{.975\linewidth}{!}{%
\begin{tikzpicture}[x=1cm,y=1cm,>=Stealth,font=\small,draw=VMink,text=VMink,
  axis/.style={->,line width=.45pt},guide/.style={thin,VMink!53},
  ray/.style={densely dashed,line width=.65pt},
  edge/.style={line width=.75pt},tick/.style={inner sep=2pt}]
  % In the central strip the half-width is twice the full travel
  % distance of a unit-speed signal. Breaks suppress the much larger gaps.
  \fill[black!14] (0,.08) rectangle (6.24,.52);
  \fill[black!14] (0,4.38) rectangle (6.24,4.82);
  \fill[black!4] (0,1.29) rectangle (6.24,3.61);
  \draw[guide] (0,1.29)--(6.24,1.29) (0,3.61)--(6.24,3.61);
  \draw[guide,dotted] (0,2.45)--(6.24,2.45);
  \foreach \t in {3.35,4.63,5.52,6.24}{
    \draw[guide,dotted] (\t,0)--(\t,.08) (\t,1.29)--(\t,3.61);}
  \draw[ray,VMrust,line width=.86pt] (0,3.03)--(6.24,2.45);
  \draw[ray,VMblue,line width=.86pt] (0,1.87)--(6.24,2.45);
  \fill (6.24,2.45) circle (1.6pt);
  \node at (3.12,4.60) {Earlier groups};
  \node at (3.12,.30) {Earlier groups};
  \node[fill=black!4,inner sep=1.4pt] at (4.10,3.26) {Right group $i$};
  \node[fill=black!4,inner sep=1.4pt] at (4.10,1.64) {Left group $i$};
  \node[text=VMrust,font=\footnotesize,rotate=-5.31] at (1.16,3.18) {$u_R=q_\infty$};
  \node[text=VMblue,font=\footnotesize,rotate=5.31] at (1.16,1.72) {$u_L=q_\infty$};
  \draw[axis] (0,0)--(6.69,0) node[right] {$t$};
  \draw[line width=.45pt] (0,0)--(0,.85) (0,.96)--(0,3.94);
  \draw[axis] (0,4.05)--(0,5.02) node[above] {$x_1$};
  \foreach \h in {.85,.96,3.94,4.05}
    \draw[line width=.54pt] (-.085,{\h-.042})--(.085,{\h+.042});
  \draw (0,2.45)--(-.07,2.45) node[left,tick] {$X_*$};
  \foreach \t/\lab in {0/a_i,3.35/{t_{ p,i }},4.63/{t_{ b,i }},5.52/{a_{ i+1 }},6.24/T}
    \draw (\t,0)--(\t,-.07) node[below,tick] {$\lab$};
  \node at (3.12,5.68) {\textup{(a)} Longitudinal separation};
  \begin{scope}[xshift=8.55cm]
    \fill[VMblue!15] (0,2.32)--(6.24,2.78)--(6.24,3.96)--(0,3.96)--cycle;
    \draw[guide] (6.24,0)--(6.24,4.78);
    \draw[ray,draw=VMblue] (0,3.96)--(6.24,3.96);
    \draw[edge,draw=VMblue] (0,2.32)--(6.24,2.78)
      node[midway,sloped,below=1pt,font=\footnotesize] {$r_i+4(t-a_i)$};
    \draw[edge] (0,1.16)--(6.24,.70)
      node[midway,sloped,above=1pt,font=\footnotesize] {$r_i/2-4(t-a_i)$};
    \node at (3.12,4.40) {$\mathcal P_i=\mathcal P_{ i-1 }$};
    \node at (3.12,3.29) {$\mathcal V_i=\mathcal P_i=\mathcal P_{ i-1 }$};
    \node at (3.12,1.74) {$\mathcal P_i=\mathcal V_i$};
    \node at (3.12,.45) {$\mathcal P_i=\mathcal U_i$};
    \draw[axis] (0,0)--(6.69,0) node[right] {$t$};
    \draw[axis] (0,0)--(0,5.02) node[above] {$|y_{\rm act}|$};
    \foreach \r/\lab in {1.16/{r_i/2},2.32/r_i,3.96/{r_{ i-1 }/3}}
      \draw (0,\r)--(-.07,\r) node[left,tick] {$\lab$};
    \foreach \t/\lab in {0/a_i,6.24/T}
      \draw (\t,0)--(\t,-.07) node[below,tick] {$\lab$};
    \node at (3.12,5.68) {\textup{(b)} Transverse matching};
  \end{scope}
\end{tikzpicture}%
}
\caption{Separation and localization at step $i\ge2$ (schematic).
\textup{(a)} The new groups lie in $|x_1-X_*|\le2(T-a_i)$.
The dashed lines are reference rays. The gaps to the earlier
groups isolate the current fields with zero data at $a_i$ through
$T$. The free correction $D_i^{\rm free}$ can still reach the
earlier groups. \textup{(b)} For $d_x\ge2$ the shaded overlap
$r_i+4(t-a_i)<|y_{\rm act}|\le r_{i-1}/3$ is a region of agreement
by Lemma~\ref{forward:join}.}
\label{fig:separation}
\end{figure}

Figure~\ref{fig:separation} shows the two spatial comparisons at step
$i\ge2$. By \eqref{sym:distance}, the $x_1$ gap between earlier and new
groups is much larger than $T-a_i$. Their currents with zero field data
at $a_i$ cannot influence the other set by $T$. The free field
$D_i^{ \rm free }$ can still reach the earlier groups. For $d_x\ge2$,
$r_i/r_{ i-1 }=p_i^{ -2 }$ and $T-a_j\ll r_j$ for $j=i-1,i$ give an open
overlap in which we can join $\mathcal V_i$ to $\mathcal P_{ i-1 }$.

Label a particle of the representative distribution by its group and
side. Sums include both sides unless indicated otherwise. The reflection
$\refl$ preserves $x_1$ and $|y|$, so separation estimates apply to both
terms in \eqref{core:proj}. The characteristic equations include $\bg$.

We assume that earlier groups stay in their boxes until this is proved
in Proposition~\ref{forward:step}. Recall
\begin{equation}\label{sym:sum}
           u_L+u_R=2q_\infty+2(T-t).
\end{equation}
For an isolated group we use \eqref{one:inc}, continuing the
incident wave by the connection and final constant. After the
wait its box is
\begin{equation}\label{scales:strip}
   -4<Q/S_i^3<-1/4,\quad -4<U/S_i^4<-1/4,\quad
             |w_2-1|<1/8,\quad |w_3|<1/4 .
\end{equation}
We allow fixed enlargements keeping the negative intervals away
from zero. The length recursion gives
\begin{equation}\label{strips:nest}
       \ell_{ j+1 } S_{ j+1 }^8\ll\ell_j,\qquad
    |q_i-q_{ j+1 }|\ll\ell_j\quad (i>j).
\end{equation}

\begin{lemma}[Separation of the supports]\label{guards}
For the isolated left group, planar or cut off, the particle support,
the $P_i$ correction and the charge primitive satisfy through
$t_{ b,i }$
\begin{equation}\label{sym:reach}
               u_L\le q_i+C_{ p_i }\ell_i S_i^2.
\end{equation}
At $t_{ b,i }$, $Q/S_i^3=-1+o(1)$, $U/S_i^4=-1+o(1)$,
$|w_2-1|<3S_i^{ -2 }$, $|w_3|<1/6$. The particles then stay
in \eqref{scales:strip} through $T$. On these particles, from
halfway through the wait until $T$,
\begin{equation}\label{sym:behind}
                u_L\le q_\infty-c\ell_i S_i^3 .
\end{equation}
The reflected bounds hold on the right. The current, $P_i$
correction and charge primitive on either side have no effect
on the opposite group. On $[a_i,T]$, $i\ge2$, older boxes satisfy
\begin{equation}\label{sym:distance}
           |x_1-X_*|\ge c\ell_{ i-1 }S_{ i-1 }^3\gg T-a_i,
\end{equation}
while the new groups have $|x_1-X_*|\le2(T-a_i)$. Current fields
with zero data at $a_i$ cannot pass between the two sets by $T$.

The additions \eqref{sym:gauss} are divergence free on $|x_1|<2$.
Relative to the incident waves the isolated cutoff data have
extra normalized $H^m_{ Q,y }$ norm $\le\mu_i\Pbd_m(S_i)$ at the
required regular orders. In physical variables, for fixed $m$
and large $i$, and from the start for $m\le14$,
\begin{equation}\label{sym:freedata}
 \sup_{ a_i\le t\le T }\|D_i^{ \rm free }(t)\|_{ H^m_x }
       +\sum_{ \nu=L,R }\|f^{ \rm add }_{ i,\nu }\|_{ H^m_{ x,v } }
       \le\eps_i^{ 2/5 }.
\end{equation}
\end{lemma}

\begin{proof}[Proof\VMproofmark{Lemma}{guards}]
In \eqref{sym:gauss}, the $x_1$ derivatives of the primitives cancel
the transverse divergence term by term. The primitive cutoff is outside
this interval. Derivatives in all suppressed coordinates vanish. For two species $E_2,B_3,B_1$ are even under $\refl$ and
$E_1$ is odd.
For $d_x=1$ both $\delta E_1$ and $\delta B_1$ in \eqref{sym:gauss}
are zero. The separate charge primitive \eqref{one:gauss} remains
for one species. In normalized units its $H^m_{Q,y}$ cost is
$\le \Pbd_m(S_i)\gamma_i\tau_i\omega_i\ell_i^{-1/2}\le \Pbd_m(S_i)\mu_i$
since $\omega_i\ell_i^{-1/2}=\sqrt{\ell_i H_i}=o(1)$.
It vanishes for the pair. The cutoff differences discussed next
occur only for nonconstant $\zeta$.

The isolated incident field on the left includes $P_i$ and both planar
increments $D_i^{ \,v }$. The initial $Z$ therefore contains the charge
primitive and the cutoff changes to the three waves, including the
longitudinal primitive. By \eqref{axis:psmall} the $P_i$ term costs at
most $\mu_i\Pbd_m(S_i)$ in normalized $H^m_{ Q,y }$, including derivatives
on the cutoff. The primitive gains $\ell_i$, and the long part costs
$\ell_i^{ -1/2 }$ in the norm.

For each increment the bound is $\Pbd_m(S_i)\eps_i\GG_i\ell_i^{ -1/2 }=o(\mu_i)$
by \eqref{axis:incrsize} and \eqref{order:scales}. In fact
a longitudinal derivative brings down two factors whose product is
$\ell_i\sqrt{H_{ i+1 }}=2S_{ i+1 }$ on either side of the reflection. This verifies
the bounds required after \eqref{one:gauss}.

In physical variables $\beta_i=\eps_i^{ 1/2-o(1) }$. For a fixed number
of derivatives in \eqref{one:born}, the powers of
$S_i,\tau_i^{ -1 },\ell_i^{ -1 }$ and $\omega_i^{ -1 }$, together with the
profile factors, cost $\eps_i^{ -o(1) }$. The support in $x_1,v$ is bounded
and we can use the full transverse area $20^2$ for every group.
Apply the same bound to the field
increments and the free curl energy estimate to get \eqref{sym:freedata}.
The initial thresholds include the finite list of orders needed from
the outset.

We next follow the particle supports from the end of preparation.
At $S_i$, Proposition~\ref{graph:prep} gives $|Q|\le C(1+S_i)^2$.
The control is bounded, the pulse displaces the particles by
$O(S_i^4d_{ p,i })$, and $Q$ decreases in the wait. This proves
\eqref{sym:reach}. Propositions~\ref{graph:aux} and \ref{opt:thm} give
$U=-(1+o(1))S_i^4$ throughout the wait, hence the stated final position.
The transverse displacement is
$O(S_i/\sqrt{H_i}+\omega_i\cP_i)=o(S_i^{ -2 })$. At most $5d_{ g,i }$ units
of $s_i$ then remain, giving \eqref{sym:behind} and \eqref{scales:strip}.

The same upper bound \eqref{sym:reach} holds for the charge primitive
and for $P_i$. In \eqref{sym:Pupdate} the integrated current vanishes beyond
the rightmost particle position and is extended only to the left.
The other supports are fixed at each order.

To separate the two sides, note that both $u_L$ and $u_R$ are
nonincreasing along any forward path of speed at most one. By
\eqref{sym:sum} and \eqref{scales:tail}, reaching the opposite group
requires a starting offset ahead of $q_\infty$ much larger than
$\ell_iS_i^8$ up to $t_{ b,i }$ and at least $c\ell_i S_i^3$ thereafter.
Lemma~\ref{local}(b) rules this out.

To separate indices, use $X_*-x_1=T-t+q_\infty-u_L$. For earlier boxes,
\eqref{strips:nest} and $2(T-a_i)\le\ell_{ i-1 }(1+7/S_i)$ give
\eqref{sym:distance}. For the new groups, $\ell_i S_i^8=o(T-a_i)$.
Thus fields with zero data at $a_i$ cannot travel between the sets by
$T$, while the older groups may still see $D_i^{ \rm free }$.
\end{proof}

\begin{lemma}[The waves seen by a new group]\label{incident}
Assume earlier planar groups stay in their boxes. In
$\mathcal U_i$ the field on the left is the isolated planar one
on $|Q|\le S_i^6$ through $t_{ b,i }$ and in the box thereafter.
At $a_i$ the right-going component is \eqref{sym:trial} and the
longitudinal one the Gauss primitive. After the wait and until
the next addition, for $|X|\le S_{ i+1 }^8$,
\begin{equation}\label{scales:next}
 R_i^{ \rm out }(q_{ *,i }+\eps_i X)
              =R_{ i+1 }^b(X)+\Lambda^{ [i+1] }
                         (\ell_{ i+1 }X-d_{ i+1 }).
\end{equation}
With $r=u_R-q_\infty$ the incident part of $L_-$ is
\begin{equation}\label{axis:sample}
                  \kappa_i\cA_i+\Lambda^{ [i+1] }(r),
\end{equation}
agreeing with \eqref{one:inc} through the wait and its continuation
thereafter. For $i\ge2$,
\begin{equation}\label{axis:incoming-range}
         r\le2(T-a_i)+C\ell_i S_i^6
                     \le\ell_{ i-1 }(1+8/S_i).
\end{equation}
These are also the incident waves for the isolated cutoff problem
with the extra data of Lemma~\ref{guards}.
\end{lemma}

\begin{proof}[Proof\VMproofmark{Lemma}{incident}]
By symmetry and Gauss' law the longitudinal field on the left is
$E_1=-\int_{ x_1 }^{ X_* }\rho(t,z)\dd z$, which vanishes for the charge
pair. Proposition~\ref{reduction} makes the normalization of $j_2$ in
\eqref{planar} the same in both problems. Right-going waves from the
right family miss the left family, so it suffices to find the right-going
wave on the left and reflect it.

We claim that on $|Q|\le S_i^8$, the right-going wave just before $a_i$
is $R_i^b(Q)+\Lambda^{ [i] }(u_L-q_\infty)$. For $i=1$ this is
\eqref{axis:initial}. Given the claim at $i$, \eqref{axis:added} yields
\eqref{sym:trial}. The older left particles lie behind the new group by
\eqref{sym:distance}. Their charge primitive vanishes at the new group
and their right-going rays from then on remain behind it.

Trace a left-going ray backwards through the wait of group $j$. The
required $u_L$ for an intersection increases. By \eqref{strips:nest}
it already exceeds \eqref{sym:behind} on the last half of the wait.
By the midpoint it has increased by at least
$d_{ w,j }/\sqrt{H_j}\gg\ell_jS_j^8$, so \eqref{sym:reach} excludes
earlier intersections.

For incident $L_-$, $r=2(T-t)+d_i-\ell_iQ\gg\ell_i S_i^8$ through $t_{ b,i }$
on $|Q|\le S_i^6$, and $r\ge c\ell_i S_i^3$ on the later box. Equation
\eqref{scales:tail} gives \eqref{axis:incoming-range}. Thus for $i\ge2$ the
previous reflected coordinate satisfies
\[
 q_{ A,i-1 }\le (d_{ i-1 }+r)/\ell_{ i-1 }
                  \le q_{ c,i-1 }+1+9/S_i
\]
by $d_{ i-1 }=\ell_{ i-1 }q_{ *,i-1 }+d_i$ and Lemma~\ref{axis:traces}.
This precedes \eqref{axis:lead}. Hence \eqref{axis:levels} gives
\eqref{axis:sample}, using \eqref{axis:initial} and \eqref{axis:rise} at $i=1$.
Lemma~\ref{guards} excludes the reflected new corrections and current.
Now $C_i=-c_i-\kappa_i\cA_i$ and \eqref{axis:clock} give \eqref{one:inc}. The
connection ends at $\kappa_i\cA_i+C_{ i+1 }$, and the box never samples the next
variation at $r=O(\ell_i)$. Adding the cutoff differences of Lemma~\ref{guards}
gives the isolated cutoff problem with its own current.

To close the induction, insert
$\ell_i(q_{ *,i }+\eps_iX)-d_i=\ell_{ i+1 }X-d_{ i+1 }$ into
\eqref{axis:transition} to get \eqref{scales:next}. By
\eqref{scales:tail} and \eqref{sym:behind} these rays stay between
the left particles and the center until $a_{ i+1 }$. The wave is constant
on each ray, proving the claim at $i+1$.
\end{proof}

We next determine the field just before group $i+1$ is inserted.
After the wait, the particles of group $i$ have left the region
near the next insertion. The field there can be read along the two
rays. To follow the next group's paths back through this region,
measure time backward from $a_{ i+1 }$. For
$t\in[t_{ b,i },a_{ i+1 }]$ and $|Q-q_{ *,i }|\le1/4$ set
\[
 z=\sqrt{H_i}(a_{ i+1 }-t),\quad
 r=2(T-a_{ i+1 })+2z/\sqrt{H_i}-\ell_i(Q-q_{ *,i })+d_{ i+1 },\quad
 Q_R=(r+d_i)/\ell_i .
\]
Continue $J_i^R$ by $\kappa_i$ for $Q_R>S_i^8$ and set
$\mathcal R_i=R/\cA_i$ here.

\begin{lemma}[The field between two groups]\label{gap}
In $\mathcal U_i$ the region between the indicated point and
the center contains no particles, and
\begin{equation}\label{axis:gapformula}
 \begin{aligned}
 R/\cA_i&=J_i^R(Q)+\Lambda_i(Q)/\cA_i,\qquad E_1=0,\\
 L_-/\cA_i&=J_i^R(Q_R)+\Lambda^{ [i+1] }(r)/\cA_i .
 \end{aligned}
\end{equation}
The field satisfies
\begin{equation}\label{axis:micro}
 \eps_i^{ -1 }|\mathcal R_i|+|\partial_Q\mathcal R_i|
    \le C\GG_i\qquad (|Q-q_{ *,i }|\le\eps_i S_{ i+1 }^8),
\end{equation}
and on each subinterval $J$ of $|Q-q_{ *,i }|\le1/4$,
\begin{equation}\label{scales:collar}
  |\mathcal R_i|\le o(1),\qquad
  \int_J|\partial_Q\mathcal R_i(Q)|\dd Q
                          \le C|J|+\gamma_i\cP_i .
\end{equation}
The variation bound in \eqref{scales:collar} requires only the
corresponding incident bounds,
the regular moment bounds in Lemma~\ref{out:top}(c) and
$|\partial_QG_c|\le\cP_i/\eps_i$ on a phase volume $\le\cP_i\eps_i$
on the bounded interval after $s_0$.
\end{lemma}

\begin{proof}[Proof\VMproofmark{Lemma}{gap}]
Since $T-t\ge\ell_i/2$ and $|u_L-q_\infty|\le\ell_i/4+|d_{ i+1 }|$,
the point is left of $X_*$. Equations \eqref{sym:distance} and
\eqref{sym:behind} exclude particles between the point and the center.
Symmetry gives $E_1=0$, and $R$ keeps its value at $t_{ b,i }$ on the ray.

Trace the $L_-$ ray backwards. In the last half of the wait the left
particles remain behind it by a fixed fraction of $\ell_iS_i^3$.
At the midpoint the value of $u_L$ needed for intersection has increased
by at least $d_{ w,i }/\sqrt{H_i}$, beyond the advance in
\eqref{sym:reach}. Lemma~\ref{incident} covers the previous groups.
Reflection now gives \eqref{axis:gapformula}.

If $Q_R>S_i^8$ the reflected current and correction both vanish there.
For $i\ge2$, $r\le8d_{ g,i }/\sqrt{H_i}+2\ell_i$ puts the ray in
\eqref{axis:incoming-range}, where the preceding level of
\eqref{axis:levels} still applies. For $i=1$ use \eqref{axis:initial}.

In the smaller window, $|\ell_iQ-d_i|\ll d_{ g,i+1 }/\sqrt{H_{ i+1 }}$
so the trace vanishes. Equations \eqref{scales:next} and
\eqref{axis:barebounds} and the absolute slope bound give
\eqref{axis:micro}. On the larger interval, \eqref{sym:trial} and
\eqref{axis:rise} bound the normalized incident value by $o(1)$ and
its derivative by a constant. The bounds on values and velocities give
$\gamma_i\Pbd(S_i)$ for the current correction.

For the variation of that correction, use Lemma~\ref{out:top}(c) on
regular moments. For the compact part, Proposition~\ref{opt:thm}
limits integration to phase volume at most $\cP_i\eps_i$. This cancels
the loss in $|\partial_Q G_c|\le\cP_i/\eps_i$ and proves
\eqref{scales:collar}.
\end{proof}

\subsection{Estimates along forward and backward particle paths}\label{sec:strips}
The stability estimate below needs bounds on the flow derivative in
both time directions. For particles already in a group, we use the
accumulated field bound through its turn. For particles of a later
group followed backward, we first estimate how the auxiliary pulse
carries the path out of the steep part of the incoming wave.

For group $j$ we use the following derivative and variation norms,
\begin{equation}\label{strips:D}
       \wD_j=(\nabla_x,\sqrt{H_j}\nabla_v),\qquad
       |(\delta x,\delta v)|_j=|\delta x|+|\delta v|/\sqrt{H_j}.
\end{equation}
The first propagator on a subinterval is the derivative of the phase flow
between its endpoints.

\begin{lemma}[First variations]\label{strips:prop}
For the isolated group $j$ take either $\zeta=1$ or $\zeta=\zeta_j$
in \eqref{sym:gauss}. On any occupied subarc $[t_0,t_1]\subset
[a_j,T]$, with the field evaluated on the path and $C$ absolute,
\begin{equation}\label{strips:first}
 \int_{ s_j(t_0) }^{ s_j(t_1) }
           \left(1+\frac{\|\nabla_x\FF\|}{H_j}
                    +\frac{|\FF|}{\sqrt{H_j}}\right)\dd s_j
       \le C\,|s_j(t_1)-s_j(t_0)|+C_{ p_j }.
\end{equation}
The first propagators and inverses in \eqref{strips:D} are bounded
by $\cP_j\exp(C|s_j(t_1)-s_j(t_0)|)$. For $t_0\ge a_{ j+1 }$ the
integral is $o(1)$ uniformly along paths starting at $t_0$ in
a fixed enlargement of \eqref{scales:strip}, occupied or not.

For either transverse cutoff and each fixed $m$, physical
$C^m,H^m$ norms of the density and generated field are bounded by
$e^{ C_mS_j }$ for large $j$, including the transported compact
and exterior parts and the incident field on the working region.
One may impose the bounds through order fourteen from the start.
\end{lemma}

\begin{proof}[Proof\VMproofmark{Lemma}{strips:prop}]
By \eqref{scales:times} and \eqref{scales:tail},
$s_j(T)=s_b+4d_g+O(\omega)<s_e$, so the one-group estimates apply up to
$T$. Suppress $j$. During preparation \eqref{one:inc} and
\eqref{scales:input} bound the incident gradient in units of $H$ by
$C|\pB'|+o(1)$ with absolute $C$. During control, pulse, wait and
connection, a $Q$ derivative of the shifted argument brings $\omega/2$,
which compensates even for the pulse derivative by \eqref{order:key}.

By Lemma~\ref{guards} the cutoff changes the normalized field data by at
most $\mu \Pbd_m(S)$ in $H^m_{ Q,y }$, including the longitudinal primitives.
For either cutoff, Propositions~\ref{graph:prep} and \ref{graph:aux}(a) and
Sobolev embedding give
\[
 \frac{|\nabla_x(\cA Z^0)|}{H}
   \le |\partial_Q Z^0|+\ell|\nabla_y Z^0|\le\mu\cP ,
\]
Here $Z^0=Z$ up to $s_0$, and the integral is
$O((1+S)\mu\cP)=o(1)$. After $s_0$ the test paths of both parts satisfy
\eqref{cone:receiver} by Proposition~\ref{graph:aux}(b). By
\eqref{opt:map} the actual paths stay in the corresponding moving
boxes. On each such subarc, \eqref{cone:D} and \eqref{opt:imp} give
\[
 \int\frac{|\nabla_x(\cA W)|}{H}\dd s
 \le\frac{1+\ell\mu}{\eps}
      \int |W(s,Q(s),y(s))|_{ *,1 }\dd s
 \le C\ell^{ 2/5 }.
\]
Equations \eqref{one:inc} and \eqref{opt:sup} bound the field itself,
including the pulse of amplitude $O(\cA S^{ 16 })$. This proves
\eqref{strips:first}. Put $Y=\delta v/\sqrt H$. In the full cylinder
coordinates of Proposition~\ref{reduction}(b) we have
\[
  (\delta x)'=Y,\qquad
  Y'=\frac{(\delta x\cdot\nabla_x)(K_\FF+\bg)}{H}
               +\frac{Y\times B}{\sqrt H}.
\]
Projection gives $(\delta x_{\rm act})'=\pi Y$ on the physical
coordinates. In particular on the line $(\delta x_1)'=Y_1$,
$\nabla\bg=0$, and no transverse spatial derivative occurs in
the second equation.
The velocities are bounded and $\|\nabla\bg\|_\infty/H=O(1)$.
Thus the matrix norm is bounded by a constant times the integrand
of \eqref{strips:first}. Gronwall's inequality gives
\[
 |(\delta x(t_1),\delta v(t_1))|_j
 \le \exp\!\big(C|s_j(t_1)-s_j(t_0)|+C C_{p_j}\big)
       |(\delta x(t_0),\delta v(t_0))|_j
\]
and the same estimate with $t_0,t_1$ interchanged. Choose the
thresholds to include $e^{C C_{p_j}}$ in $\cP_j$.

For $t_0\ge a_{ j+1 }$ the pulse is over and $O(\omega)$ units of $s$
remain by \eqref{scales:tail}. Surround the prescribed enlargement of
\eqref{scales:strip} by a second one with fixed positive margins in
$(Q/S^3,U/S^4,w)$, still keeping both negative intervals away from
zero. Up to first exit from this second box, \eqref{one:paths} and
the field bounds give $U'=O(1)$ and $|w'|\le C(H^{-1/2}+\omega)$.
Hence $|\Delta U|\le C\omega$, $|\Delta Q|\le C\omega S^4$ and
$|\Delta w|=o(1)$. This precludes exit even for initial points
on the boundary of the first box. Since $Q'=U\le-cS^4$, apply
\eqref{opt:slices} directly to
$Q(s)$. The integral of $\sup_y|W(s,Q(s),y)|_{ *,1 }$ is at most
$\eps\ell^{ 2/5 }$, giving the earlier gradient estimate. The remaining
terms all integrate to $o(1)$.

Reconstructing the density from a graph divides by $-V_\varsigma$.
For either cutoff, $V_Q$ stays close to $\partial_Qv_*$, bounded by an
absolute constant in the linear core and far tails. Between them,
the outward speed stays away from zero, bounding the transit time at
fixed order. The remaining term in $d_V$ is small. Thus
$\int_0^{ S_j }|d_V|\dd s_j\le CS_j+C_{ p_j }$ and \eqref{graph:evolution}
gives $-V_\varsigma\ge e^{ -CS_j-C_{ p_j } }$.

On subsequent regular graphs the same equation holds with the actual speed.
By \eqref{opt:ext} the changes in $V_Q$ and $V_{ w_2 }$ in $d_V$ are
$O(\ell_j^{ 1/4 })$, and the change in $V_{ w_3 }$ is $O(\mu_j\ell_j^{ 1/4 })$.
Since $F_{ \perp,U }=O(\omega_j^2\cP_j)$, Proposition~\ref{graph:aux}(a) bounds
the remaining integral of $|d_V|$ by a constant depending on the order $p_j$. Thus the lower bound persists
up to a constant factor.

At fixed order, \eqref{opt:high} and scaled Sobolev embedding bound
the implicit differentiation cost by $e^{ C_mS_j }$. This also bounds
$G_c$. Use curl energy for the generated field and
\eqref{scales:input} for the incident field. The supports are bounded,
and physical derivatives cost fixed powers of $\ell_j^{ -1 },\omega_j^{ -1 }$.
Choose the initial thresholds to include orders through fourteen.
\end{proof}

We trace test particles in $\mathcal U_i$ backwards, including paths
outside the occupied set. During the connection a dot denotes a
derivative in $z$ from Lemma~\ref{gap}.

\begin{lemma}[Backward passage of the later particles]\label{strips:incoming}
In $\mathcal U_i$ follow a test particle back from $a_{ i+1 }$ with
\begin{equation}\label{strips:nextbox}
 |Q_{ i+1 }|\le S_{ i+1 }^6,\quad |U_{ i+1 }|\le S_{ i+1 }^5,\quad
 |w_2-1|\le4S_{ i+1 }^{ -2 },\quad |w_3|\le1/5 .
\end{equation}
Down to $a_i$ it stays strictly within $|Q_i|\le S_i^6$,
$|U_i|\le S_i^5$, $|w_2-1|<3S_i^{ -2 }$ and $|w_3|<1/4$.
In fact $|w_3(t)-w_3(a_{ i+1 })|\le(a_{ i+1 }-t)\|\bg\|_\infty$.
On every subarc first propagators and inverses in physical units
are bounded by $e^{ CS_i }$ with absolute $C$. Suppress $i$ on the
current scales and put $S'=S_{i+1}$, $z_0=35/\sqrt\GG$.
A dot denotes differentiation in $z=\sqrt H(a_{i+1}-t)$.
\begin{enumerate}
\item On $0\le z\le4d_g$, $Q=q_*+O(d_g^2)$, $U=O(d_g)$ and
\begin{equation}\label{axis:constant}
        \mathcal R_i(Q)=\kappa_{ i+1 }\eps\GG
          \quad(q_{ A,i }\le Q\le q_*+C d_g^2).
\end{equation}
On $[0,z_0]$, $Q\ge q_*-C\eps(S')^6$ and
\begin{equation}\label{axis:departure}
     Q(z_0)-q_*\ge c\eps^{ 7/10 }/\GG\gg\eps(S')^8 .
\end{equation}
\item On two successive intervals covering $[z_0,4d_g]$ we have,
respectively,
\begin{equation}\label{back:divide}
       Q-q_*\ge c\eps^{ 7/10 }/\GG,\qquad
                             \dot Q\le-c\sqrt\kappa\,d_g .
\end{equation}
The path returns across $q_A$ before $4d_g$. From $z_0$ until
return the outgoing derivative vanishes. Its absolute integral
thereafter up to $4d_g$ is bounded by
$C(d_g^2+\gamma\cP)/(\sqrt\kappa\,d_g)$.
\item At $a_i$,
\begin{equation}\label{back:tail}
       Q_i=-(1+o(1))S_i^5,\qquad U_i=(1+o(1))S_i^4 .
\end{equation}
Before the pulse $U=(1+o(1))S^4\ge S^4/3$ and
$Q(S)=-(D+o(1))S^4$. Along the path
$\int_{ s_0 }^{ s_b }|\partial_Q W|\dd s\le\cP\ell^{ 1/4 }$.
The total change in transverse velocity is
$O(S/\sqrt H+\omega\cP)$. For the dynamic field of $\mathcal U_i$
along the path, with $z_*=s_b+4d_g$,
\begin{equation}\label{back:slow}
 \int_{z_0}^{z_*}(1+z-z_0)\frac{|\DOne\FF|}{H}\dd z\le CS^{-1},
 \qquad \sup_{[z_0,z_*]}\frac{|\FF|}{\sqrt H}=o(S^{-10}).
\end{equation}
\end{enumerate}
\end{lemma}

\begin{proof}[Proof\VMproofmark{Lemma}{strips:incoming}]
We follow the particle backward from $a_{i+1}$ to $a_i$ and then
estimate the field along this path.

\proofstep{Exit from the region of large slope}\label{step:incoming-exit}
At $a_{i+1}$ we have $|Q-q_*|\le\eps(S')^6$ and
$|U|\le\eps\sqrt\GG(S')^5$. The pulse \eqref{axis:lead} moves the
path out of the region of slope $O(H\GG)$ by $z=z_0$.
Put $\kappa=\kappa_i$ and $\nu=\nu_i$. In the empty region
of Lemma~\ref{gap},
\[
 \dot Q=-U,\qquad\ddot Q=w_2(\mathcal R_i(Q)+L_-/\cA),\qquad
 Q_R-q_c=d_i/\ell-q_c+r/\ell .
\]
The incoming clock is $s_b+4d_g-z+\omega Q/2$. With $r\ge3\ell/4$,
\eqref{axis:clock} and \eqref{scales:tail} give
$\lambda_{ i+1 }(r)\le S'/4+O(1)<S'$. The path therefore samples only
the constant part of the next prescription. Equations \eqref{axis:ahead},
\eqref{scales:collar} and the connection estimates bound both
normalized fields absolutely. Integrating up to first exit gives
$w_2=1+O(S^{ -2 })$, $|Q-q_*|\le Cd_g^2$ and $|U|\le Cd_g$, excluding
that exit.

Throughout $|Q-q_*|\le Cd_g^2$, since $d_g^2\ll(S')^{-9}$,
$|\ell Q-d_i|\le C\ell d_g^2+|d_{ i+1 }|\ll d_{ g,i+1 }/\sqrt{H_{ i+1 }}$.
The trace $\Lambda_i$ then vanishes and \eqref{axis:levels} yields
\eqref{axis:constant}.

On $0\le z\le z_0$ use the faster clock $l=\sqrt\GG z$ and put
\[
 Z=Q_{i+1}=(Q-q_*)/\eps,\qquad
 \chi_i=S'(Q_R-q_c-1),\qquad \cJ_i^{\rm a}=\eps^{-3/10}/\GG .
\]
By \eqref{scales:tail} and Lemma~\ref{axis:traces},
$-o(1)\le\chi_i(0)\le8$. Since $\omega\sqrt\GG=2S'$,
\[
 \partial_l Z=-U/(\eps\sqrt\GG),\qquad
 \partial_l\chi_i=1-S'\eps\partial_l Z=1+o(1).
\]
Thus $34\le\chi_i(35)\le44$ and the pulse is traversed once.
At each fixed $l\in[0,35]$, throughout the region
$|Q-q_*|\le Cd_g^2$, $Z\ge-(S')^8$, equations \eqref{axis:gapformula},
\eqref{axis:levels}, \eqref{scales:next} and \eqref{sym:bare} give
\begin{equation}\label{back:fast}
 \frac R{\cA_{i+1}}=\pB_{i+1}(Z)-4+e_{i+1}(Z),\qquad
 \frac {L_-}{\cA_{i+1}}=4-e_{i+1}(0)+\cJ_i^{\rm a}\psi_a(\chi_i).
\end{equation}
Indeed $Q_R-q_c=1+O(1/S')$, $\Lambda^{[i+1]}(r)=C_{i+1}
=-c_{i+1}-\kappa_{i+1}\cA_{i+1}$ and
$\cA_{i+1}/\cA=\eps\GG$. For $Z>(S')^8$ the first formula follows from
\eqref{axis:constant} by extending $e_{i+1}$ by zero to the right.
This extension is smooth with $\|e_{i+1}\|_{C^1}\le(S')^{-17}$
by \eqref{axis:barebounds}.

Since $\partial_l^2 Z=w_2(R+L_-)/\cA_{i+1}\ge-C$,
the initial bounds $|Z(0)|\le(S')^6$, $|\partial_l Z(0)|\le(S')^5$
give $Z\ge-C(S')^6$ up to first exit, excluding exit through the
lower endpoint. The pulse has positive integral and ends a fixed
time before $l=35$. As $\cJ_i^{\rm a}=\eps^{-3/10+o(1)}$,
integration gives $Z(35),\partial_l Z(35)\ge c\cJ_i^{\rm a}$.
This proves \eqref{axis:departure} and
$\dot Q(z_0)\ge c\eps^{7/10}/\sqrt\GG$.
At fixed $l$, $\partial_Z\chi_i=-S'\eps$. Hence \eqref{back:fast}
gives $|\DOne\FF|/H_{i+1}\le C$ and
$|\FF|/\sqrt{H_{i+1}}\le C\omega_{i+1}(1+\cJ_i^{\rm a})=o(1)$.
In the units of \eqref{strips:D} at $i+1$ the variational matrix
is bounded for $0\le l\le35$, also with the static force restored.

\proofstep{Return from the right}\label{step:incoming-return}
Before the connection the incoming component is nonnegative by
\eqref{axis:ahead} since $C_{ i+1 }>0$ by
Proposition~\ref{axis:closed} and \eqref{axis:barebounds}.
Consequently $Q$ stays above $q_{ A,i }$. For
$2\omega\le z\le z_-=(5/2-2\nu)d_g$ we have $Q_R-q_c\ge3$,
so $L_-/\cA=\kappa+C_{ i+1 }/\cA$ and
$\ddot Q=\kappa(1+o(1))$. The earlier interval of length
$2\omega\ll\kappa d_g$ has bounded acceleration. On
$[z_-,z_+]$, $z_+=(5/2+2\nu)d_g$, $|\ddot Q|\le3$.
Since $\omega|Q|\ll\nu d_g$, this interval contains the entire
transition. Hence $|\dot Q(z_+)-\dot Q(z_-)|\le3(z_+-z_-)\le\kappa^2d_g$.
Integrating and using $\kappa<1/100$ gives
\[
 \kappa d_g^2<Q(z_+)-q_*<5\kappa d_g^2,\qquad
             \kappa d_g<\dot Q(z_+)<4\kappa d_g .
\]
After the transition $L_-/\cA_i=-c_i/\cA_i-5=-1+o(1)$ and
$-6/5\le\ddot Q\le-4/5$ by \eqref{scales:collar}. At $4d_g$ this
bounds $(Q-q_*)/d_g^2$ above by
$5\kappa+4\kappa(3/2-2\nu)-(2/5)(3/2-2\nu)^2<0$.
End the first interval in \eqref{back:divide} at the downward crossing
of $q_*+\kappa d_g^2/2$. Positivity of $\dot Q$ through the transition
and concavity afterwards give the displacement bound until then.
On the decreasing arc integrate the acceleration bound against
$-\dot Q$. The drop of at least $\kappa d_g^2/2$ from the maximum gives
the required return speed, and the path crosses $q_{ A,i }$ from above.

Return to the units of group $i$. On $[z_0,4d_g]$ we have
$Q_R-q_c\ge1+34/S'$, beyond the support in \eqref{axis:lead}.
At fixed $z$, $\partial_Q Q_R=-1$, whereas along the path
$\dot Q_R=2/\omega-\dot Q\ge1/\omega$. Proposition~\ref{axis:closed}
and \eqref{axis:ahead}--\eqref{axis:levels} give
\[
 \int_{z_0}^{4d_g}|(J_i^R)'(Q_R(z))|\dd z
    \le\omega\int_{q_c+1+34/S'}^{q_c+3}|(J_i^R)'(u)|\dd u
    \le 2C_{p_i}\omega .
\]
The normalized trace in \eqref{axis:gapformula} has $Q$ derivative
$O(\omega/(\nu d_g))$ supported on $[z_-,z_+]$, of length $4\nu d_g$.
Thus \eqref{order:key} gives
\[
 \int_{z_0}^{4d_g}|\partial_Q(L_-/\cA)|\dd z
       \le C(1+C_{p_i})\omega\le C\ell^{9/10}.
\]
The outgoing derivative vanishes until return by \eqref{axis:constant}.
On the return, change variables to $Q$. The speed lower bound and
\eqref{scales:collar} give the integral bound
$C(d_g^2+\gamma\cP)/(\sqrt\kappa d_g)=o(1)$, controlling both propagators.

\proofstep{Backward passage through the pulse and preparation}
Use Lemma~\ref{incident} up to first exit from $|Q|\le S^6$.
By \eqref{opt:sup} and $-5+\sup\pB<0$ the acceleration is $\le-c$
from $s_0$ to $s_b$. Indeed, while $|U|\le S^5$, both the argument
shift in \eqref{one:inc} and the change in $w_2$ are $O(\omega\cP)$
by \eqref{one:paths} and $|c_i|\le6\cA_i$.
The wait and pulse displace the particle by
$O(S^{ -2 }+I d_p)=o(1)$. Backward integration gives speed $(1+o(1))I$
before the pulse. Back to $s_0$ it exceeds $I/2$ and $|Q|=O_p(I)$.
Then \eqref{opt:slices} gives
$\int_{ s_0 }^{ s_b }|\partial_QW|\dd s\le\ell^{ 2/5 }$ on this path.

Before $s_0$ the force changes $U$ by at most $C_p(1+S)\ll I$
and the displacement is at most $C_p(1+S)I\ll S^6$.
The transverse change is $O(S/\sqrt H+\omega\cP)$ by
\eqref{one:paths}, with $\dd w_3/\dd t=-V_b'(y_3)$.
Since $4(S')^{-2}+O(S/\sqrt H+\omega\cP)<3S^{-2}$, the
transverse bounds are strict. Just before the pulse $Q=q_*+o(1)$.
Integrating $U=(1+o(1))S^4$ backwards gives
$Q(S)=-(D+o(1))S^4$ and \eqref{back:tail}.

\proofstep{The weighted field estimate along the path}
On the connection we use the two slope integrals from
Step~\ref{step:incoming-return}. The
weight in \eqref{back:slow} stays bounded back to $s=S$.
The pulse and wait have length $O(S^{-1})$, and differentiating
the shifted pulse in $Q$ costs $O(\omega S^4d_p^{-2})=o(1)$.
Before the pulse $U\ge S^4/3$, so the time spent in
$\supp\pB'\subset[-2S,2S]$ is $O(S^{-3})$. During preparation
$Q\le Q(S)$ lies in the left tail, where \eqref{scales:input}
and Proposition~\ref{graph:prep} bound $|\DOne\FF|/H$ by $CS^{-10}$.
Together with Proposition~\ref{graph:aux}(a) and the bound on
$\partial_Q W$, this gives
\[
 \int_{z_0}^{z_*}(1+z-z_0)\frac{|\DOne\FF|}{H}\dd z
 \le C\left(\frac{d_g^2+\gamma\cP}{\sqrt\kappa\,d_g}
  +\ell^{9/10}+S^{-1}+S^{-3}+\cP\ell^{1/4}+(1+S)^2S^{-10}\right)
 \le CS^{-1}.
\]
The dynamic field satisfies $|\FF|/\sqrt H\le\omega\cP$ on
this interval. The static force adds at most
$C(1+S)^2\|V_b''\|_\infty/H=o(S^{-10})$ to the weighted gradient
integral. Gronwall in the units of \eqref{strips:D} now costs
$e^{CS}$ on every subarc in either direction. Combining the clocks
and returning to physical units preserves this bound since
$\log H_{i+1}=o(S_i)$.
\end{proof}

\subsection{Stability on one interval}
We compare with the motion that already includes the preceding
additions. In the box of an old group $j$, that motion is still
close to the isolated one. This allows us to estimate the induced
current by transporting its large density gradients along nearby
paths. Use a reference field whose difference from the isolated
field in that box is supported in time after $a_{ j+1 }$, piecewise
smooth, and has $C^1_x$ norm at most
\begin{equation}\label{strips:small}
                         2\eps_{ j+1 }^{ 1/10 }.
\end{equation}
Write $\bar\FF$ for this field and $\bar f_j$ for the densities it
transports. For each old group $j<i$ we require that $\bar f_j$ and its
compact and exterior parts agree at $a_{j+1}$ with their isolated
counterparts. Derivatives are physical unless otherwise indicated.
The new field change has $C^1_x$ norm at most $C\nu$ on the comparison
interval. In applications $\bar\FF$ and $\bar f_j$ are those of
$\mathcal U_n$ in the following two cases.
\begin{enumerate}
\item $I\subset[a_i,T]$, $n=i-1\ge1$, $\nu=\eps_i^{ 1/10 }$.
Use groups $1,\ldots,n$ in their boxes.
\item $I\subset[a_i,a_{ i+1 }]$, $n=i$, $\nu=\eps_{ i+1 }^{ 1/10 }$.
Include group $i$ with its isolated planar density and its compact
and exterior parts. When needed, include the test paths of
Lemma~\ref{strips:incoming}. For these use the planar field in
the gap and on the indicated region, with spatial $C^2$ bound
$e^{ C_2S_i }$.
\end{enumerate}
Use a phase norm for each side of each group and sum their currents
in Maxwell's equations. Split $I$ whenever a group reaches $s_0$ on
its clock. From that time the compact and exterior reference gradients
require different estimates. Set $S_*=S_n$ and use physical time on
each subinterval.

\begin{lemma}[Paths under a small change of field]\label{strips:g}
The first propagator bounds of Lemma~\ref{strips:prop} persist
on changed paths meeting the reference supports or gradients.
In case \textup{(a)} the old groups stay in their enlarged boxes.
In \textup{(b)} test paths have propagators and inverses bounded
by $e^{ CS_i }$. An initial or terminal distance $d_0\le C\nu$
gives physical displacement at most
$e^{ CS_* }(d_0+\sup_I\|\FF-\bar\FF\|_{ C^1 })$ throughout, using
field norms only on the indicated regions.

For each reference part put $g_{ 0,j }=H_j^{ -1/2 }|\wD_j\bar f_j|$.
On the volume preserving flow of the changed field, restrict to
complete paths in the comparison interval meeting $\{g_{ 0,j }>0\}$.
There are measurable $g_j\ge g_{ 0,j }$ and $W_j>0$ on these paths
such that in \eqref{proj:pair}
\begin{align}
 J_{ 1,j }&\le\cP_j\beta_j,\qquad J_{ 2,j }\le\cP_j,
                                                      \label{strips:W}\\
 g_j(r,\Phi_r z)&\le
    \cP_j\exp(C\sqrt{H_j}|t-r|)g_j(t,\Phi_t z)
                                      \qquad (t,r\in I). \label{strips:gtrans}
\end{align}
Set $g_j=0$ on other paths. In \textup{(a)} these bounds also hold
with $g_{0,j}=H_j^{-1/2}|\wD_j f_j|$ if the same $C^1_x$ bound on the
field change holds from $a_i$ through $\sup I$ and the changed field
transports $f_j$ from $\bar f_j(a_i)$. Then
\begin{equation}\label{strips:oldfirst}
       \sup_I\sum_{ j<i }\|\nabla_v f_j\|_\infty
                           \le e^{ C S_{ i-1 } },
\end{equation}
independently of higher reference norms. The constants at $j$
are independent of the number of intervening intervals. The
bounds hold in both time directions.

For the isolated reference gradients alone, \eqref{strips:W}
and \eqref{strips:gtrans} hold on any measurable family of
paths of a volume preserving $C^1$ flow satisfying the following
condition. On meeting a nonzero gradient each path stays within
$e^{ -K S_j }$ of the reference trajectory through the meeting
point on the interval of comparison, with $K$ sufficiently
large and fixed. No derivative bound on this flow is needed.
One may include errors $\le e^{ -10S_j }$ in the scaled gradients
on paths with bounded velocities, using weight one for the errors.
\end{lemma}

\begin{proof}[Proof\VMproofmark{Lemma}{strips:g}]
Compare group $j$ with its isolated motion, using the full planar field
with $j=i$ for the test paths in (b). On every subarc, Lemmas~\ref{strips:prop}
and \ref{strips:incoming} bound the first propagators by $e^{ CS_j }$
in physical units and the second field derivatives by $e^{ C_2S_j }$.
Let $d_0$ be the distance at the starting endpoint and $\Delta$ the
$C^1$ norm of the field perturbation. Variation of constants bounds
the maximum displacement $D$ by
\[
 D\le e^{ CS_j }(d_0+\Delta+e^{ C_2S_j }D^2).
\]
Assume $d_0+\Delta\le C\eps_{ j+1 }^{ 1/10 }$. While
$D\le\eps_{ j+1 }^{ 1/20 }$ the inequality gives
$D\le2e^{ CS_j }(d_0+\Delta)$, improving the bound since
$S_{ j+1 }/S_j\to\infty$. The first-variation matrices differ by at
most $C(\Delta+e^{ C_2S_j }D)$. This remains small after multiplication
by $e^{ CS_j }$, so we absorb the Duhamel error on each subarc. The
propagators in both directions differ by at most
$e^{ C'S_j }(d_0+\Delta)$. Changing to the units of \eqref{strips:D}
only changes the exponent constant. Choose $p_1$ to fit the errors
inside the box margins at every index.

To compare with $\bar\FF$ directly, subtract the equations on the
common tube. The earlier change \eqref{strips:small} and the isolated
Taylor remainder cost at most
$2\eps_{ j+1 }^{ 1/10 }+Ce^{ C_2S_j }\eps_{ j+1 }^{ 1/20 }$ times the separation.
This coefficient is small after propagation and can be absorbed,
leaving the new field change on the right.

To estimate the current both at fixed position and along a path,
we transfer the graph and fold estimates from a single nearby isolated
orbit. For the isolated density or its indicated part $f_j^{\rm iso}$
we have, on a slightly enlarged support,
\begin{equation*}\tag{\theequation a}\label{strips:gradient-close}
 H_j^{ -1/2 }|\wD_j(\bar f_j-f_j^{ \rm iso })|
                         \le e^{ -10 S_j }.
\end{equation*}
Both densities of an old part agree at $a_{ j+1 }$. Pull them back to
this time and compare the inverse maps and their derivatives. The
isolated $C^2$ bound and $e^{ CS_j }\eps_{ j+1 }^{ 1/10 }\ll e^{ -10S_j }$
give the claimed estimate. In (a), the change at $a_i$ keeps the field
in the box within $O(\eps_{ j+1 }^{ 1/10 })$ of the isolated field, so the
same estimate applies to the changed old densities. For the current
group use Lemma~\ref{incident}.

Transport the labels at $S_j$ with smooth extension by zero. This
bounds the $C^1$ norms of the changed old densities by $e^{ CS_j }$
independently of higher reference norms. Summing gives
\eqref{strips:oldfirst}.

Select one isolated orbit for each changed path meeting $\{g_{0,j}>0\}$.
Enumerate a countable dense set of times including the endpoints of
each piece. Continuity on each piece makes the first entry with
$g_{0,j}>0$ a measurable choice.

For $j<i$ pull the selected point back to $a_{j+1}$ along the flow
transporting the selected density. For $\bar f_j$ use the reference
flow throughout. For $f_j$ in \textup{(a)} use the changed flow back
to $a_i$ and then the reference flow to $a_{j+1}$. Follow the isolated
orbit from this common label. The comparison above, starting at
$a_{j+1}$ with zero separation, applies to either transport. In the
case of $\bar f_j$ also compare the changed and reference paths from
their meeting point in both time directions. For $j=i$ take the isolated
orbit through the selected point. In all cases the distance from the
changed path to the chosen orbit is at most $e^{CS_j}\eps_{j+1}^{1/10}$
throughout $I$. Let $b(t)$ be the norm of the isolated scaled gradient
on this orbit. By
\eqref{strips:gradient-close} and the isolated $C^2$ bound,
\[
 |g_{ 0,j }(t,\Phi_t z)-b(t)|\le2e^{ -10S_j },\qquad
 b(r)\le\cP_j e^{ C\sqrt{H_j}|t-r| }b(t),
\]
the latter by transport and Lemma~\ref{strips:prop}. The choice
$g_j=g_{ 0,j }+e^{ -8S_j }$ on the selected paths now gives \eqref{strips:gtrans}
even at times when the gradient is zero. All selected paths have
bounded velocities.

On a regular graph take $W_j=1$ and argue as in the proof of
Proposition~\ref{graph:prep}(c). Up to $s_0$ and later on exterior graphs,
the gradient in the variables of \eqref{graph:moment} involves
$\Psi_z$ and $(1,V_z)\Psi_\xi/V_\xi$.
The regular estimates and \eqref{opt:ext} bound first derivatives
polynomially. Strict monotonicity lets us change from $U$ to $\xi$,
canceling $1/V_\xi$. The factor $\omega_j$ in the physical
measure cancels $\omega_j^{-1}$ in $g_{0,j}$, since
$\ell_j\sqrt{H_j}=\omega_j$. For example, on the line write
$f_j^{\rm iso}=f_j^p l_b(v_3)$. Then
\[
 H_j^{-1/2}|\wD_j f_j^{\rm iso}|
 \le l_b\big(H_j^{-1/2}|\DOne f_j^p|
             +|\nabla_{v_1,v_2} f_j^p|\big)+|l_b'|\,|f_j^p|.
\]
At fixed $x_1$, the last term integrates to at most
$\|l_b'\|_1\cP_j\beta_j\omega_j$ by the polynomial $U$ range,
bounded $w_2$ support and transport. The first term uses $\int l_b=1$.
The comparison interval is bounded, so \eqref{strips:gradient-close}
gives \eqref{strips:W}.

For the compact part after $s_0$, \eqref{opt:start} and first
variations give $g_{ 0,j }\le\cP_j\beta_j/(\omega_j\eps_j)$. Keep the
selected orbit's label $\theta$ fixed. In $(Q,U,w)$ the displacement is
$o(\eps_j)$ even after polynomial losses, so enlarge the band in
\eqref{opt:proj}. Evaluating $p_\theta$ at the current transverse
coordinates costs $O(\cP_j\eps_j)$ by Propositions~\ref{graph:aux}(b)
and \ref{opt:thm}(b).

Choose $a=\cP_j\eps_j$ large enough for both errors. Then
$W_j=a+|p_\theta|$ is at least half its counterpart on the test path
with $\xi=0$, even at a zero of the gradient. With
$\dd v=\omega_j\dd U\dd w$ and $\dd t=\dd s_j/\sqrt{H_j}$, apply
Lemma~\ref{proj:fold} at order $m_j$ and \eqref{proj:column} to get
\[
 \begin{aligned}
 J_{ 1,j }&\le\cP_j\left(
  \frac{\beta_j}{\omega_j\eps_j}\omega_j a^{ 1-1/m_j }
                       +e^{ -8S_j }\right)
                 \le\cP_j\beta_j\eps_j^{ -1/m_j },\\
 J_{ 2,j }&\le\cP_j H_j^{ -1/2 }(1+|\log\eps_j|).
 \end{aligned}
\]
The gradient floor costs only bounded velocity volume times
$\cP_j e^{ -8S_j }$. Equation \eqref{order:scales} allows both losses
in $\cP_j$.
For $d_x=1$ the fold estimate here is in $U$ at fixed $w_2$,
with a bounded $w_3$ interval in the lift. The term with $l_b'$
is bounded on the same band by the displayed bound for $g_{0,j}$.
The reciprocal weight is integrated in time. Thus neither $J_{1,j}$
nor $J_{2,j}$ requires transverse spatial concentration.

For the last assertion of the lemma, the proof of \eqref{strips:W}
uses only the displacement between paths. By Lemma~\ref{strips:prop}
choose $K$ so that $e^{ -K S_j }$ times the reference $C^2$ bound is
at most $e^{ -20S_j }$ and a physical displacement $e^{ -K S_j }$ is
$o(\eps_j)$ in scaled position and velocity. Compare $g_{ 0,j }$ with
the gradient along the reference path from the meeting point. The
floor $e^{ -8S_j }$ gives \eqref{strips:gtrans}. Since the reference
derivatives of $p_\theta$ are polynomially bounded, the enlargement in
\eqref{opt:proj} covers their error as well. With bounded velocities,
estimate the other gradient errors separately by $e^{ -8S_j }$ on
the entire path.
\end{proof}

For each required derivative order $q$ assume
\begin{equation}\label{comp:resources}
   \sup_I\left(\|\bar\FF\|_{ C^q }
        +\sum_{ j\le n }\|\bar f_j\|_{ C^q }\right)
                          \le e^{ C_q S_* }
\end{equation}
and the corresponding $L^2$ bounds. Start at either end $t_0$
of $I$. Put $r_j=f_j-\bar f_j$ and in case (b) allow a density
$r_+$ on the test paths with zero reference. In (a) set $r_+=0$.
In the lifted coordinates, with
$\cT_\FF=\partial_t+v\cdot\nabla_x+(K_\FF+\bg)\cdot\nabla_v$,
\begin{equation}\label{comp:eq}
 \begin{gathered}
   \Delta\FF=D+F,\quad \FF=\bar\FF+\Delta\FF,\qquad
   \cT_\FF r_j=-K_{ \Delta\FF }\cdot\nabla_v\bar f_j,\qquad
   \cT_\FF r_+=0,\\
   \partial_t F_E=\curl F_B-\Pi\int v(r_++\textstyle\sum_j r_j)\dd v,
   \qquad \partial_t F_B=-\curl F_E .
 \end{gathered}
\end{equation}
The prescribed field $D$ will be $D_i^{ \rm free }$ in (a) and
zero in (b). Only its spatial norms enter the difference
estimate. For the moment assume bounded velocities, the
propagator bounds of Lemma~\ref{strips:g} on paths carrying the
differences and sources, and
\begin{equation}\label{comp:run}
   \sup_I\left(\|\Delta\FF\|_{ C^1 }
       +\sum_j\|r_j\|_{ C^1 }+\|r_+\|_{ C^1 }\right)\le C\nu .
\end{equation}

\begin{proposition}[Stability on one interval]\label{comp:estimate}
For fixed $m\ge0$ and sufficiently late intervals,
\begin{equation}\label{comp:main}
 \begin{split}
 \sup_I\big(\|F\|_{ H^m }+\textstyle\sum_j\|r_j\|_{ H^m }
                   +\|r_+\|_{ H^m }\big)
 \le e^{ C_m S_* }\Big(&\|F(t_0)\|_{ H^m }+\sup_I\|D\|_{ H^m }\\
       &+\textstyle\sum_j\|r_j(t_0)\|_{ H^m }
                   +\|r_+(t_0)\|_{ H^m }\Big).
 \end{split}
\end{equation}
The exponent constant is independent of the number of groups
and later orders. It can be taken to be a fixed multiple, depending
on $m$, of one plus the largest exponent in \eqref{comp:resources}
through order $m+1$.

On each interval of the subdivision at $s_0$, with $t_0$ its
starting end and $\lambda(t)=\exp(-A_m\sqrt{H_n}|t-t_0|)$ for
$A_m$ sufficiently large, the part of the weighted curl estimate
linear in the highest field derivative is at most
\begin{equation}\label{comp:small}
  C_m' |I|\sum_{ j\le n }\cP_j^{ C_m' }\beta_j\,
               \sup_I\lambda\|\Delta\FF\|_{ H^m }.
\end{equation}
For this last bound keep the transport flow fixed with the
bounds of Lemma~\ref{strips:g}. One may replace $\Delta\FF$
in the source and on the right of \eqref{comp:small} by any
field $G\in L^\infty(I;H^m)$. The source in the spatial slots
of the order-$a$ equation is then
$-K_{ \nabla_x^a G }\cdot\nabla_v g$, $a\le m$, for any reference
density or transported old density covered by that lemma.
Only its low order bounds are needed.
The coefficient is $\le1/4$ on sufficiently late intervals.
One may impose the estimates through order eight from the start.
\end{proposition}

\begin{proof}[Proof\VMproofmark{Proposition}{comp:estimate}]
On the current subinterval put $Y_m=\sup_I\lambda\|\Delta\FF\|_{ H^m }$
and let $X_m$ sum the suprema of the individual weighted phase norms.
By \eqref{scales:tail}, $\sqrt{H_n}|I|\le CS_*$, so removing the
weight costs at most $e^{ C_m S_* }$. The phase estimate by itself
gives a large coefficient on the highest field derivative. In the
curl estimate we integrate its contribution first along paths and
then in velocity. The weight controls the propagator growth so that
this composition gives a coefficient small enough to absorb.

\proofstep{The highest field derivative in the curl estimate}
Differentiate along the actual flow in the units of \eqref{strips:D}.
At order $a\le m$, include all terms with one derivative on the transport
vector in the propagator. Each covector slot evolves by the inverse
transpose of the first propagator. Use its $a$th tensor power, the
identity at $a=0$. For every $a$, including zero, the principal source
has only spatial slots and is given by
\begin{equation*}\tag{\theequation a}\label{comp:leading}
             -K_{ \nabla_x^a \Delta\FF }\cdot\nabla_v\bar f_j.
\end{equation*}
After $s_0$ split the reference gradient in \eqref{comp:leading}
into its compact and exterior parts. Apply \eqref{strips:W} to
each and add the bounds. These parts may overlap. The transported
difference and the data passed across $s_0$ retain the full label
of the group and side.
The factor $\sqrt{H_j}$ on velocity derivatives in \eqref{strips:D} cancels
$H_j^{ -1/2 }$ in $g_{ 0,j }$, giving $|\nabla_v\bar f_j|\le g_{ 0,j }$. The spatial
slots need no rescaling. Write $g_j(t)=g_j(t,\Phi_t z)$ along a path. For $r$
between $t_0$ and $t$, $\lambda(t)/\lambda(r)=e^{ -A_m\sqrt{H_n}|t-r| }$ in either
time direction. Keep one factor $\sqrt{g_j(r)}$ and use Lemma~\ref{strips:g} and
\eqref{strips:gtrans} on the other. This gives
\[
 \frac{\lambda(t)}{\lambda(r)}\cP_j^a e^{ Ca\sqrt{H_j}|t-r| }
 g_j(r)
 \le\cP_j^{ C_m }e^{ (C(a+1)\sqrt{H_j}-A_m\sqrt{H_n})|t-r| }
                \sqrt{g_j(r)g_j(t)} .
\]
Use $H_j\le H_n$ and choose $A_m>C(m+1)$. Thus the absolute
weighted current integrand before velocity integration is at most
\[
 \cP_j^{ C_m }\sqrt{g_j(t,\Phi_t z)}
    \int_{ [t_0,t] }\sqrt{g_j(r,\Phi_r z)}\,
             \lambda(r)|\nabla_x^a \Delta\FF(r,X_r z)|\,|\dd r|.
\]
Here $X_r$ is the position component. Restricting $r$ to the interval
between $t_0$ and $t$ is a measurable truncation in either direction.
After velocity integration, Lemma~\ref{proj:pairlemma} gives the factor
$J_{ 1,j }J_{ 2,j }$ up to the displayed polynomial. By \eqref{strips:W}
the $L^2_{ t,x }$ bound is
$\cP_j^{ C_m }\beta_j\|\lambda\nabla_x^a\Delta\FF\|_{ L^2_{ t,x } }$.
Differentiation preserves the contraction bound for $\Pi$.

The input norm is at most $|I|^{ 1/2 }Y_m$. For the zero-data curl evolution,
$\lambda(t)\le\lambda(r)$ on the integration interval. Curl energy and
Cauchy--Schwarz therefore give the weighted output bound
$|I|^{ 1/2 }\|\lambda J\|_{ L^2_{ t,x } }$ for current $J$. Together the two
factors of $|I|^{ 1/2 }$ give \eqref{comp:small}. With the flow fixed,
only the input norm was used, so $G$ may replace $\Delta\FF$. The
series converges by \eqref{order:scales} and $|I|\to0$. For a fixed
finite list of orders choose initial thresholds with coefficient
below $1/4$.

\proofstep{Closing the coupled estimates}
In the phase norm, volume preservation and \eqref{comp:resources}
bound \eqref{comp:leading} by $e^{ C_mS_* }Y_m$. The other sources use
fewer field derivatives, including when a velocity derivative falls
on $K_{ \Delta\FF }$. They cost at most $e^{ C_mS_* }Y_{ m-1 }$. Commutators
with two or more derivatives on the reference vector, including the
prescribed force, cost at most $e^{ C_mS_* }X_{ m-1 }$.

For $2\le b\le a$ the remaining products are
$D_{ x,v }^bK_{ \Delta\FF }\,D_{ x,v }^{ a+1-b }r_j$ and the corresponding
products with $r_+$. Cut off outside the common velocity ball and
apply the product inequality to the two gradients. The weighted cost
by \eqref{comp:run} is $e^{ C_mS_* }\nu(X_m+Y_m)$, including the
changes of units and the sum over $n\le S_n$ groups. In (b) this also
covers the full propagator bound $e^{ C_mS_i }$ for $r_+$, which has
no principal source. Cauchy--Schwarz gives the same bounds after
velocity integration.

Denote by $D_m^0$ the sum of the data norms in parentheses in
\eqref{comp:main}. Set $X_{-1}=Y_{-1}=0$, $A=e^{C_m S_*}$ and
$B=D_m^0+X_{m-1}+Y_{m-1}$. The first propagator bounds and the
free curl estimate give
\[
 X_m\le A\big(B+Y_m+\nu(X_m+Y_m)\big),\qquad
 Y_m\le\tfrac14 Y_m+A\big(B+\nu(X_m+Y_m)\big).
\]
Multiply the first inequality by $1/(4A)$ and add the second. Since $A\ge1$,
\[
 \frac{X_m+Y_m}{4A}
 \le \frac{X_m}{4A}+\frac{Y_m}{2}
 \le \left(A+\tfrac14\right)\big(B+\nu(X_m+Y_m)\big).
\]
In both cases $A^2\nu=\exp(2C_m S_n-|\log\eps_{n+1}|/10)=o(1)$,
so we can absorb the term with $\nu$ and obtain $X_m+Y_m\le C A^2 B$.
Induct on $m$ and remove the weight.
At $s_0$, split only the reference gradient of the newest group and
carry the whole difference across. The number of factors depends only
on $m$, giving the stated dependence on the exponents in
\eqref{comp:resources}.
\end{proof}

The forward iteration also needs an estimate at the same order as
the preceding solution.

\begin{lemma}[Propagation of higher norms]\label{comp:top}
In \textup{(a)} assume that on $I$ the barred quantities solve
the transport and curl equations with exactly the old groups
as sources. Start at $a_i$ with $r_j=F=0$, $r_+=0$ and assume
\eqref{comp:run}. Put
$M_q=1+\sup_I(\|\FF\|_{ H^q }+\sum_{ j<i }\|f_j\|_{ H^q })$.
For fixed $q\ge5$ and large $i$,
\begin{equation}\label{comp:upgrade}
 M_q\le e^{ C_q S_{ i-1 } }\big(1+
       \|\bar\FF(a_i)\|_{ H^q }
       +\textstyle\sum_{ j<i }\|\bar f_j(a_i)\|_{ H^q }
       +\sup_I\|D\|_{ H^q }+M_{ q-1 }^2\big).
\end{equation}
The exponent uses only the low order propagator and scale bounds.
Orders through fourteen may be included from the start.
\end{lemma}

\begin{proof}[Proof\VMproofmark{Lemma}{comp:top}]
Add the reference equations to \eqref{comp:eq}. For
$f_j=\bar f_j+r_j$ and $\FF=(E,B)=\bar\FF+D+F$ this gives
\[
 \cT_\FF f_j=0,\qquad
 \partial_t(\FF-D)=
 \left(\curl(B-D_B)-\Pi\int v\sum_{ j<i }f_j\dd v,\,
                         -\curl(E-D_E)\right).
\]
The curl equation for $\FF-D$ starts at $\bar\FF(a_i)$ and contains
no time derivative of $D$. Differentiate transport to order $q$ in
the units of \eqref{strips:D} and include the terms with one drift
derivative in the first propagator. The only principal source with
$q$ field derivatives is $-K_{ \nabla_x^q\FF }\cdot\nabla_v f_j$.
Lemma~\ref{strips:g} applies to the actual old densities. With
$G=\FF$, \eqref{comp:small} bounds this source's contribution to the
weighted curl estimate for $\FF-D$ by $Y/4$, where
$Y=\sup_I\lambda\|\FF\|_{ H^q }$.

Let $b\ge2$ derivatives fall on the force, $l$ of them spatial. Since
the force is affine in velocity, $l=b$ or $l=b-1$. The evolving field
has $l\le q-1$ after removing the principal source. At most $q+1-b$
derivatives fall on the phase factor. On the bounded velocity support,
\[
 H_x^{ q-1-l }\cdot H_x^{ b-2 }(L_v^2)\longrightarrow L^2_{ x,v }.
\]
The exponents are nonnegative and sum to at least $q-3>3/2$, even for
$b=q$ and $l=q-1$. Apply spatial Sobolev embedding and H\"older's
inequality. Propagation and conversion of units bound the lower terms,
including derivatives of $\bg$, by $e^{ C_q S_{ i-1 } }M_{ q-1 }^2$. The
initial norms carry the same exponential factor.

Add $\sup_I\|D\|_{ H^q }$ and absorb $Y/4$ to estimate $Y$. By
\eqref{strips:oldfirst}, the top source costs $e^{ C_q S_{ i-1 } }Y$ in the
phase norm. Remove the weight to get \eqref{comp:upgrade}, using only
the stated lower norms of the reference solution.
\end{proof}

\subsection{Forward evolution with finitely many insertions}\label{sec:finite}
At each insertion the new currents evolve separately from the old
supports. The old groups respond to the free part of the added field.
We use the one-interval estimate for that response and choose the
growth of the successive scales so the old groups remain in their boxes.

Let $\Omega_{ <i }(t)$ be the union of the spatial projections at time $t$
of the enlarged boxes \eqref{scales:strip} for $j<i$ on both sides. We
take the field norm on the empty set to be zero.

\begin{proposition}[Solutions with one more group]\label{forward:step}
Both $\mathcal U_i,\mathcal V_i$ exist smoothly on $[a_i,T]$
with speeds below three. Earlier groups stay in their boxes.
For either solution write $\FF_{ \rm new }$ for its field and
use bars for $\mathcal U_{ i-1 }$. Then
\begin{equation}\label{forward:small}
  \sup_{ a_i\le t\le T }\left(
     \|\FF_{ \rm new }-\bar\FF\|_{ C^1_x(\Omega_{ <i }(t)) }
        +\sum_{ j<i }\|f_j-\bar f_j\|_{ C^1 }\right)
                                          \le\eps_i^{ 1/8 }.
\end{equation}
Subtracting the field of the new pair with its initial corrections
leaves a change in the old field of global spatial $C^2$ norm
$\le\eps_i^{ 1/8 }$. The bounds \eqref{comp:resources} and their
$H^q$ versions hold with $S_*=S_i$ at each fixed order for large
$i$, with $H^{ 14 }$ and $C^9$ from the start. On the entire cylinder,
for the total density and field,
\begin{equation}\label{forward:value}
  \sup_{ [a_i,T] }\big(\|\mathcal U_i-\mathcal U_{ i-1 }\|_\infty+
               \|\mathcal V_i-\mathcal U_{ i-1 }\|_\infty\big)
                                               \le\eps_i^{ 1/10 }
\end{equation}
with all fixed low order bounds available from $i=1$.
\end{proposition}

\begin{proof}[Proof\VMproofmark{Proposition}{forward:step}]
Starting from $\mathcal U_0$, solve the isolated problem for the new group on
each side, using the incident wave of Lemma~\ref{incident}. Include the data
from Lemma~\ref{guards} when there is a transverse cutoff. The field to be
added, $F_{ \rm in }$, consists of one free evolution of the initial field changes
and the two zero-data curl solutions driven by the new currents. The current,
profile correction $P_i$, and charge primitive on either side cannot reach
the new group on the other. This completes the step when $i=1$.

For $i>1$ solve \eqref{comp:eq} for the old groups with $D=D_i^{ \rm free }$,
$F(a_i)=r_j(a_i)=r_+=0$. Use as full field
\begin{equation*}\tag{\theequation a}\label{forward:full}
                     \bar\FF+F+F_{ \rm in }.
\end{equation*}
By \eqref{sym:distance} the older groups see $D=F_{ \rm in }$ on their boxes,
while $F=0$ on the new groups. Consequently \eqref{forward:full} satisfies
the transport and curl equations as long as the old particles remain
in their boxes.

Assume \eqref{comp:run} on the interval of comparison. Since
$\sum_{ k>j }\eps_k^{ 1/8 }\le2\eps_{ j+1 }^{ 1/10 }$, the accumulated changes in
the box of group $j$ satisfy \eqref{strips:small}. Lemma~\ref{strips:g} keeps
each old group strictly inside its box. The preceding $H^{ 14 }$ bound gives
\eqref{comp:resources} through order nine. Applying \eqref{comp:main} with
\eqref{sym:freedata} yields
\begin{equation*}\tag{\theequation b}\label{forward:H2}
 \sup_I\left(\|D\|_{ H^8 }+\|F\|_{ H^8 }
       +\sum_{ j<i }\|f_j-\bar f_j\|_{ H^8 }\right)
       \le C e^{ C_8 S_{ i-1 } }\eps_i^{ 2/5 }
       \le\eps_i^{ 1/3 }.
\end{equation*}
Sobolev embedding improves the $C^1$ comparison bound and gives the global
$C^2$ bound for $F$. On the new groups, $|v_1-1|\le C\omega_i S_i^5$ in
oriented coordinates, and the transverse velocities stay in the fixed chart.
These bounds allow continuation to $T$ by Lemma~\ref{local} and give
\eqref{forward:small}.
These embeddings hold in the full six phase variables since
$14-9>6/2$ and $8-2>6/2$. In particular no reduction of the
Sobolev dimension is needed for the line.

To choose the exponents in the induction, we treat the compact and
exterior parts of each old group separately, using
\eqref{strips:W}--\eqref{strips:gtrans} on this interval after their waits.
Count both in \eqref{comp:small}. For each new problem Lemma~\ref{strips:prop}
gives $e^{ C_q^0S_i }$ at the fixed orders independently of the preceding
solution. The same holds for $F_{ \rm in }$ by curl energy and $D$ by
\eqref{sym:freedata}. At each fixed order $m$, the first free wave is bounded by $e^{C_m S_1}$.

To choose an exponent independent of the number of steps, start with the
order-fourteen bound $e^{ AS_{ i-1 } }$ on the preceding solution.
Proposition~\ref{comp:estimate} then uses the exponent $C(1+A)S_{ i-1 }$ in
\eqref{forward:H2}, with $C$ independent of $A$. If
$C(1+A)/p_1<1/1000$, the new norms through order eight are bounded by
$e^{ (C_8^0+2)S_i }$ after increasing $C_8^0$.

The reference solution $\mathcal U_{ i-1 }$ on $[a_i,T]$ transports
exactly the old groups, whose current supplies the curl equations.
Thus Lemma~\ref{comp:top} applies to $\bar\FF+D+F$. Apply \eqref{comp:upgrade}
successively at orders nine through fourteen, then add $F_{ \rm in }-D$ to
recover the full field.

The previous norm enters with exponent proportional to $AS_{ i-1 }$.
If $A/p_i\le1$, the logarithms of the new bounds divided by $S_i$ have
upper bounds independent of $A$. Choose $A$ above these bounds and the
initial exponents, then choose $p_1$ large enough for this ratio and the
earlier smallness condition. This closes the induction with the same
exponent at every step.

Fix a higher order. On all sufficiently late intervals the lower norms are
controlled and \eqref{comp:upgrade} adds at most $C_qS_i$ to the logarithm
of the bound. Sum these increments using $\sum_{ j\le i }S_j\le2S_i$ and absorb
the finite initial part in the constant. Four additional orders give the
corresponding $C^q$ bounds.

It remains to estimate the changes in the total density and field on
the entire cylinder. We use the regular field energy before $s_0$ and
for $Z^0$ thereafter.
For each isolated group, \eqref{opt:sup} gives
$\|W\|_\infty\le\cP_i\gamma_i\sqrt{\eps_i}$ on the whole cylinder
from $s_0$ up to $s_i(T)<s_e$. Subtract the free evolution of the
initial corrections from each generated field. In physical units the
remainder vanishes initially and, by \eqref{order:scales}, is bounded by
\[
 C\cA_i\cP_i\big(\mu_i+\gamma_i\sqrt{\eps_i}\big)\le\eps_i^{ 2/5 }.
\]
Together with \eqref{sym:freedata}, the transported supremum $\beta_i\Pbd(S_i)$,
\eqref{forward:small} and the estimate for $F$, this proves
\eqref{forward:value}.
\end{proof}

\begin{lemma}[Transverse localization]\label{forward:join}
The solution $\mathcal P_i$ is smooth through $T$ with speeds
below three, symmetry \eqref{core:side} and
\begin{align}
 \mathcal P_i(t)&=\mathcal U_i(t)
             &&(|y|<r_i/2-4(t-a_i)),\nonumber\\
 \mathcal P_i(t)&=\mathcal P_{ i-1 }(t)
             &&(|y|>r_i+4(t-a_i)).\label{forward:paste}
\end{align}
For $i>1$, wherever the solution changes in $|y|\le r_{ i-1 }/3$ it agrees
with $\mathcal V_i$. At the first step $\mathcal P_1=\mathcal V_1$.
The identities hold for every label, and
$\sup_{ [a_i,T] }\|\mathcal P_i-\mathcal P_{ i-1 }\|_\infty
\le\eps_i^{ 1/10 }$.
\end{lemma}

\begin{proof}[Proof\VMproofmark{Lemma}{forward:join}]
On the line the first identity in \eqref{forward:paste} holds everywhere
and the second has empty domain. The bound is \eqref{forward:value},
and uniqueness preserves the symmetries. Suppose henceforth that $d_x\ge2$.

Start with $\mathcal P_1=\mathcal V_1$. At $a_i$ the preceding localized solution
agrees with $\mathcal U_{ i-1 }$ on $|y|\le r_{ i-1 }/2-4(T-a_{ i-1 })$ by induction.
In this region use $\mathcal V_i$, moving the boundary inwards at speed four.
Keep $\mathcal P_{ i-1 }$ on $|y|>r_i+4(t-a_i)$. Since $r_i/r_{ i-1 }=p_i^{ -2 }$
and $T-a_{ i-1 }\ll r_{ i-1 }$, the inner region still contains $|y|\le r_{ i-1 }/3$
and overlaps the outer region on an open set. Proposition~\ref{forward:step}
and Lemma~\ref{local}(b) give agreement throughout the overlap. Both regions are
invariant under $\refl$, so we can apply uniqueness to the physical pair.

On $|y|<r_i/2$ the new data are planar. Local comparison yields the inner
identity in \eqref{forward:paste}, and transport gives the identities for
each label. Uniqueness also preserves symmetry. Where the solution changes,
the difference is $\mathcal V_i-\mathcal U_{ i-1 }$, controlled by
\eqref{forward:value}.
\end{proof}

\subsection{Backward continuation and convergence to smooth initial data}\label{sec:backward}
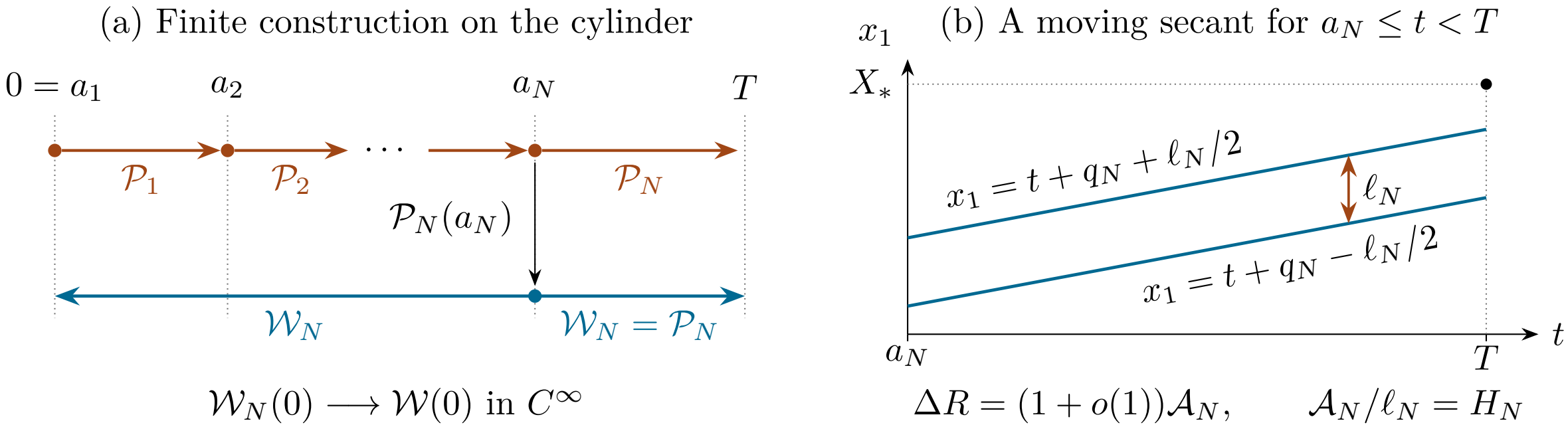
\begin{figure}[!htbp]
\centering
\begin{tikzpicture}[x=1cm,y=1cm,>=Stealth,font=\small,
    guide/.style={densely dotted,black!52,thin},
    forward/.style={->,line width=.8pt,shorten >=2pt,shorten <=2pt},
    pathline/.style={line width=.9pt,VMblue}]
  \begin{scope}
    \node at (3.40,3.93) {\textup{(a)} Finite construction on the cylinder};
    \foreach \x/\lab in {0/{0=a_1},1.72/a_2,4.78/a_N,6.87/T}{
      \node at (\x,3.30) {$\lab$};
      \draw[guide] (\x,3.02)--(\x,1.00);}
    \foreach \x in {0,1.72,4.78}
      \fill[VMrust] (\x,2.67) circle (1.9pt);
    \draw[forward,VMrust] (0,2.67)--(1.72,2.67) node[midway,below] {$\mathcal P_1$};
    \draw[forward,VMrust] (1.72,2.67)--(2.99,2.67) node[midway,below] {$\mathcal P_2$};
    \node at (3.31,2.67) {$\cdots$};
    \draw[forward,VMrust] (3.65,2.67)--(4.78,2.67);
    \draw[forward,VMrust] (4.78,2.67)--(6.87,2.67)
        node[midway,below] {$\mathcal P_N$};
    \draw[->,thin] (4.78,2.55)--(4.78,1.32);
    \node[anchor=east] at (4.70,1.99) {$\mathcal P_N(a_N)$};
    \draw[pathline,->] (4.78,1.22)--(0,1.22)
        node[midway,below] {$\mathcal W_N$};
    \draw[pathline,->] (4.78,1.22)--(6.87,1.22)
        node[midway,below] {$\mathcal W_N=\mathcal P_N$};
    \fill[VMblue] (4.78,1.22) circle (1.9pt);
    \node at (3.40,.13)
      {$\mathcal W_N(0)\longrightarrow\mathcal W(0)$ in $C^\infty$};
  \end{scope}
  \begin{scope}[xshift=8.49cm]
    \node at (3.10,3.93) {\textup{(b)} A moving secant for $a_N\le t<T$};
    \draw[->,thin] (0,.84)--(6.28,.84) node[right] {$t$};
    \draw[->,thin] (0,.84)--(0,3.58) node[above left] {$x_1$};
    \draw[guide] (0,3.33)--(5.76,3.33);
    \draw[guide] (5.76,.84)--(5.76,3.33);
    \node[left] at (0,3.33) {$X_*$};
    \fill (5.76,3.33) circle (1.6pt);
    \draw[pathline] (0,1.80)--(5.76,2.88);
    \draw[pathline] (0,1.12)--(5.76,2.20);
    \node[rotate=10.62,above] at (1.91,2.158) {$x_1=t+q_N+\ell_N/2$};
    \node[rotate=10.62,below] at (3.75,1.823) {$x_1=t+q_N-\ell_N/2$};
    \draw[<->,VMrust,line width=.7pt] (4.39,1.943)--(4.39,2.623)
         node[midway,right,text=black] {$\ell_N$};
    \foreach \x/\lab in {0/a_N,5.76/T}
      \draw (\x,.84)--(\x,.77) node[below,inner sep=1pt] {$\lab$};
    \node at (3.10,.13)
       {$\Delta R=(1+o(1))\cA_N,\qquad \cA_N/\ell_N=H_N$};
  \end{scope}
\end{tikzpicture}
\caption{Backward continuation and the moving secant (schematic).
\textup{(a)} The upper row shows the insertions up to $a_N$.
The lower row follows one solution $\mathcal W_N$ backward, changing
only the reference at earlier insertion times.
\textup{(b)} At $y=0$, $\Delta R$ is $R$ on the upper ray minus $R$ on the lower ray.
The $o(\cA_N)$ error preserves the slope by \eqref{sym:uniform-tail}
and \eqref{sym:secant}. The center estimate \eqref{axis:read}
uses a different time window.}
\label{fig:backward}
\end{figure}

Fix $N$ and solve backward from $\mathcal P_N(a_N)$. At the right endpoint
of $I_i=[a_i,a_{ i+1 }]$, switch the reference from $\mathcal P_{ i+1 }$
to $\mathcal P_i$. The data of $\mathcal W_N$ are carried across the
endpoint by the equation. The change of reference adds the newly
included tail and the field of that insertion to the comparison error.
We compare on the region where $\mathcal P_i$ agrees with $\mathcal U_i$.
For $d_x=1$ this is the entire cylinder. A superscript $N$ denotes components of
$\mathcal W_N$, and $\nu=L,R$ labels the sides.
Figure~\ref{fig:backward}\textup{(a)} distinguishes the successive
changes of reference from the evolution of $\mathcal W_N$.

\Needspace{10\baselineskip}

\begin{proposition}[Backward continuation]\label{reverse:bound}
Starting with $\mathcal P_N(a_N)$, the solution $\mathcal W_N$
exists on $[0,T]$ with speeds below three. On $I_i$, $i<N$,
\begin{align}
  \mathcal W_N(t)&=\mathcal P_i(t)
       &&\text{if }|y|> r_{ i+1 }+4(T-t),                    \label{reverse:ysupp}\\
  \|\mathcal W_N(t)-\mathcal P_i(t)\|_{ H^q }
                   &\le\eps_{ i+1 }^{ 1/4 } .
                                                            \label{reverse:small}
\end{align}
The support assertion \eqref{reverse:ysupp} concerns $d_x\ge2$ and
holds for every label.
Explicitly, the left side of \eqref{reverse:small} is
\[
 \|\FF^N-\FF^{ \mathcal P_i }\|_{ H^q_x }
 +\sum_{ j\le i,\nu }\|f^N_{ j,\nu }-f^{ \mathcal P_i }_{ j,\nu }\|_{ H^q_{ x,v } }
 +\left\|\sum_{ i<j\le N,\nu } f^N_{ j,\nu }\right\|_{ H^q_{ x,v } } .
\]
The same convention applies in the limit. The bound holds
throughout for $q=8$ and for each fixed $q$ at large $i$,
uniformly in $N$.

In the comparison region, paths of the first $i$ groups
are within $\eps_{ i+1 }^{ 1/4 }$ of their planar references. Later
groups satisfy \eqref{strips:nextbox} at $a_{ i+1 }$ on either side
and stay within $\eps_{ i+1 }^{ 1/4 }$ in physical phase variables
of the test paths in Lemma~\ref{strips:incoming} on $I_i$.
At $a_i$ they satisfy the analogous box condition with index $i$,
and group $i$ lies within $\eps_{ i+1 }^{ 1/4 }$ of its prescribed
support. The distance of $v_3$ at zero for group $j$ to its
prescribed interval at $a_j$ is bounded by
$T\|\bg\|_\infty+C\sum_{ k\ge2 }\eps_k^{ 1/4 }$.
\end{proposition}

\begin{proof}[Proof\VMproofmark{Proposition}{reverse:bound}]
On $[a_N,T]$ set $\mathcal W_N=\mathcal P_N$ and retain the
labels as we proceed backward. On each preceding interval we
compare the old labels with the reference distribution for that
interval. For the remaining labels we take the reference density
to be zero and compare their trajectories with the incoming test
paths. Only for $d_x\ge2$ do we need to join the result to the
localized solution on an overlap.

At $a_{ i+1 }$ switch the reference from $\mathcal P_{ i+1 }$ to $\mathcal P_i$.
This adds $D_{ i+1 }^{ \rm free }(a_{ i+1 })$ to the field error and leaves the
errors of the first $i$ groups unchanged. Including group $i+1$ in the
tail gives, at this endpoint,
\[
 \sum_{ i<j\le N,\nu } f^N_{ j,\nu }
  =\sum_\nu\big(f^{ \rm add }_{ i+1,\nu }
        +f^N_{ i+1,\nu }-f^{ \mathcal P_{ i+1 } }_{ i+1,\nu }\big)
      +\sum_{ i+1<j\le N,\nu }f^N_{ j,\nu }.
\]
By \eqref{sym:freedata} and the induction hypothesis, the triangle
inequality bounds the left hand side of \eqref{reverse:small} at
$a_{ i+1 }$ by $\eps_{ i+1 }^{ 2/5 }+\eps_{ i+2 }^{ 1/4 }\le2\eps_{ i+1 }^{ 2/5 }$.
The second term is absent on the first step. For $d_x\ge2$ the difference
is supported in $|y|\le r_{ i+1 }+4(T-a_{ i+1 })$, strictly inside
the region of agreement in \eqref{forward:paste}. On the line
$\mathcal P_i=\mathcal U_i$ everywhere. Add the difference
to $\mathcal U_i(a_{ i+1 })$ on the entire cylinder. The resulting densities are
nonnegative, since the reference solution agrees with $\mathcal P_i$ everywhere
we have altered the data.

To continue the solution from $a_{i+1}$ back to $a_i$, apply
Lemma~\ref{strips:g} in case~\textup{(b)} with
$\bar\FF=\FF^{\mathcal U_i}$ and $D=0$ in \eqref{comp:eq}.
Take $\eps_{i+1}^{1/10}$ as the tolerance in \eqref{comp:run}.
Keep the errors of the first $i$ groups separate and put the sum
of all later densities in $r_+$. The reference bounds come from
Proposition~\ref{forward:step}. At $a_{ i+1 }$ the first $i$ supports are within
$\eps_{ i+2 }^{ 1/4 }$ of the reference supports, with equality of the supports
when $i+1=N$.
This is the trajectory assertion of the induction at the next
interval, since insertion at $a_{i+1}$ leaves every old label in
place. The Sobolev error alone would give no such support inclusion.

The later particles satisfy \eqref{strips:nextbox}. On the first backward
step they are the newly added group. At subsequent steps the preceding
estimate places all groups of index greater than $i+1$ in that box, and
group $i+1$ lies there by proximity to its prescribed addition.

Under \eqref{comp:run} on an interval ending at $a_{ i+1 }$,
apply Lemmas~\ref{strips:incoming}, \ref{strips:g} and
Proposition~\ref{comp:estimate} to get
\[
 \sup\big(\|F\|_{ H^8 }+\textstyle\sum_{ j\le i }\|r_j\|_{ H^8 }
              +\|r_+\|_{ H^8 }\big)
       \le2e^{ C_8S_i }\eps_{ i+1 }^{ 2/5 }\le\eps_{ i+1 }^{ 1/3 }.
\]
Sobolev embedding improves \eqref{comp:run}. The first $i$ groups are
displaced by at most $e^{ CS_i }(\eps_{ i+1 }^{ 1/3 }+\eps_{ i+2 }^{ 1/4 })
\le\eps_{ i+1 }^{ 1/4 }$. The distance of the remaining groups from the test
paths is at most $e^{ CS_i }\eps_{ i+1 }^{ 1/3 }$. The strict longitudinal and
$w_2$ bounds in Lemma~\ref{strips:incoming} then put these particles in the
prescribed box at $a_i$.

For $d_v=2$ there is no drift in $w_3$. For $d_v=3$ we sum
the drifts over all intervening intervals. Each group
enters with $|w_3|<1/8$. The error on its own section and the errors on all
earlier intervals add up to at most $C\sum_{ k\ge2 }\eps_k^{ 1/4 }$. To this we add
at most $T\|\bg\|_\infty$ for the planar drift. We require the sum to be less
than $\sigma_0/16$, leaving a strict margin in $|w_3|\le1/5$. This rules out
a first exit and Lemma~\ref{local} gives continuation back to $a_i$.

For fixed $q>8$ choose a threshold in $i$ beyond which
\eqref{sym:freedata} and \eqref{comp:main} hold at order $q$ and
$2e^{ C_q S_i }\eps_{ i+1 }^{ 2/5 }\le\eps_{ i+1 }^{ 1/3 }$. This threshold is
independent of $N$, so the same induction applies from $a_N$ down to it.
The estimate of order eight covers all lower orders.

For $d_x=1$ this proves \eqref{reverse:small} on the entire cylinder
and closes the induction.

For $d_x\ge2$ we must match the solution just constructed to
$\mathcal P_i$. Outside $|y|\le r_{ i+1 }+4(T-t)$ the new solution agrees with
$\mathcal U_i$ by Lemma~\ref{local}(b). Since $r_{ i+1 }=r_i/p_{ i+1 }^2$, we have
$r_{ i+1 }+4(T-a_i)<r_i/2$ by \eqref{scales:tail}. This leaves an open overlap
with the planar region of \eqref{forward:paste}. There the fields agree,
transport gives agreement for every label and all later densities vanish.

Use $\mathcal P_i$ outside and the new solution inside. The old density
differences and the sum of the later densities vanish on the overlap, so extension
by zero gives \eqref{reverse:small} globally. At $a_i$ the support of group $i$ is
close to the prescribed one inside. Outside, its density is exactly the prescribed
addition with cutoff. The joined solution has the data of $\mathcal W_N$ at
$a_{ i+1 }$, closing the induction by uniqueness.
\end{proof}

On a fixed interval $I_i$, the bound in \eqref{reverse:small} does
not improve as $N$ grows. We therefore compare two solutions directly.
For $M>N$ we estimate the $L^2$ difference between $\mathcal W_M$
and $\mathcal W_N$ on $[0,a_N]$ in terms of their difference at $a_N$.
Interpolation then gives smooth convergence.

\begin{proposition}[A single smooth Cauchy datum]\label{reverse:limit}
With fixed profiles and additions, $\mathcal W_N$ converges in
all smooth norms on compact time intervals in $[0,T)$ to a
solution $\mathcal W$ of the transport and curl equations.
It has symmetry \eqref{core:side}, $\Div E=\rho,\Div B=0$ on
$|x_1|<2$, speeds $\le3$ and particle support in
$|x_1|,|y|<1/4$, $|x-x_*|\le2r_1+10T$.
\begin{enumerate}
\item In those same norms
\begin{equation}\label{mat:decomp}
       f=\sum_{ i\ge1 }(f_{ i,L }+f_{ i,R }).
\end{equation}
The parts are smooth, nonnegative, transported by the same
field, paired by \eqref{core:side} and have disjoint positive
sets. Each mass equals the positive mass added at $a_i$,
per unit volume in the unused coordinates. The sum tends to zero with
the initial scales.
\item Proposition~\ref{reverse:bound} holds in the limit,
including the path bounds. On $I_i$,
\begin{equation}\label{reverse:actual}
 \|\mathcal W(t)-\mathcal P_i(t)\|_{ C^2_{ x,v } }
                          \le C\eps_{ i+1 }^{ 1/4 }
\end{equation}
and on the remaining time interval
\begin{equation}\label{sym:uniform-tail}
      \sup_{ a_i\le t<T }\|\mathcal W(t)-\mathcal P_i(t)\|_\infty
                          \le C\eps_{ i+1 }^{ 1/10 }.
\end{equation}
The limit extends continuously to $T$.
\item For sufficiently large $p_1$ and then $S_0$,
\begin{equation}\label{initial:small}
 \|f(0)\|_{H^6}+
 \|\FF^{\mathcal W}(0)-\FF^{\mathcal U_0}(0)\|_{H^6}
       \le\eps_1^{1/3}.
\end{equation}
\end{enumerate}
\end{proposition}

\begin{proof}[Proof\VMproofmark{Proposition}{reverse:limit}]
We first bound the supports uniformly in $N$. For each fixed $N$ we
also show that distinct labels have disjoint positivity sets.
At insertion $|x_1-X_*|\le2T$ by Lemma~\ref{guards} and
$|y|\le r_1$ in the active coordinates. Following a particle to $a_N$
and then forward or backward takes at most $2T$. Hence
$|x_1-X_*|\le8T$ and the stated bounds follow from \eqref{scales:tail}. The distant
cutoffs and finite propagation of the curl equations confine the dynamic
fields to a common bounded set.

By \eqref{forward:paste} each addition takes place where the old solution
is planar. The old and new particles are separated by \eqref{sym:distance},
the two sides by \eqref{sym:sum} and \eqref{sym:reach}. The same phase flow
transports all the labels, so their positive sets stay disjoint in both
time directions.

On the closure of the positive set of any one label, all derivatives
of every other density vanish. Off that closure the chosen density
vanishes locally. Thus $\|f^N_{j,\nu}(t)\|_{H^m}\le\|f^N(t)\|_{H^m}$
for every label.

\proofstep{Comparison of two truncations in $L^2$}
Take $M>N$ and write $r,\Delta\FF$ for the differences of total density
and field between $\mathcal W_M$ and $\mathcal W_N$. At $a_N$ we have
$\mathcal W_N=\mathcal P_N$. Applying \eqref{reverse:small} to
$\mathcal W_M$ with $i=N$ gives
\[
 \|\Delta\FF\|_2+\|r\|_2+
 \sup_{j\le N,\nu}\|f^M_{j,\nu}-f^N_{j,\nu}\|_2
       \le C\eps_{N+1}^{1/4}\qquad(t=a_N).
\]

On $I_i$ with $i<N$ transport the difference on the cylinder with
the field $\FF^{\mathcal U_i}+\FF^M-\FF^{\mathcal P_i}$.
On the line this is exactly $\FF^M$. For $d_x\ge2$ it equals $\FF^M$
on the supports of $r$ and $\Delta\FF$ by \eqref{reverse:ysupp}
and \eqref{forward:paste}. In both cases the source of $r$ is
\[
 -K_{ \Delta\FF }\cdot\nabla_v f^{ \mathcal U_i }
       -K_{ \Delta\FF }\cdot\nabla_v(f^N-f^{ \mathcal P_i }).
\]
On each side of $s_0$ take the order zero weight of
Proposition~\ref{comp:estimate}. Lemma~\ref{strips:g} applies in
case~\textup{(b)} by \eqref{reverse:small}.
For the first source \eqref{comp:small} bounds
the field contribution by one quarter of $\sup\lambda\|\Delta\FF\|_2$.
For the second, the order eight bound gives $C\eps_{ i+1 }^{ 1/4 }\|\Delta\FF(t)\|_2$
already in phase $L^2$. Integrate along the flow, then in the curl equation.
Volume preservation, bounded velocities and monotonicity of the weight give at
most $C|I_i|^2\eps_{ i+1 }^{ 1/4 }\sup\lambda\|\Delta\FF\|_2$.

The transported parts have bounded velocities by \eqref{forward:value} and
the small field change. The homogeneous terms are bounded by a constant times
their initial norms. Absorb both field contributions in the weighted estimate,
then remove the weight. In the phase estimate use
$\|\nabla_v f^{ \mathcal U_i }\|_\infty\le e^{ CS_i }$. Combining the two subintervals
gives
\[
 \sup_{ I_i }(\|\Delta\FF\|_2+\|r\|_2)
       \le e^{ CS_i }(\|\Delta\FF(a_{ i+1 })\|_2+\|r(a_{ i+1 })\|_2).
\]
Since $\sum_{ i<N }S_i\le2S_{ N-1 }$, iteration gives an error
$\le e^{ CS_N }\eps_{ N+1 }^{ 1/4 }$ on $[0,a_N]$.

For $j\le N$ transport the label difference by the field of
$\mathcal W_M$. The source on $I_i$ satisfies
\[
 \|K_{\Delta\FF}\cdot\nabla_v f^N_{j,\nu}\|_2
 \le C\|\nabla_v f^N\|_\infty\|\Delta\FF\|_2
 \le e^{CS_i}\|\Delta\FF\|_2
\]
by disjointness, the common velocity bound, \eqref{reverse:small},
Proposition~\ref{forward:step} and Lemma~\ref{forward:join}.
Integration back from $a_N$ and volume preservation give the same
$e^{CS_N}\eps_{N+1}^{1/4}$ error bound for each common label.

\proofstep{Smooth convergence on compact time intervals before $T$}
At a fixed higher order we only have the backward estimates from a
sufficiently late interval onward. This is enough for interpolation.
Fix $q\ge8$. To bound the $H^q$ norms by $e^{ C_q S_N }$ on $[0,a_N]$
uniformly for $M>N$, first use Proposition~\ref{forward:step}.
For $a_i\le t\le T$ the open overlaps in \eqref{forward:paste}
give, by restricting the derivatives of each increment,
\[
 \|\mathcal P_i(t)\|_{H^q}
 \le\|\mathcal U_0(t)\|_{H^q}
    +\sum_{k=1}^i\big(\|\mathcal V_k(t)\|_{H^q}
                      +\|\mathcal U_{k-1}(t)\|_{H^q}\big).
\]
There is no differentiation of an indicator at an interface.
On the line simply use $\mathcal P_i=\mathcal U_i$. Add
\eqref{reverse:small} on the late intervals. On the finitely
many earlier intervals use \eqref{local:high}
from a fixed late section backward, with the uniform $C^1$ bounds
from order eight. The bound also holds for each label by disjointness.

For fixed $m\ge0$ choose $q\ge\max(8,2m)$. Interpolating with the
$L^2$ estimate gives, for the field, the total density and each
common label, an $H^m$ error on $[0,a_N]$ bounded by
\[
 e^{C_q S_N}\eps_{N+1}^{1/8}=o(1)
\]
uniformly in $M>N$, since $S_N=o(S_{N+1})$. Thus all these sequences
are Cauchy on every compact time interval before $T$.

The uniform support bound permits passage to the limit in the equations, which
then give convergence of successive time derivatives. Symmetry passes to the
limit, as do the constraints on $|x_1|<2$ by Lemmas~\ref{guards} and \ref{local}
in both time directions.

For $j\le N$, transport the label $(j,\nu)$ by $\mathcal P_k$ on
$I_k$ for $j\le k<N$, then by $\mathcal W_N$ from $a_N$ to $t$.
Each insertion leaves the earlier labels unchanged. Volume preservation
on each interval gives
\[
 \|f^N_{j,\nu}(t)\|_p
   =\|f^{\mathcal P_N}_{j,\nu}(a_N)\|_p
   =\|f^{\rm add}_{j,\nu}\|_p,\qquad p=1,2 .
\]
In particular $\|f^N_{j,\nu}(t)\|_2\le\eps_j^{2/5}$ by \eqref{sym:freedata}.
Fix $t_*<T$. Interpolation with the uniform $H^{2m}$ bound
on $[0,t_*]$ gives $C_{m,t_*}\eps_j^{1/5}$ in $H^m$, also valid for $m=0$. The
majorant is summable and independent of $N$. We may therefore pass to the limit
under the sum in \eqref{mat:decomp}. Taking higher spatial orders first and using
the common transport equation gives convergence of the time derivatives as well.
Products of distinct densities remain zero.

The common compact support lets us pass to the limit in the mass
identity. Each mass is positive by \eqref{out:positive}, and their sum
is at most $C\sum_j\eps_j^{2/5}$ by \eqref{sym:freedata}.
To obtain physical masses divide by $20^{3-d_x}$, the volume of the
unused periods. For $d_v=2$ all labels have the same normalized factor
$l_b(v_3)$. Integrating it out preserves the active moments and the
disjointness of positive sets, since it is positive on a common interval.
For fixed $i$, subtracting the first $i$ groups from the total
density gives smooth convergence of the tail on $I_i$. Thus
\eqref{reverse:small} passes to the limit with the stated norms.
Continuous dependence of the flow gives the path bounds of
Proposition~\ref{reverse:bound} first on the positive sets and
then, by continuity, on their closures.

We next estimate the initial norms in \textup{(c)}.
At $a_1=0$ the first insertion differs from $\mathcal U_0$ by at
most $\eps_1^{2/5}$ in $H^6$ by \eqref{sym:freedata}. The order-eight
estimate \eqref{reverse:small} passes to the limit at $i=1$ and adds
at most $\eps_2^{1/4}$. Their sum is at most $\eps_1^{1/3}$, proving
\eqref{initial:small}.

\proofstep{Continuous extension to $T$}
Sobolev embedding gives \eqref{reverse:actual}. For $t\in I_j$, $j\ge i$,
compare each successive pair at the same time $t$ to obtain
\[
 \|\mathcal W(t)-\mathcal P_i(t)\|_\infty
   \le C\eps_{ j+1 }^{ 1/4 }+
           \sum_{ k=i+1 }^j\|\mathcal P_k(t)-\mathcal P_{ k-1 }(t)\|_\infty .
\]
Lemma~\ref{forward:join} gives \eqref{sym:uniform-tail} and uniform convergence
of $\mathcal P_i(T)$. Define $\mathcal W(T)$ by this limit. Insert
$\mathcal P_i(t)$ and $\mathcal P_i(T)$ between $\mathcal W(t)$ and
$\mathcal W(T)$. For large fixed $i$, the first and last errors are uniformly
small on $a_i\le t<T$. The middle difference tends to zero as $t\uparrow T$.
\end{proof}

\subsection{Localization of the singularity and gradient blowup}\label{sec:point}\label{sec:blowup}
For $d_x\ge2$, off the axis all sufficiently late solutions agree locally
with a single finite solution. In every dimension, if $x_1\ne X_*$ the new particles
and their forward cones eventually miss a neighborhood of the point.
The longitudinal primitives \eqref{one:gauss} and \eqref{sym:gauss}
can still contribute there. Summing the small free-field changes and
the response of older particles gives the uniform first derivative
bound needed for local continuation.

\begin{lemma}[Continuation away from the center]\label{point:away}
At every physical point other than the center $x_*$
the solution $\mathcal W$ extends smoothly through $T$, satisfying
transport, the curl equations and the constraints wherever
they held before $T$.
\end{lemma}

\begin{proof}[Proof\VMproofmark{Lemma}{point:away}]
For $d_x\ge2$ and $y\ne0$, choose $i$ with a neighborhood of the point outside
$|y|\le r_{ i+1 }+4(T-a_i)$. The restriction of $\mathcal W$ to this neighborhood
on each $I_j$, $j\ge i$, agrees with $\mathcal P_j$ by \eqref{reverse:ysupp}.
Repeated use of \eqref{forward:paste} identifies every restriction with the
same finite solution $\mathcal P_i$, which extends smoothly past $T$ by
Lemma~\ref{local}.

Fix $\delta>0$. For large $i$ the new particles and their forward cones
up to $T$ lie in $|x_1-X_*|<\delta/4$ by Lemma~\ref{guards}. Thus in
$|x_1-X_*|>\delta/2$ the only contributions to $\mathcal P_i-\mathcal P_{ i-1 }$
are $D_i^{ \rm free }$ and the response of the old particles.
By \eqref{sym:freedata}, Proposition~\ref{forward:step} and
Lemma~\ref{forward:join} the $C^1$ norm of the difference is at most
$C(\eps_i^{ 2/5 }+\eps_i^{ 1/8 })$. Sum up to the interval containing $t$ and apply
\eqref{reverse:actual} to obtain a uniform $C^1$ bound for $\mathcal W$
in this region.

It remains to consider $y_{\rm act}=0$ and $|x_1-X_*|>\delta$.
Take a box centered at the point inside the region of the uniform
$C^1$ bound, symmetric in the active transverse coordinates and
full in the passive ones. Start late enough that shrinking its
active faces at speed four leaves a neighborhood at $T$.
For $d_x=1$ only the two longitudinal faces move. For the pair
this region is invariant under $\refl$, so \eqref{local:high} applies
to the two transported distributions with the same local bounds.
It bounds every higher norm there. The equations and Sobolev
embedding give smooth convergence in a smaller box. Cut off the
terminal data with a reflection-invariant cutoff equal to one on
a still smaller box and apply Lemma~\ref{local}, propagating the
constraints locally.
\end{proof}

It remains to show that the field gradient becomes unbounded near $x_*$.
At the center we evaluate the derivative when the rise in \eqref{axis:rise}
passes through, after the particles have left. To get a lower bound on every
sufficiently late time slice, use a secant through the linear part of the
profile to the left of the rise (Figure~\ref{fig:backward}\textup{(b)}).

\begin{proposition}[Measurements at the center]\label{sym:directions}
For $\mathcal W$, $\FF(T,x_*)=0$ and uniformly for $7/5\le s\le8/5$,
\begin{equation}\label{axis:read}
 \begin{aligned}
  \frac{\partial_{ x_1 }E_2(T-s\ell_i,x_*)}
                         {2\kappa_i H_i}&=\Phi'(s)+o(1),\\
  \frac{\partial_t B_3(T-s\ell_i,x_*)}
                         {2\kappa_i H_i}&=-\Phi'(s)+o(1).
 \end{aligned}
\end{equation}
At $t=T-7\ell_i/2$, $\nabla_x\FF(t,x_*)\to0$. Uniformly for
$a_i\le t\le T$, $|X|\le1/2$, $|y|\le r_i/3$,
\begin{equation}\label{sym:secant}
 R(t,t+q_i+\ell_i X,y)=\cA_i(-4+X+o(1)).
\end{equation}
These estimates imply \eqref{intro:point} and
\begin{equation}\label{intro:axis}
 \liminf_{t\uparrow T}\partial_t B_3(t,x_*)=-\infty,\qquad
 \limsup_{h\downarrow0}
 \frac{|R(T,x_*-he_1)-R(T,x_*)|}{h}=\infty .
\end{equation}
These conclusions remain valid if we add a smooth field near
$(T,x_*)$ that vanishes at this point.
Along $t_n=T-7\ell_n/2\uparrow T$, the limiting spatial gradient
at $x_*$ is then that of the added field at $(T,x_*)$.
In particular, for the field obtained by adding $(\bg,0)$ we have
\begin{equation}\label{intro:quiet}
 \nabla_x E(t_n,x_*)\longrightarrow-b(x_*)e_3\otimes e_3,\qquad
 \nabla_x B(t_n,x_*)\longrightarrow0 ,
\end{equation}
where we retain only the columns for the active spatial coordinates.
\end{proposition}

\begin{proof}[Proof\VMproofmark{Proposition}{sym:directions}]
Let $7/5\le s\le7/2$. By \eqref{scales:tail} the time $t=T-s\ell_i$ lies
between $t_{ b,i }$ and $a_{ i+1 }$. In $\mathcal U_i$ follow the right-going
ray arriving at the center at this time. By \eqref{sym:behind} and
\eqref{sym:distance} it has been free of particles since $t_{ b,i }$.
Its coordinate is $Q=d_i/\ell_i+s=q_{ c,i }+s+O(S_i^{ -10 })$. In a neighborhood
of this ray we have
\[
 R=\cA_i J_i^R(Q)+C_{ i+1 }.
\]
Lemma~\ref{incident} and \eqref{planar} give the outgoing wave at $t_{ b,i }$.
In \eqref{axis:lambda}, the argument $s\ell_i$ lies between the connection and
the next prescription by \eqref{scales:tail} and Lemma~\ref{axis:traces}.
On $7/5\le s\le8/5$, \eqref{axis:ahead}, \eqref{axis:rise} and
\eqref{axis:barebounds} give $\DOne R=H_i(\kappa_i\Phi'(s)+o(\kappa_i))$,
with zero contribution from $\chi_C$ and $P_i^a$. At $s=7/2$ the profile is
locally constant by \eqref{axis:levels}.

At the center reflection gives $L_-=R$ but $\DOne L_-=-\DOne R$.
Gauss' law gives $E_1=0$ throughout the gap. Hence in the planar solution
$\DOne E_2=2\DOne R=-\partial_t B_3$ at the center. At $s=7/2$ all first
spatial derivatives vanish and the only possibly nonzero component is
$B_3=2(\kappa_i\cA_i+C_{ i+1 })$. Passing to $\mathcal W$ changes these
values and derivatives by $O(\eps_{ i+1 }^{ 1/4 })$ by \eqref{forward:paste},
\eqref{reverse:actual} and Faraday's law. This gives \eqref{axis:read} and the
limit at $s=7/2$. Continuity determines the terminal value.

On the rays in \eqref{sym:secant} the incident value in $\mathcal U_i$
is $\cA_i(-4+X+o(1))$ by \eqref{sym:trial}, \eqref{scales:input} and
\eqref{sym:bare}. Only the new group on the left can meet these rays,
since $u_L<q_\infty$ and \eqref{sym:distance} holds. The estimates on the
density and velocities give the bound $\Pbd(S_i)$ for its normalized current.
Thus after division by $\cA_i$ the change is at most $\gamma_i \Pbd(S_i)$.
We can now use \eqref{forward:paste} and \eqref{sym:uniform-tail} since
$\eps_{ i+1 }^{ 1/10 }=o(\cA_i)$, and extend the estimate to $T$ by continuity.

At $x_*$, \eqref{axis:read} gives divergence along the stated sequence since
$\min_{ [7/5,8/5] }\Phi'>0$ and $\kappa_i H_i\to\infty$. For a fixed ball about
$x_*$, take the segment from $X=-1/2$ to $X=1/2$ at $y=0$ in
\eqref{sym:secant}. Its secant slope is $(1+o(1))H_i$ throughout $[a_i,T]$.
Because $T-a_i+d_i+\ell_i\to0$, the segment lies in the ball on this entire
interval for large $i$. For any prescribed lower bound, choose one such $i$
with slope above that bound. The mean value theorem then supplies a field
derivative of at least that size at every $t\in[a_i,T)$.

At $T$ take $X=0$ and $y=0$. From $0<d_i\le2\ell_i S_i$ the absolute difference
quotient based at $x_*$ is at least $H_i/S_i\to\infty$. A smooth field
vanishing at the terminal point adds only bounded terms to the slopes and
derivatives and changes the limit of the gradient as stated.
\end{proof}

\subsection{Small initial velocities}\label{app:slow}
At $a_1=0$ the left particles have $(v_1,v_2)$ close to $(1,1)$. A finite train
of plane pulses reduces their speeds when followed back to an earlier initial
surface. The estimate of the current before time zero in
Section~\ref{sec:radiation} also uses the derivative of the velocity at zero
with respect to the velocity at an intermediate time.

\begin{lemma}[Deceleration in a plane wave]\label{slow:pulses}
There are $T_{ \rm dec }>0$ and $R^a,L^a\in C_c^\infty((-\infty,-1/2))$
such that in the planar field
\[
 E_2=R^a(x_1-t)-L^a(x_1+t),\qquad
 B_3=R^a(x_1-t)+L^a(x_1+t),
\]
with other components zero, the path ending at $(x_1,v_1,v_2)=(0,1,1)$
at zero has $v_1=v_2=0$ at $-T_{ \rm dec }$ and $v_1^2+v_2^2\le2$ on
$[-T_{ \rm dec },0]$. If $\mathcal V(t,x,v)$ denotes the first velocity at
zero of the path through $(x,v)$ at time $t$, then
\begin{equation}\label{slow:row}
          \inf_{ -T_{ \rm dec }\le t\le0 }
          |\nabla_{ v_1,v_2 }\mathcal V(t,x(t),v(t))|>0 .
\end{equation}
\end{lemma}

\begin{proof}[Proof\VMproofmark{Lemma}{slow:pulses}]
Run backwards in $r=-t$ and put $u=x_1-t$, $p=x_1+t$. Then
\[
 u_r=1-v_1,\quad p_r=-1-v_1,\quad
 (v_1)_r=-v_2(R^a+L^a),\quad (v_2)_r=-u_rR^a-p_rL^a .
\]
For a single pulse of speed $c=\pm1$, $(v_1-c)^2+v_2^2$ is conserved. In a
passage with decreasing argument, $v_2$ changes by the integral of the pulse.
Choose smooth pulses with a strict sign in the interior of each interval.

The first pulse, in $p$ on $[-2,-1]$, has integral $-1$. It decreases the speed
and takes $(1,1)$ to $(1+\delta,0)$, where $\delta=\sqrt5-2<1/4$. At the exit
$u>-1$. Choose an even integer $N$ with $N(\delta/2)^2>1$. In the $u$ intervals
$[-6-6j,-5-6j]$, $0\le j<N$, put pulses of alternating integrals $a,-a$,
where $0<a\le\delta/2$ will be chosen below. During these passages $|v_2|\le a$
and $v_1=1+\sqrt{\delta^2-v_2^2}$, so each pair restores the incoming velocity.

In the interval with $j=N$ put a positive pulse of integral $2\delta$.
From its right endpoint $u_+$ we have $v_2=F(u):=\int_u^{ u_+ }R^a(z)\dd z$
and $u_r^2=\delta^2-F(u)^2$. Since $2\delta>\delta$, $F(u_*)=\delta$
at an interior point. There $(\delta^2-F^2)'(u_*)=2\delta R^a(u_*)>0$,
so the particle reaches $u_*$ in finite time. At $u_*$ we have $v_1=1$
and $(v_1)_r=-\delta R^a(u_*)<0$. Thus $u$ reverses direction and the
particle exits at $u_+$ with velocity $(1-\delta,0)$. From the end of
the first pulse to this exit the speed never exceeds $1+\delta<\sqrt2$.

On the return trip the particle encounters the $N$ pulses again.
Before each one, of integral $a_j=\pm a$, insert a pulse of the same integral
in $p$ on $[p_e-2,p_e-1]$, where $p_e$ is the value of $p$ at the last exit.
If the incoming velocity is $(1-s,0)$, the velocities at the two exits are
$(X,a_j)$ and $(1-s',0)$, respectively, with
\[
 X=\sqrt{(2-s)^2-a^2}-1,\qquad
 (s')^2=(1-X)^2+a^2=s^2+4(1-s-X).
\]
Starting at $s=\delta$, use the positive square root and cap the new value at
one at each step. The final value depends continuously on $a$. It equals
$\delta$ at $a=0$ and one at $a=\delta/2$, since each uncapped step increases
the square by at least $a^2$. Take the least $a$ giving final value one and
approach it from below to obtain an uncapped trajectory. Strict increase of
the square puts the first occurrence of one at the last step.

The order of the encounters follows from $0\le1-s'<X<1-s<1$.
By the invariants $v_1$ decreases on both passages. Thus $0\le v_1<1$
and $0<\dd u/\dd(-p)=(1-v_1)/(1+v_1)\le1$. As $p$ decreases from $p_e$
to $p_e-2$, including the wait before the inserted pulse, $u$ advances
by at most two units, less than the gap of five.
At the intermediate exit the squared speed reaches its maximum
$(1-s)^2+2(1-s-X)\le(1-\delta)^2+2a^2<1$. After the last exit the
particle is at rest. Choose $T_{ \rm dec }$ strictly beyond that exit.

In forward time a passage from a fixed position, full or partial,
has velocity map
\[
 v'_2=v_2+d,\qquad (v'_1-c)^2=(v_1-c)^2+v_2^2-(v_2+d)^2.
\]
Here $d$ depends on the entrance and exit arguments. All exits are
transverse, even the one following the turn. Hence small perturbations
preserve both the order of the encounters and the branch at each exit.
The velocity map of a complete passage is independent of the entry time.
For $v_1\ne c$ its differential is invertible. Flatness gives the same
assertion at the pulse boundaries.

At the turn $(1,\delta)$, the variation $(0,1)$ becomes $(1,1)$ at the
forward exit $(1+\delta,0)$. The next $N$ pulses act together as the
identity. In the last pulse
$v'_1+1=\sqrt{(v_1+1)^2+v_2^2-(v_2+1)^2}$, so the variation of the first
component is $(1+\delta)/2>0$. Compactness now gives \eqref{slow:row}.
\end{proof}

With $\sigma_0,l_b$ of Proposition~\ref{reduction}, put
$\lambda=\sqrt{\ell_1}$, $t_{ \rm in }=-T_{ \rm dec }\lambda$. Add to the field
for $t\ge0$ the waves
\begin{equation}\label{slow:added}
      R=\lambda^{ -1 }R^a((x_1-t)/\lambda),\qquad
      L_-=\lambda^{ -1 }L^a((x_1+t)/\lambda)
\end{equation}
and their reflections \eqref{core:side}.

\begin{proposition}[An earlier initial surface]\label{slow:prop}
For $p_1$ and then $S_0$ large enough the added waves and their
reflections vanish near the particles on $[0,T)$, near $(T,x_*)$
and on $I_j$ where $|Q_j|\le S_j^6$ on either side. The solution
extends smoothly to $t_{ \rm in }$ with speeds below three,
$\supp_v f(t_{ \rm in })\subset\{|v|<\sigma_0\}$ and spatial support
of the particles in $|x-x_*|\le2r_1+10T+3T_{ \rm dec }\lambda$ throughout.
It keeps \eqref{core:side} and, for two species, the symmetry in
Proposition~\ref{reduction}(b).

In $(t/\lambda,x/\lambda,v)$ on the earlier left paths the field
$\lambda\FF$, also with $\lambda(\bg,0)$ restored, differs by
$o(1)$ in spatial $C^1$ from the field of Lemma~\ref{slow:pulses}.
For $t_{\rm in}\le t\le0$ the unscaled central flow from $t$ to zero
satisfies
\begin{equation}\label{slow:flow}
     |\partial_v x(0)|\le C\lambda,\qquad
     |\partial_v v(0)|\le C,\qquad
     |\nabla_{ v_1,v_2 }v_1(0)|\ge c>0 .
\end{equation}
These bounds include paths ending at zero with
$|x_1|\le2\ell_1S_1^6$, $|v_1-1|\le2\omega_1S_1^5$,
$|v_2-1|\le5S_1^{ -2 }$, $|v_3|\le1/4$, and the reflected paths.
The error tends to zero with the initial choice of scales.

Write $\FF^v$ for the field of $\mathcal U_0$. Before adding the waves we have
\begin{equation}\label{slow:data}
 \begin{aligned}
 \|f(0)\|_{ H^6 }+\|\FF^{ \mathcal W }(0)-\FF^v(0)\|_{ H^6 }
      &\le \ell_1^{ 100 },\\
 \sup_{ 0\le t<T }\|\FF^{ \mathcal W }(t)\|_\infty
      &\le \ell_1^{ 3/4 },\\
 \sup_t\|\FF^v(t)\|_{C^1}&\le\ell_1^{-1/4},\qquad
 \sup_t\|\FF^v(t)\|_{C^6}\le\ell_1^{-7}.
 \end{aligned}
\end{equation}
We choose $100$ to absorb the losses from rescaling and taking up to six derivatives.
\end{proposition}

\begin{proof}[Proof\VMproofmark{Proposition}{slow:prop}]
By \eqref{one:born}, Lemma~\ref{strips:incoming} and
Propositions~\ref{reverse:bound}, \ref{reverse:limit}, the
left particles at zero have
\begin{equation*}\tag{\theequation a}\label{slow:initial}
  |x_1|\le 2\ell_1 S_1^6,\quad
  |v_1-1|\le 2\omega_1 S_1^5,\quad
  |v_2-1|\le 5S_1^{ -2 },\quad |v_3|<\sigma_0/4 .
\end{equation*}
Indeed $v_3$ is constant for $d_v=2$. For $d_v=3$ its change
from the prescribed interval is
$\le T\|\bg\|_\infty+C\sum_{ k\ge2 }\eps_k^{ 1/4 }<\sigma_0/8$.

Let $\FF^v$ denote the free field of $\mathcal U_0$. For \eqref{slow:data},
apply \eqref{initial:small} with $p_1$ chosen large before $S_0$ is fixed.
The outgoing profile in
\eqref{axis:initial} has derivative $O(H_1)$ and $C^6$ norm
$O_{ p_1 }(H_1\ell_1^{ -5 })$, where $H_1$ is a fixed power of
$S_1$. At order $m\le6$ the other trace, including the connection
and cutoff, is bounded by $\cA_1 H_1^{ m/2 }\Pbd_m(S_1)$. In particular
$\|\FF^v\|_\infty=o(\ell_1^{ 3/4 })$. We can now apply
Lemma~\ref{forward:join} and \eqref{sym:uniform-tail} at $i=1$.
Indeed, $a_1=0$ and the two comparisons bound the field change
from $\mathcal U_0$ by $\eps_1^{1/10}+C\eps_2^{1/10}$ uniformly
up to $T$. As $\eps_1=\ell_1^{12+p_1}$, this is $o(\ell_1^{3/4})$
and $\eps_1^{1/3}\le\ell_1^{100}$ for sufficiently large $p_1$.

On the left, integration of the longitudinal force, to which
$\bg$ contributes nothing, gives for $0\le t<T$
\[
 |x_1-t|\le 2\ell_1 S_1^6+2T\omega_1 S_1^5+
 CT^2\ell_1^{ 3/4 }=o(\lambda).
\]
Use $2X_*-x_1$ in place of $x_1$ on the right. Since $X_*=T+q_\infty$ and
$|q_\infty|=o(\lambda)$, both pulse arguments $x_1\pm t$ have lower bound
$-o(\lambda)$ on the particles, also after reflection. The added divergence-free
waves vanish there and near $(T,x_*)$. In the stated $Q_j$ regions,
\eqref{ray:positions} and \eqref{sym:sum} bound both $u_L$ and $u_R$ below by
$-C\ell_j S_j^6$. Thus superposition of the waves for positive times leaves the
motion unchanged.

For the backward continuation set $(\tilde t,\tilde x)=(t,x)/\lambda$
and rescale the unknowns by
$\widetilde f=\lambda^2 f$ and $\widetilde\FF=\lambda\FF$. The equations retain
their form with transverse period $20/\lambda$ and prescribed force
$\lambda\bg(\lambda\tilde x)$. Let $\FF^a$ be the rescaled sum of $\FF^v$, the waves in
\eqref{slow:added} and their reflections. Write
$\widetilde\FF=\FF^a+Z$. By \eqref{slow:data},
\[
 \|\FF^a\|_{ C^1_x }\le C,\qquad \|\FF^a\|_{ C^6_x }\le C\ell_1^{ -7 },
 \qquad \|\widetilde f(0)\|_{ H^6 }+\|Z(0)\|_{ H^6 }\le\ell_1^{ 99 },
\]
where the last estimate includes the change in the transverse
periods even on the line. Indeed, in the full cylinder norms,
a mixed derivative with $a$ spatial derivatives and any number
of velocity derivatives has dilation factor $\lambda^{2+a-3/2}$
for the density and $\lambda^{1+a-3/2}$ for the field remainder.
Thus the largest loss is $\lambda^{-1/2}$, and
$\lambda^{-1/2}\ell_1^{100}=\ell_1^{100-1/4}\le\ell_1^{99}$.
As long as the combined $H^6$ norm is less than one and the speeds are below
three, the force $F^a=K_{\FF^a}+\lambda\bg(\lambda\tilde x)$
has bounded first derivatives and derivatives of orders two through
six bounded by $C\ell_1^{-7}$ on the particle support.
Thus \eqref{local:paths} with $A=O_{T_{\rm dec}}(1)$ and
$D=C\ell_1^{-7}$ bounds the combined $H^6$ norm by
$C_{T_{\rm dec}}\ell_1^{57}$ uniformly on the enlarged cylinder.

Since $T/\lambda\to\infty$ the reflected pulses cannot reach the paths on
the left. In scaled units the original free field, $Z$ and
$\lambda\bg(\lambda\tilde x)$ are $o(1)$ in spatial $C^1$.
On the fixed scaled interval,
\eqref{slow:initial} and continuous dependence keep $(\tilde x_1,v_1,v_2)$
within $o(1)$ of the orbit in Lemma~\ref{slow:pulses}, uniformly in the
transverse positions. The third velocity changes by $o(1)$. Thus the speed
stays below three by a fixed margin and is less than $\sigma_0/2$ at
the earlier endpoint.

Both provisional inequalities have been improved, so the solution
continues smoothly. The two symmetries follow by uniqueness,
and the extra displacement is at most $3T_{ \rm dec }\lambda$.

The larger terminal box is admissible because $v_3$ does not enter the active
planar equations. The variational equations give convergence of the scaled
flow derivatives uniformly in the starting time. In physical units a velocity
variation has the same velocity response, and its position response gains a
factor $\lambda$. Apply \eqref{slow:row} to obtain the lower bound.
\end{proof}

\subsection{The divergence constraints in the whole space}\label{sec:whole}
The cylinder solution fixes the data near the center. To extend
them we prescribe an exterior charge, solve the divergence equation
and match the two fields by finite propagation. On the line the
longitudinal field is fixed by Gauss' law and its value at the center.
This requires a separate charge balance on each side for compact fields.

Translate the center to the origin and write $B_r$ for the ball of
physical radius $r$. Take the distributions $f_\sigma^{\rm c}$ of
Proposition~\ref{reduction}(b) on the central copy of the active spatial
coordinates and extend them by zero. For $d_v=2$ integrate out
$l_b$ as explained after Proposition~\ref{reduction}. Denote the field after restoration
of $(\bg,0)$ by $\FF^{\rm c}$ and put
$\rho_{\rm c}=\sum_\sigma\sigma\int f_\sigma^{\rm c}\dd v$.

\begin{lemma}[Realization in the whole space]\label{point:lift}
Under the hypotheses of Theorem~\ref{main}, fix $\delta>0$ independently
of the entry scales so that $B_{10\delta}$ lies in the central copy
where the local constraints hold. On this ball $V_b''=b$ if $x_3$
is active and $V_b=b=0$ otherwise.
For sufficiently large entry scales the central particles stay in
$B_{\delta/8}$ and there is a solution of \eqref{VM} on $[t_{\rm in},T)$
with
\begin{equation}\label{point:data}
 f_\sigma=f_\sigma^{\rm c}+f_\sigma^{\rm ext}\quad\text{on }\R^{d_x},
 \qquad \FF=\FF^{\rm c}\quad\text{on }B_\delta .
\end{equation}
The data satisfy the support, velocity and charge conditions of
Theorem~\ref{main} and, for even prescriptions, \eqref{inversion}.
The field is bounded, extends continuously to $T$ and continues
smoothly through $T$ outside $B_{3\delta/4}$.

In \textup{(a)} and \textup{(c)} there are no exterior particles.
In \textup{(b)}, on a time neighborhood of $[t_{\rm in},T]$,
$f^{\rm ext}$ is smooth with bounded velocity support, vanishes on
$B_{5\delta}$ and equals $F_\infty$ outside a fixed ball.
Its current is spatially compact.
\end{lemma}

\begin{proof}[Proof\VMproofmark{Lemma}{point:lift}]
Write $d=d_x$ and use a subscript $0$ for values at $t_{\rm in}$.
Put $m=\int\rho_{\rm c,0}\dd x$ and fix a smooth radial probability
density $\chi_0$ supported in $B_{\delta/8}$. In \textup{(a)} and
\textup{(c)} set the exterior distribution and field equal to zero.

For smooth mean-zero $h$ compactly supported in a fixed box
centered at zero, let $\mathcal K h$ be the following compactly
supported divergence inverse, with zero inactive components.
Put $h_1(x')=\int h(u,x')\dd u$. With an even smooth probability
density $\psi$ compactly supported in the first interval, set
\[
 \mathcal K h=\left(\int_{-\infty}^{x_1}
 [h(u,x')-\psi(u)h_1(x')]\dd u,\ \psi(x_1)\mathcal K h_1(x')\right).
\]
The recursion ends with the primitive from $-\infty$. The first
integrand has zero integral on each line. Thus
$\Div\mathcal K h=h$, $\|\mathcal K h\|_{C^k}\le C_k\|h\|_{C^k}$,
and the construction commutes with coordinate reflections.

\proofstep{Exterior data in case \textup{(b)}}
Let $\mathcal P$ consist of the two half-lines if $d=1$ and of
$\R^d$ alone otherwise. By \eqref{core:side} the central density on
the line is even. Thus for $\Omega\in\mathcal P$ the central charge
$m_\Omega=\int_\Omega\rho_{\rm c,0}\dd x=m\int_\Omega\chi_0\dd x$
is $m/2$ on either half-line and $m$ in higher dimensions.
Choose smooth radial $0\le\eta\le1$ equal to zero on $B_R$ and one
off $B_{2R}$, $R\ge8\delta$. For each $\Omega$ take a smooth probability
density $g_\Omega$ compactly supported in $x\in\Omega$, $|x|>8\delta$,
$|v|<\sigma_0$, with $g_{-\Omega}(-x,-v)=g_\Omega(x,v)$. Put
\begin{equation}\label{line:balance}
 M_\Omega=\int_\Omega(b-\eta b_\infty)\dd x,\qquad
 f^{\rm ext}_0=\eta F_\infty+
      \sum_{\Omega\in\mathcal P}(M_\Omega-m_\Omega)g_\Omega .
\end{equation}
Each $M_\Omega$ is positive by hypothesis when $b_\infty=0$, and
for large $R$ otherwise since $b_\infty\int_\Omega(1-\eta)\dd x$
then grows without bound. Fix such an $R$ and $0<m_0<\min_\Omega M_\Omega$.
For $0\le m\le m_0$ we have $f^{\rm ext}_0\ge0$ and
$\int_\Omega(\rho_{\rm ext,0}-b)\dd x=-M_\Omega+(M_\Omega-m_\Omega)=-m_\Omega$.
Set $E^{\rm ext}_0=\mathcal K(\rho_{\rm ext,0}-b+m\chi_0)$,
$B^{\rm ext}_0=0$. The argument has integral zero on each $\Omega$.
Both $f^{\rm ext}_0-F_\infty$ and $E^{\rm ext}_0$ are affine in $m$
with fixed compact support bounds. Lemma~\ref{local}(c) gives an
exterior solution with background $b-m\chi_0$ in Gauss' law.
Its interval $|t-t_{\rm in}|\le\tau$ and speed bound $V_{\rm ext}$
are uniform in $m$. Take $V_{\rm ext}\tau<3\delta$. The exterior
particles stay outside $B_{5\delta}$. Off a fixed ball the solution
equals $(F_\infty,0)$ and the current vanishes.

\proofstep{Matching the initial fields}
Now choose the entry scales by \eqref{scales:tail} and
Propositions~\ref{reverse:limit} and \ref{slow:prop} so that
\[
 T-t_{\rm in}<\min(T_0,\delta/8),\qquad
 2r_1+10T+3T_{\rm dec}\lambda<\delta/8,
\]
and in \textup{(b)} also $m<m_0$, $T-t_{\rm in}<\tau/2$.
In \textup{(a)} put $E_{\rm loc}=\cC[\rho_{\rm c,0}]$.
In \textup{(b)} and \textup{(c)} take
$E_{\rm loc}=\mathcal K(\rho_{\rm c,0}-m\chi_0)$ in a centered box
containing $B_{\delta/8}$ and contained in $B_\delta$.
Since $m=0$ in \textup{(c)}, in all cases
$\Div(E^{\rm ext}_0+E_{\rm loc})=\rho_0-b$.
As $\rho_{\rm ext,0}=0$ in $B_{4\delta}$, the local constraints
and Proposition~\ref{reduction}(b) imply that both fields in
\[
 (G_E,G_B)=\FF^{\rm c}_0-\FF^{\rm ext}_0-(E_{\rm loc},0)
\]
have zero divergence there.

Choose a smooth radial $\chi$ equal to one on $B_{2\delta}$ and
supported in $B_{3\delta}$. For $d\ge2$ and $G=G_E,G_B$ set, on
active indices,
\[
 A_{ik}(x)=\int_0^1 s^{d-2}\big(x_kG_i(sx)-x_iG_k(sx)\big)\dd s,
 \qquad \widetilde G_i=\sum_k\partial_k(\chi A_{ik}).
\]
Indeed $\sum_k\partial_k A_{ik}=\int_0^1\partial_s(s^{d-1}G_i(sx))\dd s
=G_i(x)$, and antisymmetry gives $\Div\widetilde G=0$.
Multiply inactive components by $\chi$.

On the line put $P(x)=\int_0^x\chi_0(z)\dd z$. In \textup{(b)}
the separate balances give
\begin{equation}\label{line:match}
 E^{\rm ext}_{1,0}(x)=\int_0^x(\rho_{\rm ext,0}-b)(z)\dd z+mP(x),\qquad
 (E_{\rm loc})_1(x)=\int_0^x\rho_{\rm c,0}(z)\dd z-mP(x).
\end{equation}
In \textup{(a)} the Coulomb primitive vanishes at zero by evenness,
and in \textup{(c)} the two densities cancel pointwise.
Thus $(G_E)_1$ is constant on $B_{4\delta}$ and vanishes at zero
by \eqref{core:side}. Only $(G_E)_2,(G_B)_3$ need to be cut off by $\chi$.

The data $\FF_0=\FF^{\rm ext}_0+(E_{\rm loc},0)+(\widetilde G_E,\widetilde G_B)$
satisfy both constraints and agree with $\FF^{\rm c}_0$ on $B_{2\delta}$.
The radial extensions, like $\mathcal K$, commute with coordinate
reflections. Hence the data retain \eqref{inversion} for even
prescriptions and the field symmetry $\mathscr D$ in \textup{(c)}.
For $d_v=2$
the construction preserves $E_3=B_1=B_2=0$, as do the curl equations
since $\partial_{x_3}=j_3=0$.

\proofstep{Finite propagation and preservation of the constraints}
Solve the linear curl equations with current $j_{\rm c}+j_{\rm ext}$.
In \textup{(a)} subtract the stationary curl-free field $(E_{\rm loc},0)$
first. Since $T-t_{\rm in}<\delta/8$, Lemma~\ref{local}(b) gives
\[
 \FF=\FF^{\rm c}\quad (|x|<\delta),\qquad
 \FF=\FF^{\rm ext}+
 \begin{cases}
 (E_{\rm loc},0)&\text{in (a)},\\
 0&\text{in (b), (c)}
 \end{cases}
 \quad (|x|\ge4\delta).
\]
The inner cones stay in $B_{2\delta}$ and the outer cones miss
$B_{3\delta}$. The two regions contain the respective particle
supports, so the transport equations hold with the assembled field
and charge conservation propagates the constraints. Outside
$B_{3\delta/4}$ the cones miss the central current even slightly past
$T$, giving smooth continuation there with the exterior current alone.
Together with continuity of $\FF^{\rm c}$ up to $T$ and the far-field
bounds, this proves the asserted boundedness and continuity.

On the line $E_1(t,0)=0$. In \textup{(b)} we have $E^{\rm ext}_1=mP$
on $B_{4\delta}$ by \eqref{line:match} and $\partial_t E^{\rm ext}_1
=-j^{\rm ext}_1=0$ there. Gauss' law and central evenness give
\begin{equation}\label{line:gauss}
 E_1(t,x)=\int_0^x(\rho(t,z)-b(z))\dd z
 =\begin{cases}
   \cC[\rho_{\rm c}(t)]_1(x),&\text{in (a)},\\
   \cC[\rho_{\rm c}(t)]_1(x)+E_1^{\rm ext}(t,x)-mP(x),&\text{in (b)},\\
   0,&\text{in (c)}.
 \end{cases}
\end{equation}
The tails in \textup{(a)} are $\pm m/2$. In \textup{(b)} they cancel
since $P(\pm\infty)=\pm1/2$, without any exterior symmetry.
\end{proof}

\subsection{Formation of the first singularity}\label{sec:formation}

\begin{proof}[Proof of Theorem~\ref{main}\VMproofmark{Theorem}{main}]
To construct the central solution, we apply Proposition~\ref{axis:closed}
with $\Pi$ and $V_b$ from
Proposition~\ref{reduction}. Propositions~\ref{reverse:limit} and
\ref{slow:prop} give smooth data at $t_{\rm in}$ with speeds below
$\sigma_0$. The central mass, support radius and lifetime
$T-t_{\rm in}$ can be made arbitrarily small. Take $T-t_{\rm in}<T_0$.

For one species use $f$. For two use $(f/2,f^\#/2)$, of equal
positive masses. On the line the reflection reverses only $v_2$,
so $\rho=j_1=E_1=0$ in \textup{(c)} and the signed transverse
currents add. The reflection commutes with inversion.

For the initial data on the whole space, Lemma~\ref{point:lift} gives
the support, velocity and charge conditions in all three cases,
including \eqref{line:balance}
for $d_x=1$ in \textup{(b)}.
For even prescriptions the matching preserves \eqref{inversion}
by \eqref{core:side}.

On the line the left particles of the central family pass from
$|v_1|<\sigma_0<1/2$
at $t_{\rm in}$ to $v_1=\sqrt5-1+o(1)>1$ at the exit of the first
pulse followed backward in Lemma~\ref{slow:pulses}. At $a_1=0$
the two sides are separated and $v_2=1+o(1)$ on the left for the
representative by \eqref{slow:initial}. Hence $j_2$ is positive somewhere.

Near $(T,x_*)$ the pulses vanish by Proposition~\ref{slow:prop},
so \eqref{point:data} gives the field of $\mathcal W$ plus $(\bg,0)$.
Since $\bg(0)=0$ and $\nabla_x\bg(0)=-b(x_*)e_3\otimes e_3$ on
the active columns, Proposition~\ref{sym:directions} gives
\eqref{intro:point}, \eqref{intro:axis} and \eqref{intro:quiet}.
Thus $x_*$ is singular.
Lemmas~\ref{point:away} and \ref{point:lift} give smooth continuation
elsewhere. Proposition~\ref{reverse:limit} and Lemma~\ref{point:lift}
give continuity at $T$ and the bounds in \eqref{intro:life}.
Transport and bounded velocities control the densities and currents.

It remains to exclude a nonnegative $C^1$ solution with the same data
through time $T$ in the stated classes.
On compact time intervals before $T$, the derivatives of the
distributions are bounded by smoothness on compact sets and the
fixed far-field values outside an expanding ball. Together with
\eqref{intro:life} this verifies the reference bounds in
Lemma~\ref{uniqueness}\textup{(d)}. By that lemma any competing
solution in the stated classes agrees with ours before $T$,
contradicting the pointwise blowup in \eqref{intro:point}.
For $b_\infty>0$ only
\textup{(a)} and \textup{(d)} of the lemma apply.
On the line the normals are $\pm1$, the flux satisfies
$2|E_2B_3|\le|E|^2+|B|^2$ and the initial tails cancel in the
field difference.
Translate $t_{\rm in}$ to zero and the center to the prescribed point.
\end{proof}

\section{Transfer of the field gradient between successive particle groups}\label{sec:radiation}

Which particles produce the large field gradient found in
Section~\ref{sym:pair}? To prove Theorem~\ref{main:transfer},
we mark a small part of each group at the end of preparation and
follow it in both time directions. Its earlier current must make
a negligible contribution to the gradient. Proposition~\ref{emit:prop}
identifies the wave generated at the turn. Proposition~\ref{hist:thm}
bounds the sum of the absolute contributions of the remaining sources,
both along paths of the next group and at the center.

We use the clock $a_1=0$ of Section~\ref{sym:pair} in this section
and the next. The initial surface in \eqref{emit:operators} is
$t_{\rm in}$. To distinguish the construction from the coordinates
of Theorem~\ref{main}, denote the latter by primes and the prescribed
point by $x_*'$. With $x_*=(X_*,0)$ and $X_*=T+q_\infty$, we have
\begin{equation}\label{physical:translation}
 \begin{gathered}
 t'=t-t_{\rm in},\qquad x'=x_*'+x-x_*,\qquad T'=T-t_{\rm in},\\
 q_i'=x_{*,1}'-T'+q_i-q_\infty,\qquad q_\infty'=x_{*,1}'-T'.
 \end{gathered}
\end{equation}
Thus $x_1=t+q_i$ becomes $x_1'=t'+q_i'$. Lengths, velocities
and field amplitudes are unchanged. Spatial translations commute
with $\cC$ and $U_M$, and the latter depends only on elapsed time.
Consequently in these coordinates \eqref{emit:operators} reads
\[
 \cM[h](t)=(\cC[\rho_h(t_{\rm in})],0)+\cD_{t_{\rm in}}[h](t).
\]
We use the entire physical distribution of each compact group in
this Coulomb field.

We record the region where \eqref{point:data} applies, writing
$B_r=B_r(x_*)$. For $a_i\le t<T$ and $|Q_i|\le S_i^8$ the longitudinal
distance to the center is at most $T-a_i+|d_i|+\ell_i S_i^8$ on either
side. By \eqref{scales:tail}, \eqref{strips:nest} and Lemma~\ref{axis:traces},
the observation boxes and test endpoints below, with $|y|\le r_i/3$,
lie in $B_{\delta/4}$ for sufficiently large entry scales. This
includes the rays with $Q_i=q_{*,i}+\eps_i X$, $|X|\le S_{i+1}^8$.
The central particles lie in $B_{\delta/8}$. For the additional
test paths use the speed bound three in the central solution, as
verified by the comparisons below using Lemmas~\ref{strips:incoming}
and \ref{strips:g} and Proposition~\ref{slow:prop}. The paths and
their backward light cones to $t_{\rm in}$ stay within distance
$\delta/4+4(T-t_{\rm in})<\delta$ of the center. By uniqueness of
characteristics the same paths occur in the matched field. No speed
bound of three is required of the exterior particles.

We include the static field in $\FF$ and assign unit positive charge
to the representative $f$ and its parts in \eqref{mat:decomp}.
Write $\pi v=(v_1,\pi_\perp w)$ on the active spatial coordinates.
For $d_v=2$ we may adjoin $w_3$ in flow estimates. The physical
flow is independent of $w_3$, which stays constant. Integrating
the lifted density against $\dd w_3$ removes its factor $l_b$
by \eqref{core:passive}. All masses and currents below use physical
variables. In particular on the line
\[
 \dd x\,\dd v=\ell_i\omega_i\,\dd Q\,\dd U\,\dd w_2,\qquad
 (\rho_h,(j_h)_1,(j_h)_2)=
 \omega_i\int_{\R^2}(1,1+\omega_i U,w_2)h\,\dd U\,\dd w_2
\]
in the left group coordinates. Equations for transverse positions
are then omitted.

\subsection{Selection of the particles}
At the end of preparation, we mark particles whose labels are close
to those of the central path. Their share of the group's mass tends
to zero, yet they account for the leading change in the slope of
the outgoing wave.

Put $\FF_{ i,\nu }=\cM[f_{ i,\nu }]$ and $\delta_i=\eps_i^{ 1/(2k_i) }$.
At $t_{ p,i }$ multiply $f_{ i,L }$ by
\begin{equation}\label{emit:tag}
   \chi_{\rm tag}((Q-1)/\delta_i)
     \chi_{\rm tag}((w_2-1)/\delta_i)\,\zeta_i^0(y).
\end{equation}
Take $0\le\chi_{\rm tag}\le1$ smooth, supported in $(-2,2)$ and equal to
one on $[-1,1]$. In two and three space dimensions take a smooth
radial cutoff $0\le\zeta_i^0(y)=\zeta^0(y/r_i)\le1$, supported in
$|y|<r_i/6$ and equal to one for $|y|\le r_i/8$. On the line take
$\zeta_i^0=1$ and use the convention
$r_i^{d_x-1}=\int\zeta^0=\int\zeta_*=1$ for zero transverse dimensions.
Transport the product from $t_{ p,i }$ in both directions
to define $g_{ i,L }$ and reflect by \eqref{core:side} to obtain $g_{ i,R }$.
We take $g_{ i,\nu }=0$ for finitely many initial indices including $i=1$
and study the selection for large $i$.

Write $A_{ i,\nu }=\cM[g_{ i,\nu }]$. For $h=f_{ i,\nu }$ or $g_{ i,\nu }$ the
physical parts satisfy
\begin{equation}\label{emit:split}
   h^+=\lambda_+h,\qquad
   h^-=\tfrac12 h^\#\quad(-1\in\Sigma),\qquad
                  -\cM[h^\#]=\mathscr D\cM[h].
\end{equation}
The last identity follows from \eqref{data} and curl symmetry,
also for $\cD_a$. Thus the field $A_i$ of Theorem~\ref{main:transfer}
is $A_{i,L}$ for one species and
$(A_{i,L}+\mathscr D A_{i,L})/2$ for two.

For each species the decomposition into nonnegative transported
parts is
\[
 f_\sigma=f_\sigma^{\rm ext}+\sum_{i\ge1,\,\nu=L,R}f^\sigma_{i,\nu},
 \qquad 0\le g^\sigma_{i,\nu}\le f^\sigma_{i,\nu}.
\]
The exterior part vanishes near $x_*$. Within each species the groups
on both sides have positive mass and pairwise disjoint positivity sets.
Lemma~\ref{emit:particles} gives the marked mass fraction
in \eqref{emit:ratio}. To separate the contributions of the
individual groups, write
\[
 F^\sigma_{i,\nu}=\sigma\cM[f^\sigma_{i,\nu}],\quad
 A^\sigma_{i,\nu}=\sigma\cM[g^\sigma_{i,\nu}],\quad
 \FF_{\rm rem}=\FF-\sum_{i,\nu,\sigma}F^\sigma_{i,\nu}.
\]
Let $\mathfrak E$ be the indexed family consisting of
$\FF_{\rm rem}$ and all the fields $A^\sigma_{i,\nu}$ and
$F^\sigma_{i,\nu}-A^\sigma_{i,\nu}$. Lemma~\ref{hist:before}
justifies the sum and shows that $\FF_{\rm rem}$ extends smoothly
through $T$ near $x_*$.

For individual fields use
\begin{equation}\label{emit:norm}
          \|G\|_{ \holder{m} }
           =\|G\|_{ C_b^m }+\|\nabla_xG\|_{ H^m }
\end{equation}
to allow the $1/|x|$ tail in two dimensions and the constant tails
on the line. In the latter case continuity of charge and
$\partial_t E_1=-j_1$ give the exact identities
\begin{equation}\label{line:source}
 \begin{aligned}
  (\cM[h])^E_1(t,x)&=\cC[\rho_h(t)]_1(x),&
  \partial_x(\cM[h])^E_1&=\rho_h,\\
  (\cD_a[h])^E_1(t,x)&=\cC[\rho_h(t)-\rho_h(a)]_1(x),&
  \|(\cM[h])^E_1\|_\infty&\le M(h)/2 .
 \end{aligned}
\end{equation}
Indeed the primitive of $-\partial_x(j_h)_1$ is $-(j_h)_1$ since
the current vanishes at both ends. For the transverse components
of $G=\cD_a[h]$, integration of \eqref{planar} gives
\[
  W_\nu[G](t,x)=-\frac{\nu}{2}
  \int_a^t(j_h)_2(u,x-\nu(t-u))\dd u,\qquad \nu=\pm1.
\]
Here $W_+[G]=(G^E_2+G^B_3)/2$ and $W_-[G]=(G^B_3-G^E_2)/2$.
These are the characteristic
formulas of \cite[Section~2]{GPS} with zero initial field and our
choice of signs. They hold for each source separately, without
neutrality. Free evolution fixes the longitudinal component and
translates the two transverse waves. Thus \eqref{emit:norm} never
requires square integrability of the undifferentiated longitudinal
field.

\begin{lemma}[Size and motion of the selection]\label{emit:particles}
For large $i$ the selection has positive mass with
\begin{equation}\label{emit:ratio}
 \frac{M(g_{ i,L })}{M(f_{ i,L })}=
 (1+o(1))\,
 \frac{(\int\chi_{\rm tag})^2\int\zeta^0}
      {(\int\chi)(\int b_*)(\int\zeta_*)}
           S_i^2 e^{ -S_i }\eps_i^{ 1/k_i }.
\end{equation}
Every path of positive $g_{ i,L }$ has $|y|<r_i/5$ on $I_i$.
During preparation $|Q|\le3/2$, $|U|\le2$,
$|w_2-1|=o(S_i^{ -2 })$, $|w_3|<1/6$. It crosses $v_1=1$
from above in $(t_{ p,i },a_{ i+1 })$ with
$\dot v_1=-(1+o(1))\cA_i$, $v_2=1+o(1)$.
\end{lemma}

\begin{proof}[Proof\VMproofmark{Lemma}{emit:particles}]
We first compute the fraction of the mass of the left group carried
by the selected particles.
Let $\mathcal N_i=\beta_i\ell_i\omega_i r_i^{d_x-1}\int h_i\dd\xi$.
By \eqref{one:born} and the label decomposition in
Proposition~\ref{reverse:limit},
\[
 M(f_{i,L})=\mathcal N_i\tau_i S_i^{-2}
             \Big(\int\chi\Big)\Big(\int b_*\Big)\Big(\int\zeta_*\Big).
\]
To compute the selected mass at $t_{ p,i }$ first use the planar graph,
with $Q=1+\theta$ and $w_2=1+\eta$. On the support of \eqref{emit:tag} we have
the Jacobian $|\partial_\xi v_1|=(1+o(1))\omega_i\eps_i$ by \eqref{graph:norm}
and $S_i\delta_i\to0$.

Both cutoffs in the original density are one on the domain of
integration. Indeed, the initial $Q$ is $O(S_i^{ -12 }+e^{ -cS_i })$
by Proposition~\ref{graph:prep}(b). By \eqref{one:paths} the change
in $w_2$ is at most $O(S_i/\sqrt{H_i}+\omega_i\cP_i)=o(S_i^{ -2 })$.
Thus $\chi=b_*=1$. Since $\dd\theta\dd\eta=\dd Q\dd w_2$ at $S_i$,
each label cutoff contributes $\delta_i\int\chi_{\rm tag}$.
Integrating with \eqref{core:passive} gives the planar selected mass
\[
 (1+o(1))\mathcal N_i\eps_i\delta_i^2
          \Big(\int\chi_{\rm tag}\Big)^2\int\zeta^0 .
\]
Each inactive spatial period is divided out as in
Proposition~\ref{reverse:limit}. On the line the two transverse
spatial factors are one and both label factors remain.

At $t_{p,i}$ use the same bounded multiplier \eqref{emit:tag} on
the two densities. Its support lies in the planar region of
\eqref{forward:paste}. Cauchy--Schwarz on the common bounded phase
region and \eqref{reverse:small} for this label give an absolute
mass error $O(\eps_{i+1}^{1/4})$. By \eqref{out:positive} and
\eqref{order:scales} the planar mass is $\eps_i^{3/2+o(1)}$,
since $\beta_i=\eps_i^{1/2+o(1)}$ and
$\ell_i\omega_i r_i^{d_x-1}\delta_i^2=\eps_i^{o(1)}$.
Thus the relative error tends to zero by $S_{i+1}/S_i\to\infty$.
Division by the full mass gives \eqref{emit:ratio}, since
$\eps_i/\tau_i=e^{-S_i}$ and $\delta_i^2=\eps_i^{1/k_i}$.

We next follow the selected particles through resonance.
By the speed bound and \eqref{scales:tail} they remain
in $|y|<r_i/5$. In the units of this group, Proposition~\ref{reverse:limit}(b)
puts them within $o(\eps_i^m)$ of their planar reference paths for each fixed
$m$. At $S_i$ the reference paths satisfy $|\theta|+|\eta|\le5\delta_i$.
In this region $v_*=\sqrt{w_2}Q$, so the preparation estimates follow from
Proposition~\ref{graph:prep}(a),(b).

Near the turn compare the positions and velocities with the central orbit
of \eqref{one:ode}. We use \eqref{graph:thin}, Proposition~\ref{graph:aux}(c)
and \eqref{opt:map}. All the errors tend to zero, since the product
of $\delta_i$ with each of the polynomials occurring here tends to zero.
For the accelerations use \eqref{one:paths}, \eqref{opt:sup} and
\eqref{reverse:actual}.

At each order choose a small interval about $T_c$ on which the
central orbit satisfies $|U'+1|<1/p$ and $U$ has opposite signs at
the endpoints. Increase the thresholds to preserve these strict
bounds for the selected paths. At the crossing $U=0$,
\[
 v_1=1,\qquad
 \dot v_1=\omega_i\sqrt{H_i}\,U'=-(1+o(1))\cA_i,\qquad
 v_2=1+o(1).
\]
\end{proof}

\begin{lemma}[Before preparation]\label{emit:full}
For fixed $m$ and large $i$,
\begin{equation}\label{emit:pre}
 \sup_{ t_{ \rm in }\le t\le a_i }
   \big(\|f_{ i,\nu }(t)\|_{ C^m }+\|\FF_{ i,\nu }(t)\|_{ \holder{m} }\big)
                                                   \le\eps_i^{ 1/4 }.
\end{equation}
Up to $a_i$ the phase flow in both directions has derivatives
bounded by $e^{ o(S_i) }$ at each fixed order on these paths,
also on earlier test paths satisfying the support and cylinder
conditions of Proposition~\ref{reverse:bound}.
\end{lemma}

\begin{proof}[Proof\VMproofmark{Lemma}{emit:full}]
At $a_i$ the $C^m$ norm of the full group is $O_m(\eps_i^{ 2/5 })$ by
\eqref{sym:freedata} and the higher order bounds of \eqref{reverse:small}
passed to the limit. Now follow this group across an earlier interval $I_j$.
The first propagators cost at most $e^{ CS_j }$ on each subarc, also for test
paths, by Lemmas~\ref{strips:incoming} and \ref{strips:g}. For large $j$,
\eqref{comp:resources} and \eqref{reverse:small} bound fixed order field
derivatives by $e^{ C_m S_j }$. Induction in the variation of constants formula
therefore bounds the flow derivatives in both directions through order $m$
by $e^{ C'_m S_j }$.

For each map choose a common constant and bound each derivative of order
$d\le m$ by the $d$th power of that constant. The chain rule then costs
just a constant depending on $m$ per composition. Including the fixed
smooth initial segment, we obtain $\exp(O_m(1+\sum_{ j<i }S_j))=e^{ o(S_i) }$.
Applied to the density, this gives $\eps_i^{ 1/3 }$, also on the boundary of the
support by continuity.

All supports lie in a fixed compact phase region. For such densities
\[
 \|\cC[\rho]\|_{ \holder{m} }\le C_m
    (\|\rho\|_1+\|\rho\|_{ C^m }+\|\rho\|_{ H^m }).
\]
For the local part of the kernel put the derivatives on $\rho$.
For the gradient use the bounded Fourier multiplier with symbol
$\xi\otimes\xi/|\xi|^2$. On the line these two bounds follow
directly from $\|\cC[\rho]\|_\infty\le\|\rho\|_1/2$ and
$\partial_x\cC[\rho]_1=\rho$. Only the zero-data source integral
needs an $H^{m+2}$ estimate. The curl energy inequality bounds it
by $\int\|j\|_{H^{m+2}}\dd t$, and $H^{m+2}$ embeds into
$\holder{m}$ since $d_x\le3$. Apply the density bound through
order $m+2$ on the fixed support to obtain \eqref{emit:pre}.
\end{proof}

\subsection{The selection at the entrance}
At $a_i$, differentiating the first cutoff in \eqref{emit:tag} with
respect to the scaled longitudinal velocity $U_i(a_i)$ can cost a
factor of $e^{ S_i }/\delta_i$ in the transition region. Using
$\theta=Q_i(t_{ p,i })-1$ as a velocity integration variable keeps
this cutoff fixed and gives the small Jacobian in \eqref{hist:inletjac}.
Put $X=Q_i(a_i)$ and consider the box
\begin{equation}\label{hist:box}
 |X|<S_i^{ -5 },\quad |y|<r_i/4,\quad |w_2-1|<S_i^{ -2 },\quad
              |w_3|<1/6,\quad |\theta|<3\delta_i .
\end{equation}
An upper bound $e^{ o(S_i) }$ means a bound by $e^{ \delta S_i }$
for each $\delta>0$ and sufficiently large $i$.

\begin{lemma}[The entrance surface]\label{hist:inlet}
For large $i$ the selection at $a_i$ lies in \eqref{hist:box} with
margins $\ge e^{-o(S_i)}$ and is parametrized by
\begin{equation}\label{hist:graph}
       U_i(a_i)=V_{ \rm in }(X,y,w,\theta),
 \qquad v_1=\mathsf v_i(x,w,\theta)=1+\omega_i V_{ \rm in }.
\end{equation}
For these endpoints there is a unique connecting path in
$|Q|\le3/2$, $|U|\le2$. On the parameter box~\eqref{hist:box}, we have
\begin{align}
 V_{ \rm in }&=o(1),\qquad
  \partial_X V_{ \rm in }=-1+o(1),\qquad
           \partial_{ y,w } V_{ \rm in }=O(1),\nonumber\\
       0<\partial_\theta V_{ \rm in }&\le C e^{ -S_i }.
                                                        \label{hist:width}
\end{align}
At each fixed order the derivatives of $V_{\rm in}$ and of the
final transverse variables in $(X,y,w,\theta)$ are polynomially
bounded. In physical coordinates each $x_1$ derivative introduces
$\ell_i^{-1}=e^{o(S_i)}$. On a slightly smaller box containing
the selection we have, in the variables $(x,w,\theta)$,
\begin{equation}\label{hist:inletjac}
   \|\partial_\theta\mathsf v_i\|_{ C^m }\le e^{ -S_i+o(S_i) } .
\end{equation}
For remaining preparation time $a=S_i-s\ge1$, write
$\Theta=Q(S_i)-1$, $W_2=w_2(S_i)$, $Y=y(S_i)$ as functions of
the current phase variables. On the selected paths and the
planar paths selected by the first two factors of \eqref{emit:tag},
including the closed supports,
\begin{equation}\label{hist:short}
 \partial_U\Theta\ge c e^a,\qquad
             |\partial_Q\Theta|+|\partial_Q W_2|+|\partial_Q Y|\le C e^a .
\end{equation}
At fixed $Q,y,w$ each $\Theta$ determines at most one such $U$.
The upper bounds extend to $0\le a\le1$.
\end{lemma}

\begin{proof}[Proof\VMproofmark{Lemma}{hist:inlet}]
The required margins follow from the estimate on the initial $Q$
in Proposition~\ref{graph:prep}(b), Lemma~\ref{emit:particles} and
Proposition~\ref{reverse:bound}, since $\delta_i^{ -1 }=e^{ o(S_i) }$.
During preparation we restrict the calculation to $|Q|\le3/2$,
$|U|\le2$ and $|y|<r_i/3$. In this region we can replace the actual field
by the planar field up to an error $o(\eps_i^m)$ for every fixed $m$.
This remains true for any fixed number of spatial derivatives in the current
units, by \eqref{forward:paste}, \eqref{reverse:small} and Sobolev embedding.
Here $g=0$ and $|c_i|\le6\cA_i$. Set $S=S_i$. By \eqref{one:paths},
\eqref{scales:input} and Proposition~\ref{graph:prep} we have
\[
 Q''-Q=(w_2-1)Q+O(S^{ -12 }),\quad y'=\pi_\perp w/\sqrt{H_i},\quad
 w'=-V_b'(y_3)e_3/\sqrt{H_i}+O(\omega_i\cP_i)
\]
with the same error bounds through first order. The first error is
independent of $U$. On the line the only transverse equation is
\[
 w_2'=2c_i/\sqrt{H_i}-\omega_i^2U b_{\rm w}
       +\omega_i(K_Z)_2+o(\eps_i^n)
\]
for every fixed $n$, where $Z$ is the generated comparison field.
For any fixed $M\ge1$, eventually $M+1\le M_1(p_i)$.
Lemma~\ref{axis:invariant} gives polynomial bounds on $T_{M+1}$ and
the data in \eqref{one:born} through order $M+1$. By Lemma~\ref{out:top},
$Z/\gamma$ then has a polynomial $C_Q^{M+1}$ bound throughout preparation.
The same fixed-order bounds for the equations follow by the field
comparison above.

Prescribe the two endpoints $Q(0)=X$ and $Q(S)=1+\theta$ and the initial
transverse data $y,w$. Given $(Q,Q')$ we first solve the transverse equations.
The independent motion has a bounded propagator. Consequently both the change
in $w_2$ and the Lipschitz constant of the map into $(y,w)$ from $(Q,Q')$
with the uniform norms are $O(\omega_i\cP_i)$. The change in $w_3$ is
$O(S/\sqrt{H_i}+\omega_i\cP_i)$.

For the longitudinal equation invert $\partial_s^2-1$ with Dirichlet
conditions. The kernel is $-\sinh(\min(s,u))\sinh(S-\max(s,u))/\sinh S$.
Its absolute integral in $u$ is bounded uniformly in $s$. The same holds for
its first derivative with respect to $s$. The resulting map is a contraction on
a small fixed $C^1$ ball about
\[
 [X\sinh(S-s)+(1+\theta)\sinh s]/\sinh S .
\]
Every solution in the prescribed region differs from this function by
$O(S^{ -2 })$, also after differentiation in $X$. The derivatives in $y,w$ are
bounded. At higher orders we have the same linear equation with polynomially
bounded lower order terms. This proves \eqref{hist:graph} and the first line
of \eqref{hist:width}.

For the width, start at any $s$ with $a=S-s>0$ remaining and set
$u(b)=\partial_{U(s)}Q(s+b)$ at fixed $Q(s),y(s),w(s)$. Put
$N_a=\sup_{0\le b\le a}e^{-b}(|u(b)|+|u'(b)|)$.
The transverse variations are $O(\omega_i\cP_i e^b N_a)$ by the
bounded transverse propagator. Thus $u''-u=O(S^{-2}e^b N_a)$
with data $(0,1)$. Convolution with $\sinh$ gives
\[
 |u(b)-\sinh b|+|u'(b)-\cosh b|
       \le Cb S^{-2}e^b N_a .
\]
Since $a\le S$, we have $N_a\le 1+CS^{-1}N_a$ and
$u(a)\ge ce^a$ for $a\ge1$. At $s=0$ inversion of
$Q(S)=1+\theta$ gives $\partial_\theta V_{\rm in}=1/u(S)$.

Fix $M>m$ and interpolate the $C^0$ bound on $\partial_\theta V_{\rm in}$
with its $C^M$ bound. By Lemma~\ref{scales:lemma} and \eqref{order:scales},
the polynomial factors, inverse margins and conversion to physical units
together cost at most $e^{o(S)}$. Hence
\[
 \limsup_{i\to\infty} S_i^{-1}
    \log\|\partial_\theta\mathsf v_i\|_{C^m}
       \le -1+\frac mM .
\]
Letting $M\to\infty$ proves \eqref{hist:inletjac}.

The same variation with data $(1,0)$ bounds the derivatives with
respect to $Q(s)$ by $Ce^a$, including the transverse components.
This gives \eqref{hist:short}. For paths with the same current
$Q,y,w$ and terminal $\Theta$, the Dirichlet inverse applied to
their difference on $[s,S]$ gives uniqueness. Its kernel and first
derivative have uniformly bounded absolute integrals also for
$a\le1$. For the planar selection the comparison error is zero.
\end{proof}

\subsection{Velocity projections on earlier intervals}
We can still integrate in $\theta$ before entry if some velocity
projection stays nonsingular. Its minors are given, up to sign, by
the velocity components of the normal to the transported graph
\eqref{hist:graph} at fixed $\theta$. Write the normal as $(N_x,N_v)$.
At entry
$N_x=-\nabla_x\mathsf v_i$ and
$N_v=(1,-\nabla_w\mathsf v_i)$. To recover the normal at an earlier time we apply
the inverse transpose of the phase differential. Write $z=h(t_0-t)$ for backward
time with constant $h>0$ and put $Y=hN_v$. Extend $N_x$ by zero at
every unused spatial index and set the corresponding derivatives to
zero. On the line $N_x=(N_{x,1},0,0)$. This gives
\begin{equation}\label{hist:adj}
    \frac{dN_x}{dz}=\left(\frac{\nabla_x K_\FF}{h^2}\right)^{ \!T }Y,
   \qquad
    \frac{dY}{dz}=N_x+
                     \left(\frac{\nabla_v K_\FF}{h}\right)^{ \!T }Y .
\end{equation}
On the line, writing primes for $z$ derivatives, this is
\[
 \begin{aligned}
 h^2 N_{x,1}'&=\DOne(E_1+v_2B_3)Y_1+\DOne(E_2-v_1B_3)Y_2,\\
 Y_1'&=N_{x,1}-(B_3/h)Y_2,\qquad Y_2'=(B_3/h)Y_1 .
 \end{aligned}
\]
Thus $N_{x,2}=0$ while $Y_2$ remains coupled to $Y_1$.
We change the scale $h$ once on each preceding interval.

\begin{lemma}[The two time scales of a passage]\label{hist:wave}
For large $i$ follow paths from the smaller box in Lemma~\ref{hist:inlet}
back through $I_j$, $1\le j<i$. On $I_j$ the $o(1)$ terms tend to zero
as $j\to\infty$, uniformly in the admissible $i>j$. Write
$S=S_j$, $S'=S_{j+1}$ and $B=\pB_{j+1}$. For $l=\sqrt{H_{j+1}}(a_{j+1}-t)$
in $[0,35]$, put $Z=Q_{ j+1 }=(Q_j-q_{ *,j })/\eps_j$.
With a dot for differentiation in $l$,
\begin{align}
 \ddot Z&=w_2\big(B(Z)+\cJ_j^{\rm a}\psi_a(\chi_j)\big)+O((S')^{ -10 }),
          &\cJ_j^{\rm a}&=\eps_j^{ -3/10 }/\GG_j,\nonumber\\
 \chi_j&=S'(Q_R-q_{ c,j }-1),&
                 \dot\chi_j&=1-S'\eps_j\dot Z=1+o(1).
                                                        \label{hist:exit}
\end{align}
For $h=\sqrt{H_{ j+1 }}$,
\begin{equation}\label{hist:matrix}
 \frac{\nabla_x K_\FF}{h^2}
       =w_2 B'(Z)e_1\otimes e_1+O((S')^{ -10 }),
       \qquad
          \frac{|\nabla_v K_\FF|}{h}\le (S')^{ -10 }.
\end{equation}
Moreover, writing $a_-=\max(-a,0)$,
\begin{equation}\label{hist:slope}
 \begin{aligned}
 \int_0^{ 35 }|B'(Z)|\dd l&\le C(S')^{ -4 }&&(j<i-1),\\
 \int_0^{ 35 }(B'(Z))_-\dd l&=o(1)&&(j=i-1).
 \end{aligned}
\end{equation}
On the remaining interval take $h=\sqrt{H_j}$ and
\[
 z=\sqrt{H_j}(a_{j+1}-t)-35/\sqrt{\GG_j}.
\]
This is the backward time of Lemma~\ref{gap} shifted to give $z=0$ at $l=35$.
The endpoint $a_j$ is at $z_e=S+O(1)$ and
\begin{equation}\label{hist:int}
 \int_0^{ z_e }(1+z)\frac{|\nabla_x K_\FF|}{H_j}\dd z
              \le C S^{ -1 },\qquad
     \sup_{ 0\le z\le z_e }\frac{|\nabla_v K_\FF|}{\sqrt{H_j}}
              \le S^{ -10 }.
\end{equation}
For transverse spatial derivatives alone the first integral is $\le S^{ -10 }$.
\end{lemma}

\begin{proof}[Proof\VMproofmark{Lemma}{hist:wave}]
We compare the paths with their planar counterparts and estimate the
field derivatives on the two time scales. On the fast time scale we
distinguish two entrance conditions.

\proofstep{Comparison with planar paths and the slow passage}
First omit the decelerating waves. At each $a_{j+1}$ take the
planar path with the same endpoint in \eqref{strips:nextbox}.
For $j=i-1$ the box condition follows from \eqref{hist:box}
and \eqref{hist:width}. On $I_j$ compare in $|y|<r_j/3$,
where \eqref{forward:paste} applies. Lemmas~\ref{strips:incoming}
and \ref{strips:g} with \eqref{reverse:actual} give a displacement
$\le Ce^{CS_j}\eps_{j+1}^{1/4}$. This closes the comparison up to
first exit since the speed stays below three and
$r_i/4+3(T-a_j)<r_j/3$. The strict bounds at $a_j$ allow iteration.
For $w_3$ start with $|w_3|\le1/6$ and take
$T\|\bg\|_\infty+C\sum_j e^{CS_j}\eps_{j+1}^{1/10}<1/60$.
This also covers unoccupied paths. Since $|Q_j|\le S_j^6$, the
added waves vanish on these paths by Proposition~\ref{slow:prop}.

The planar $C^2$ bound $e^{C_2S_j}$ implies that the forces and
their first derivatives along the two paths differ by at most
$e^{C'S_j}\eps_{j+1}^{1/4}$. This remains $o(\eps_j^n)$ for every
fixed $n$ as $j\to\infty$ even after conversion to the two clocks,
since $\ell_{j+1}^{-1},\cA_{j+1}^{-1}\le e^{CS_j}$. Choose $p_1$
and then $S_0$ so that the low-order bounds hold from $j=1$.

On the slow passage the shift by $35/\sqrt{\GG_j}$ gives
$z_e=s_{b,j}+4d_{g,j}-35/\sqrt{\GG_j}$ by \eqref{scales:times}.
Apply \eqref{back:slow} at bounded speed, noting that $\nabla_v K_\FF$
depends only on the magnetic field. The only transverse spatial
derivative in the planar force comes from $\bg$, contributing at most
$C(1+S)^2\|V_b''\|_\infty/H_j=o(S^{-10})$. This proves
\eqref{hist:int} with the required transverse bound.

\proofstep{Estimates on the fast time scale}
Apply \eqref{back:fast} with index $j$. The comparison error
above absorbs the changes in $Z,\dot Z,\chi_j$ in these formulas,
since $\|\pB_{j+1}\|_{C^2}\le e^{CS_j}$ and
$\cJ_j^{\rm a}=\eps_j^{-3/10+o(1)}$. In the planar gap
$K_1=w_2(R+L_-)$, so the constants $\pm4$ cancel, leaving the
error $e_{j+1}(Z)-e_{j+1}(0)=O((S')^{-17})$. This gives
\eqref{hist:exit} since $\ddot Z=(\dd v_1/\dd t)/\cA_{j+1}$ and
$\dot\chi_j=1-S'\eps_j\dot Z$ on either path.

For the planar field $K_2=(1-v_1)R-(1+v_1)L_-$. At fixed $l$,
\[
 \frac{\DOne R}{H_{j+1}}=B'(Z)+O((S')^{-17}),\qquad
 \frac{\DOne L_-}{H_{j+1}}=-S'\eps_j\cJ_j^{\rm a}\psi_a'(\chi_j).
\]
Integration gives $|1-v_1|=\omega_{j+1}|\dot Z|
\le C\omega_{j+1}((S')^5+\cJ_j^{\rm a})$. Since
$\omega_{j+1}=2S'\eps_j$, this bound, the normalized incoming slope
and $|R+L_-|/\sqrt{H_{j+1}}$ are $o((S')^{-10})$.
Adding the static derivative of size $\|V_b''\|_\infty/H_{j+1}$ and
the comparison error proves \eqref{hist:matrix}.

\proofstep{Slope bounds for the two entrance conditions}
As in Step~\ref{step:incoming-exit} of the proof of
Lemma~\ref{strips:incoming},
$-o(1)\le\chi_j(0)\le8$ up to a vanishing comparison error.
The pulse is traversed once and $\ddot Z\ge-C$ by \eqref{hist:exit}.
For $j<i-1$, \eqref{back:tail} gives $Z(0)\le-(S')^5/2$. Thus
\[
 |Z(l)|\le2S'\ \Longrightarrow\
 \dot Z(l)\ge\frac{Z(l)-Z(0)}{l}-\frac{Cl}{2}\ge c(S')^5,\qquad
 \int_0^{35}|B'(Z)|\dd l\le\frac{4S'\|B'\|_\infty}{c(S')^5}.
\]
Here the path crosses the strip at most once and
$\supp B'\subset[-2S',2S']$. For $j=i-1$, \eqref{hist:box} and
\eqref{hist:width} give $(Z(0),\dot Z(0))=o(1)$. Let $\chi_j(l_a)=21$.
Until $l_a$ the pulse vanishes. Since $B(0)=0$, Gronwall on this bounded
interval gives $|Z|+|\dot Z|=o(1)$, hence $B'=1$.
For fixed $0<\Delta<1$, the integral of $\psi_a(\chi_j)$ on
$[l_a,l_a+\Delta/2]$ has a positive lower bound depending only
on $\Delta$. Thus $Z,\dot Z\ge c_\Delta\cJ_j^{\rm a}-C$ at $l_a+\Delta$.
As $\cJ_j^{\rm a}/S'\to\infty$ and $\ddot Z\ge-C$, the path stays beyond
$2S'$ thereafter. The uniform Lipschitz bound for $B$ gives
$\limsup_{j\to\infty}\int_0^{35}(B'(Z))_-\dd l\le C\Delta$.
Letting $\Delta\downarrow0$ proves \eqref{hist:slope}.
\end{proof}

\begin{lemma}[A nonvanishing velocity minor]\label{hist:projection}
For large $i$, on the smaller box of Lemma~\ref{hist:inlet} we have
$N_{v,1}\ge c$ for $0\le t\le a_i$, and at time zero
\begin{equation}\label{hist:zero}
 |N_x(0)|\le C\sqrt{H_1}N_{ v,1 }(0)/S_1,\qquad
 |N_{ v,\perp }(0)|\le\eta_0N_{ v,1 }(0),
\end{equation}
with $\eta_0>0$ arbitrarily small on increasing the first scales.
In the clock $a_1=0$,
\begin{equation}\label{hist:longitudinal}
 N_{ x,1 }(0)\asymp\sqrt{H_i},\qquad
 N_{ v,1 }(0)\asymp T N_{ x,1 }(0),\qquad
 \sup_{ [0,a_i] }N_{ v,1 }\le C T N_{ x,1 }(0).
\end{equation}
For $t_{ \rm in }\le t\le a_i$,
\begin{equation}\label{hist:minor}
 \max_{ 1\le a\le3 }
  \left|\det\frac{\partial(X_t,V_t^{ \hat a })}
                    {\partial(x,w)}\right|
             =\max_{ 1\le a\le3 }|N_{ v,a }(t)|\ge c>0 .
\end{equation}
Here $(X_t,V_t)$ is the unscaled phase flow from \eqref{hist:graph}
at fixed $\theta$, including the passive third velocity if $d_v=2$,
and $V_t^{\hat a}$ omits component $a$. Constants are independent of $i$.
\end{lemma}

\begin{proof}[Proof\VMproofmark{Lemma}{hist:projection}]
From $a_i$ back to zero we control $N_{ v,1 }$ itself. To follow
the normal through the preceding waves, normalize both vectors
in \eqref{hist:adj} by the entering value of $N_{ x,1 }$.
On the first fast interval $j=i-1$ the initial data satisfy $N_{ x,1 }=1$, $Y_1=1+o(1)$
and $|N_{ x,\perp }|+|Y_\perp|=o(1)$ by \eqref{hist:width}. By \eqref{hist:matrix}
and \eqref{hist:slope} we may drop the errors in the integral equation and retain
only the positive part of $B'$ at a cost $o(1)$ in the propagator on $[0,35]$.
In the reduced system both longitudinal components are positive and nondecreasing.
In the full system they stay between positive absolute constants, with normalized
transverse components $o(1)$.

On subsequent fast intervals assume after normalization
\[
 N_{ x,1 }=1,\quad S'/2\le Y_1\le2S',\quad
 |N_{ x,\perp }|\le1/10,\quad |Y_\perp|\le S'/2.
\]
On the interval of length $35$, \eqref{hist:matrix} and Gronwall's
inequality give $\sup(|N_x|+|Y|)\le CS'$ for these data.
The first line of \eqref{hist:slope} then bounds the change in
$N_{x,1}$ by $O(S'(S')^{-4})$. Substitution in the second equation
gives $dY_1/dl=1+O((S')^{-3})$. In both cases $N_{x,\perp}$
changes by $O((S')^{-8})$ by \eqref{hist:matrix}.

Change clocks by multiplying $Y$ by $\GG_j^{ -1/2 }$ and divide
both vectors again by the positive $N_{ x,1 }$. Then
$|Y(0)|\le CS'/\sqrt{\GG_j}=o(1)$, $Y_1(0)>0$. By
\eqref{hist:int}, first bounding $|Y|/(1+z)$ by $C(|Y(0)|+
\sup|N_x|)$ and substituting in the first equation, we find
\[
 \sup_{ [0,z_e] }(|N_x|+|Y|/(1+z))\le C,\quad
 N_{ x,1 }=1+O(S^{ -1 }),\quad |N_{ x,\perp }(z)-N_{ x,\perp }(0)|\le CS^{ -10 }.
\]
In particular $Y'_1=1+O(S^{ -1 })$ and hence
$Y_1(z_e)=S+O(1)$. For the transverse components we get
$|Y_\perp(z_e)|\le|Y_\perp(0)|+(S+C)\sup|N_{ x,\perp }|+O(S^{ -7 })$. After the first
passage, all subsequent passages together multiply the relative transverse
position error by at most $\prod_j(1+C/S_j)$ and add errors totaling at most
$C\sum_j S_j^{ -8 }$. Increasing the initial scales thus closes the induction
with a strict margin and proves \eqref{hist:zero}.

Return to the original units. On the first fast interval $N_{ v,1 }$ has a positive
lower bound in these units. Thereafter $Y'_1\ge1/2$ in each normalization
and $N_{ v,1 }$ has the same value on the two clocks at each transition. The first
divisor is $(1+o(1))\sqrt{H_i}$ and the product of the others is bounded above
and away from zero by absolute constants. Hence $N_{ x,1 }(0)\asymp\sqrt{H_i}$.

In the final normalized clock we have $Y_1(z_e)=S+O(1)$. Using also
$S_j/\sqrt{H_j}\le CT$ at each step gives \eqref{hist:longitudinal}.

During deceleration the component giving the lower bound may change.
We therefore bound the length of $N_v$ from below and recover the
minor by volume preservation.
At zero the graph paths meet the enlarged box of Proposition~\ref{slow:prop} by
\eqref{back:tail} and Lemma~\ref{hist:wave}. On the earlier interval
\[
 N_v(t)=(\partial_v x(0))^T N_x(0)+(\partial_v v(0))^T N_v(0).
\]
Normalize by $N_{ v,1 }(0)$. By \eqref{hist:zero} and \eqref{slow:flow} the combined
contribution from all rows except the first velocity row has norm at most
$C(\lambda\sqrt{H_1}/S_1+\eta_0)$. The length of the first velocity row has
a positive lower bound independent of this error, so $|N_v|\ge c$.

At entry the signed maximal minors of the parametrization form the graph normal
up to an overall sign. Under the phase flow this vector transforms by the
cofactor matrix, equal to the inverse transpose since the flow preserves volume.
Thus deletion of velocity row $a$ gives $\pm N_{v,a}$.
The phase dimension used here is $d_x+3$. The zero entries added
to $N_x$ in \eqref{hist:adj} implement the transpose of the spatial
projection. For $d_v=2$ the entrance graph is independent of $w_3$,
$V_{t,3}=w_3$ and the other components are independent of $w_3$.
Hence $N_{v,3}=0$. For $a=1,2$, expansion in the $w_3$ column
gives precisely the corresponding physical minor in dimension
$d_x+2$, in particular for $(x_1,v_1,v_2)$ on the line.
\end{proof}

\begin{lemma}[The earlier field of the selection]\label{hist:before}
For each fixed integer $m\ge0$ and all sufficiently large $i$,
\begin{equation}\label{hist:small}
 \sup_{ t_{ \rm in }\le t\le a_i }
 \big(\|(\rho_{ g_{ i,\nu } },j_{ g_{ i,\nu } })(t)\|_{ C^m_x }
                 +\|A_{ i,\nu }(t)\|_{ \holder{m} }\big)
                                      \le\eps_i^{ 3/2-o(1) } .
\end{equation}
For every $t_*<T$ with $t_*\ge t_{\rm in}$ and every such $m$,
the family $\mathfrak E$ defined after \eqref{emit:split}
satisfies
\[
 \sum_{G\in\mathfrak E}\sup_{t_{\rm in}\le t\le t_*}
            \|G(t)\|_{\holder{m}}<\infty,\qquad
 \sum_{G\in\mathfrak E}G=\FF
\]
in the norm \eqref{emit:norm}. Near $x_*$ the remainder
$\FF_{\rm rem}$ extends smoothly through $T$.
\end{lemma}

\begin{proof}[Proof\VMproofmark{Lemma}{hist:before}]
Fix $\theta$ and use the physical variables $z=(x,w)$ on
the entrance graph. For $d_v=2$ delete the passive row and
column as in Lemma~\ref{hist:projection}. In particular on the
line the two available minors are, up to sign,
\[
 \det\frac{\partial(X_{t,1},V_{t,2})}{\partial(x_1,w_2)},
 \qquad
 \det\frac{\partial(X_{t,1},V_{t,1})}{\partial(x_1,w_2)} .
\]
By
Lemmas~\ref{hist:inlet}, \ref{hist:wave} and \ref{emit:full} and the local
agreement in \eqref{point:data}, the map $(X_t,V_t)$ of Lemma~\ref{hist:projection}
has bounds $e^{ o(S_i) }$ in every fixed order of differentiation.
At a given $t$ use \eqref{hist:minor} to omit, locally, a velocity coordinate
$a$ so that the map
\[
 (z,\theta)\longmapsto(X_t,V_t^{ \hat a },\theta)
\]
has inverse derivatives bounded by $e^{ o(S_i) }$. Indeed its last row is the
$\theta$ coordinate row, and the determinant of the remaining block has modulus
$|N_{ v,a }(t)|$. Let $K$ bound the inverse matrix at the center and $L$ the second
derivative on the box. Within the available margin take the radius so that
$KL$ times the radius is at most $1/2$. Integration on segments gives a lower
Lipschitz bound $1/(2K)$. Higher inverse derivatives follow by differentiation
of the inverse identity.

The cofactor bound gives $K\le e^{ o(S_i) }$. A regular mesh with the above radii
needs only $e^{ o(S_i) }$ charts. Choose a smooth partition supported inside the
charts, with the same bounds on its derivatives. We may sum the local integrals
without a global injectivity assumption.

At $a_i$ the phase volume element is $\partial_\theta\mathsf v_i\dd z\dd\theta$.
The flow preserves it. On each chart the change from $(z,\theta)$ to
$(X_t,V_t^{ \hat a },\theta)$ introduces the reciprocal factor $1/|N_{ v,a }(t)|$.
Fixing $X_t$, we therefore integrate in $\dd V_t^{ \hat a }\dd\theta$ the following
expression for the partition member $\chi$, composed with the local inverse,
\[
 \chi\, (1,V_t)\, f_{ i,L }(a_i,x,\mathsf v_i,w)
 \,\mathcal T_i(z,\theta)\,\frac{\partial_\theta\mathsf v_i}{|N_{ v,a }(t)|},
\]
extended by zero off the chart. The interior support of $\chi$ permits
differentiation of this extension. On the line the integration
variables are just $V_{t,3-a}$ and $\theta$ for $a\in\{1,2\}$.
The cutoff $\mathcal T_i$ in \eqref{emit:tag}, evaluated by the
boundary value problem, costs $e^{o(S_i)}$ in these coordinates.
At every fixed order the density contributes $\eps_i^{ 1/2-o(1) }$ by
\eqref{one:born}, \eqref{scales:rules} and \eqref{reverse:small}. By
\eqref{hist:inletjac} the numerator of the Jacobian quotient contributes another
$e^{ -S_i+o(S_i) }=\eps_i^{ 1-o(1) }$, even when differentiated. The chart sum thus
costs $\eps_i^{3/2-o(1)}$. Apply this moment estimate through
order $m+2$ for the source integral and through order $m$ for
the Coulomb term as in Lemma~\ref{emit:full}. Reflection gives
the same bounds for the right group.

Fix $t_*<T$. For all sufficiently large $i$, $t_*\le a_i$, so \eqref{emit:pre}
and \eqref{hist:small} give summable bounds on $[t_{ \rm in },t_*]$ at every fixed
spatial order. The same holds for the reflections in \eqref{emit:split} and,
by subtraction, for the complements.

Sum first over whole groups. The common compact phase support
and \eqref{mat:decomp} allow summation in the charge and current,
also on $[t_{\rm in},0]$ by smooth transport. The Coulomb and curl
bounds in Lemma~\ref{emit:full} allow summation in the field formula.
By \eqref{emit:split} the signed sum uses precisely the central
charge and current. The remainder thus has initial value
\[
 \FF_{\rm rem}(t_{\rm in})=
 \FF(t_{\rm in})-(\cC[\rho_{\rm c}(t_{\rm in})],0)
\]
with the matched initial field, and its only source is the exterior
current. This current is smooth through $T$ and spatially compact
on the interval in question by Lemma~\ref{point:lift} and the zero
current of $F_\infty$. The initial remainder belongs to every
$\holder{m}$ by the same Coulomb bound and the support properties
of Theorem~\ref{main}. Differentiated curl energy estimates, followed
by integration of the equations in time for the field values, give
the required bounds and smooth extension.

On the line the longitudinal fields in \eqref{line:source} sum,
with their signs, to $\cC[\rho_{\rm c}(t)]_1$. The longitudinal
remainder is zero in \textup{(a)} and \textup{(c)}. In \textup{(b)}
it is $E_1^{\rm ext}-mP$ in the centered coordinates of
\eqref{line:gauss}. It vanishes near the center but has constant
tails $\mp m/2$. Thus no correction is made to individual groups
and no undifferentiated $L^2$ bound on these fields is used.
Absolute convergence permits the splitting into the marked parts
and their complements.
\end{proof}

\subsection{The measured current and field}
Lemma~\ref{hist:before} controls the field of the marked particles up
to $a_i$. It remains to compute their current along the rays that
supply the next incident wave. Parametrize the observation points by
$x_i(t,X,y)=(t+q_{ i+1 }+\ell_{ i+1 }X,y)$ and put $\mathbf e=(e_2,e_3)$
with the electric component first. Let $\widehat{\FF}_i=\cD_{ a_i }[g_{ i,L }]$.
For a density $g$ and weight $\lambda$ set
\begin{equation}\label{mat:meas}
 \cJ_i[g,\lambda](X,y)=
 \frac{1}{2\cA_{ i+1 }}\int_{ a_i }^{ a_{ i+1 } }\!\!\int_{ \R^{d_v} }
     \lambda(t,v)v_2\,g(t,x_i(t,X,y),v)\dd v\dd t .
\end{equation}
We take $|X|\le S_{ i+1 }^8$ and $|y|\le r_i/16$. Let
$0\le\varpi_i(t,v)\le1$ be smooth, supported in
\begin{equation}\label{mat:window}
 \begin{gathered}
  |s_i-S_i-T_{ c,i }(0)|\le2\delta_i,\qquad
  |v_1-1|\le2\omega_i\sqrt{\eps_i}\,P_{\varpi}(S_i),\qquad
  |v_2-1|\le2S_i^{ -2 },
 \end{gathered}
\end{equation}
and equal to one on the half ranges. At each order we fix a sufficiently
large polynomial $P_{\varpi}$ for this window. The weight $\varpi_i$ limits the time and velocities at which we
observe the current. It does not change the weight \eqref{emit:tag} assigned
to a particle at $t_{ p,i }$.

For $h=f_\sigma$ only the current enters \eqref{intro:transfer},
so compact support of the full species is unnecessary.
We will show that for both choices of $h$ in \eqref{intro:transfer}
the second limit is unchanged if we insert $\varpi_i$ in the
velocity integral for $(j_h)_2$, replacing $v_2$ by $\sigma v_2$
in the weight alone. This restricts the observation to a shrinking
time interval about the central turn and to $(v_1,\sigma v_2)$
near $(1,1)$. The same limit holds with only the restrictions on
$t$ and $v_1$.

\begin{lemma}[Comparison with planar currents]\label{emit:comparison}
In $\mathcal U_i$ transport the left group and its product at
$t_{ p,i }$ with all three factors of \eqref{emit:tag}. On $I_i$,
$|y|\le r_i/4$, the currents of $f_{ i,L },g_{ i,L }$ differ from
these planar comparisons, even with measurable weights depending
only on $(t,v)$ of modulus $\le1$, by at most
\begin{equation}\label{emit:cost}
                      e^{ C_m S_i }\eps_{ i+1 }^{ 1/4 }
\end{equation}
in each fixed spatial $C^m$ norm. For unweighted currents the
same bound holds for $\cD_{ a_i }$ in three regions,
\begin{enumerate}
\item on $I_i$ for $|y|\le r_i/5$,
\item at $x_i(t,X,y)$ in the observation region for $a_{ i+1 }\le t<T$,
\item for $q_{ A,i }\le Q\le S_i^8$, $|y|\le r_i/16$, $t_{ b,i }\le t<T$.
\end{enumerate}
In the last two regions no source of this group after $a_{ i+1 }$
enters the backward cones. In the comparison one may omit
$\zeta_i^0$ for current observations in $|y|\le r_i/10$ and
field observations in $|y|\le r_i/16$. For unweighted moments and for
moments with a weight from \eqref{mat:window} independent of $w_3$, we can
then integrate out $w_3$ by \eqref{core:passive} and the evenness of $l_b$.
\end{lemma}

\begin{proof}[Proof\VMproofmark{Lemma}{emit:comparison}]
Use bars for the planar comparison in $\mathcal U_i$ and include
the same static field in $\FF$ and $\bar\FF$. For the full group
in $|y|<r_i/3$ use \eqref{forward:paste} and the higher order
estimates of \eqref{reverse:small}. At $t_{p,i}$ the common cutoff
$\mathcal T_i$ of \eqref{emit:tag}, with $\zeta_i^0=1$ on the line,
gives the data
\[
 g_{i,L}=\mathcal T_i f_{i,L},\qquad
 \bar g_{i,L}=\mathcal T_i\bar f_{i,L}.
\]
The order $m$ cost is at most $e^{C_mS_i}$ for the label cutoffs
and polynomial for the transverse cutoff. Transport in either direction
preserves the exponential bound for the planar product. Indeed,
Lemma~\ref{strips:prop} bounds the first propagator, and each higher
variation has a source involving products of lower variations.

Subtracting the two transport equations as in \eqref{comp:eq},
we obtain for $d=g_{i,L}-\bar g_{i,L}$
\[
 (\partial_t+\pi v\cdot\nabla_x+K_\FF\cdot\nabla_v)d
   =-K_{\FF-\bar\FF}\cdot\nabla_v\bar g_{i,L}.
\]
On paths meeting this source or the planar
support, Lemma~\ref{strips:g} bounds the first propagator in both
directions by $e^{CS_i}$. For paths meeting only the actual
support the same bound follows by the path comparison in
Proposition~\ref{reverse:limit}(b) and the perturbation estimate
in the proof of Lemma~\ref{strips:g}. The speed bound keeps all
these comparisons in $|y|<r_i/3$ from $|y|\le r_i/4$.
In the equation for $D^m d$ the terms with one drift derivative
are propagated by the $m$-fold tensor power of the inverse
transpose of the phase differential. Higher drift derivatives cost $e^{C_mS_i}$ and
multiply lower derivatives of $d$. Induction with
\eqref{reverse:small} therefore gives \eqref{emit:cost}.
The additional pulses of Proposition~\ref{slow:prop} vanish on
these supports. A bounded measurable weight independent of $x$
does not enter the spatial differentiation, and the velocity
supports are uniformly bounded.

We may stop the source integral at $\min(t,a_{ i+1 })$. At $a_{ i+1 }$ both
supports on the left are behind $q_\infty$ in the $u_L$ coordinate by at least
$c\ell_i S_i^3$, by \eqref{sym:behind} and Proposition~\ref{reverse:bound}.
The remaining time is at most $\ell_i$ and the speeds are below three. In
\textup{(b)} the observations satisfy $|u_L-q_\infty|\le2\ell_{ i+1 }S_{ i+1 }^8$.
In \textup{(c)} they satisfy $u_L>q_\infty$ by \eqref{sym:advance} and
Lemma~\ref{axis:traces}. No subsequent signal from these particles can
reach either region.

On the line $\partial_t E_1=-(j_h)_1$ and the transport
formulas following \eqref{line:source} bound each spatial
derivative of the zero-data field difference by the time
integral of the supremum of the same derivative of the current
difference, up to an absolute factor. In higher dimensions take a spatial
cutoff equal to one on the backward cones, with fixed longitudinal
margins and transverse derivatives bounded by powers of $r_i^{-1}$.
Since $4(T-a_i)\ll r_i$, the curl energy estimate with two
additional derivatives gives \eqref{emit:cost}.

If $|y|\le r_i/10$ at emission, as is the case on the cones from
$|y|\le r_i/16$, then $|y|<r_i/8$ at $t_{ p,i }$ on the particle path. It follows
that $\zeta_i^0$ is one. For unweighted moments the remaining
cutoffs depend only on the active labels of the planar motion.
Thus \eqref{core:passive} and evenness give the stated reduction,
also with weights independent of $w_3$.
\end{proof}

\begin{proposition}[The current and the field of a single group]\label{emit:prop}
Uniformly in the observation region,
\begin{equation}\label{emit:tagprofile}
 \cJ_i[g_{ i,L },1]=4+\kappa_{ i+1 }-\pB_{ i+1 }(X)
                                    +o(\kappa_{ i+1 })
                       \quad\text{in }C^1_X .
\end{equation}
The formula remains valid for $\cJ_i[g_{ i,L },\varpi_i]$ and
$\cJ_i[f,\varpi_i]$, even if we keep only the restrictions
on $t,v_1$. For $\cJ_i[f_{ i,L },1]$ it is the differentiated
formula that holds, with the same error $o(\kappa_{ i+1 })$.
At $x_i(t,X,y)$ for $a_{ i+1 }\le t<T$ we have
\begin{equation}\label{emit:field}
  \frac{\nabla_x G}{H_{ i+1 }}=
      \pB_{ i+1 }'(X)\,\mathbf e\otimes e_1+o(\kappa_{ i+1 }),
  \qquad G\in\{\FF_{ i,L },\ \widehat{\FF}_i,\ A_{ i,L }\}.
\end{equation}
The value of the selected field satisfies
\begin{equation}\label{emit:vector}
 \frac{A_{ i,L }}{\cA_{ i+1 }}
      =-(4+\kappa_{ i+1 }-\pB_{ i+1 }(X))\mathbf e+o(\kappa_{ i+1 }).
\end{equation}
For $q_{ A,i }\le Q\le S_i^8$, $|y|\le r_i/16$, $t_{ b,i }\le t<T$,
\begin{equation}\label{emit:ahead}
   |\nabla_x G|\le H_i\gamma_i \Pbd(S_i)+C\eps_i^{ 1/4 }
                           \qquad(G\in\{\FF_{ i,L },A_{ i,L }\}).
\end{equation}
The same assertions hold in the reflected coordinates.
\end{proposition}

\begin{proof}[Proof\VMproofmark{Proposition}{emit:prop}]
Fix $i$ and abbreviate its scales by $S,\eps,\alpha,\ldots$.
For $h=f_{i,L},g_{i,L}$ let $I_h(Q)$ be the time integral of the
planar $J_2$ of Lemma~\ref{emit:comparison} in group units from $0$
to $s_b$, omitting $\zeta_i^0$. Thus $I_{f_{i,L}}=2\mathcal I_i$.
On $Q=q_*+\eps X$ there is no later contribution by \eqref{sym:behind}.
Writing $\cJ_i^{\rm pl}$ for the planar comparison in \eqref{mat:meas},
we obtain from \eqref{scales:rules}
\[
 \cJ_i^{\rm pl}[h,1]=
 \frac{\beta\omega}{2\sqrt H\,\cA_{i+1}}I_h(Q)
 =\eps^{-\alpha}I_h(Q),\qquad \partial_X=\eps\partial_Q .
\]

\proofstep{The leading current and the effect of selection}
Put $\widetilde{\mathcal I}_i(Q)=(\mathcal E_{q_A}\mathcal I_i)(Q)$.
At the fixed point of Proposition~\ref{axis:closed},
$\mathfrak h_i^\sharp=\mathfrak h_i$. By \eqref{axis:bareout},
\eqref{sym:bupdate} and \eqref{sym:bare}, the current in the matching
identity \eqref{axis:transition} satisfies, for $|X|\le S_{i+1}^8$,
\[
 \mathcal H_i(X)
 =2\eps^{-\alpha}(\mathcal I_i-\widetilde{\mathcal I}_i)(Q)
 =\kappa_{i+1}-\frac{R_{i+1}^b(X)}{\cA_{i+1}}
 =4+\kappa_{i+1}-\pB_{i+1}(X)-e_{i+1}(X).
\]
By \eqref{axis:barebounds} and Lemma~\ref{scales:lemma},
$\|e_{i+1}\|_{C^1}\le S_{i+1}^{-17}=o(\kappa_{i+1})$.
For the full group, differentiating and using \eqref{sym:half} gives
\[
 \partial_X\big(\cJ_i^{\rm pl}[f_{i,L},1]-\mathcal H_i\big)
 =2\eps^{1-\alpha}\widetilde{\mathcal I}_i'(Q)
 =O(\Pbd(S)\eps^{1-\alpha}).
\]
For the compact current the proof of Lemma~\ref{out:error} gives
\[
 \|(\mathcal I_{\rm reg}-\widetilde{\mathcal I}_i)(q_*+\eps\,\cdot)\|_{C^1_X}
 \le\Pbd(S)\eps,\qquad
 \|\eps^{-\alpha}I_c(q_*+\eps\,\cdot)-\mathcal H_i\|_{C^1_X}
 \le\Pbd(S)\eps^{1-\alpha}.
\]
Indeed $\mathcal I_{\rm reg}-\widetilde{\mathcal I}_i=-I_c/2$ at
$q_A$, where $I_c=O(\Pbd(S)\eps)$ by \eqref{sym:gap} and
Lemma~\ref{out:measure}. Use Lemma~\ref{out:top}(c) and
\eqref{sym:half} over $|Q-q_A|\le\eps\Pbd(S)$, then
$2\mathcal I_i=I_c+2\mathcal I_{\rm reg}$.

We next show that the selection and either observation window
preserve the leading contribution to the current.
On the central section \eqref{out:co}, with $z=(\theta,\eta)$,
Lemma~\ref{out:section} gives
\[
 |z|\le\Pbd(S)\eps^{1/k}\ll\delta_i,\qquad
 |s-S-T_c(z)|\le\Pbd(S)\sqrt\eps .
\]
Thus \eqref{emit:tag} is one there after omitting $\zeta_i^0$ by
Lemma~\ref{emit:comparison}. Smoothness of $T_c$, the simple turn,
\eqref{graph:thin}, \eqref{opt:map} and \eqref{one:paths} give
\[
 |s-S-T_c(0)|=o(\delta_i),\qquad
 |U|\le\Pbd(S)\sqrt\eps,\qquad |w_2-1|=o(S^{-2}).
\]
Choose $P_{\varpi}$ so that either window is one near this section
for all allowed $w_3$. Conversely, \eqref{mat:window} requires
$s-S=T_c(0)+o(1)$ and $U=o(1)$. The exterior labels stay in the
constant tails. For the compact labels, Proposition~\ref{sym:atlas}(c)
excludes the other lower labels by a position gap and the outer
branch by a speed gap at the stationary boundary. Both gaps persist
by Proposition~\ref{graph:aux}(c) and \eqref{opt:proj}, even without
the $v_2$ restriction since Proposition~\ref{graph:prep} gives
$|\eta|<3S^{-2}$ for the entire group.

With a smooth cutoff off a smaller chart the contribution to $I_c$ is
$O(\Pbd(S)\eps)$ in $C^1_X$ by Lemmas~\ref{out:measure} and
\ref{out:top}(b). This also holds with the tag since its scaled
label derivatives cost powers of $\eps/\delta_i\le1$.
The tag selects only compact labels. Before $S$ they stay in
$|Q|\le3/2$ by Proposition~\ref{graph:prep}(b), whereas the ray has
$Q>9$. Their contribution $I_{\rm early}$ on $[S,s_0]$ satisfies
\[
 |I_{\rm early}|+\delta_i|\partial_Q I_{\rm early}|\le\Pbd(S)\eps .
\]
Indeed $|V_\xi|+|\partial_Q V_\xi|\le\Pbd(S)\eps$ by
\eqref{graph:thin} and \eqref{graph:evolution}, and the inverse
label map at fixed $\xi$ has polynomial first derivatives in
\eqref{graph:moment}. Thus $\cJ_i^{\rm pl}[g_{i,L},1]$ and
$\cJ_i^{\rm pl}[h,\varpi_i]$ for both $h$ and either window agree
with $\eps^{-\alpha}I_c(Q)$ up to $O(\Pbd(S)\eps^{1-\alpha})
=o(\kappa_{i+1})$ in $C^1_X$ by Lemma~\ref{scales:lemma}.

Put $\Delta_i=e^{CS_i}\eps_{i+1}^{1/4}=o(\eps_i^N)$ for every fixed
$N$, since $S_{i+1}/S_i\to\infty$. The error from
Lemma~\ref{emit:comparison} is $O(\Delta_i/\cA_{i+1})=o(\kappa_{i+1})$
in $C^1_X$ since the windows are independent of $X$. For the total $f$,
Lemma~\ref{guards} excludes older groups and the opposite side from
the window in the reference solution \eqref{forward:paste}.
Estimate \eqref{reverse:small} controls the errors for all labels
through $i$ and the sum of later densities at the same cost.
This proves the current assertions.

\proofstep{Polarization and the field estimates}
In the two regions of \eqref{emit:field} and \eqref{emit:ahead} put
$r=\min(t,a_{i+1})$ and $Q=(x_1-t-q_i)/\ell_i$.
By Lemma~\ref{emit:comparison} we can omit $\zeta_i^0$ on the
backward cones. Let $D_h$ be the planar field with zero data at
$a_i$, driven by the comparison current through $r$ and free
thereafter. At fixed $x_1$, charge conservation gives
\[
 (D_h)^E_1(t,x_1)=-\int_{x_1}^\infty
  \big(\rho_h^{\rm pl}(r,z)-\rho_h^{\rm pl}(a_i,z)\big)\dd z=0 .
\]
Both endpoint supports lie to the left of the same physical $x_1$
by \eqref{one:born} and \eqref{sym:behind}, since $Q>9$.
A left-going signal emitted at $t'$ requires
$u_L(t')=q_i+\ell_i Q+2(t-t')$. Before the midpoint of the wait
the shift is at least $d_w/\sqrt H\gg C_{p_i}\ell_i S_i^2$, contradicting
\eqref{sym:reach}. By \eqref{sym:behind}, no later emission reaches
either region in either direction. The third current vanishes by
evenness. Thus \eqref{planar} gives
\[
 D_h=-\tfrac12\cA_i\gamma_i I_h(Q)\,\mathbf e,\qquad
 \nabla_xD_h=-\tfrac12 H_i\gamma_i I_h'(Q)\,\mathbf e\otimes e_1 .
\]
On the matching rays the scalar coefficients divided by
$\cA_{i+1},H_{i+1}$ are $-\cJ_i^{\rm pl}[h,1]$ and
$-\partial_X\cJ_i^{\rm pl}[h,1]$, respectively.
For $Q\ge q_A$, \eqref{sym:half} bounds $I_{f_{i,L}}'$ by $\Pbd(S)$.
Since $|\theta|\le2\delta_i<\theta_m$ on the tag,
\eqref{sym:domain} and the argument through the wait in
Proposition~\ref{sym:regular} give $I_{g_{i,L}}=I_{\rm early}$
there. Hence $|I_{g_{i,L}}'|\le\Pbd(S)\eps/\delta_i$.

Write $\cM[h](t)=U_M(t-a_i)F+\cD_{a_i}[h](t)$ with $F=\cM[h](a_i)$.
The curl energy estimate for $\nabla_x F$ and integration in time give
$\|U_M(u)F\|_{C^1}\le\|F\|_{C^1}+Cu\|\nabla_x F\|_{H^3}$ for $u\ge0$.
By \eqref{emit:pre}, \eqref{hist:small} and Lemma~\ref{emit:comparison},
the additional errors from free evolution and planar comparison
in \eqref{emit:field} and \eqref{emit:vector} are bounded respectively by
\[
 \frac{C(\Delta_i+\eps_i^{1/4})}{H_{i+1}}=o(\kappa_{i+1}),\qquad
 \frac{C\Delta_i+\eps_i^{3/2-o(1)}}{\cA_{i+1}}=o(\kappa_{i+1}),
\]
since $\cA_{i+1}=4S_{i+1}^2\eps_i/\ell_i$. There is no free term for
$\widehat{\FF}_i$. Before normalization the gradient error is
$O(\eps_i^{1/4})$, giving \eqref{emit:ahead}.

On the line the actual endpoint supports likewise lie to the left
on the matching rays by Proposition~\ref{reverse:bound} and
Lemma~\ref{emit:comparison}. Thus \eqref{line:source} gives
$(\widehat{\FF}_i)^E_1=0$ and $(A_{i,L})^E_1=M(g_{i,L})/2$.
By \eqref{hist:small} at $a_i$ and bounded spatial support,
$M(g_{i,L})\le\eps_i^{3/2-o(1)}=o(\kappa_{i+1}\cA_{i+1})$.
Reflection \eqref{core:side} gives the right-hand assertions.
\end{proof}

During preparation on the left we single out the marked particles of index
$i-1$ on that side. At the center we retain the marked particles from
both sides. In each case we estimate the sum of the absolute errors from
the remaining sources.

\begin{proposition}[Absolute bounds for the remaining sources]\label{hist:thm}
Uniformly for $a_i\le t\le t_{ p,i }$, $|Q_i|\le3/2$, $|y|\le r_i/5$,
\begin{equation}\label{hist:main}
  \sum_{ G\in\mathfrak E\setminus\{A^\sigma_{ i-1,L }:\sigma\in\Sigma\} }
                                   |\nabla_x G(t,x)|
                                                           =o(H_i).
\end{equation}
At $(T-s\ell_i,x_*)$, uniformly for $7/5\le s\le8/5$,
\begin{equation}\label{hist:axis}
 \begin{gathered}
 \DOne\big((A^\sigma_{ i-1,\nu })^E\big)_2
  =\lambda_\sigma\kappa_i H_i\big(\Phi'(s)+o(1)\big),
                       \qquad \sigma\in\Sigma,\quad \nu=L,R,\\
 \sum_{ G\in\mathfrak E\setminus
               \{A^\sigma_{ i-1,\nu }:\sigma\in\Sigma,\,\nu=L,R\} }
                      |\nabla_x G|=o(\kappa_i H_i).
 \end{gathered}
\end{equation}
\end{proposition}

\begin{proof}[Proof\VMproofmark{Proposition}{hist:thm}]
The slope scale is $H_i$ during preparation and $\kappa_i H_i$
at the center. The second measurement therefore requires the
smaller error $o(\kappa_i H_i)$ on both sides.

\proofstep{Summation of the individual field bounds}
For the preceding left group use \eqref{emit:field} with $i-1$ for both the whole
group and the selection. Their leading terms agree, so the gradient of the field
of their complement is $o(\kappa_i H_i)$ by linearity. This subtraction takes
place within one group, before we sum absolute values.

During preparation $|Q_i|\le3/2$, $r_i/5<r_{ i-1 }/16$ and $\pB_i'=1$.
At the center $Q_i=d_i/\ell_i+s=q_{ c,i }+s+O(S_i^{ -10 })$, so \eqref{axis:rise}
gives $\pB_i'=\kappa_i(\Phi'(s)+o(1))$. Reflection across the center reverses
both $E_2$ and the first coordinate. The two derivatives therefore agree there,
and the same complement estimate follows on the right from \eqref{emit:field}.

For $j\le i-2$, \eqref{sym:sum} and \eqref{scales:tail} give
$|u_L-q_\infty|+|u_R-q_\infty|\le3\ell_{i-1}$.
Thus $|u_\nu-q_{j+1}|/\ell_{j+1}\le2S_{j+1}+3<S_{j+1}^8$,
and $r_i/5<r_j/16$ whenever transverse positions are present.
By \eqref{emit:field} and the uniform Lipschitz bound, each sufficiently late group contributes at most
$CH_{ j+1 }$ to the absolute sum, using the triangle inequality for its complement.
Since $H_{ j+1 }/H_j=\GG_j\to\infty$, these bounds sum to at most $C(1+H_{ i-1 })$.
This is $o(\kappa_i H_i)$ by $\kappa_i\GG_{ i-1 }\to\infty$.

The finitely many initial groups are separated from the terminal point by
$c\ell_j S_j^3$ at $a_{ j+1 }$. In the time left, at most $\ell_j$, no new signal
from them reaches a neighborhood of that point. Their earlier fields contribute
a bounded amount, as does the remainder by Lemma~\ref{hist:before}. Finally
$T-a_{ i+1 }=(1+o(1))\ell_i/2$, so even the center measurement precedes $a_{ i+1 }$.
For $j>i$ the absolute bounds from \eqref{emit:pre} and \eqref{hist:small} sum
to $O(\sum_{ j>i }\eps_j^{ 1/4 })$.

We still have to estimate the preceding right group during
preparation and both groups of index $i$ at the center.
During preparation the left family satisfies
$q_{ A,i-1 }\le (u_R-q_{ i-1 })/\ell_{ i-1 }\le S_{ i-1 }^8$
by $T-t_{ p,i }\ge D_i/\sqrt{H_i}\gg\ell_i S_i$,
\eqref{sym:advance} and \eqref{axis:incoming-range}. Apply
\eqref{emit:ahead} to the preceding right group. At the center
the two groups of index $i$ have finished waiting and
$Q_i>q_{ A,i }$. The same estimate applies to them.
All these errors are $o(\kappa_i H_i)$.

\proofstep{The two groups of index $i$ during preparation}
On the left observation box during preparation,
\[
 u_R-q_\infty=2(T-t)+d_i-\ell_i Q_i
       \ge 2(T-t_{p,i})-2\ell_i\gg \ell_i S_i^8.
\]
At every earlier emission time in $[a_i,t]$, the group of index
$i$ on the right has
$u_R-q_\infty\le C_{p_i}\ell_i S_i^2+o(\ell_i)$
by the reflected \eqref{sym:reach} and the path bounds of
Propositions~\ref{reverse:bound} and~\ref{reverse:limit}.
Indeed, the backward cone stays within $|y|<r_i/3$ when $d_x>1$,
and the longitudinal displacement error is at most
$\eps_{i+1}^{1/4}=o(\ell_i)$. Since $u_R$ cannot increase
in a forward light cone, neither the right group nor its
selection contributes to the zero-data field here, even after
differentiation. The free terms from $a_i$ on both sides are
small by \eqref{emit:pre} and \eqref{hist:small}.
For the left group retain the transverse cutoff in
Lemma~\ref{emit:comparison}, so the selected product is
\[
 \beta_i G^p(s,Q,U,w_2)l_b(y_3,w_3)
 \chi_{\rm tag}(\Theta/\delta_i)\chi_{\rm tag}((W_2-1)/\delta_i)\zeta^0(Y/r_i),
\]
where $Y=y+H_i^{-1/2}\int_s^{S_i}\pi_\perp w(u)\dd u$.
Here $G^p,\Theta,W_2$ and, when present, $Y_2-y_2$ are independent
of $y,w_3$. If $x_3$ is active, $Y_3$ comes from the independent
smooth transverse flow. Omit $l_b$ for $d_v=2$. On the line
the last cutoff is one and the remaining variables are
$(s,Q,U,w_2)$.
For this product and for the density without the selection
cutoffs, let $(n_h,J_h)=(\rho_h,j_h)/(\beta_i\omega_i)$ be the
individual moments, taken before applying $\Pi$. We claim
\[
 \max_{0\le a\le1,\ |\alpha|\le2}
 \|\partial_Q^a\partial_y^\alpha(n_h,J_h)\|_\infty
        \le \Pbd(S_i)/\delta_i .
\]
The transverse derivatives act only on the passive factor and
the final spatial cutoff, at a cost $O(r_i^{-1})$ per derivative.
On the line only $\alpha=0$ occurs.
Proposition~\ref{graph:prep}(c) controls
$\int|\partial_Q G^p|\dd U\dd w_2$ by a polynomial, using
\eqref{core:passive}. A $Q$ derivative on a cutoff costs at most
$\Pbd(S_i)e^b/\delta_i$ by \eqref{hist:short}, where $b=S_i-s$.
For $b\ge1$ fix $Q,y,w$ and change from $U$ to $\Theta$ on the selected set. By
Lemma~\ref{hist:inlet} this map is injective there and $\partial_U\Theta\ge ce^b$.
Since $|\Theta|\le2\delta_i$, the set has length at most
$C\delta_i e^{-b}$, even if disconnected. In particular on the
line the $U$ integral at fixed $w_2$ costs at most
$\Pbd(S_i)(e^b/\delta_i)(\delta_i e^{-b})$ for this term, and
the remaining $w_2$ interval has bounded length.
For $b\le1$ use the polynomial velocity range.

On the line \eqref{planar}, applied to the source term alone,
gives for either density $h$ in this comparison
\[
 \|\partial_x\cD_{a_i}[h](t)\|_\infty
 \le C\int_{a_i}^t\|\partial_x j_h(u)\|_\infty\dd u
 \le \frac{\beta_i\omega_i}{\ell_i\sqrt{H_i}}
                      \frac{\Pbd(S_i)}{\delta_i}=o(H_i).
\]
Here $\partial_x=\ell_i^{-1}\partial_Q$ and
$t-a_i\le S_i/\sqrt{H_i}$. In higher dimensions apply
\eqref{cone:transverse} in \eqref{cone:curlrep} to the first derivatives
of the sources, including the charge frozen at $a_i$, which translates in $Q$.
The first derivative costs at most $\ell_i^{ -1 }$. One more transverse
derivative comes with $O(T-a_i)$. Absorbing $S_i$ in the polynomial gives
\[
 \frac{\beta_i\omega_i}{\ell_i\sqrt{H_i}}
 \frac{\Pbd(S_i)}{\delta_i}
       =H_i\gamma_i \Pbd(S_i)/\delta_i=o(H_i).
\]
In both cases
$\gamma_i \Pbd(S_i)/\delta_i=\eps_i^{1/2-o(1)}=o(\kappa_i)$
by \eqref{order:scales} and $k_i\to\infty$.
Add the error \eqref{emit:cost}. For each remaining complement
use the sum of the absolute gradient bounds for the whole group
and its selection. The transverse
reflection $\refl$ preserves both observation regions, and $\mathscr D$ fixes
the second electric component and commutes with $\DOne$. Thus \eqref{emit:split}
gives half the leading derivative to each sign in the two-charge problem.
Each reflected error has the same bound, and the remainder enters the sum once.
\end{proof}

\subsection{The two observations}
We now prove Theorem~\ref{main:transfer} and quantify the
contribution of each species along the marked paths and at $x_*$.
In Theorem~\ref{main}\textup{(c)} the two species are related by
reflection in the second coordinate. On the axis the change of sign
of $v_2$ compensates for the opposite charges, so that each species
contributes $\sigma(j_{f_\sigma})_2=j_2/2$ to the transverse current.

Uniformly along the marked paths with $g^\sigma_{i,L}>0$ for
$a_i\le t\le t_{p,i}$,
\begin{equation}\label{intro:force}
 \begin{gathered}
  \sigma\DOne(K_\FF)_1=(1+o(1))H_i,\qquad
  \sigma\DOne(K_G)_1=(\lambda_\tau+o(1))H_i,\\
  G\in\{F^\tau_{ i-1,L },\, A^\tau_{ i-1,L },\,
                       \tau\cD_{ a_{ i-1 } }[g^\tau_{ i-1,L }]\},\quad\tau\in\Sigma,\\
  \sum_{ G\in\mathfrak E\setminus\{A^\tau_{ i-1,L }:\tau\in\Sigma\} }
                          |\gradx G|=o(H_i).
 \end{gathered}
\end{equation}
Thus each source species contributes the same leading term whether
we integrate its marked current from $a_{i-1}$ or from the initial
time $t_{\rm in}$ with the initial Coulomb field included.
The ray and force estimates on the right follow by \eqref{core:side}.

At $(T-s\ell_i,x_*)$, with $\ell_i$ as in \eqref{scales:rules},
we have uniformly for $7/5\le s\le8/5$,
\begin{equation}\label{intro:two}
 \begin{gathered}
  \DOne E_2\longrightarrow+\infty,\qquad
  \DOne\big((A^\sigma_{ i-1,\nu })^E\big)_2
       =(\lambda_\sigma/2+o(1))\DOne E_2
                  \quad(\sigma\in\Sigma,\ \nu=L,R),\\
  \sum_{ G\in\mathfrak E\setminus
       \{A^\tau_{ i-1,\nu }:\,\tau\in\Sigma,\,\nu=L,R\} }
                      |\gradx G|=o(\DOne E_2).
 \end{gathered}
\end{equation}
For one species each side supplies half of the leading derivative.
For a neutral pair each species on each side supplies one quarter.
In particular, both species contribute to every transfer in
Theorem~\ref{main}\textup{(c)}.

\begin{proof}[Proof of Theorem~\ref{main:transfer} and estimates
\eqref{intro:force}--\eqref{intro:two}\VMproofmark{Theorem}{main:transfer}]
By \eqref{scales:rules}, \eqref{scales:times} and Lemma~\ref{scales:lemma},
$a_i\uparrow T$, $\sqrt{H_i}(t_{p,i}-a_i)=S_i\to\infty$ and
$\ell_i\downarrow0$. Since $H_{i+1}=4S_{i+1}^2/\ell_i^2$ and
$\log H_i=o(L_i)$, both $H_i$ and $H_{i+1}/H_i$ tend to infinity.
Take $q_i$ as in \eqref{ray:positions}.

The label decomposition and the agreement with the physical
solution follow from Proposition~\ref{reverse:limit} and
Lemma~\ref{point:lift}. Use \eqref{emit:split} for the individual
species. Transport back to $t_{\rm in}$
preserves masses and disjointness within each species.
Lemma~\ref{emit:particles} gives the mass ratio and crossings since
$\refl$ reverses only $v_2$ and \eqref{core:side} reverses both $v_1$ and $v_2$.
Lemma~\ref{hist:before} gives absolute convergence and a smooth remainder.

At $(a_i,a_i+q_i,0)$ use Lemma~\ref{incident}, \eqref{sym:trial} and
\eqref{scales:input} with $\pB_i'(0)=1$. The comparison in \eqref{forward:paste}
and \eqref{reverse:actual}, together
with the vanishing of the pulses in Proposition~\ref{slow:prop},
gives the first limit in \eqref{intro:transfer} for the actual solution.
On $(t,t+q_{i+1},0)$ during $I_i$ the same comparison bounds both transverse
terms in \eqref{intro:ray} and their first derivatives by $O(\eps_{i+1}^{1/4})$.
Neither involves $\bg$, and both vanish identically on the line.
Differentiate \eqref{intro:ray} in $x_1$ and integrate along the ray.
The initial and final slopes are $O(H_i)$ and $(1+o(1))H_{i+1}$,
respectively. Hence
\[
 -\frac{1}{2H_{i+1}}\int_{a_i}^{a_{i+1}}
       \DOne j_2(t,t+q_{i+1},0)\dd t
 =\frac{\big[\DOne R(t,t+q_{i+1},0)\big]_{t=a_i}^{t=a_{i+1}}}{H_{i+1}}
   +o(1)=1+o(1).
\]
The exterior current vanishes there. Since $\refl$ fixes the ray
and commutes with $\DOne$,
$(j_{h^\#})_2(t,x)=-(j_h)_2(t,\refl x)$ gives equal signed shares
in the two-species case.

For the representative distribution, differentiating \eqref{emit:tagprofile}
at $(X,y)=(0,0)$ gives $-1+o(1)$ for the marked current with or without
a window and for the full current with either window.
In \eqref{mat:meas} the substitution $v\mapsto\refl v$ reverses $v_2$
and reflects the weight. Thus \eqref{emit:split} gives
$-\sigma\lambda_\sigma+o(1)$ for the corresponding derivative of
species $\sigma$. In particular, since
$\ell_{i+1}/\cA_{i+1}=1/H_{i+1}$,
\[
 -\frac{\sigma}{2H_{i+1}}\int_{a_i}^{a_{i+1}}
     \DOne(j_{g^\sigma_{i,L}})_2(t,t+q_{i+1},0)\dd t
 =-\sigma\partial_X\cJ_i[g^\sigma_{i,L},1](0,0)
 =\lambda_\sigma+o(1).
\]
The same factor applies with either window, using $\sigma v_2$ in the weight.
This proves \eqref{intro:transfer}.

On a marked path apply \eqref{emit:field} with index $i-1$ at $x$ and
$\refl x$. Both have $|X|\le3/2$, where $\pB_i'=1$. Since $\mathscr D$
fixes $\mathbf e$ and commutes with $\DOne$, each source field $G$ in
\eqref{intro:force} satisfies $\DOne G=(\lambda_\tau\mathbf e+o(1))H_i$.
Now $\sigma(K_{\mathbf e})_1=\sigma v_2=1+o(1)$ and $\sum_\tau\lambda_\tau=1$.
By linearity, termwise differentiation in Lemma~\ref{hist:before},
the uniform speed bound and \eqref{hist:main},
\[
 \begin{aligned}
 \sigma\DOne(K_{A_{i-1}})_1
 &=\sum_{\tau\in\Sigma}\sigma\DOne(K_{A^\tau_{i-1,L}})_1=(1+o(1))H_i,\\
 \big|\sigma\DOne(K_{\FF-A_{i-1}})_1\big|
 &\le (1+|v|)\!\!
 \sum_{G\in\mathfrak E\setminus\{A^\tau_{i-1,L}:\tau\in\Sigma\}}
 |\gradx G|=o(H_i).
 \end{aligned}
\]
This proves \eqref{intro:force} and the claimed identity uniformly
throughout preparation. Reflection \eqref{core:side} reverses both the
longitudinal force and $x_1$ relative to the center, preserving the derivative.

At $x_*$, \eqref{axis:read} gives $\DOne E_2\ge c\kappa_i H_i\to\infty$
since $\min_{[7/5,8/5]}\Phi'>0$. Division in \eqref{hist:axis} gives
\eqref{intro:two} uniformly in $s$. The translations in
\eqref{physical:translation} preserve all these assertions.
\end{proof}

\subsection{Weighted local growth}
Along the sequence in \eqref{intro:quiet}, $\DOne E_2$ tends to zero
at $x_*$. On every ball about $x_*$ the gradient grows so rapidly
that no nonnegative power of $T-t$ makes its supremum norm integrable.

\begin{corollary}[Divergence of weighted gradient integrals]\label{weighted}
For every ball $B$ about $x_*$ and every $a\ge0$, the solutions of
Theorem~\ref{main} satisfy
\begin{equation}\label{late:int}
 \int_0^T (T-t)^a\|\nabla_x\FF(t)\|_{ L^\infty(B) }\dd t
 =\int_0^T (T-t)^a\|\DOne j_2(t)\|_{ L^\infty(B) }\dd t
 =\infty .
\end{equation}
Each species gives a divergent current integral. The same holds with $\|\DOne f_\sigma(t)\|_{ L^\infty(B\times\R^{ d_v }) }$ in place
of the current norm. In three space dimensions with $b=0$,
both \textup{(a)} and \textup{(c)} of Theorem~\ref{main} allow the total particle
mass, initial energy and lifespan to be made simultaneously arbitrarily
small while retaining any prescribed initial speed bound.
\end{corollary}

\begin{proof}[Proof\VMproofmark{Corollary}{weighted}]
Put $d=d_{g,i}/\sqrt{H_i}$. In $\mathcal U_i$ the ray
$(t+q_{i+1},0)$ and its neighbors meet no particles on
$[t_{b,i},a_{i+1}]$ by Lemma~\ref{gap}. Hence \eqref{planar}
makes $\DOne R$ constant along this ray for a time $4d$. At
$a_{i+1}$ its value in the actual solution is $(1+o(1))H_{i+1}$
by \eqref{intro:transfer}. By \eqref{forward:paste},
\eqref{reverse:actual} and Proposition~\ref{slow:prop} the same
asymptotic holds throughout the gap. This comparison does not
require the actual solution to be free of later particles there.

For large $i$ the ray lies in $B$. The first half of the gap already
contributes at least $c_a d^{ a+1 }H_{ i+1 }$ to the integral of the field
derivative. This quantity tends to infinity since $\log(1/d)=o(L_i)$ and
$\log H_{ i+1 }=2L_i+o(L_i)$ by \eqref{order:scales} and \eqref{scales:rules}.

At $a_i$ the slope is $O(H_i)=o(H_{i+1})$ by Lemma~\ref{incident},
\eqref{scales:input} and \eqref{reverse:actual}. In the differentiated
equation \eqref{intro:ray} the integrated transverse errors are
$O(\eps_{i+1}^{1/4})$ by planar agreement and \eqref{reverse:actual},
and vanish on the line. Thus along the ray
\[
 -\tfrac12\int_{a_i}^{t_{b,i}}\DOne j_2\dd t=(1+o(1))H_{i+1}.
\]
Here $T-t\ge4d$. On the axis the reflection fixes the spatial point
and reverses $v_2$, so the charge-weighted derivative of each
species is $\lambda_\sigma\DOne j_2$ by \eqref{core:proj} and
\eqref{point:data}. Consequently
\[
 \int_{a_i}^{t_{b,i}}(T-t)^a
       \|\DOne(j_{f_\sigma})_2(t)\|_{L^\infty(B)}\dd t
 \ge (2\lambda_\sigma-o(1))(4d)^a H_{i+1}\longrightarrow\infty .
\]
For $j_2$ replace $\lambda_\sigma$ by one. Bounded velocity support
gives $|\DOne(j_{f_\sigma})_2|\le C\|\DOne f_\sigma(t,x,\cdot)\|_\infty$
in every case, including the integral in $(v_1,v_2)$ on the line.

For $d_x=3$, $b=0$, center at the origin and replace $(f_\sigma,\FF)$ by
$(r^2 f_\sigma(rt,rx,v),r\FF(rt,rx))$, $r>1$. This preserves \eqref{VM} and the
velocity support and multiplies mass, initial energy and lifespan by $r^{ -1 }$.
Translate back to $x_*$.
\end{proof}

\section{The field on the scale of one wave}\label{first:section}

Proposition~\ref{sym:directions} describes the passage of a wave at the center.
To see how the two waves overlap near the singularity, we now use
the width of a single wave as our unit of length and time.
In the rescaling $\mathscr S_i$ of Theorem~\ref{first:profile}, time is measured
backwards by $s=(T-t)/\ell_i$. We reserve $s_i=\sqrt{H_i}(t-a_i)$
for the forward time of group $i$.

\begin{proof}[Proof of Theorem~\ref{first:profile}\VMproofmark{Theorem}{first:profile}]
By \eqref{point:data} and Proposition~\ref{slow:prop}, near
$(T,x_*)$ the field is that of Proposition~\ref{reverse:limit}
plus the smooth stationary field $(\bg,0)$. The latter vanishes
at the point, tends to zero in $C^1$ under $\mathscr S_i$ since
$\kappa_iH_i\to\infty$, and contributes nothing to $E_2,B_3$.

\proofstep{The remainder after truncation at index $i-1$}
Fix a ball $B$ about $x_*$ with $\overline B\subset B_\delta(x_*)$
and $i_0$ so large that the earlier pulses vanish on
$[a_{i_0},T]\times B$. On this set put
$G_i=\FF-(\FF^{\mathcal P_{i-1}}+(\bg,0))$ for $i>i_0$.
By \eqref{point:data} this is the difference of the two dynamic
fields. For $2\le r<\infty$ and $0<c_r<\min(1/10,1/r)$
we claim that, for large $i$,
\begin{equation}\label{first:remainder}
 \sup_{a_i\le t\le T}
 \left(\|G_i(t)\|_{W^{1,r}(B)}+
       \|\partial_t G_i(t)\|_{L^r(B)}\right)\le\eps_i^{c_r}.
\end{equation}
Derivatives at $T$ are taken by continuity in $L^r$ from the left.

By the open overlap in Lemma~\ref{forward:join}, each spatial
derivative of $\mathcal P_i-\mathcal P_{i-1}$ agrees locally with
that of $\mathcal V_i-\mathcal U_{i-1}$ or vanishes. On the line
the first identity holds everywhere.
The earlier groups contribute at most
$\eps_i^{1/8}$ in the spatial $C^2$ norm by
Proposition~\ref{forward:step}. Use \eqref{sym:freedata} for the free
change. For each isolated current subtract from $\cA Z$ the free
evolution of its initial field, suppressing the index $i$.
The initial correction has $H^m_{Q,y}$ norm at most $\mu \Pbd_m(S)$
in normalized units by Lemma~\ref{guards}. Spatial energy and Sobolev
embedding thus bound the physical gradient of its free evolution by
$H\mu\cP$. The same bound holds for $\cA Z^0$ by
Propositions~\ref{graph:prep} and~\ref{graph:aux}, with $Z^0=Z$ up
to $s_0$. For $W=Z-Z^0$ we have, by \eqref{cone:D},
\[
 |\nabla_x(\cA W)|\le H\big(|\partial_Q W|+\ell|\nabla_y W|\big)
       \le H(1+\ell\mu)\eps^{-1}|W|_{*,1}.
\]
On the line $\nabla_y W=0$. Since $s_i(T)<s_e$, \eqref{opt:sup}
and \eqref{opt:high} yield
\[
 \|\nabla_x(\cA W)\|_\infty\le\cP H\gamma/\sqrt\eps
          =\eps^{-o(1)},\qquad
 \|\nabla_x(\cA W)\|_2\le\cP\sqrt\ell H\gamma
          =\eps^{1/2-o(1)} .
\]
Here $\dd x_1=\ell\dd Q$. For fields independent of the unused
coordinates, passage from the cylinder to one copy of the active
coordinates multiplies the $L^2$ norm by $20^{-(3-d_x)/2}$.
In particular the factor is $1/20$ on the line. The gain $\sqrt\ell$
comes entirely from $x_1$. Interpolating with exponents $2/r$ and
$1-2/r$ on the $L^2$ and supremum bounds gives
$\eps^{1/r-o(1)}$ for this gradient in $L^r$. The regular
terms cost $O_B(\eps_i^{1/8})$ there, since
$H\mu\cP=\eps^{1/2-o(1)}$. The field values and currents change by
$O(\eps_i^{1/10})$ by \eqref{forward:value} and the velocity bound.
In the curl equations the time derivative of the field difference
is bounded by a constant times its spatial gradient plus the
current difference. This also follows directly from \eqref{planar}
on the line. Thus each increment admits any exponent
$c'_r$ strictly between $c_r$ and $\min(1/10,1/r)$ in the norms
of \eqref{first:remainder}.

For $t\in I_n$, $n\ge i$, sum these differences from $i$ to $n$
and add \eqref{reverse:actual}, using the curl equations again.
By \eqref{scales:rules} and \eqref{order:scales} the sum of any
fixed positive power of $\eps_l$ over $l\ge i$ is bounded by twice
its first term for large $i$. This proves \eqref{first:remainder}
for $t<T$. To pass to $T$, compare the full field at
$t,t'\in[a_i,T)$ with the same finite solution. In
$W^{1,r}(B)\times L^r(B)$ the difference of the pairs
$(\FF,\partial_t\FF)$ is bounded by $2\eps_i^{c_r}$ plus the
corresponding difference for $\mathcal P_{i-1}$. First choose $i$
large, then let $t,t'\uparrow T$ using smoothness of that fixed
solution. Completeness gives a $W^{1,r}$ field trace agreeing with
\eqref{sym:uniform-tail} after restoring $(\bg,0)$, and an $L^r$
trace of $\partial_t\FF$. Passing to the limit in
$\FF(t')-\FF(t)=\int_t^{t'}\partial_u\FF(u)\dd u$ in $L^r(B)$
identifies the latter with the left derivative in $L^r(B)$.
This proves \eqref{first:remainder} at $T$ as well. All these
bounds are local to $B$, so the tails in \eqref{line:gauss}
do not enter.

\proofstep{The wave from group $i-1$ and the limiting profile}
Write $j=i-1$, $h=T-t$, $h_i=T-a_i$ and $r_\nu=h+\nu(x_1-X_*)$.
For $a_i\le t\le T$, $|y|\le r_j/4$, use $\mathcal U_j$
for $\mathcal P_j$ by \eqref{forward:paste}. If both offsets lie in
$[-\ell_j/4,2h_i]$, the dynamic longitudinal field vanishes by
Gauss' law and reflection. The wave at either offset $r_\nu$ is
\begin{equation}\label{first:finite}
 \begin{gathered}
  \cA_j J_j^R(Q)+\Lambda^{[i]}(r_\nu),\\
  Q=\frac{r_\nu+d_j}{\ell_j}=q_{*,j}+\eps_j X,\qquad
  X=\frac{r_\nu+d_i}{\ell_i}.
 \end{gathered}
\end{equation}
Indeed, on tracing the ray back to $t_{b,j}$ its own offset stays
fixed and the opposite offset increases. The two groups at index $j$
miss it by \eqref{sym:behind}, and the older ones by
\eqref{sym:distance}. Thus \eqref{planar} transports the outgoing
value unchanged. Use \eqref{ray:positions}, \eqref{axis:lambda}
and Proposition~\ref{axis:closed} to obtain \eqref{first:finite}.

For $0\le s\le M$, $|z|\le M$ and $t=T-\ell_i s$, $x=x_*+\ell_i z$,
we have $M\ell_i\ll h_i$ and
\[
 X=q_{c,i}+s+\nu z_1+O(S_i^{-10})
\]
by Lemma~\ref{axis:traces}. The trace $\Lambda^{[i]}$ is zero here
since $|r_\nu|\ll d_{g,i}/\sqrt{H_i}$. By \eqref{axis:transition}
the remaining field component equals $R_i^b(X)$.
Since $p_i+4\to\infty$, \eqref{sym:bare} and \eqref{axis:rise} give
\[
 \frac{R_i^b(X)}{\kappa_i\cA_i}
    =\Phi(X-q_{c,i})+\frac{e_i(X)}{\kappa_i}.
\]
The last term tends to zero in $C^1$ by \eqref{axis:barebounds}
and $\kappa_i^{-1}\le S_i^{1/10}$. On any fixed cylinder
$[0,M]\times\{|z|\le M\}$, \eqref{first:remainder} gives
\[
 \|\mathscr S_i G_i\|_{C_sL^r_z}
 +\ell_i^{-1}\|\nabla_{s,z}(\mathscr S_i G_i)\|_{C_sL^r_z}
 \le C_{M,r}\frac{\ell_i^{-d_x/r}\eps_i^{c_r}}{\kappa_i\ell_i H_i}
 \longrightarrow0 .
\]
Indeed the spatial change of variables costs only $\ell_i^{-1/r}$
on the line, and in all dimensions each derivative in $s,z$ gains
$\ell_i$. The limit follows from $|\log\ell_i|=o(S_i)$ and
$\kappa_i H_i\to\infty$. Together with the stationary field estimate
this proves the asserted convergence through first derivatives,
also for $r<2$ by inclusion on bounded sets. For fixed $0<\alpha<1$
choose $r>(d_x+1)/(1-\alpha)$. The convergence just proved implies
convergence in $W^{1,r}$ on the space-time cylinder, hence in
$C^{0,\alpha}$ up to $s=0$. The space-time dimension here is two
on the line.

For the marked fields apply \eqref{emit:vector} and \eqref{emit:field}
at index $j$. Indeed $|X|\le S_i^8$, $|y|\le r_j/16$ for large $i$.
By \eqref{emit:split} and \eqref{core:side} the coefficient of
$\lambda_\sigma\mathbf e_\nu$ in the rescaled field is
\[
 -\frac{4+\kappa_i-\pB_i(X)}{\kappa_i}+o(1)
   =\Phi(X-q_{c,i})-1+o(1).
\]
The spatial derivatives have the corresponding limits. To justify
the time derivative and the endpoint, recall from the proof of
Lemma~\ref{emit:comparison} that at $a_i=a_{j+1}$ the group on
either side is separated longitudinally from the center by at least
$c\ell_j S_j^3$, by \eqref{sym:behind} and the path comparison of
Proposition~\ref{reverse:limit}. The remaining time is at most $\ell_j$.
Even allowing speed three for the particles and speed one for the
backward cone, $M\ell_i+4\ell_j=o(\ell_j S_j^3)$. Hence on a
neighborhood of the observation cylinder each marked field agrees
up to $T$ with the free evolution of its own data at $a_i$. This
gives smooth continuation there for each fixed $i$, and the
homogeneous curl equations give convergence of the rescaled time
derivatives from the spatial ones. On the line the separation
and \eqref{line:source} give the constant
\[
 \big((A^\sigma_{j,\nu})^E\big)_1
       =\tfrac12\sigma\nu M(g^\sigma_{j,\nu})
\]
on this cylinder, with $\nu=1$ for the left family. Its modulus
is $o(\kappa_i\cA_i)$ by the mass bound in the proof of
Proposition~\ref{emit:prop}. Both derivatives vanish, without any
cancellation between species. This proves \eqref{first:emitted}.
\end{proof}

\section*{Acknowledgement}
Feimin Huang is partially supported by the National Key R\&D Program
of China (Grant~No.~2021YFA1000800) and the National Natural Science
Foundation of China (Grant~No.~12288201). Jingpeng Wu is supported by
the National Natural Science Foundation of China (Grant~No.~12501282).
Hang Xiong is supported by the National Natural Science Foundation of
China (Grant~No.~12601438).

\section*{AI Disclosure}
This work was carried out with extensive assistance from generative AI tools.
Human contributions included formulating the research problem and the main
conjectures, directing the AI-assisted research, verifying the mathematical
arguments, and reviewing and revising successive drafts; generative AI tools
developed the proofs and drafted the bulk of the manuscript. The three authors
jointly assume full responsibility for the manuscript.

Specifically, in mid-November 2026, an AI-assisted study of a simpler
nonrelativistic vector Vlasov--wave system revealed a blowup mechanism driven
by wave--particle resonance. Building on this mechanism, blowup constructions
for the nonrelativistic Vlasov--Maxwell system were obtained in $1.5$ and $2$
dimensions in late November and extended to $3$ dimensions in early December.
Subsequent refinements yielded a precise characterization of the first
singularity.

\end{document}